\documentclass[11pt,a4paper]{amsart}
\usepackage[T1]{fontenc}
\usepackage[utf8]{inputenc}
\usepackage[english]{babel}
\usepackage{csquotes}
\usepackage{lmodern,microtype}
\usepackage{amsmath,amssymb,amsthm,mathtools}
\usepackage{mathrsfs}
\usepackage{graphicx}
\graphicspath{{./}{figures/}}
\usepackage{xcolor}
\usepackage{tikz}
\usepackage{tikz-cd}
\usetikzlibrary{arrows.meta,calc,positioning,decorations.pathreplacing,decorations.markings,shapes.geometric}
\usepackage[a4paper,textwidth=6.05in,textheight=9.2in,centering,headsep=18pt]{geometry}
\usepackage{enumitem,booktabs,array,longtable}

\usepackage[hidelinks]{hyperref}
\usepackage{aliascnt}
\usepackage[capitalize,nameinlink]{cleveref}
\hypersetup{pdftitle={Algebraically ramified solutions of a genuinely nonlinear equation: datum-dependent cusps, their classification, and the birth of shocks},
  pdfauthor={Denys Dutykh and Eric Leichtnam}}

\definecolor{navy}{HTML}{17365D}
\definecolor{wine}{HTML}{8E2A3F}
\definecolor{teal}{HTML}{007F86}
\definecolor{ochre}{HTML}{B66A19}
\definecolor{plum}{HTML}{6E4B9E}
\definecolor{lilac}{HTML}{9C86C8}
\definecolor{ink}{HTML}{1C1C1C}
\definecolor{slate}{HTML}{5C6670}
\definecolor{mist}{HTML}{C7CDD4}
\definecolor{sand}{HTML}{F1EBDD}
\definecolor{paper}{HTML}{FBF9F4}

\numberwithin{equation}{section}
\newtheorem{theorem}{Theorem}[section]
\newaliascnt{proposition}{theorem}\newtheorem{proposition}[proposition]{Proposition}\aliascntresetthe{proposition}
\newaliascnt{lemma}{theorem}\newtheorem{lemma}[lemma]{Lemma}\aliascntresetthe{lemma}
\newaliascnt{corollary}{theorem}\newtheorem{corollary}[corollary]{Corollary}\aliascntresetthe{corollary}
\newtheorem*{lemma*}{Lemma}
\newtheorem{maintheorem}{Theorem}

\theoremstyle{definition}
\newaliascnt{definition}{theorem}\newtheorem{definition}[definition]{Definition}\aliascntresetthe{definition}
\newaliascnt{example}{theorem}\aliascntresetthe{example}
\theoremstyle{remark}
\newaliascnt{remark}{theorem}\newtheorem{remark}[remark]{Remark}\aliascntresetthe{remark}
\crefname{proposition}{Proposition}{Propositions}
\crefname{lemma}{Lemma}{Lemmas}
\crefname{corollary}{Corollary}{Corollaries}
\crefname{definition}{Definition}{Definitions}
\crefname{example}{Example}{Examples}
\crefname{remark}{Remark}{Remarks}
\crefname{figure}{Figure}{Figures}
\crefname{maintheorem}{Theorem}{Theorems}
\crefname{lemma*}{Lemma}{Lemmas}

\newcommand{\C}{\mathbb C}
\newcommand{\R}{\mathbb R}
\newcommand{\Z}{\mathbb Z}
\newcommand{\OO}{\mathcal O}
\newcommand{\cA}{\mathcal A}
\newcommand{\Nm}{\operatorname{N}}
\newcommand{\Tr}{\operatorname{Tr}}
\newcommand{\Id}{\mathrm{Id}}
\newcommand{\rr}{\mathbf r}
\newcommand{\BB}{\mathcal B}
\newcommand{\HH}{\mathcal H}
\newcommand{\EE}{\mathcal E}
\newcommand{\DD}{\mathscr D}
\newcommand{\SSop}{\mathscr S}
\newcommand{\TT}{\mathscr T}
\newcommand{\LL}{\mathscr L}
\newcommand{\jj}{\mathsf U}

\newcommand{\cmaj}{c_{\rm maj}}
\newcommand{\ealg}{\varepsilon_{\rm alg}}

\newcommand{\auxY}{\mathbf Y}

\title[Algebraically ramified solutions and the birth of shocks]{Algebraically ramified solutions\\ of a genuinely nonlinear equation:\\ datum-dependent cusps, their classification,\\ and the birth of shocks}

\author{Denys Dutykh}
\address{Mathematics Department, Khalifa University of Science and Technology, PO Box 127788,
Abu Dhabi, United Arab Emirates}
\email{Denys.Dutykh@ku.ac.ae}
\urladdr{https://www.denys-dutykh.com/}

\author{\'Eric Leichtnam}
\address{CNRS, Institut de Math\'ematiques de Jussieu--Paris Rive Gauche, UMR 7586, B\^atiment Sophie
Germain, 56-58 avenue de France, BC 7012, 75205 Paris Cedex 13, France}
\email{Eric.Leichtnam@imj-prg.fr}

\date{}
\dedicatory{\`A la m\'emoire de Claude Bardos, en t\'emoignage d'admiration et reconnaissance.}

\begin{document}
\begin{abstract}
For linear equations, the singularities of a ramified Cauchy datum propagate along characteristics fixed in
advance. We show what replaces this principle for the genuinely nonlinear equations
$\partial_t^mu=(\partial_x^{m-1}u)\,\partial_x^mu$ of every order $m\geqslant2$. A single datum ramified like a cube root at a smooth point of the initial line produces a
solution ramified along a cusp whose position and opening depend on the datum. The solution is an iterated
primitive, normalized on one section, of a function algebraic over a depressed cubic; this proves the
existence statements of two conjectures of our earlier work. The construction solves a regular Goursat problem
on a smooth normalization, where the solution is an integral surface of the Cartan distribution of the space of
jets. The solutions of the conjectured form are not unique: they are parametrized by one holomorphic function
of time, the speed at which the section carrying the vanishing lower jets crosses the characteristics, which
corrects a uniqueness expectation of that work. For real compressive data the cusp is the birth of a shock. Two complex
branch points meet on the real axis, three real sheets appear, the two determinations merging at a fold differ
by a half-integer power of the distance to the fold, and a conservative compressive shock is built inside the cusp from the
outer sheets; to second order in time, its front is the barycentre of the fronts of the individual conservation
laws. The link of the
cusp is the trefoil, and the monodromy is the reduction modulo two of the action of the braid group on the
periods of an elliptic curve attached to the solution.
\end{abstract}

\maketitle
\setcounter{tocdepth}{1}
\begingroup\small\setlength{\parskip}{0pt}\tableofcontents\endgroup
\section{Introduction}\label{sec:introduction}

\begin{figure}[tbp]
\centering
\includegraphics[width=\textwidth]{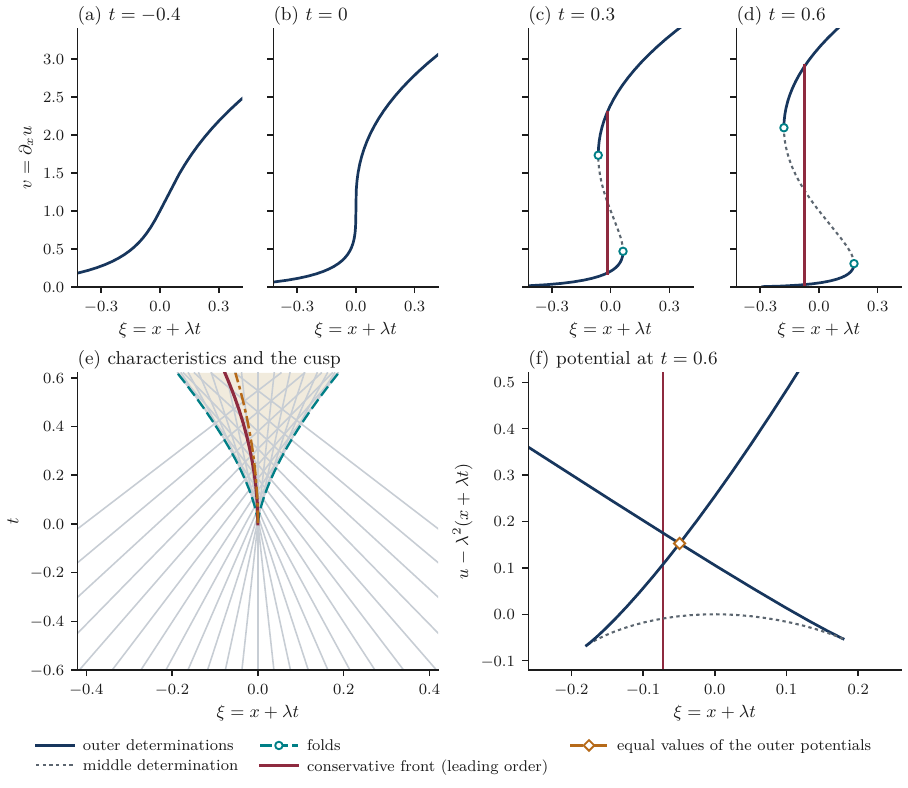}
\caption{The birth of the cusp and of the shock, for an explicit solution of \eqref{eq:pdeintro} with $m=2$
(\cref{prop:explicit}, $\lambda=\mu=1$). Panels (a)--(d) show the bounded jet $v=\partial_xu$ against $\xi=x+\lambda t$
before, at and after $t=0$: one real determination for $t<0$; for $t>0$ three, the outer ones solid and the middle one
dotted, between two folds; the conservative shock jumps between the outer determinations, whose values at the front it
corrects only by $O(t^2)$ (\cref{prop:reflection}). Panel (e) is the space--time diagram:
the characteristics, their envelope (the real cusp), the shock front of \cref{thm:shock} and the curve where the outer
determinations of the potential are equal. Panel (f) shows the multivalued part of the potential at a positive time.}
\label{fig:birth}
\end{figure}

For a linear partial differential equation with analytic coefficients, a singularity of the Cauchy data
propagates along characteristics determined in advance by the operator: the solution of a ramified Cauchy
problem is ramified around the characteristic hypersurfaces issued from the singular set of the data, a
principle that goes back to Leray and was developed by G\aa rding, Kotake, Hamada and Wagschal
\cite{Leray1957,Garding1964,Hamada1969,Hamada1976,Wagschal1974} and, for data with algebraic singularities,
by the second author \cite{Leichtnam1993}. For a genuinely nonlinear equation this principle fails, because
the characteristics depend on the solution. This paper describes exactly how it fails for the quasilinear
equations
\begin{equation}\label{eq:pdeintro}
 \partial_t^mu=\bigl(\partial_x^{m-1}u\bigr)\,\partial_x^mu,\qquad m\geqslant2 .
\end{equation}
A single Cauchy datum ramified like $x^{1/3}$ at the smooth point $x=0$ of the initial line produces a
solution ramified along a \emph{singular} curve, a cusp, whose position and opening depend on the datum. We
construct these solutions, we classify them, and we follow them onto the real line, where, for real compressive data,
the cusp is the birth of a shock (\cref{fig:birth}). The existence statement was conjectured in \cite{Dutykh2025}, where the
phenomenon was isolated for the Burgers equation and numerical evidence was given for $m=2$.

\subsection{The setting}
All statements are local. The data are germs on the initial covering $x=s^3$,
\begin{equation}\label{eq:dataintro}
 \widehat f(s)=f(s^3)=s^{3(m-1)}\psi(s),\qquad \psi\in\C\{s\},\qquad \psi(0)\psi'(0)\neq0 ;
\end{equation}
they contain the data of Conjectures~7.1 and~7.4 of \cite{Dutykh2025} (\cref{prop:conjecturedata}). On the
covering, the derivative of order $m-1$ of the datum is
$f_{m-1}(s)=(\partial_x^{m-1}f)(s^3)=\alpha+\beta s+\gamma s^2+O(s^3)$ with $\alpha=(m-1)!\,\psi(0)\neq0$ and
$\beta\neq0$: it is bounded, and its first non-integral term is a nonzero multiple of $x^{1/3}$. A root $\lambda$ of
$\lambda^m=\alpha$ selects one family of characteristics, of speed $-a(\partial_x^{m-1}u)$ with $a(w)^m=w$ and
$a(\alpha)=\lambda$, and we write $a(f_{m-1}(s))=\lambda+\mu s+\nu s^2+O(s^3)$, where $\mu=\beta/(m\lambda^{m-1})\neq0$
measures the interaction between the genuine nonlinearity of the family and the singular part of the datum.

The solutions are written with a normalized primitive. On the surface $z^3=pz+q$, with coordinates $(p,z)$, put
\[
 (Ig)(p,z)=\int_0^z(3\xi^2-p)\,g(p,\xi)\,d\xi ;
\]
this is a primitive with respect to $q$ at fixed $p$, because $(3\xi^2-p)\,d\xi$ is the differential of $q=\xi^3-p\xi$
along a curve $p=\mathrm{const}$ of the surface; it is normalized by the vanishing on the whole curve $z=0$, and
$I^{m-1}$ is its iterate, normalized at each step (\cref{sec:primitives}).

A short computation explains the form of these solutions. Label each characteristic of the selected family by the
point $x=\varrho^3$ of the initial line from which it leaves, so that the label $\varrho$ is the coordinate of the
initial covering. At leading order in the scaling $\varrho\sim t^{1/2}$, $x+\lambda t\sim t^{3/2}$, the characteristic
with label $\varrho$ moves with the speed $-a(f_{m-1}(\varrho))=-(\lambda+\mu\varrho)$ and reaches at the time $t$ the
point $x=\varrho^3-(\lambda+\mu\varrho)t$. Its label is therefore a root of the depressed cubic
$z^3=\mu t\,z+(x+\lambda t)$, that is, of $z^3=pz+q$ with $p=\mu t$ and $q=x+\lambda t$. Characteristics with
neighbouring labels cross where $\partial x/\partial\varrho=3\varrho^2-\mu t$ vanishes, and their envelope is the
discriminant $4p^3=27q^2$: a cusp with its vertex at the singular point of the datum, tangent to the characteristic
$x+\lambda t=0$, and of half-width $2(\mu t/3)^{3/2}$. Across the labels the jet $v=\partial_x^{m-1}u$ varies by
$\beta\varrho$, of order $\sqrt t$, and along a characteristic by $O(t)$, so that $v$ is carried by the
characteristics at leading order; and $u$, whose derivative of order $m-1$ in $x$ is $v$, is obtained from $v$ by
$m-1$ integrations in $x$, that is, in this model, in $q$ at fixed $p$, normalized on the curve where its lower jets
vanish. This is
the form $I^{m-1}(\cdot)$. The model is exact when $a(f_{m-1}(s))=\lambda+\mu s$, and it is then the explicit solution of
\cref{prop:explicit}, whose characteristics and cusp are drawn in \cref{fig:birth}(e). What \cref{thm:main} adds is
that, for every admissible datum, the covering is exactly a cubic $z^3=pz+q$ and its branch locus the cusp
$4p^3=27q^2$, in holomorphic coordinates $(p,q)$ whose linear parts are $\mu t$ and $x+\lambda t$, although in general
the characteristics are then curved and the generator $z$ is no longer a label.

\subsection{The main results}
The first theorem answers the existence question of \cite{Dutykh2025}.

\begin{maintheorem}[Existence]\label{thm:main}
For every $m\geqslant2$, every datum \eqref{eq:dataintro} and every root $\lambda$, there are holomorphic germs
$p,q,a_0,a_1,a_2$ at the origin of $\C^2$, with
\[
 p(0,x)=0,\qquad q(0,x)=x,\qquad p_t(0,0)=\mu,\qquad q_t(0,0)=\lambda,
\]
such that $(p,q)$ are local coordinates and the function
\[
 u=I^{m-1}\bigl(a_0+a_1z+a_2z^2\bigr),\qquad z^3=p(t,x)\,z+q(t,x),
\]
the amplitudes being expressed in $(p,q)$, solves \eqref{eq:pdeintro} on every regular branch and satisfies
$u(0,s^3)=\widehat f(s)$ on the initial covering $z=s$. The covering is finite of degree three with smooth source, its
branch locus is the cusp $4p^3=27q^2$, with tangent $x+\lambda t=0$, the monodromy group of the three determinations is
$S_3$, and $\partial_x^mu$ has a genuine pole along the critical curve. The same solution is
$u=\sum_j\widetilde a_jI^{m-1}(z^j)$ with holomorphic $\widetilde a_j$.
\end{maintheorem}

This proves the existence statements of Conjectures~7.1 and~7.4 of \cite{Dutykh2025} (\cref{cor:conjectures}), and,
in the notation of its Conjecture~9.2, the case of one space variable and cubic ramification for this operator. The
cusp is datum dependent: its tangent depends on $\psi(0)$ through $\lambda$, its opening on $\psi'(0)$ through $\mu$, and
the whole germs $p,q$ on the whole datum. It is singular although the singular set of the datum is a smooth point of the
initial line, and the monodromy changes from the cyclic group $\Z/3$ of the datum to the symmetric group $S_3$.

The conjectures of \cite{Dutykh2025} were accompanied by the expectation that the solution of the conjectured form is
unique once the root is fixed. The second theorem shows that it is not, and describes all the solutions. The size of
the freedom can be anticipated. At a regular point of the initial line, an equation of order $m$ with the single trace
$u(0,x)$ would leave $m-1$ functions of $x$ free, the traces $\partial_t^ju(0,x)$ for $1\leqslant j\leqslant m-1$. At
the singular point the conjectured form asks instead that all the jets of order less than $m-1$ vanish on a curve
through it, which amounts to $m-1$ conditions on the jet of order $m-1$, one for each transverse coordinate
(\cref{sec:rankone}), while the curve itself is not prescribed. The conditions balance the free traces, and what
remains free is the curve, one germ of one variable, whatever the order $m$.

\begin{maintheorem}[Classification]\label{thm:B}
The solutions of the form of \cref{thm:main}, with $p(0,x)=0$, $q(0,x)=x$, $q_t(0,0)=\lambda$, and with the given datum,
are in bijection with the germs of one variable $\mathfrak b\in\frac\nu3+t\,\C\{t\}$. The germ $\mathfrak b$ is the speed
at which the curve $z=0$, where all the jets of order less than $m-1$ of the solution vanish, crosses the selected
characteristics. If two germs differ by $k\,t^n+O(t^{n+1})$, $k\neq0$, the traces on the initial covering of the
derivatives $\partial_t^j\partial_x^{m-1-j}u$, $1\leqslant j\leqslant m-1$, of the two solutions agree below the order
$s^{3n+3}$, and the vector of their differences is
$\frac{2m^2(n+2)\lambda^{m-1}\mu}{(3m-1)(n+1)}\,k\,D^{n+1}h\,s^{3n+3}+O(s^{3n+4})$; this vector is not zero, although
some of its components may vanish. Here $h=(j\lambda^j/m)_j$, and $D$ is the explicit
matrix \eqref{eq:varpiD} of the transverse part of the characteristic system, taken at the value $\alpha$ of
$\partial_x^{m-1}u$ at the singular point; its eigenvalues are $1/(\lambda(\omega^l-1))$, $\omega=e^{2\pi i/m}$,
$1\leqslant l\leqslant m-1$.
\end{maintheorem}

\Cref{thm:classification,thm:leading,prop:spectrum} prove this statement. In particular the uniqueness expected in
\cite{Dutykh2025}, in its preface and in the paragraph that follows its Remark~7.2, fails for every admissible datum; the solution of the conjectured form is unique only
modulo one holomorphic function of time, and a simple wave belongs to the class if and only if $\nu=0$
(\cref{cor:nonuniqueness}).

The third theorem reads the solutions on the real line. For real data, a real root and the compressive sign $\mu>0$,
the cusp is real for $t>0$, and the model above shows what to expect. For $t<0$ the branch points of the solution in
the complex $x$-plane are two complex conjugate points; they reach the real axis at $t=0$, and for $t>0$ they become
the two folds of a real cusp, between which the cubic has three real roots. At the centre of the cusp the outer labels
are $\pm\sqrt{\mu t}$ at leading order, so that the jets of order $m-1$ of the two outer determinations differ by
$2\beta\sqrt{\mu t}$ at leading order, in the direction of the characteristic eigenvector. A single-valued solution that
continues the smooth one on both sides of the cusp must therefore jump from one outer determination to the other, and
the jump conditions then force a correction of the order $t^{3/2}$.

\begin{maintheorem}[The birth of the shock]\label{thm:C}
For real compressive data and the solution of \cref{thm:main} constructed with the transport parameter $\nu/3$, two
complex conjugate branch points, at the distance $2(\mu|t|/3)^{3/2}+O(t^2)$ from the
real axis at the time $t<0$, reach it at $t=0$; for $t>0$ there are three real determinations between the folds
$x=-\lambda t\pm2(\mu/3)^{3/2}t^{3/2}+O(t^2)$. At a fold the two merging determinations differ by
$y^{m-1/2}$ times a nonvanishing holomorphic function of $t$ and of the coordinate $y$ measured from the fold, and the
discriminant of the
three determinations is $\Delta^{2m-1}C^2$ with $C$ holomorphic. Inside the cusp, on a horn of width $O(t^{3/2})$
about the front $x=-\lambda t+\sigma_4t^2$, there is a conservative weak solution whose order-$(m-1)$ jet jumps across
the front by $2\beta\sqrt\mu\sqrt t+O(t^{3/2})$ in the direction of the characteristic eigenvector, whose jets on the
two sides are those of the outer determinations of $u$ corrected by $O(t^{3/2})$, and which is compressive; these two
jets are the values of one analytic function at $(\sqrt t,\eta)$ and at $(-\sqrt t,-\eta)$, where
$\eta=(x-\varsigma(t))/t^{3/2}$.
The $m$ fronts on which the potentials of the $m$ conservation laws are continuous are distinct, their coefficients of
$t^2$ are equally spaced, and the front of the shock is their barycentre to second order: its coefficient $\sigma_4$ of
$t^2$ is the mean of theirs.
\end{maintheorem}

The proofs are \cref{prop:realcusp,thm:fold,prop:discriminant,thm:shock,prop:reflection,thm:barycentre}. The last
assertion stops at the second order: for the explicit solutions, the barycentre of the fronts of the laws leaves the
front of the shock at the order $t^3$, and for $m\geqslant3$ the fronts cease to be equally spaced at that order
(\cref{prop:beyondsecond}). Two features
deserve emphasis. The outer determinations of $u$ cannot simply be glued: their jets violate the jump conditions at the
third order in the jump (\cref{prop:defect}), their potentials are equal, for even $m$, only along a curve that is not a
conservative front, and for odd $m$ never (\cref{prop:outerjump}). And for $m=2$ the shock dissipates the energy of the
nonlinear string (\cref{prop:energy}).

\subsection{Relation to previous work}
The present work continues \cite{Leichtnam1985,Leichtnam1987,Leichtnam1990,Leichtnam1991,Leichtnam1993} and
\cite{Dutykh2025}. In \cite{Leichtnam1987} the second author constructed solutions ramified around a smooth hypersurface
depending on the datum, the case of an algebraic equation of degree two; the cubic case conjectured in \cite{Dutykh2025}
is harder because the discriminant of a cubic is singular. Caflisch, Ercolani, Hou and Landis \cite{Caflisch1993}
constructed multivalued analytic solutions of $2\times2$ hyperbolic or elliptic systems whose branch points move with
the solution along envelopes of characteristics, and proved that the stable singularities are square-root branch
points, cube-root branch points formed by the tangential collision of two square-root branch points of one family,
and umbilics \cite[Theorems~1.1 and~1.2]{Caflisch1993}; their Burgers example with the datum $-x^{1/3}$
\cite[Section~2.1]{Caflisch1993} is the case $m=1$ of our picture, and for $m=2$ our companion system belongs to their
class, near the vertex of our cusp. What is new here is the order $m\geqslant3$, where the equation has $m$ characteristic
speeds; and, for every $m\geqslant2$, a cusp produced by a single trace prescribed on the initial line, with tangent
and opening read from the datum, which is a degenerate case of their analysis, since a branch point of full Cauchy data
on the initial line generically splits into folds of both families \cite[p.~478]{Caflisch1993}; the global algebraic
form of the solutions, their classification, and the real analysis of the shock.

The real picture belongs to the theory of shock formation. For $m=2$ the companion system is the $p$-system of the
nonlinear string \cite{Zabusky1962}; the formation of singularities \cite{Zabusky1962,Lax1964,John1974,Klainerman1980} and the
construction of the shock issuing from the first singular point \cite{Lebaud1994,Chen2001a,Kong2002} are classical. For
the compressible Euler equations in several space dimensions, the shock development problem has been solved in
spherical symmetry \cite{Christodoulou2016}, in azimuthal symmetry \cite{Buckmaster2022a} and, in its restricted form,
without symmetry \cite{Christodoulou2019}; the formation of the first singularity \cite{Buckmaster2022} and the boundary
of the maximal development that the general problem requires \cite{Shkoller2024} have also been described. Our shock is
a germ on a horn, not the entropy solution of the Cauchy problem that the works on the $p$-system construct for $m=2$
(\cref{rem:entropysolution}). What it adds is the next order of the expansion, explicit in the datum and valid for every $m$:
the coefficient $\sigma_4$ of $t^2$ of the front, which their estimates leave in a remainder and which is also the
coefficient of the first approximate front of Chen and Dong \cite{Chen2001a} (\cref{prop:incidentfront}), the amplitude
of the jump, and traces that are analytic in $\sqrt t$.
The universal cubic of \cref{prop:universal} is the self-similar Burgers profile at a preshock
\cite{Eggers2009,Buckmaster2022a}. The geometric theory of multivalued solutions \cite{Krasilshchik1986,Lychagin1985}
provides the frame of \cref{sec:jets}. Lychagin's principle of building discontinuous solutions from multivalued ones, one
conservation law at a time \cite[\S4]{Lychagin1985}, is the starting point of \cref{thm:barycentre}, which shows that for
our system the $m$ laws propose $m$ distinct fronts, and that the conservative shock sits at their barycentre to second
order.

Two published statements are corrected here. Besides the expectation of uniqueness of \cite{Dutykh2025}, which
\cref{thm:B} replaces (\cref{sec:classification}), the
discussion of the Burgers equation in \cite[\S4.3.1]{Dutykh2025} places the shock created by the datum $x^{1/3}$ at the
time when two characteristics meet; the entropy shock is in fact stationary at $x=0$ from the initial time, and the
meeting point is not on it (\cref{sec:burgers}).

\subsection{The method}
\begin{figure}[tbp]
\centering
\begin{tikzpicture}[node distance=0.55cm and 0.6cm,
 box/.style={draw=ink,fill=navy!8,rounded corners=2pt,align=flush center,font=\small,inner sep=4pt,text width=3.8cm},
 res/.style={draw=ink,fill=wine!8,rounded corners=2pt,align=flush center,font=\small,inner sep=4pt,text width=3.8cm},
 arr/.style={-{Stealth[length=2.2mm]},draw=slate,line width=0.6pt}]
 \node[box] (data) {datum $f(s^3)$, root $\lambda$,\\ parameter $\mathfrak b$};
 \node[box,right=of data] (gours) {regular Goursat problem for $(v,J,\mathbf r)$\\ (\cref{thm:goursatexists})};
 \node[box,right=of gours] (recon) {covering of degree~3 and tower of jets (\cref{thm:ramified})};
 \node[box,below=of recon] (normal) {cubic $z^3=pz+q$,\\ with $z=0$ on the section\\ (\cref{lem:cubic})};
 \node[res,left=of normal] (thmA) {\cref{thm:main}:\\ $u=I^{m-1}(a_0+a_1z+a_2z^2)$};
 \node[res,left=of thmA] (thmB) {\cref{thm:B}: all solutions $\leftrightarrow\mathfrak b$\\ (\cref{thm:classification,thm:leading})};
 \node[box,below=of normal] (prim) {branch differences, folds, discriminant (\cref{sec:primitives,sec:real})};
 \node[res,left=of prim] (thmC) {\cref{thm:C}: real cusp and conservative shock (\cref{sec:shock})};
 \draw[arr] (data) -- (gours);
 \draw[arr] (gours) -- (recon);
 \draw[arr] (recon) -- (normal);
 \draw[arr] (normal) -- (thmA);
 \draw[arr] (thmA) -- (thmB);
 \draw[arr] (normal) -- (prim);
 \draw[arr] (prim) -- (thmC);
\end{tikzpicture}
\caption{The architecture of the proofs: the auxiliary Goursat problem is solved for every transport parameter, the
covering and the jets are reconstructed, the cubic normal form is found, and the three theorems follow.}
\label{fig:architecture}
\end{figure}
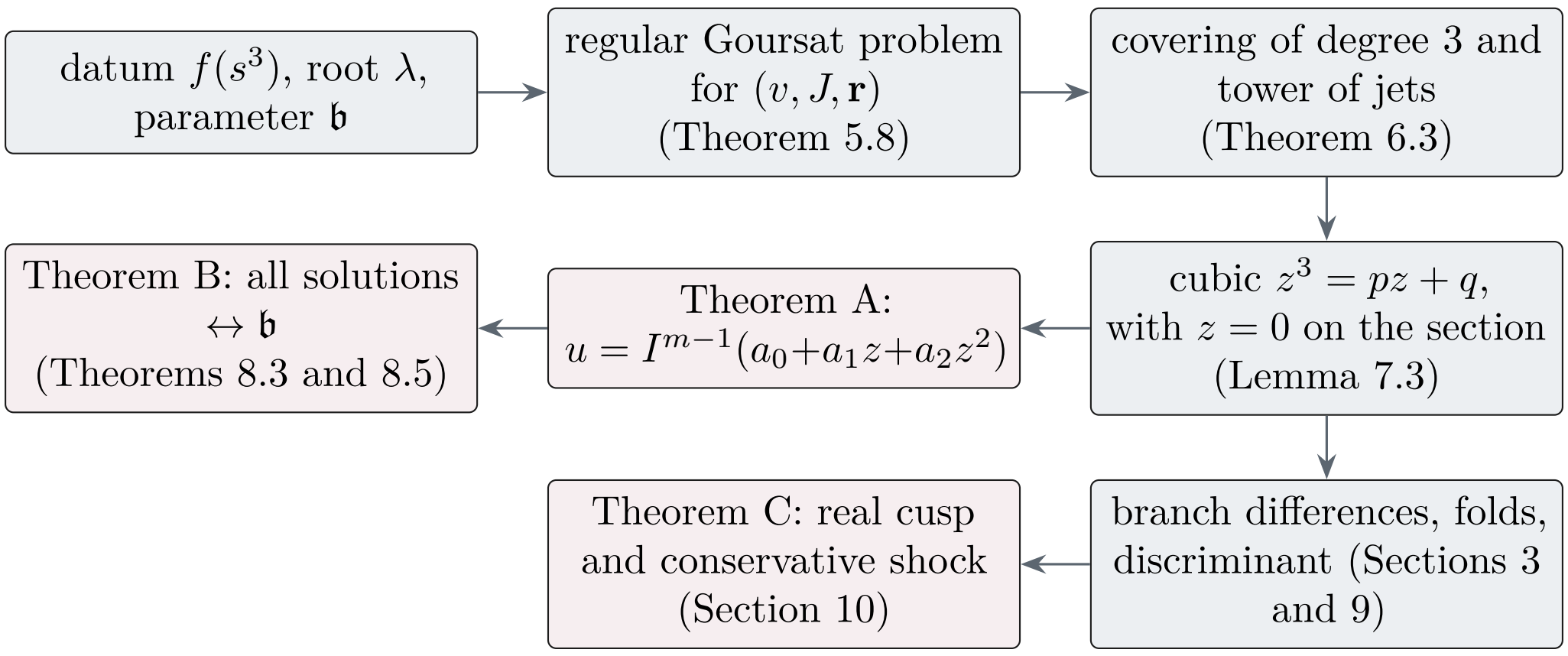

The solution is not obtained by substituting an ansatz: the cubic form is a normal form found at the end. Four
obstructions organize the proof. First, the physical derivatives become singular on the ramification locus, so the
equation is written on a normalization plane $(t,s)$, as an integral surface of the Cartan distribution of the space of
jets of order $m-1$ whose projection to the base folds (\cref{sec:cartan,fig:pleat}), with the Jacobian of the
projection cleared. Second, the characteristic reduction is not a Cauchy problem: after separating the characteristic
eigenvector from the transverse directions it becomes a regular Goursat problem with data on the two axes $t=0$ and $s=0$
(\cref{prop:goursatreduction,fig:goursat}), solved by an explicit linear inverse, majorants and the stabilization of
Taylor coefficients (\cref{sec:goursat}); \cref{fig:roadmap} shows the chain of reformulations that leads to it. Third, for $m>2$ the vanishing of $u$ on a curve does not determine an iterated
normalized primitive, so the construction produces the whole tower of jets with all lower jets vanishing on one section
(\cref{sec:reconstruction}); the rank-one condition imposed there is Hadamard's description of the jets of a function
vanishing to order $m-1$ along a curve. Fourth, the generator given by Weierstrass preparation does not vanish on that
section; a trace-free algebraic correction does, for every transport parameter, and the initial normalization holds when
$\mathfrak b(0)=\nu/3$ (\cref{lem:cubic}). The transport parameter $\mathfrak b$, which lets the section on which the
lower jets vanish slide across the characteristics, is the only free object of the construction, and \cref{thm:B} shows that it is exactly the freedom of the
problem: at the singular point of the datum, the hypothesis of the theorem of Cauchy and Kovalevskaya fails, and the
freedom it creates is one function of one variable (\cref{sec:freedom}). \Cref{fig:architecture} shows how these steps
lead to the three theorems.

\subsection{Structure and connections}
The solutions belong to several parts of mathematics at once, and \cref{sec:structure} records how. They are algebraic of
degree three over the field of meromorphic germs, with differential Galois group $S_3$. The link of the cusp is the trefoil
knot, the fundamental group of the complement of the singular set is the braid group $B_3$, and the monodromy is the
reduction modulo two of the action of $B_3$ on the periods of the elliptic curve $w^2=4(z^3-pz-q)$ attached to each point; the
discriminant $4p^3-27q^2$ is, up to the factor $16$, the modular discriminant. The covering is the map from the quotient of the Cartan subalgebra of $\mathfrak{sl}_3$ by the stabilizer of
a coordinate onto its quotient by the Weyl group of $A_2$ (\cref{prop:weyl}), the roots
satisfy a hypergeometric system, the normalized primitives have an Airy-type generating function, and the differences of
determinations are integrals over vanishing paths. Two new algebraic facts about the normalized primitives support the
analysis: a Cauchy formula for iterated primitives and an exact Leibniz rule (\cref{prop:cauchy,lem:leibniz}), from which the
equality of the two forms of the solutions follows constructively, and the factorization of the determinant $(q\Delta)^{m-1}$
of the primitives into a normalization factor $q^{m-1}$ and a regularity factor $\Delta^{m-1}$ (\cref{prop:regularpart}).

\subsection{Organization}
\Cref{sec:setting} fixes the data, the root and the transport parameter, and \cref{sec:primitives} develops the normalized
primitives. \Cref{sec:jets,sec:goursat,sec:reconstruction} construct the ramified solution for every transport parameter,
\cref{sec:normalform} finds its cubic normal form and proves \cref{thm:main}, and \cref{sec:classification} proves
\cref{thm:B}. \Cref{sec:real,sec:shock} prove \cref{thm:C}, \cref{sec:structure} describes the structures behind the results,
and \cref{sec:perspectives} lists open problems. A table of notation (\cref{sec:notation}) closes the paper.

\subsection*{Declaration on the use of AI}
This work was begun in 2022, in parallel with our Burgers paper~\cite{Dutykh2025}, begun in 2019 and published
in 2025, and the proof was completed in 2026. Once the manuscript had been written, the authors used Claude
Opus~5.5 (Anthropic) to polish the language and to check the mathematics. The model corrected the text and
proposed a few minor mathematical corrections, concerning routine computations and illustrations and leaving the
proofs unchanged. All content was reviewed and verified by the authors, who take full responsibility for the
paper.

\section{The equation, ramified data and the transport parameter}\label{sec:setting}

This section fixes the objects that enter all the statements of the paper: the equation, the
ramified data, the characteristic root that selects one family of characteristics, and the free
parameter of the construction, which will turn out to parametrize all the normalized solutions.
All statements are local. We write $\C\{\xi\}$ for the ring of convergent power series in the
variables $\xi$ at the origin and $\mathfrak m$ for its maximal ideal when the variables are clear.
A germ is represented by a holomorphic function on a neighbourhood of its base point, and
representatives may always be restricted to a smaller common neighbourhood.

\subsection{The equation and its characteristics}\label{sec:equations}
Fix an integer $m\geqslant2$. We study the quasilinear equation of order $m$
\begin{equation}\label{eq:pde}
 \partial_t^m u=\bigl(\partial_x^{m-1}u\bigr)\,\partial_x^m u
\end{equation}
for a function $u(t,x)$ of two complex variables; it is the equation of Conjectures~7.1 (for
$m=2$) and~7.4 of \cite{Dutykh2025}. For $m=2$ it is the nonlinear string
$u_{tt}=u_xu_{xx}$, equivalently the $p$-system for $(u_x,u_t)$ with pressure $-u_x^2/2$; for
$m=1$ it would be the inviscid Burgers equation for $u$. Its characteristics are those of the
system satisfied by the jets of order $m-1$ (\cref{prop:companion}): at a state where
$\partial_x^{m-1}u=w\neq0$ there are $m$ distinct characteristic speeds $-\sigma$, where
$\sigma^m=w$, and each family is genuinely nonlinear, since $d\sigma/dw=1/(m\sigma^{m-1})$ never
vanishes. The value of $\partial_x^{m-1}u$ at the singular point of the datum will be denoted
$\alpha$ and will be nonzero.

\subsection{Ramified data}\label{sec:data}
A datum ramified like $x^{1/3}$ at $x=0$ is a function of $x^{1/3}$, that is, a germ
$\widehat f\in\C\{s\}$ on the \emph{initial covering} $x=s^3$; we write $f(s^3)=\widehat f(s)$. On
the punctured covering the spatial derivatives of $f$ lift to
\begin{equation}\label{eq:liftedderivatives}
 f_k(s):=\bigl(\partial_x^kf\bigr)(s^3)=\Bigl(\frac{1}{3s^2}\frac{d}{ds}\Bigr)^k\widehat f(s),
 \qquad s\neq0,\quad k\geqslant0,
\end{equation}
where the left-hand side is computed on any regular local branch of $x=s^3$.

The conditions imposed on the data have simple reasons. The jet $v=\partial_x^{m-1}u$ plays the role of the unknown
of the Burgers equation: it should be bounded, which is the holomorphy of $f_{m-1}$ on the covering, with a term in
$x^{1/3}$, which is the condition $\beta\neq0$. The vanishing of the lower jets at $x=0$ is the trace at $t=0$ of a property of the solution, whose jets of
order less than $m-1$ vanish on a curve through the singular point (\cref{prop:jettower}). It costs nothing: a datum
whose lifted jets $f_0,\ldots,f_{m-1}$ are holomorphic, with $\alpha\neq0$ and $\beta\neq0$, but whose lower jets do not
vanish at $x=0$ becomes admissible once the polynomial $\sum_{k<m-1}f_k(0)\,x^k/k!$ is subtracted; the equation is
unchanged, since $\partial_t^m$, $\partial_x^{m-1}$ and $\partial_x^m$ annihilate this polynomial, and so are $f_{m-1}$ and
the constants $\alpha,\beta,\gamma$ introduced below. The condition $\alpha\neq0$ gives $m$
distinct characteristic speeds, and $\beta\neq0$ makes the speed $-a(f_{m-1}(s))$ of the selected characteristics vary
at the first order in the label $s$, which is what opens the cusp: its width is proportional to
$\mu^{3/2}$ (\cref{prop:realcusp}).

\begin{definition}[Admissible datum]\label{def:admissible}
A germ $\widehat f\in\C\{s\}$ is an \emph{admissible datum of order $m$} if the functions
$f_0,\ldots,f_{m-1}$ of \eqref{eq:liftedderivatives} extend holomorphically to $s=0$ and
\begin{equation}\label{eq:admissible}
 f_k(0)=0\quad(0\leqslant k<m-1),\qquad
 \alpha:=f_{m-1}(0)\neq0,\qquad \beta:=f_{m-1}'(0)\neq0.
\end{equation}
\end{definition}

Thus the datum vanishes to order $m-1$ at the singular point, its derivative of order $m-1$ takes
the value $\alpha$ there, and the first term of this derivative that is not a power of $x$ is a
nonzero multiple of $x^{1/3}$. The next lemma gives the explicit form of these data.

\begin{lemma}[Explicit form of the admissible data]\label{lem:admissible}
A germ $\widehat f\in\C\{s\}$ is admissible of order $m$ if and only if
\begin{equation}\label{eq:generaldata}
 \widehat f(s)=s^{3(m-1)}\psi(s),\qquad \psi\in\C\{s\},\qquad \psi(0)\,\psi'(0)\neq0.
\end{equation}
In that case
\begin{equation}\label{eq:alphabeta}
 \alpha=(m-1)!\,\psi(0),\qquad
 \beta=\psi'(0)\prod_{j=1}^{m-1}\Bigl(j+\frac13\Bigr),\qquad
 \frac{f_{m-1}''(0)}{2}=\frac{\psi''(0)}{2}\prod_{j=1}^{m-1}\Bigl(j+\frac23\Bigr).
\end{equation}
\end{lemma}

The proof rests on one observation. On the covering, a derivative in $x$ lowers the exponent of a monomial
$s^a=x^{a/3}$ by three, so that a power $x^{a/3}$ with $3\nmid a$ never disappears under differentiation and must have
a degree large enough for $f_{m-1}$ to stay bounded, while an integral power $x^k$ disappears after $k+1$ derivatives
and contributes $k!\,\phi_{3k}$ to the value $f_k(0)$.

\begin{proof}
\emph{Action on monomials.} For an integer $a\geqslant0$ the operator in
\eqref{eq:liftedderivatives} acts on $s^a=x^{a/3}$ as differentiation in $x$, so that
\begin{equation}\label{eq:monomialaction}
 \Bigl(\frac{1}{3s^2}\frac{d}{ds}\Bigr)^k s^a
 =\Bigl[\prod_{i=0}^{k-1}\Bigl(\frac a3-i\Bigr)\Bigr]s^{a-3k}.
\end{equation}
If $3$ does not divide $a$, no factor $a/3-i$ vanishes.

\emph{Laurent series of the lifted derivatives.} Let $\widehat f=\sum_{a\geqslant0}\phi_as^a$,
convergent for $|s|<\rho$. On the punctured disc $0<|s|<\rho$ the operator
$(3s^2)^{-1}d/ds$ has holomorphic coefficients, and the series may be differentiated term by term,
uniformly on compact subsets. By \eqref{eq:monomialaction}, $f_k$ is therefore given on the punctured
disc by the Laurent series
\[
 f_k(s)=\sum_{a\geqslant0}\phi_a\Bigl[\prod_{i=0}^{k-1}\Bigl(\frac a3-i\Bigr)\Bigr]s^{a-3k},
\]
in which distinct exponents $a$ give distinct powers $s^{a-3k}$. By the uniqueness of Laurent
expansions, $f_k$ extends holomorphically to $s=0$ if and only if every coefficient of a negative
power of $s$ vanishes.

\emph{Necessity.} Let $\widehat f$ be admissible. Take first $k=m-1$. A monomial with
$a<3(m-1)$ and $3\nmid a$ contributes to $f_{m-1}$ the negative power $s^{a-3(m-1)}$ with the
nonzero factor $\prod_{i=0}^{m-2}(a/3-i)$, and no other monomial contributes to that power; the
holomorphy of $f_{m-1}$ forces $\phi_a=0$ for all such $a$. The remaining monomials of degree
below $3(m-1)$ are the powers $s^{3k}=x^k$ with $k<m-1$. Fix such a $k$ and evaluate the Laurent
series of $f_k$ at $s=0$, which is legitimate since no negative power is left in it. A monomial
$s^{3k'}$ with $k'<k$ is annihilated by $k$ derivatives in $x$, the factor $\prod_{i=0}^{k-1}(k'-i)$
containing $i=k'$; a monomial with $a>3k$ contributes a positive power of $s$; and $s^{3k}$
contributes $\prod_{i=0}^{k-1}(k-i)\,\phi_{3k}=k!\,\phi_{3k}$. Hence
\[
 f_k(0)=k!\,\phi_{3k}\qquad(0\leqslant k<m-1),
\]
and $f_k(0)=0$ forces $\phi_{3k}=0$. All monomials of degree below $3(m-1)$ are therefore absent,
and $\widehat f=s^{3(m-1)}\psi$ with $\psi(s)=\sum_{j\geqslant0}\phi_{3(m-1)+j}s^j$, a series with the
same radius of convergence as $\widehat f$. By \eqref{eq:monomialaction} with $k=m-1$, the
monomials $s^{3(m-1)+j}$, $j=0,1,2$, contribute to $f_{m-1}$ the terms
\[
 \phi_{3(m-1)+j}\prod_{i=0}^{m-2}\Bigl(m-1-i+\frac j3\Bigr)s^j
 =\phi_{3(m-1)+j}\prod_{l=1}^{m-1}\Bigl(l+\frac j3\Bigr)s^j,
\]
where the product was reindexed by $l=m-1-i$, and the higher monomials contribute only to higher
powers of $s$. Since $\phi_{3(m-1)+j}=\psi^{(j)}(0)/j!$, the coefficients of $1$, $s$ and $s^2$ in
$f_{m-1}$ are the three values \eqref{eq:alphabeta}, and $\alpha\beta\neq0$ gives
$\psi(0)\psi'(0)\neq0$.

\emph{Sufficiency.} If $\widehat f=s^{3(m-1)}\psi$, every monomial has degree $a\geqslant3(m-1)$, so
for $k\leqslant m-1$ the exponent $a-3k$ in the Laurent series of $f_k$ is nonnegative, and it is
positive when $k<m-1$. Hence every $f_k$, $k\leqslant m-1$, is a power series without negative
powers, and $f_k(0)=0$ for $k<m-1$. The coefficients of these series are those of $\widehat f$
multiplied by the polynomials $\prod_{i<k}(a/3-i)$ of degree $k$ in $a$, and such factors do not
change the radius of convergence, since $|P(a)|^{1/a}\to1$ for a nonzero polynomial $P$. The values
\eqref{eq:alphabeta} were computed in the proof of necessity, which used only the form
$\widehat f=s^{3(m-1)}\psi$, and the first two are nonzero because $\psi(0)\psi'(0)\neq0$ and the
products are positive.
\end{proof}

\begin{proposition}[The data of Conjectures~7.1 and~7.4]\label{prop:conjecturedata}
The following data are admissible.
\begin{enumerate}[label=(\roman*),leftmargin=2.2em]
\item The datum of Conjecture~7.4 of \cite[(7.14b)]{Dutykh2025},
\begin{equation}\label{eq:data74}
 f(x)=c_1x^{m-1}+c_2x^{m-1+1/3}+c_3x^{m-1+2/3}+x^mu_0(x),\qquad c_1c_2\neq0,\quad u_0\in\C\{x\},
\end{equation}
with $\alpha=(m-1)!\,c_1$, $\beta=c_2\prod_{j=1}^{m-1}(j+\frac13)$ and
$f_{m-1}''(0)/2=c_3\prod_{j=1}^{m-1}(j+\frac23)$.
\item The datum of Conjecture~7.1 of \cite[(7.1b)]{Dutykh2025}, with $m=2$:
$f(x)=\sum_{j=1}^{N_0}c_jx^{1+(j-1)/3}$ with $c_1c_2\neq0$, and $\alpha=c_1$,
$\beta=\frac43c_2$.
\end{enumerate}
\end{proposition}

\begin{proof}
\emph{The datum of Conjecture~7.4.} On the initial covering $x=s^3$ the four terms of
\eqref{eq:data74} become $c_1s^{3(m-1)}$, $c_2s^{3(m-1)+1}$, $c_3s^{3(m-1)+2}$ and $s^{3m}u_0(s^3)$, so
that
\[
 \widehat f(s)=s^{3(m-1)}\psi(s),\qquad \psi(s)=c_1+c_2s+c_3s^2+s^3u_0(s^3).
\]
If $u_0$ converges for $|x|<\rho$, then $u_0(s^3)$ converges for $|s|<\rho^{1/3}$, so $\psi\in\C\{s\}$.
Its Taylor coefficients of order $0$, $1$ and $2$ are $c_1$, $c_2$ and $c_3$, the last term
$s^3u_0(s^3)$ contributing only from the order three on: $\psi(0)=c_1$, $\psi'(0)=c_2$ and
$\psi''(0)/2=c_3$. Since $c_1c_2\neq0$, \cref{lem:admissible} shows that the datum is admissible,
and \eqref{eq:alphabeta} gives the three values stated in~(i).

\emph{The datum of Conjecture~7.1.} Here $m=2$ and, on the covering,
$c_jx^{1+(j-1)/3}=c_js^{3+(j-1)}=c_js^{j+2}$, so that
\[
 \widehat f(s)=\sum_{j=1}^{N_0}c_js^{j+2}=s^3\psi(s),\qquad \psi(s)=c_1+c_2s+\cdots+c_{N_0}s^{N_0-1},
\]
a polynomial with $\psi(0)=c_1$ and $\psi'(0)=c_2$. Since $c_1c_2\neq0$, \cref{lem:admissible} with
$m=2$ applies, and \eqref{eq:alphabeta} gives $\alpha=1!\,c_1=c_1$ and
$\beta=c_2\,(1+\frac13)=\frac43c_2$.
\end{proof}

The class of Conjecture~7.1 is not contained in the class \eqref{eq:data74} with $m=2$, because its
terms beyond $x^2$ are powers of $x^{1/3}$ rather than $x^2u_0(x)$; both lie in the admissible
class. Conversely, every admissible datum is a sum $\sum_{j=0}^{2}\upsilon_j(x)x^{m-1+j/3}$ with
$\upsilon_j\in\C\{x\}$ and $\upsilon_0(0)\upsilon_1(0)\neq0$. Indeed, grouping the monomials of
$\psi=\sum_k\psi_ks^k$ according to the residue of their degree modulo three gives
$\psi(s)=\sum_{j=0}^2s^j\upsilon_j(s^3)$ with $\upsilon_j(x)=\sum_{l\geqslant0}\psi_{3l+j}x^l$, which
converges for $|x|<\rho^3$ when $\psi$ converges for $|s|<\rho$; then
$\widehat f(s)=\sum_js^{3(m-1)+j}\upsilon_j(s^3)$, that is, $f(x)=\sum_j\upsilon_j(x)x^{m-1+j/3}$, and
$\upsilon_0(0)=\psi(0)$, $\upsilon_1(0)=\psi'(0)$. For admissible data we write
\begin{equation}\label{eq:highestjet}
 f_{m-1}(s)=\alpha+\beta s+\gamma s^2+O(s^3).
\end{equation}

\subsection{The characteristic root}\label{sec:root}
Fix a root $\lambda$ of $\lambda^m=\alpha$. The root selects the family of characteristics along which the
singularity of the datum will propagate, the family whose speed at the singular point is $-\lambda$; each of the $m$
roots gives its own solutions. Choose a disc $D_\alpha$ about $\alpha$ not containing
$0$, and let
\[
 a:D_\alpha\longrightarrow\C,\qquad a(w)^m=w,\qquad a(\alpha)=\lambda,
\]
be the holomorphic branch of $w^{1/m}$ selected by $\lambda$. It exists and is unique. Since
$D_\alpha$ is simply connected and does not contain $0$, it carries a holomorphic logarithm $L$,
which may be chosen with $L(\alpha)=m\ell$ for a logarithm $\ell$ of $\lambda$, because
$e^{m\ell}=\lambda^m=\alpha$; then $a=e^{L/m}$ satisfies $a^m=e^L=w$ and $a(\alpha)=e^\ell=\lambda$. If
$\widetilde a$ is another such branch, the quotient $\widetilde a/a$ is a continuous function on the
connected disc with values among the $m$th roots of unity, hence constant, and equal to $1$ at
$\alpha$. The branch has no zero, since $a^m=w\neq0$. Differentiating $a(w)^m=w$ gives
$m\,a^{m-1}a'=1$, that is, $a'=a/(m\,w)$, and differentiating once more,
\[
 a''=\frac{a'\,w-a}{m\,w^2}=\frac{a/m-a}{m\,w^2}=-\frac{(m-1)\,a}{m^2w^2}.
\]
At $w=\alpha=\lambda^m$ these give
\begin{equation}\label{eq:aprime}
 g:=a'(\alpha)=\frac{1}{m\lambda^{m-1}},\qquad a''(\alpha)=-\frac{m-1}{m^2\lambda^{2m-1}} .
\end{equation}
The function $-a(\partial_x^{m-1}u)$ will be the speed of the characteristic family selected by
$\lambda$ (\cref{prop:companion}). Since $f_{m-1}(0)=\alpha$, the composition $a\circ f_{m-1}$ is a
germ. By \eqref{eq:highestjet}, $f_{m-1}(s)-\alpha=\beta s+\gamma s^2+O(s^3)$ and
$(f_{m-1}(s)-\alpha)^2=\beta^2s^2+O(s^3)$, so Taylor's formula for $a$ at $\alpha$ gives
\[
 \begin{aligned}
 a\bigl(f_{m-1}(s)\bigr)&=\lambda+a'(\alpha)\bigl(f_{m-1}(s)-\alpha\bigr)+\frac12a''(\alpha)\bigl(f_{m-1}(s)-\alpha\bigr)^2+O(s^3)\\
 &=\lambda+a'(\alpha)\beta\,s+\Bigl(a'(\alpha)\gamma+\frac12a''(\alpha)\beta^2\Bigr)s^2+O(s^3),
 \end{aligned}
\]
and the values \eqref{eq:aprime}, together with $\mu^2=\beta^2/(m^2\lambda^{2m-2})$, turn it into
\begin{equation}\label{eq:rootjet}
 \begin{gathered}
 a\bigl(f_{m-1}(s)\bigr)=\lambda+\mu s+\nu s^2+O(s^3),\\
 \mu=\frac{\beta}{m\lambda^{m-1}}\neq0,\qquad
 \nu=\frac{\gamma}{m\lambda^{m-1}}-\frac{m-1}{2\lambda}\,\mu^2 ,
 \end{gathered}
\end{equation}
since $\frac12a''(\alpha)\beta^2=-\frac{(m-1)\beta^2}{2m^2\lambda^{2m-1}}=-\frac{m-1}{2\lambda}\,\mu^2$.
The coefficient $\mu=a'(\alpha)\beta$ measures the interaction of the two ingredients of the
phenomenon: the genuine nonlinearity, through $a'(\alpha)$, and the singular part of the datum,
through $\beta$.

\subsection{The transport parameter}\label{sec:parameter}
The solution is multivalued on the base, and its derivatives of order $m$ become infinite on the branch locus, on the
determinations that merge there, but its jets of order at most $m-1$ are bounded. They become holomorphic functions once they are lifted to a smooth plane
mapped three-to-one onto the base, and the construction takes place on this plane. It is an auxiliary plane with coordinates $(t,s)$, the
\emph{normalization plane}, which carries a holomorphic map
\[
 \pi:(\C^2_{t,s},0)\longrightarrow(\C^2_{t,x},0),\qquad \pi(t,s)=\bigl(t,X(t,s)\bigr),
 \qquad X(0,s)=s^3,
\]
onto the base of the equation; at $t=0$ it is the initial covering. The function $v(t,s)$ will be
the lift of $\partial_x^{m-1}u$, with $v(0,s)=f_{m-1}(s)$. The coordinate $s$ is not determined by
the solution: it is a label of the selected characteristics shifted by a function of time, and we are free to
choose the shift, that is, to let the coordinate $s$, and with it the curve $s=0$, slide across the characteristics.
We fix this freedom by a germ $\mathfrak b\in\C\{t\}$, the
\emph{transport parameter}, and require
\begin{equation}\label{eq:transportX}
 X_t-\mathfrak b(t)\,X_s=-a(v),\qquad \DD:=\partial_t-\mathfrak b(t)\,\partial_s .
\end{equation}
By \eqref{eq:transportX}, the image under $\pi$ of an integral curve of $\DD$ moves with the
characteristic speed $-a(v)$: along such a curve $ds/dt=-\mathfrak b(t)$, so that
$\frac{d}{dt}X(t,s(t))=X_t-\mathfrak b\,X_s=-a(v)$. The integral curves of $\DD$ are the level curves
of the \emph{characteristic label} $\varrho=s+\int_0^t\mathfrak b$, since
$\DD\varrho=\mathfrak b(t)-\mathfrak b(t)\cdot1=0$, and the curve $\Sigma_0=\{s=0\}$ crosses them with
speed $\mathfrak b$, since $\varrho=\int_0^t\mathfrak b$ along it. This curve, the \emph{distinguished section}, plays the
central role: all the lower jets of the solution will vanish on it, and the primitives of the
cubic normal form will be normalized on it. Its image
\[
 \Gamma_0=\{(t,x):x=\chi(t)\},\qquad \chi(t)=X(t,0),
\]
is a curve of the base that is not known in advance.

\begin{figure}[tbp]
\centering
\includegraphics[width=\textwidth]{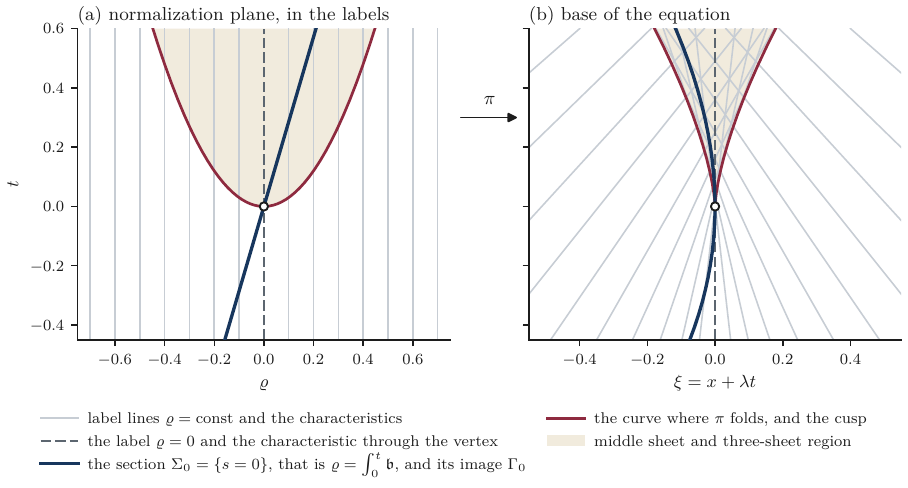}
\caption{The two planes of the construction, for the explicit solutions of \cref{prop:explicit} with $\lambda=\mu=1$.
(a) The normalization plane, drawn in the characteristic labels $\varrho$, which are fixed by the solution: the label
lines are vertical, the parabola is the critical curve of $\pi$, along which $\pi$ folds except at the vertex, a cusp
point, and the section $\Sigma_0=\{s=0\}$ is the line
$\varrho=\int_0^t\mathfrak b$, drawn for a constant $\mathfrak b=0.35$ chosen only to make the crossing visible; the
explicit solutions themselves have $\mathfrak b\equiv0$, and their lower jets vanish on the label $\varrho=0$. (b) The
base, in the moving abscissa $\xi=x+\lambda t$: the characteristics, images of the label lines, envelop the cusp, and
the image $\Gamma_0$ of the section drawn in (a) leaves the characteristic through the vertex at the second order,
$\xi=-\mu\mathfrak b\,t^2+O(t^3)$.}
\label{fig:geometry}
\end{figure}

The parameter is therefore more than a choice of coordinates. The labels $\varrho$ are fixed by the solution, and a
change of the parameter alone would only rename the points of the normalization plane; but the construction requires
all the lower jets to vanish on the curve $s=0$, that is, on the curve $\varrho=\int_0^t\mathfrak b$, so that
$\mathfrak b$ is the speed of this curve across the labels. Its image is tangent to the characteristic through the
vertex and departs from it by $-\mu\,\mathfrak b(0)\,t^2+O(t^3)$: if $Y(t,\varrho)=X(t,\varrho-\int_0^t\mathfrak b)$ denotes the position at the time $t$ of the characteristic
with label $\varrho$, then $\chi(t)=Y(t,\int_0^t\mathfrak b)$, and since $\partial_\varrho Y(t,0)=-\mu t+O(t^2)$,
\[
 \chi(t)=Y(t,0)-\mu\,\mathfrak b(0)\,t^2+O(t^3);
\]
the section is characteristic only when $\mathfrak b\equiv0$ (\cref{sec:adapted}). \Cref{fig:geometry} shows the two
planes, the labels and the section. That different curves give different solutions is not a consequence of this
picture: it is the content of \cref{thm:B}.

Restricting \eqref{eq:transportX} to $t=0$,
where $X_s(0,s)=3s^2$ and $v(0,s)=f_{m-1}(s)$, and using \eqref{eq:rootjet}, gives
\begin{equation}\label{eq:Xtinitial}
 X_t(0,s)=\mathfrak b(0)\cdot3s^2-a\bigl(f_{m-1}(s)\bigr)
 =-\lambda-\mu s+\bigl(3\,\mathfrak b(0)-\nu\bigr)s^2+O(s^3).
\end{equation}
The coefficient of $s^2$ is the only one that the parameter can change, and it has a simple meaning. Up to a unit,
$X(t,s)-x$ is a cubic polynomial in $s$, and the sum of its three roots, the three points of the normalization plane
over a base point, vanishes on $t=0$ and is $(\nu-3\mathfrak b(0))\,t+O(t^2)+O(tx)$ (\cref{lem:weierstrassjets}); the
value of the parameter that cancels the coefficient is the one for which the trace of $s$ has no linear term at the
vertex. This is
forced: the generator $z$ of a depressed cubic has trace zero, and when $z(0,s)=s$ and $z$ vanishes on the section,
$z-s$ is divisible by $ts$, whose trace is $t$ times a function vanishing at the origin. When the coefficient vanishes, the value on
the section of the generator given by Weierstrass preparation vanishes to second order in $t$
(\cref{lem:sectioncorrection}), and the corrected generator of \cref{lem:cubic} satisfies $z(0,s)=s$, with
$p(0,x)=0$ and $q(0,x)=x$.
We call
\begin{equation}\label{eq:bstar}
 \boxed{\ b_*:=\frac{\nu}{3}\ }
\end{equation}
the \emph{normalized value} of the parameter. Its role is precisely the following. For every germ $\mathfrak b$ the construction
produces a ramified solution whose lower jets vanish on $\Sigma_0$ (\cref{thm:ramified}), and its
covering always admits a generator $z$ of trace zero that vanishes exactly on $\Sigma_0$
(\cref{lem:cubic}); the correction that produces $z$ is holomorphic for every $\mathfrak b$. The
condition $\mathfrak b(0)=b_*$ is what makes this generator equal to $s$ at $t=0$, that is, what
gives the initial normalization $p(0,x)=0$ and $q(0,x)=x$ (\cref{lem:cubic,prop:bnecessary}). The
derivatives of $\mathfrak b$ at $t=0$ are not constrained, and \cref{thm:classification} shows that
they parametrize all the solutions with this normalization.

The objects of this section are now in place: an equation whose characteristic families are all
genuinely nonlinear, a datum described by one convergent series $\psi$, a root $\lambda$, and a
germ $\mathfrak b$. The next section introduces the algebraic objects in which the solutions are
written, the normalized primitives on the cubic covering.

\section{Normalized primitives on the cubic covering}\label{sec:primitives}

The solutions of this paper are written as iterated primitives of algebraic functions on the
cubic surface $z^3=pz+q$. This section develops the algebra of these primitives. The central
point is a normalization: a primitive with respect to $q$ is fixed by requiring it to vanish on the
whole curve $z=0$ of the surface, and an iterated primitive is fixed by requiring this at every
step. Five facts will be used later: an integral formula of Cauchy type for the iterated primitive
(\cref{prop:cauchy}), a characterization of the iterated primitives by the holomorphy and the
vanishing of their derivatives (\cref{lem:module}), the behaviour of these primitives under the
other derivation $\partial_p$ (\cref{lem:otherderivative}), a formula for the difference of two
determinations as an integral along a vanishing path (\cref{prop:branchdifference}), and the
equality of the two ways of writing the solutions, with amplitudes inside or in front of the
primitives (\cref{thm:twoexpressions}). The last result comes with a description of the module of
functions with a prescribed number of holomorphic derivatives, which explains the determinant
$(q\Delta)^{m-1}$ that appears in this problem (\cref{prop:regularpart}).

\subsection{The normalized primitive}\label{sec:normalizedprimitive}
\begin{figure}[tbp]
\centering
\includegraphics[width=\textwidth]{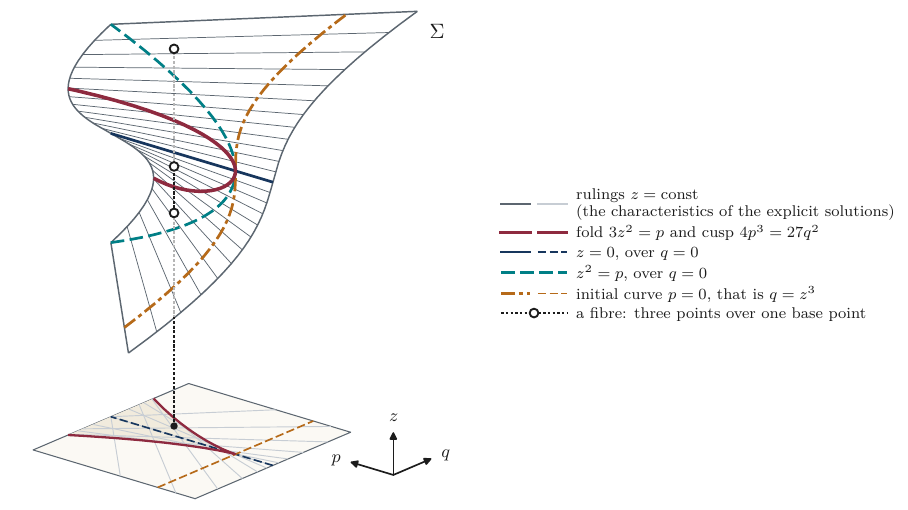}
\caption{The real surface $z^3=pz+q$ over $-0.3\leqslant p\leqslant1$, $|z|\leqslant1$, drawn by its straight lines
$z=\mathrm{const}$, which for the explicit solutions of \cref{prop:explicit} are the lifted characteristics ($p=\mu t$,
$q=x+\lambda t$); their projections on the base, drawn below the surface, are tangent to the cusp $4p^3=27q^2$. Over a
point inside the cusp, here $(p,q)=(0.6,0.12)$, the surface has three points; its projection folds along the curve
$3z^2=p$, except at the origin, a cusp point, and the image of this curve is the cusp. The curve $z=0$, on which the normalized primitives vanish, and the curve $z^2=p$ lie
over the line $q=0$; the curve $p=0$ is the initial covering $q=z^3$, whose tangent at the origin is vertical, so that
its projection is not an immersion there. The part of the fibre hidden by a sheet is drawn pale.}
\label{fig:pleat}
\end{figure}

Let $(p,q)$ be coordinates on $(\C^2,0)$, put $\OO=\C\{p,q\}$, and consider the surface
\[
 \Sigma=\{(p,q,z)\in\C^3:\ z^3=pz+q\}.
\]
It is the graph of the polynomial $q=Q(p,z):=z^3-pz$ over the plane of $(p,z)$, so it is a smooth
surface with global coordinates $(p,z)$, and its ring of germs at the origin is $\cA=\C\{p,z\}$.
Base functions are pulled back to $\Sigma$: a germ $A\in\OO$ defines the germ $A(p,Q(p,z))\in\cA$.
This pull-back is injective, because every base point near the origin is the image of a point of
$\Sigma$ near the origin, namely of a root of $z^3-pz-q$; in this way $\OO\subset\cA$. The projection
$\pi_{\rm cub}(p,z)=(p,Q(p,z))$ has the Jacobian matrix
\[
 \frac{\partial(p,Q)}{\partial(p,z)}=\begin{pmatrix}1&0\\-z&3z^2-p\end{pmatrix},
\]
whose determinant is $3z^2-p$. Over a base point $(p,q)$ the fibre consists of the roots of
$z^3-pz-q$, three of them counted with multiplicity, and two of them coincide exactly when the
discriminant of this cubic vanishes. The discriminant of $z^3+az+b$ is $-4a^3-27b^2$; with $a=-p$ and
$b=-q$ it is $4p^3-27q^2$, so the branch locus of $\pi_{\rm cub}$ is the cusp
\[
 \Delta:=4p^3-27q^2=0 .
\]
The real part of $\Sigma$ is the pleat of singularity theory, drawn in \cref{fig:pleat}: a smooth surface whose
projection to the plane of $(p,q)$ has the critical curve $3z^2=p$, with a fold at each of its points other than the
origin and a cusp at the origin; the image of the critical curve is the cusp $4p^3=27q^2$. For
the explicit solutions of \cref{prop:explicit}, $p=\mu t$, $q=x+\lambda t$ and $z$ is the characteristic label, so
that the straight lines $z=\mathrm{const}$ of the surface are the lifted characteristics.

The regular locus $\{3z^2-p\neq0\}$ is dense in $\Sigma$, because $3z^2-p$ is a holomorphic
function that is not identically zero, and on it $\pi_{\rm cub}$ is a local biholomorphism. For a
base function $G(p,q)$ the chain rule gives
$\partial_z\bigl(G(p,Q(p,z))\bigr)=(3z^2-p)\,(\partial_qG)(p,Q(p,z))$, so the coordinate derivation
$\partial_q$ of the base, at fixed $p$, lifts to
\begin{equation}\label{eq:dq}
 \partial_q=\frac{1}{3z^2-p}\,\partial_z ,
\end{equation}
which is only a meromorphic derivation of $\cA$, with poles on the critical curve $3z^2=p$.

The normalized primitive inverts this derivation without creating poles. For the solutions of \cref{thm:main},
$p(0,x)=0$ and $q(0,x)=x$, so that on the initial line $\partial_q$ is exactly $\partial_x$, and the primitive below is
there the primitive in $x$ normalized at $x=0$, the operation that produces the datum from its derivative $f_{m-1}$ of
order $m-1$ (see the remark that follows \cref{prop:cauchy}); and the curve $z=0$ will be the curve on which all the
lower jets of the solution vanish.

\begin{definition}[Normalized primitive]\label{def:primitive}
For $g\in\cA$, the \emph{normalized primitive} of $g$ is
\begin{equation}\label{eq:I}
 (Ig)(p,z)=\int_0^z(3\xi^2-p)\,g(p,\xi)\,d\xi .
\end{equation}
\end{definition}

The integral is taken at fixed $p$ along the segment from $0$ to $z$. Parametrizing the segment by
$\xi=\theta z$, $0\leqslant\theta\leqslant1$,
\[
 (Ig)(p,z)=z\int_0^1\bigl(3\theta^2z^2-p\bigr)\,g(p,\theta z)\,d\theta .
\]
If $g$ is holomorphic on a polydisc $\{|p|<r_1,\ |z|<r_2\}$, the integrand is holomorphic in $(p,z)$
on this polydisc and continuous in $\theta$, so that $Ig$ is holomorphic on the same polydisc, by
differentiation under the integral sign. Thus $Ig\in\cA$, also across the critical locus. By the
fundamental theorem of calculus, $\partial_z(Ig)=(3z^2-p)\,g$, and therefore, by \eqref{eq:dq},
\[
 \partial_q(Ig)=g\quad\text{on the regular locus},\qquad (Ig)(p,0)=0\quad\text{for every }p .
\]
The normalization is imposed on the whole curve $z=0$, not at one point: a condition at the origin
alone would leave an arbitrary function of $p$ undetermined. This is the convention of
Definition~5.7 of \cite{Dutykh2025}, as used in the proof of its Lemma~5.8. The curve $z=0$ is one of
the components of the inverse image of $\{q=0\}$, which is $\{z(z^2-p)=0\}=\{z=0\}\cup\{z^2=p\}$; the
normalization concerns the first component only. The symbol $I^k$ denotes the $k$th iterate of $I$,
normalized at each step, and $I^0$ is the identity.

\begin{lemma}[Uniqueness]\label{lem:uniqueness}
If $\varphi\in\cA$ satisfies $\partial_q\varphi=0$ on the regular locus and $\varphi(p,0)=0$, then
$\varphi=0$. Consequently $Ig$ is the only element of $\cA$ with derivative $g$ that vanishes on
$z=0$, and $I$ is injective.
\end{lemma}

\begin{proof}
\emph{Step 1: the derivative in $z$ vanishes.} By \eqref{eq:dq}, the hypothesis reads
$(3z^2-p)^{-1}\partial_z\varphi=0$ on the regular locus, so $\partial_z\varphi=0$ there. The function
$\partial_z\varphi$ is holomorphic on a neighbourhood of the origin and vanishes on the dense subset
where $3z^2\neq p$; by continuity it vanishes identically.

\emph{Step 2: the function vanishes.} For fixed $p$, the fundamental theorem of calculus along the
segment from $0$ to $z$ and Step~1 give
\[
 \varphi(p,z)=\varphi(p,0)+\int_0^z\partial_\xi\varphi(p,\xi)\,d\xi=\varphi(p,0)=0 .
\]

\emph{Step 3: the consequences.} Let $w\in\cA$ satisfy $\partial_qw=g$ on the regular locus and
$w(p,0)=0$. The function $\varphi=w-Ig$ satisfies $\partial_q\varphi=g-g=0$ on the regular locus and
$\varphi(p,0)=0-0=0$, by the properties of $Ig$ established after \cref{def:primitive}; by Step~2,
$w=Ig$. Finally, if $Ig=0$, then $g=\partial_q(Ig)=0$ on the regular locus, and $g=0$ by continuity,
the regular locus being dense; so $I$ is injective.
\end{proof}

The first new tool is an explicit integral formula for the iterated primitive. It is the analogue,
on a ramified covering, of Cauchy's formula for repeated integrals, and it turns estimates on $I^k$
into estimates on a single integral.

\begin{proposition}[Cauchy formula for iterated primitives]\label{prop:cauchy}
For $g\in\cA$ and $k\geqslant1$, writing $Q(\xi)=\xi^3-p\xi$ at fixed $p$,
\begin{equation}\label{eq:cauchy}
 (I^kg)(p,z)=\frac{1}{(k-1)!}\int_0^z\bigl(Q(z)-Q(\xi)\bigr)^{k-1}g(p,\xi)\,Q'(\xi)\,d\xi .
\end{equation}
On the line $p=0$ the primitives of monomials are
\begin{equation}\label{eq:gammavalues}
 I^k(z^j)\big|_{p=0}=\frac{\Gamma(1+j/3)}{\Gamma(k+1+j/3)}\,z^{3k+j}.
\end{equation}
\end{proposition}

Formally the formula is clear: at fixed $p$ the substitution $q_1=Q(\xi)$ turns $I$ into an integral $\int g\,dq_1$, and
\eqref{eq:cauchy} becomes the repeated-integral formula in the variable $q$. The substitution is not a change of
variables, since $Q$ is three-to-one and $Q'$ vanishes at the critical points, and the proof works on the segment from
$0$ to $z$ instead.

\begin{proof}
\emph{Step 1: the case $k=1$.} For $k=1$ the factor $(Q(z)-Q(\xi))^{k-1}$ equals one, and
$Q'(\xi)=3\xi^2-p$; so \eqref{eq:cauchy} is the definition \eqref{eq:I}.

\emph{Step 2: the induction.} Assume \eqref{eq:cauchy} for some $k\geqslant1$. The variable $p$ is
fixed throughout and is not written. By the definition of $I$ and the induction hypothesis,
\[
 \begin{aligned}
 (I^{k+1}g)(z)&=\int_0^zQ'(\eta)\,(I^kg)(\eta)\,d\eta\\
 &=\frac{1}{(k-1)!}\int_0^zQ'(\eta)\Bigl(\int_0^\eta\bigl(Q(\eta)-Q(\xi)\bigr)^{k-1}g(\xi)\,Q'(\xi)\,d\xi\Bigr)d\eta ,
 \end{aligned}
\]
both integrals running along the segment from $0$ to $z$. Writing $\xi=\sigma z$ and $\eta=\tau z$, the
double integral becomes $z^2$ times the integral over the triangle
$T=\{(\sigma,\tau):0\leqslant\sigma\leqslant\tau\leqslant1\}$ of the continuous function
\[
 F(\sigma,\tau)=Q'(\tau z)\bigl(Q(\tau z)-Q(\sigma z)\bigr)^{k-1}g(\sigma z)\,Q'(\sigma z).
\]
By Fubini's theorem for a continuous function on the compact triangle $T$, we may integrate first in
$\tau$, from $\sigma$ to $1$, and then in $\sigma$, from $0$ to $1$. Returning to $\xi$ and $\eta$,
\[
 (I^{k+1}g)(z)=\frac{1}{(k-1)!}\int_0^zg(\xi)\,Q'(\xi)\Bigl(\int_\xi^zQ'(\eta)\bigl(Q(\eta)-Q(\xi)\bigr)^{k-1}\,d\eta\Bigr)d\xi ,
\]
where the inner integral is taken along the part of the segment that goes from $\xi$ to $z$.

\emph{Step 3: the inner integral.} At fixed $\xi$, the function $\eta\mapsto(Q(\eta)-Q(\xi))^k/k$ has
the derivative $Q'(\eta)(Q(\eta)-Q(\xi))^{k-1}$ and vanishes at $\eta=\xi$. By the fundamental theorem
of calculus,
\[
 \int_\xi^zQ'(\eta)\bigl(Q(\eta)-Q(\xi)\bigr)^{k-1}\,d\eta=\frac{\bigl(Q(z)-Q(\xi)\bigr)^k}{k}.
\]
Substituting this into Step~2, and using $(k-1)!\,k=k!$,
\[
 (I^{k+1}g)(z)=\frac{1}{k!}\int_0^z\bigl(Q(z)-Q(\xi)\bigr)^kg(\xi)\,Q'(\xi)\,d\xi ,
\]
which is \eqref{eq:cauchy} at order $k+1$.

\emph{Step 4: the values on the line $p=0$.} On this line $Q(\xi)=\xi^3$ and $Q'(\xi)=3\xi^2$, and
\eqref{eq:cauchy} with $g=z^j$ reads
\[
 I^k(z^j)\big|_{p=0}=\frac{1}{(k-1)!}\int_0^z\bigl(z^3-\xi^3\bigr)^{k-1}\xi^j\,3\xi^2\,d\xi .
\]
Along the segment write $\xi=\theta z$ with $0\leqslant\theta\leqslant1$, and put $w=\theta^3$. Then
$\xi^3=z^3w$, $\xi^j=z^j\theta^j=z^jw^{j/3}$ because $\theta\geqslant0$, and
$3\xi^2\,d\xi=3\theta^2z^3\,d\theta=z^3\,dw$, so that
\[
 I^k(z^j)\big|_{p=0}=\frac{z^{3(k-1)+j+3}}{(k-1)!}\int_0^1(1-w)^{k-1}w^{j/3}\,dw
 =\frac{z^{3k+j}}{(k-1)!}\,\frac{\Gamma(k)\,\Gamma(1+j/3)}{\Gamma(k+1+j/3)} ,
\]
by Euler's Beta integral $\int_0^1(1-w)^{a-1}w^{b-1}\,dw=\Gamma(a)\Gamma(b)/\Gamma(a+b)$ with $a=k$
and $b=1+j/3$. Since $\Gamma(k)=(k-1)!$, this is \eqref{eq:gammavalues}.
\end{proof}

Formula \eqref{eq:gammavalues} explains the constants of \cref{lem:admissible}. At $t=0$ the cubic
of our solutions is $z^3=x$, and the datum is $I^{m-1}$ applied to its derivative of order $m-1$.
By \eqref{eq:gammavalues} with $k=m-1$, the coefficient of $s^{3(m-1)+j}$ in $\widehat f$ is the
coefficient of $s^j$ in $f_{m-1}$ multiplied by $\Gamma(1+j/3)/\Gamma(m+j/3)$, and the functional
equation $\Gamma(x+1)=x\,\Gamma(x)$, applied $m-1$ times, gives
$\Gamma(m+j/3)/\Gamma(1+j/3)=\prod_{i=1}^{m-1}(i+j/3)$. For $j=1$ this is the relation
$\beta=\psi'(0)\prod_{i=1}^{m-1}(i+1/3)$.

The next lemma characterizes the iterated primitives by their derivatives. In one variable, a function is the
$k$-fold primitive, normalized at $0$, of its derivative of order $k$ exactly when it vanishes at $0$ together with its
first $k-1$ derivatives; on the covering, \enquote{at $0$} becomes \enquote{on the curve $z=0$}, and the existence of
the derivatives becomes the holomorphic extension of the functions $\partial_q^rw$ across the critical curve. The
identity \eqref{eq:commutator} is an integration by parts.

\begin{lemma}[Characterization of iterated primitives]\label{lem:module}
Let $k\geqslant1$. An element $w\in\cA$ belongs to $I^k(\cA)$ if and only if, for
$0\leqslant r\leqslant k$, the function $\partial_q^rw$, defined on the regular locus, extends
holomorphically to $\Sigma$, and these extensions satisfy
\[
 \bigl(\partial_q^rw\bigr)(p,0)=0\qquad(0\leqslant r<k).
\]
In particular $I^k(\cA)$ is an $\OO$-submodule of $\cA$. Moreover, for $A\in\OO$ and $w\in\cA$,
\begin{equation}\label{eq:commutator}
 I(Aw)=A\,I(w)-I\bigl((\partial_qA)\,I(w)\bigr).
\end{equation}
\end{lemma}

\begin{proof}
\emph{Step 1: the derivatives of an iterated primitive.} For $h\in\cA$, the identity
$\partial_q(Ih)=h$ holds on the regular locus. We show by induction on $r$ that, for $g\in\cA$ and
$0\leqslant r\leqslant k$,
\[
 \partial_q^r\bigl(I^kg\bigr)=I^{k-r}g\qquad\text{on the regular locus.}
\]
For $r=0$ both sides are $I^kg$. If the identity holds for some $r<k$, then, since $k-r-1\geqslant0$,
\[
 \partial_q^{r+1}\bigl(I^kg\bigr)=\partial_q\bigl(I^{k-r}g\bigr)=\partial_q\bigl(I(I^{k-r-1}g)\bigr)=I^{k-r-1}g .
\]

\emph{Step 2: necessity.} Let $w=I^kg$ with $g\in\cA$. By Step~1, $\partial_q^rw$ is, for
$0\leqslant r\leqslant k$, the restriction to the regular locus of $I^{k-r}g\in\cA$, so it extends
holomorphically; the extension is unique, the regular locus being dense. For $r<k$ the extension
$I^{k-r}g=I(I^{k-r-1}g)$ is a normalized primitive, which vanishes on $z=0$.

\emph{Step 3: sufficiency.} Assume the conditions, and let $w_r\in\cA$ denote the holomorphic
extension of $\partial_q^rw$ for $0\leqslant r\leqslant k$. Then $w_0=w$, and $\partial_qw_r=w_{r+1}$
on the regular locus for $r<k$. We prove $w_r=I^{k-r}w_k$ by descending induction on $r$. For $r=k$
the claim reads $w_k=w_k$. Suppose that $w_{r+1}=I^{k-r-1}w_k$ for some $r<k$. The two functions
$w_r$ and $I(w_{r+1})$ satisfy
\[
 \partial_qw_r=w_{r+1}=\partial_q\bigl(I(w_{r+1})\bigr)\ \text{on the regular locus},\qquad
 w_r(p,0)=0=I(w_{r+1})(p,0),
\]
the first vanishing by hypothesis, since $r<k$, and the second by the definition of $I$. By
\cref{lem:uniqueness} applied to their difference, $w_r=I(w_{r+1})=I(I^{k-r-1}w_k)=I^{k-r}w_k$. For
$r=0$ this gives $w=I^kw_k\in I^k(\cA)$.

\emph{Step 4: the module structure.} Let $w\in I^k(\cA)$ and $A\in\OO$. The derivative in $q$ of a
base function is a base function, so every $\partial_q^iA$ belongs to $\OO\subset\cA$. On the regular
locus $\partial_q$ is a derivation, and the Leibniz rule gives
\[
 \partial_q^r(Aw)=\sum_{i=0}^r\binom ri\bigl(\partial_q^{r-i}A\bigr)\bigl(\partial_q^iw\bigr).
\]
For $r\leqslant k$, each factor $\partial_q^iw$ with $i\leqslant r$ extends holomorphically, by
Step~2, so $\partial_q^r(Aw)$ extends holomorphically. For $r<k$, each such factor has $i\leqslant
r<k$, and its extension vanishes on $z=0$, by Step~2; so the extension of $\partial_q^r(Aw)$ vanishes
on $z=0$. By Step~3, $Aw\in I^k(\cA)$. The set $I^k(\cA)$ is also closed under sums, being the image
of the $\C$-linear map $I^k$, so it is an $\OO$-submodule of $\cA$.

\emph{Step 5: the commutator.} Put $L=I(Aw)$ and $R=A\,I(w)-I\bigl((\partial_qA)\,I(w)\bigr)$, two
elements of $\cA$. On the curve $z=0$ the function $A$ takes the value $A(p,0)$, because there
$q=Q(p,0)=0$, while the normalized primitives $I(w)$, $I(Aw)$ and $I\bigl((\partial_qA)I(w)\bigr)$
vanish; hence $L$ and $R$ vanish on $z=0$. On the regular locus, by the Leibniz rule and the identity
$\partial_q(Ih)=h$,
\[
 \partial_qR=(\partial_qA)\,I(w)+A\,w-(\partial_qA)\,I(w)=A\,w=\partial_qL .
\]
By \cref{lem:uniqueness} applied to $L-R$, the identity \eqref{eq:commutator} holds.
\end{proof}

Vanishing of $w$ alone on $z=0$ is far from sufficient when $k\geqslant2$: the base function $q$
vanishes on $z=0$, but $\partial_qq=1$ does not, so $q\notin I^2(\cA)$. This is why the
construction of \cref{sec:reconstruction} produces all the lower jets of the solution, and not only
the solution, with zero restriction to the distinguished section. The next lemma concerns the other
base derivation, $\partial_p$ at fixed $q$; it is what makes the physical jets of order at most $k$ of an
element of $I^k(\cA)$, and not only its derivatives in $q$, holomorphic on the covering. The lift of $\partial_p$ has a pole on the
critical curve, the coefficient $z/(3z^2-p)$ of $\partial_z$ in Step~1 of the proof below; on a normalized primitive
this pole meets the factor $3z^2-p$ of $\partial_z(Ig)=(3z^2-p)\,g$ and disappears. This is the mechanism of the case
$k=1$, and the commutation of $\partial_p$ with $\partial_q$ carries it to every $k$.

\begin{lemma}[The other derivation]\label{lem:otherderivative}
On the regular locus let $\partial_p$ denote the lift of the derivation of the base at fixed $q$.
For $k\geqslant1$ and $w\in I^k(\cA)$, the function $\partial_pw$ extends holomorphically to
$\Sigma$, vanishes on $z=0$, and belongs to $I^{k-1}(\cA)$. Consequently, for $a+b\leqslant k$ the
function $\partial_q^a\partial_p^bw$ extends to an element of $I^{k-a-b}(\cA)$, which vanishes on
$z=0$ when $a+b<k$.
\end{lemma}

\begin{proof}
\emph{Step 1: the lift of $\partial_p$.} For a base function $G(p,q)$, the chain rule gives, with
$\partial_pQ=-z$ and $\partial_zQ=3z^2-p$,
\[
 \partial_p\big|_z\bigl(G(p,Q(p,z))\bigr)=G_p-z\,G_q,\qquad
 \partial_z\bigl(G(p,Q(p,z))\bigr)=(3z^2-p)\,G_q ,
\]
the derivatives $G_p$ and $G_q$ being evaluated at $(p,Q(p,z))$. Eliminating $G_q$ between the two
identities, the lift of $\partial_p$ at fixed $q$ is, on the regular locus,
\[
 \partial_p=\partial_p\big|_z+\frac{z}{3z^2-p}\,\partial_z .
\]
This is the vector field on the regular locus that $\pi_{\rm cub}$ maps to $\partial_p$; it acts on
all functions there, not only on base functions.

\emph{Step 2: the case $k=1$.} Let $w=Ig$ with $g\in\cA$. The segment of integration in \eqref{eq:I}
does not depend on $p$, so differentiation under the integral sign gives
$\partial_p|_z(Ig)=\int_0^z\partial_p|_\xi\bigl((3\xi^2-p)\,g(p,\xi)\bigr)\,d\xi$, where $\partial_p|_\xi$ differentiates in the
first argument at fixed $\xi$, while $\partial_z(Ig)=(3z^2-p)\,g$. By Step~1, on the regular locus,
\begin{equation}\label{eq:dpI}
 \partial_p(Ig)=\int_0^z\Bigl((3\xi^2-p)\,\partial_p|_\xi\,g(p,\xi)-g(p,\xi)\Bigr)\,d\xi+z\,g(p,z),
\end{equation}
the derivative on the left being the lift of $\partial_p$ at fixed $q$.
The right-hand side is holomorphic on the whole surface and vanishes at $z=0$. Thus $\partial_pw$
extends holomorphically, its extension vanishes on $z=0$, and it belongs to $I^0(\cA)=\cA$.

\emph{Step 3: the two lifted derivations commute.} Let $V$ be an open subset of the regular locus on
which $\pi_{\rm cub}$ is a biholomorphism onto its image, and let $F$ be holomorphic on $V$. Then
$F=f\circ\pi_{\rm cub}$ with $f=F\circ(\pi_{\rm cub}|_V)^{-1}$, and by the definition of the lifts,
$\partial_pF=(\partial_pf)\circ\pi_{\rm cub}$ and $\partial_qF=(\partial_qf)\circ\pi_{\rm cub}$. The
symmetry of the second derivatives of the holomorphic function $f$ gives
\[
 \partial_q\partial_pF=(\partial_q\partial_pf)\circ\pi_{\rm cub}=(\partial_p\partial_qf)\circ\pi_{\rm cub}=\partial_p\partial_qF .
\]
Hence $\partial_q^r\partial_p=\partial_p\partial_q^r$ on the regular locus, for every $r\geqslant0$.

\emph{Step 4: the case $k\geqslant2$.} Let $w=I^kg$ with $g\in\cA$. For $0\leqslant r\leqslant k-1$,
Step~3 and Step~1 of the proof of \cref{lem:module} give, on the regular locus,
\[
 \partial_q^r\bigl(\partial_pw\bigr)=\partial_p\bigl(\partial_q^rw\bigr)=\partial_p\bigl(I^{k-r}g\bigr)=\partial_p\bigl(I(I^{k-r-1}g)\bigr).
\]
Since $k-r-1\geqslant0$, Step~2, applied to $I^{k-r-1}g\in\cA$, shows that this function extends
holomorphically and that its extension vanishes on $z=0$. The function $\partial_pw$ therefore
satisfies the conditions of \cref{lem:module} with $k-1\geqslant1$ in place of $k$: its derivatives in
$q$ of orders $0,\ldots,k-1$ extend holomorphically, and those of orders less than $k-1$ vanish on
$z=0$. Hence $\partial_pw\in I^{k-1}(\cA)$, and the case $r=0$ shows that $\partial_pw$ vanishes on
$z=0$.

\emph{Step 5: the iterated derivatives.} By Steps~2 and~4, $\partial_p$ maps $I^j(\cA)$ into
$I^{j-1}(\cA)$ for every $j\geqslant1$. By induction on $b$, $\partial_p^bw\in I^{k-b}(\cA)$ for
$0\leqslant b\leqslant k$. Write $\partial_p^bw=I^{k-b}h$ with $h\in\cA$. By Step~1 of the proof of
\cref{lem:module}, $\partial_q^a(I^{k-b}h)=I^{k-b-a}h$ for $0\leqslant a\leqslant k-b$, so
$\partial_q^a\partial_p^bw\in I^{k-a-b}(\cA)$; by Step~3 the order in which the two derivations are
applied does not matter. Finally, an element $I^jh'$ with $j\geqslant1$ is a normalized primitive and
vanishes on $z=0$, which gives the vanishing when $a+b<k$.
\end{proof}

\begin{figure}[tbp]
\centering
\includegraphics[width=\textwidth]{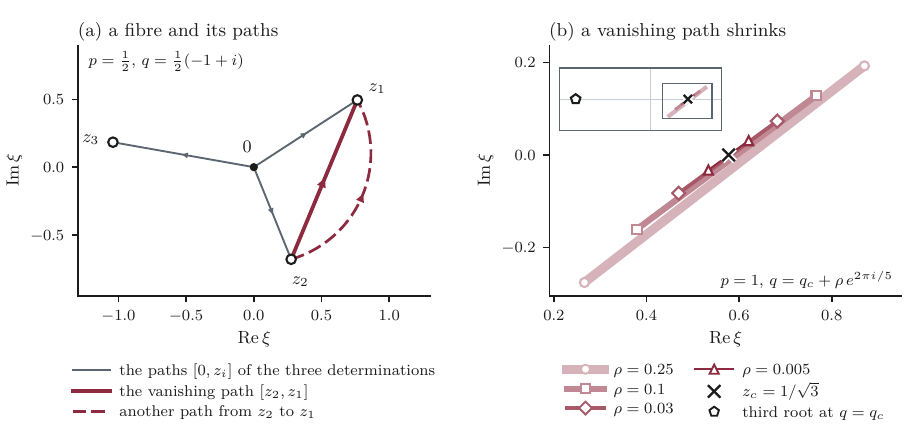}
\caption{Branch differences along vanishing paths (\cref{prop:branchdifference}). (a) Over the complex base point
$p=\tfrac12$, $q=\tfrac12(-1+i)$, the three determinations of an iterated primitive are integrals from $0$ to the three
roots $z_1,z_2,z_3$ of $\xi^3-p\xi=q$; the difference of two of them is an integral from one root to the other, along
any path, and the segment drawn joins the two closest roots. (b) When the base point approaches the branch curve, here
along $p=1$, $q=q_c+\rho e^{2\pi i/5}$ with $q_c=-2/(3\sqrt3)$ and $\rho=0.25,0.1,0.03,0.005$, two roots merge at the
critical point $z_c=1/\sqrt3$ of $\xi^3-p\xi$, their distance being about $2(\rho/\sqrt3)^{1/2}$, and the vanishing path
shrinks to $z_c$; the inset shows the third root, which stays near $-2/\sqrt3$. The factor $(q-\xi^3+p\xi)^{m-1}$ of
the integrand vanishes at both ends of the path. The real picture of the outer roots inside the cusp is
\cref{fig:vanishing}(a).}
\label{fig:paths}
\end{figure}

Over a regular base point the fibre of $\Sigma$ consists of three distinct points $z_1,z_2,z_3$,
the roots of $z^3=pz+q$, and an element $w\in\cA$ takes the values $w_i=w(p,z_i)$ there; these are
the three determinations of the multivalued function on the base defined by $w$. The last general
fact expresses the difference of two determinations of an iterated primitive. By the formula of \cref{prop:cauchy},
the three determinations are the same integral, taken from $0$ to the three roots of $Q(\xi)=q$; their difference is
therefore an integral from one root to another, independent of the path, and an integration by parts trades the factor
$Q'$ for one more power of $q-Q$, which vanishes at both ends (\cref{fig:paths}).

\begin{proposition}[Branch differences along vanishing paths]\label{prop:branchdifference}
Let $m\geqslant2$, $G\in\cA$, and $u=I^{m-1}G$. If $z_i$ and $z_j$ are two roots of $z^3=pz+q$ over
the same base point, then
\begin{equation}\label{eq:branchdifference}
 u_i-u_j=\frac{1}{(m-1)!}\int_{z_j}^{z_i}\bigl(q-\xi^3+p\xi\bigr)^{m-1}\,\partial_\xi G(p,\xi)\,d\xi,
\end{equation}
the integral being taken, at fixed $p$, along any path from $z_j$ to $z_i$ in a disc centred at the origin that
contains them and on which $G(p,\cdot)$ is holomorphic.
\end{proposition}

\begin{proof}
\emph{Step 1: the two determinations.} Fix $p$, and let $G(p,\cdot)$ be holomorphic on a disc $D$ of
the $\xi$-plane centred at $0$ that contains $z_i$ and $z_j$. By \eqref{eq:cauchy} with $k=m-1$,
evaluated at $z=z_i$, where $Q(z_i)=z_i^3-pz_i=q$,
\[
 u_i=\frac{1}{(m-2)!}\int_0^{z_i}\bigl(q-Q(\xi)\bigr)^{m-2}G(p,\xi)\,Q'(\xi)\,d\xi ,
\]
and the same formula with $z_j$ in place of $z_i$ holds for $u_j$, because $Q(z_j)=q$ as well. The
two integrands are therefore the same function
\[
 h(\xi)=\bigl(q-Q(\xi)\bigr)^{m-2}G(p,\xi)\,Q'(\xi),
\]
which is holomorphic on $D$.

\emph{Step 2: the difference as one integral.} The difference $u_i-u_j$ is $1/(m-2)!$ times the
integral of $h$ along the path that goes from $z_j$ to $0$ and then from $0$ to $z_i$. By Cauchy's
integral theorem in the disc $D$, the integral of the holomorphic function $h$ from $z_j$ to $z_i$
does not depend on the path inside $D$. Hence
\[
 u_i-u_j=\frac{1}{(m-2)!}\int_{z_j}^{z_i}\bigl(q-Q(\xi)\bigr)^{m-2}G(p,\xi)\,Q'(\xi)\,d\xi
\]
along any path from $z_j$ to $z_i$ in $D$.

\emph{Step 3: integration by parts.} Since
$\frac{d}{d\xi}\bigl(q-Q(\xi)\bigr)^{m-1}=-(m-1)\bigl(q-Q(\xi)\bigr)^{m-2}Q'(\xi)$, the integrand of
Step~2 is $-\frac{1}{m-1}\,G\,\frac{d}{d\xi}(q-Q)^{m-1}$, and an integration by parts along the path,
together with $(m-2)!\,(m-1)=(m-1)!$, gives
\[
 \begin{aligned}
 u_i-u_j={}&-\frac{1}{(m-1)!}\Bigl[\bigl(q-Q(\xi)\bigr)^{m-1}G(p,\xi)\Bigr]_{\xi=z_j}^{\xi=z_i}\\
 &+\frac{1}{(m-1)!}\int_{z_j}^{z_i}\bigl(q-Q(\xi)\bigr)^{m-1}\partial_\xi G(p,\xi)\,d\xi .
 \end{aligned}
\]
The bracket vanishes, because $q-Q$ vanishes at both roots $z_i$ and $z_j$ and its exponent $m-1$ is
at least one. Since $q-Q(\xi)=q-\xi^3+p\xi$, this is \eqref{eq:branchdifference}.
\end{proof}

In the language of singularity theory, the segment from $z_j$ to $z_i$ is a vanishing path: when
the base point approaches the part of the cusp where these two roots merge, the path shrinks to a
point, and the integrand carries the factor $(q-Q)^{m-1}$, which vanishes to order $m-1$ at both
ends. Formula \eqref{eq:branchdifference} measures exactly how fast two determinations of the
solution come together: \cref{sec:real} draws from it the fold exponent $m-\frac12$ and the
discriminant of the solution, and \cref{sec:shock} the jump of the potential between the outer real
sheets inside the cusp.

\subsection{Two expressions of the same solutions}\label{sec:cubicprimitives}
The polynomial $Z^3-pZ-q$ in the variable $Z$, with coefficients in $\OO$, is a Weierstrass
polynomial of degree three: it is monic, and its other coefficients vanish at $p=q=0$. Let
$\varphi\in\cA=\C\{p,z\}$, regarded as a germ in $(p,q,Z)$ that does not depend on $q$, with $Z$ in
place of $z$. The Weierstrass division theorem gives unique germs $H\in\C\{p,q,Z\}$ and
$R_0,R_1,R_2\in\OO$ such that
\[
 \varphi(p,Z)=H(p,q,Z)\,\bigl(Z^3-pZ-q\bigr)+R_0(p,q)+R_1(p,q)\,Z+R_2(p,q)\,Z^2 .
\]
Restricting to the surface, where $q=Q(p,z)$ and $Z=z$, the first term disappears, and
$\varphi=R_0+R_1z+R_2z^2$ with base functions $R_j$. These coefficients are unique. Indeed, if
$R_0+R_1z+R_2z^2=0$ in $\cA$, then for every base point $(p,q)$ near the origin with
$\Delta(p,q)\neq0$ the polynomial $R_0(p,q)+R_1(p,q)Z+R_2(p,q)Z^2$ vanishes at the three distinct
roots of $Z^3-pZ-q$, which lie near the origin, so its three coefficients vanish at $(p,q)$; the
complement of $\{\Delta=0\}$ is dense, and the $R_j$ vanish identically. Hence
\[
 \cA=\OO[Z]/(Z^3-pZ-q)=\OO\oplus\OO z\oplus\OO z^2 ,
\]
a free $\OO$-module of rank three with basis $(1,z,z^2)$. For $g\in\cA$ let $\mathsf m_g$ be the
multiplication by $g$, an $\OO$-linear endomorphism of this module; its determinant and its trace,
which do not depend on the basis, are the \emph{norm} $\Nm(g)$ and the \emph{trace} $\Tr(g)$. Over a
regular base point the three roots $z_1,z_2,z_3$ are distinct, and evaluation at them identifies the
fibre $\C[Z]/\bigl((Z-z_1)(Z-z_2)(Z-z_3)\bigr)$ of $\cA$ with $\C^3$, by the Chinese remainder
theorem; multiplication by $g$ becomes the diagonal matrix of the three values $g(p,z_i)$, so that
$\Nm(g)$ and $\Tr(g)$ are the product and the sum of these values. In the basis $(1,z,z^2)$ the
relations $z^3=q+pz$ and
\[
 \begin{aligned}
 (3z^2-p)\cdot1&=-p+3z^2,\\
 (3z^2-p)\,z&=3z^3-pz=3q+2pz,\\
 (3z^2-p)\,z^2&=3qz+2pz^2
 \end{aligned}
\]
give the matrices, whose columns are the coordinates of the images of $1$, $z$, $z^2$,
\[
 [\mathsf m_z]=\begin{pmatrix}0&0&q\\1&0&p\\0&1&0\end{pmatrix},\qquad
 [\mathsf m_{3z^2-p}]=\begin{pmatrix}-p&3q&0\\0&2p&3q\\3&0&2p\end{pmatrix}.
\]
Expanding along the first rows, $\det[\mathsf m_z]=q\cdot(1\cdot1-0\cdot0)=q$ and
$\det[\mathsf m_{3z^2-p}]=(-p)(4p^2)-(3q)(-9q)=-4p^3+27q^2$. The norm is multiplicative, since
$\mathsf m_{gh}=\mathsf m_g\mathsf m_h$, and therefore
\begin{equation}\label{eq:norms}
 \Nm(z)=q,\qquad \Nm(3z^2-p)=-\Delta,\qquad \Nm\bigl(z(3z^2-p)\bigr)=-q\Delta .
\end{equation}

Two ways of writing a solution occur in \cite{Dutykh2025}. In Conjectures~7.1 and~7.4 the
amplitudes stand inside the primitive, $I^{m-1}(a_0+a_1z+a_2z^2)$, while formula~(7.3) of
\cite{Dutykh2025} places coefficients in front of primitives of monomials. Since $I$ is not
$\OO$-linear, by \eqref{eq:commutator}, the amplitudes of the two expressions differ in general,
and it is not obvious that they describe the same functions. The next theorem shows that they do.
Its proof is constructive: it computes the amplitudes in front from the amplitudes inside by a
convergent series, and its key is an exact Leibniz rule for normalized primitives. This rule is the Leibniz formula
$\partial^n(Aw)=\sum_r\binom nr(\partial^rA)\,\partial^{n-r}w$ with $n=-k$, since
$\binom{-k}{r}=(-1)^r\binom{k+r-1}{r}$, and it follows from \eqref{eq:commutator} by iteration. The series converges
because the $r$ derivatives of $A$ in $q$ cost at most $r!/\rho^r$ by Cauchy's inequalities, while the $r$ additional
primitives gain the factor $\varepsilon^r$ of the $q$-range together with a factorial, so that the terms decrease like
$(\varepsilon/\rho)^r$.

\begin{lemma}[Leibniz rule for normalized primitives]\label{lem:leibniz}
Let $A\in\OO$ and $w\in\cA$ be represented on a polydisc. For $k\geqslant1$, on a smaller polydisc,
\begin{equation}\label{eq:leibniz}
 I^k(Aw)=\sum_{r\geqslant0}(-1)^r\binom{k+r-1}{r}\bigl(\partial_q^rA\bigr)\,I^{k+r}w,
\end{equation}
and the series converges uniformly, with terms bounded by a geometric sequence.
\end{lemma}

\begin{proof}
\emph{Step 1: neighbourhoods and constants.} Choose $\rho\in(0,1]$ such that $A$ is holomorphic on a
neighbourhood of the closed polydisc $\{|p|\leqslant2\rho,\ |q|\leqslant2\rho\}$, and let $C_A$ bound
$|A|$ there. For $|p|\leqslant\rho$ and $|q|\leqslant\rho$, the closed disc of radius $\rho$ about
$q$ in the $q$-plane lies in this polydisc, and Cauchy's inequalities give
\begin{equation}\label{eq:cauchyA}
 \bigl|\partial_q^rA(p,q)\bigr|\leqslant C_A\,\frac{r!}{\rho^r}\qquad(r\geqslant0,\ |p|\leqslant\rho,\ |q|\leqslant\rho).
\end{equation}
Let $w$ be holomorphic on a neighbourhood of a closed polydisc $\{|p|\leqslant r_1,\ |z|\leqslant r_2\}$
and bounded there by $C_w$. Fix $\varepsilon\in(0,\rho)$, choose $0<r_1'\leqslant\min(r_1,\rho)$ and
$0<r_2'\leqslant r_2$ with $2r_2'^3+2r_1'r_2'\leqslant\varepsilon$, and put
\[
 P'=\bigl\{|p|\leqslant r_1',\ |z|\leqslant r_2'\bigr\},\qquad L=3r_2'^2+r_1' .
\]
For $|p|\leqslant r_1'$ and $\xi,\eta$ in the disc $|\cdot|\leqslant r_2'$,
\[
 \begin{gathered}
 \bigl|Q(p,\xi)-Q(p,\eta)\bigr|\leqslant|\xi|^3+|\eta|^3+|p|\,\bigl(|\xi|+|\eta|\bigr)\leqslant2r_2'^3+2r_1'r_2'\leqslant\varepsilon,\\
 \bigl|Q'(p,\xi)\bigr|=\bigl|3\xi^2-p\bigr|\leqslant L .
 \end{gathered}
\]
With $\eta=0$ this gives $|Q(p,z)|\leqslant\varepsilon<\rho$ on $P'$: the base point of every point of
$P'$ lies in the polydisc where \eqref{eq:cauchyA} holds.

\emph{Step 2: a bound for iterated primitives.} Let $h$ be holomorphic on $P'$ with $|h|\leqslant C_h$.
For $(p,z)\in P'$ the segment from $(p,0)$ to $(p,z)$ lies in $P'$, its length is $|z|\leqslant r_2'$,
and \eqref{eq:cauchy} together with the bounds of Step~1 gives, for $n\geqslant1$,
\begin{equation}\label{eq:Inbound}
 \bigl|(I^nh)(p,z)\bigr|\leqslant\frac{1}{(n-1)!}\,|z|\,\varepsilon^{n-1}C_hL\leqslant\frac{C_hLr_2'\,\varepsilon^{n-1}}{(n-1)!}.
\end{equation}
With $h=w$, $n=k+r$ and \eqref{eq:cauchyA}, the term of rank $r$ of \eqref{eq:leibniz} is bounded on
$P'$ by
\[
 \binom{k+r-1}{r}C_A\frac{r!}{\rho^r}\,\frac{C_wLr_2'\,\varepsilon^{k+r-1}}{(k+r-1)!}
 =\frac{C_AC_wLr_2'\,\varepsilon^{k-1}}{(k-1)!}\Bigl(\frac{\varepsilon}{\rho}\Bigr)^r ,
\]
because $\binom{k+r-1}{r}\,r!=(k+r-1)!/(k-1)!$. Since $\varepsilon<\rho$, the series \eqref{eq:leibniz}
converges uniformly on $P'$, its terms being bounded by a geometric sequence, and its sum is
holomorphic on $P'$, by Weierstrass's theorem on uniform limits of holomorphic functions.

\emph{Step 3: the case $k=1$.} We prove by induction on $R\geqslant1$ the identity
\begin{equation}\label{eq:leibnizR}
 I(Aw)=\sum_{r=0}^{R-1}(-1)^r\bigl(\partial_q^rA\bigr)\,I^{r+1}w+(-1)^R\,I\bigl((\partial_q^RA)\,I^Rw\bigr).
\end{equation}
For $R=1$ it is \eqref{eq:commutator}. If it holds for some $R$, apply \eqref{eq:commutator} with
$\partial_q^RA$ in place of $A$ and $I^Rw$ in place of $w$:
\[
 I\bigl((\partial_q^RA)\,I^Rw\bigr)=(\partial_q^RA)\,I^{R+1}w-I\bigl((\partial_q^{R+1}A)\,I^{R+1}w\bigr);
\]
multiplying by $(-1)^R$ and substituting into \eqref{eq:leibnizR} gives \eqref{eq:leibnizR} for $R+1$.
It remains to show that the last term of \eqref{eq:leibnizR} tends to zero. By \eqref{eq:cauchyA} and
\eqref{eq:Inbound} with $n=R$, the function $(\partial_q^RA)\,I^Rw$ is bounded on $P'$ by
\[
 C_A\frac{R!}{\rho^R}\,\frac{C_wLr_2'\,\varepsilon^{R-1}}{(R-1)!}=\frac{C_AC_wLr_2'}{\varepsilon}\,R\,\Bigl(\frac{\varepsilon}{\rho}\Bigr)^R ,
\]
and \eqref{eq:Inbound} with $n=1$ shows that $I$ multiplies a bound on $P'$ by at most $Lr_2'$. Hence
the last term of \eqref{eq:leibnizR} is bounded on $P'$ by
$C_AC_wL^2r_2'^2\,\varepsilon^{-1}R\,(\varepsilon/\rho)^R$, which tends to zero as $R\to\infty$, because
$\varepsilon/\rho<1$. Letting $R\to\infty$ gives \eqref{eq:leibniz} for $k=1$.

\emph{Step 4: the induction on $k$.} Assume \eqref{eq:leibniz} on $P'$ for some $k\geqslant1$. The
operator $I$ is an integral over a segment contained in $P'$, and \eqref{eq:Inbound} with $n=1$ shows
that it commutes with uniformly convergent series on $P'$; hence
\[
 I^{k+1}(Aw)=\sum_{r\geqslant0}(-1)^r\binom{k+r-1}{r}\,I\bigl((\partial_q^rA)\,I^{k+r}w\bigr).
\]
By the case $k=1$, applied with $\partial_q^rA$ in place of $A$ and $I^{k+r}w$ in place of $w$,
\[
 I\bigl((\partial_q^rA)\,I^{k+r}w\bigr)=\sum_{l\geqslant0}(-1)^l\bigl(\partial_q^{r+l}A\bigr)\,I^{k+r+l+1}w .
\]
The double series so obtained converges absolutely. Indeed, by \eqref{eq:cauchyA}, and by \eqref{eq:Inbound}
with $k+r+l+1$ in place of $n$, its term of indices $(r,l)$ with $r+l=n$ is bounded on $P'$ by
\[
 \binom{k+r-1}{r}\,C_A\frac{n!}{\rho^n}\,\frac{C_wLr_2'\,\varepsilon^{k+n}}{(k+n)!} ,
\]
and the hockey-stick identity
\[
 \sum_{r=0}^n\binom{k-1+r}{r}=\binom{k+n}{n},
\]
which follows by induction on $n$ from Pascal's rule $\binom{k+n}{n}+\binom{k+n}{n+1}=\binom{k+n+1}{n+1}$,
shows that the terms with $r+l=n$ contribute together at most
\[
 \binom{k+n}{n}\,C_A\frac{n!}{\rho^n}\,\frac{C_wLr_2'\,\varepsilon^{k+n}}{(k+n)!}=\frac{C_AC_wLr_2'\,\varepsilon^k}{k!}\Bigl(\frac{\varepsilon}{\rho}\Bigr)^n ,
\]
a geometric sequence. The double series may therefore be summed along the diagonals $n=r+l$:
\[
 \begin{aligned}
 I^{k+1}(Aw)&=\sum_{n\geqslant0}(-1)^n\biggl[\sum_{r=0}^n\binom{k+r-1}{r}\biggr]\bigl(\partial_q^nA\bigr)\,I^{k+1+n}w\\
 &=\sum_{n\geqslant0}(-1)^n\binom{k+n}{n}\bigl(\partial_q^nA\bigr)\,I^{k+1+n}w ,
 \end{aligned}
\]
which is \eqref{eq:leibniz} at order $k+1$.
\end{proof}

Put $w^{(k)}_j=I^k(z^j)$ for $k,j\geqslant0$. Integrating the monomial and reducing
$z^{j+3}=z^jz^3=pz^{j+1}+qz^j$,
\[
 I(z^j)=\int_0^z(3\xi^2-p)\,\xi^j\,d\xi=\frac{3z^{j+3}}{j+3}-\frac{pz^{j+1}}{j+1}
 =\frac{3q}{j+3}\,z^j+\Bigl(\frac{3}{j+3}-\frac{1}{j+1}\Bigr)p\,z^{j+1},
\]
and $\frac{3}{j+3}-\frac{1}{j+1}=\frac{3(j+1)-(j+3)}{(j+1)(j+3)}=\frac{2j}{(j+1)(j+3)}$, so that
\begin{equation}\label{eq:Imonomial}
 I(z^j)=\frac{3q}{j+3}\,z^j+\frac{2jp}{(j+1)(j+3)}\,z^{j+1}.
\end{equation}
Two consequences of \eqref{eq:commutator} allow us to apply $I^k$ to this identity. With $A=p$, for
which $\partial_qp=0$, it gives $I(pw)=p\,I(w)$, hence $I^k(pw)=p\,I^k(w)$ for every $k$. With $A=q$,
for which $\partial_qq=1$, it gives $I(qw)=q\,I(w)-I^2(w)$, and by induction on $k$
\[
 I^k(qw)=q\,I^k(w)-k\,I^{k+1}(w),
\]
since, if this holds for $k$, then $I^{k+1}(qw)=I\bigl(qI^kw\bigr)-kI^{k+2}w=qI^{k+1}w-I^{k+2}w-kI^{k+2}w$.
Applying the $\C$-linear map $I^k$ to \eqref{eq:Imonomial} therefore gives
\[
 w^{(k+1)}_j=\frac{3}{j+3}\bigl(q\,w^{(k)}_j-k\,w^{(k+1)}_j\bigr)+\frac{2j}{(j+1)(j+3)}\,p\,w^{(k)}_{j+1} ,
\]
and multiplying by $j+3$ and collecting the terms in $w^{(k+1)}_j$ we obtain the first identity of
\begin{equation}\label{eq:wrec}
 (3k+j+3)\,w^{(k+1)}_j=3q\,w^{(k)}_j+\frac{2j}{j+1}\,p\,w^{(k)}_{j+1},
 \qquad w^{(k)}_3=\frac{q}{k+1}\,w^{(k)}_0+p\,w^{(k)}_1 .
\end{equation}
The case $j=0$ of the first identity reads $w^{(k+1)}_0=q\,w^{(k)}_0/(k+1)$; iterated from
$w^{(0)}_0=1$, it gives $w^{(k)}_0=q^k/k!$. The second identity comes from $z^3=q+pz$, which gives
$w^{(k)}_3=I^k(q)+p\,w^{(k)}_1$, together with
\[
 I^k(q)=I^k(q\cdot1)=q\,w^{(k)}_0-k\,w^{(k+1)}_0=q\,w^{(k)}_0-\frac{k}{k+1}\,q\,w^{(k)}_0=\frac{q}{k+1}\,w^{(k)}_0 .
\]
Let $B_k$ be the matrix whose columns are the coordinates of $w^{(k)}_0,w^{(k)}_1,w^{(k)}_2$ in the
basis $(1,z,z^2)$, so that $B_0=\Id$. The cases $j=0,1,2$ of the first identity of \eqref{eq:wrec},
the second identity being used to eliminate $w^{(k)}_3$ in the case $j=2$, read
\[
 \begin{gathered}
 w^{(k+1)}_0=\frac{q}{k+1}\,w^{(k)}_0,\qquad
 w^{(k+1)}_1=\frac{3q}{3k+4}\,w^{(k)}_1+\frac{p}{3k+4}\,w^{(k)}_2,\\
 w^{(k+1)}_2=\frac{4pq}{3(k+1)(3k+5)}\,w^{(k)}_0+\frac{4p^2}{3(3k+5)}\,w^{(k)}_1+\frac{3q}{3k+5}\,w^{(k)}_2 ,
 \end{gathered}
\]
that is, $w^{(k+1)}_j=\sum_i(C_k)_{ij}\,w^{(k)}_i$ with
\begin{equation}\label{eq:Ck}
 C_k=\begin{pmatrix}
 \dfrac{q}{k+1}&0&\dfrac{4pq}{3(k+1)(3k+5)}\\[0.7em]
 0&\dfrac{3q}{3k+4}&\dfrac{4p^2}{3(3k+5)}\\[0.7em]
 0&\dfrac{p}{3k+4}&\dfrac{3q}{3k+5}
 \end{pmatrix}.
\end{equation}
Taking coordinates in the basis $(1,z,z^2)$, these relations read $B_{k+1}=B_kC_k$, hence
$B_k=C_0C_1\cdots C_{k-1}$. Expanding along the first column gives the determinant of $C_k$:
\begin{equation}\label{eq:detCk}
 \begin{aligned}
 \det C_k&=\frac{q}{k+1}\Bigl(\frac{3q}{3k+4}\cdot\frac{3q}{3k+5}-\frac{4p^2}{3(3k+5)}\cdot\frac{p}{3k+4}\Bigr)\\
 &=\frac{q}{k+1}\Bigl(\frac{9q^2}{(3k+4)(3k+5)}-\frac{4p^3}{3(3k+4)(3k+5)}\Bigr)\\
 &=\frac{q\,(27q^2-4p^3)}{3(k+1)(3k+4)(3k+5)}=-\frac{q\Delta}{(3k+3)(3k+4)(3k+5)} .
 \end{aligned}
\end{equation}
Each primitive of order $k+1$ of a monomial is thus a combination of primitives of order $k$ with
polynomial coefficients.

\begin{theorem}[Two expressions of the iterated primitives]\label{thm:twoexpressions}
For every $k\geqslant1$,
\begin{equation}\label{eq:twoexpressions}
 I^k(\cA)=\OO\,I^k(1)\oplus\OO\,I^k(z)\oplus\OO\,I^k(z^2),
\end{equation}
and
\begin{equation}\label{eq:detB}
 \det B_k=\frac{2(-1)^k}{(3k+2)!}\,(q\Delta)^k=\frac{2}{(3k+2)!}\,\Nm\bigl(z(3z^2-p)\bigr)^k .
\end{equation}
More precisely, if $G=A_0+A_1z+A_2z^2$ with $A_j\in\OO$, then $I^k(G)=\sum_i\widetilde A_iI^k(z^i)$
with
\begin{equation}\label{eq:amplitudesfront}
 \widetilde A_i=\sum_{j=0}^2\sum_{r\geqslant0}(-1)^r\binom{k+r-1}{r}\bigl(\partial_q^rA_j\bigr)
 \bigl(C_kC_{k+1}\cdots C_{k+r-1}\bigr)_{ij},
\end{equation}
a series of holomorphic functions that converges uniformly near the origin; the empty product
($r=0$) is the identity.
\end{theorem}

The independence of the three primitives comes from their determinant, the product of the determinants of the
recursion matrices $C_l$, which is not identically zero. Their generating property comes from the Leibniz rule, which moves the
amplitudes in front of primitives of higher orders, and from the recursion, which brings these primitives back to the
order $k$ with coefficients small enough for the series to converge.

\begin{proof}
\emph{Step 1: the determinant.} Taking determinants in $B_k=C_0C_1\cdots C_{k-1}$, by the
multiplicativity of the determinant and \eqref{eq:detCk},
\[
 \det B_k=\prod_{l=0}^{k-1}\frac{-q\Delta}{(3l+3)(3l+4)(3l+5)}=\frac{(-q\Delta)^k}{\prod_{n=3}^{3k+2}n}
 =\frac{2\,(-q\Delta)^k}{(3k+2)!} ,
\]
because the factors $(3l+3)(3l+4)(3l+5)$, $0\leqslant l\leqslant k-1$, run exactly once over the
integers from $3$ to $3k+2$, whose product is $(3k+2)!/2$. Since $(-q\Delta)^k=(-1)^k(q\Delta)^k$, and
$-q\Delta=\Nm(z(3z^2-p))$ by \eqref{eq:norms}, this is \eqref{eq:detB}.

\emph{Step 2: independence.} Let $A_0,A_1,A_2\in\OO$ with $\sum_jA_j\,I^k(z^j)=0$. Since
$(1,z,z^2)$ is a basis of $\cA$ over $\OO$ and the columns of $B_k$ are the coordinates of the
$I^k(z^j)$, this relation reads $B_k\,(A_0,A_1,A_2)^{\mathsf T}=0$. Multiplying on the left by the
adjugate matrix, which satisfies $(\operatorname{adj}B_k)\,B_k=(\det B_k)\Id$, gives
$(\det B_k)\,A_j=0$ for each $j$. The ring $\OO$ is an integral domain and $\det B_k\neq0$ by Step~1,
so $A_j=0$. The sum in \eqref{eq:twoexpressions} is therefore direct.

\emph{Step 3: the amplitudes in front.} Let $G=A_0+A_1z+A_2z^2$. For each $j$, \cref{lem:leibniz}
applied to $A=A_j$ and $w=z^j$ gives
\[
 I^k(A_jz^j)=\sum_{r\geqslant0}(-1)^r\binom{k+r-1}{r}\bigl(\partial_q^rA_j\bigr)\,I^{k+r}(z^j),
\]
a series that converges uniformly near the origin of $\Sigma$. The relation
$w^{(l+1)}_j=\sum_i(C_l)_{ij}\,w^{(l)}_i$ says that the row $(w^{(l)}_0,w^{(l)}_1,w^{(l)}_2)$ is
multiplied on the right by $C_l$ when $l$ increases by one; applied for $l=k,\ldots,k+r-1$, it gives
the exact identity
\[
 I^{k+r}(z^j)=\sum_{i=0}^2\bigl(C_kC_{k+1}\cdots C_{k+r-1}\bigr)_{ij}\,I^k(z^i),
\]
the product being the identity for $r=0$. Substituting, and exchanging the finite sums over $i$ and
$j$ with the series in $r$, which is legitimate once the series \eqref{eq:amplitudesfront} are shown
to converge absolutely in Step~4,
\[
 I^k(G)=\sum_{j=0}^2I^k(A_jz^j)=\sum_{i=0}^2\widetilde A_i\,I^k(z^i),
\]
with $\widetilde A_i$ given by \eqref{eq:amplitudesfront}.

\emph{Step 4: convergence of the amplitudes.} Choose $\rho\in(0,1]$ and $C$ such that the $A_j$ are
holomorphic on a neighbourhood of the closed polydisc of radius $2\rho$ and bounded there by $C$. As
in \eqref{eq:cauchyA}, $|\partial_q^rA_j|\leqslant C\,r!\,\rho^{-r}$ on the polydisc
$|p|,|q|\leqslant\rho$. Let $0<\varepsilon<\rho/3$, so that $\varepsilon<1$. On the polydisc
$|p|,|q|\leqslant\varepsilon$ each entry of $C_l$ is bounded by $\varepsilon/(l+1)$. Indeed, by
\eqref{eq:Ck} and the inequalities $3(l+1)<3l+4<3l+5$,
\[
 \frac{|q|}{l+1},\ \frac{3|q|}{3l+4},\ \frac{|p|}{3l+4},\ \frac{3|q|}{3l+5}\leqslant\frac{\varepsilon}{l+1},
\]
while $3(3l+5)\geqslant15$, $\varepsilon\leqslant1$ and $4\varepsilon(l+1)\leqslant4(l+1)\leqslant3(3l+5)$ give
\[
 \frac{4|pq|}{3(l+1)(3l+5)}\leqslant\frac{4\varepsilon^2}{15(l+1)}\leqslant\frac{\varepsilon}{l+1},\qquad
 \frac{4|p|^2}{3(3l+5)}\leqslant\frac{4\varepsilon^2}{3(3l+5)}\leqslant\frac{\varepsilon}{l+1}.
\]
If
$M_1,\ldots,M_r$ are $3\times3$ matrices whose entries are bounded by $b_1,\ldots,b_r$, then every
entry of $M_1M_2\cdots M_r$ is bounded by $3^{r-1}b_1\cdots b_r$, by induction on $r$, since an entry of
$M_1(M_2\cdots M_r)$ is a sum of three products of an entry of $M_1$ and an entry of $M_2\cdots M_r$.
Hence, for $r\geqslant1$, every entry of $C_k\cdots C_{k+r-1}$ is bounded by
\[
 3^{r-1}\varepsilon^r\prod_{l=k}^{k+r-1}\frac{1}{l+1}=3^{r-1}\varepsilon^r\,\frac{k!}{(k+r)!} .
\]
The term of rank $r\geqslant1$ in \eqref{eq:amplitudesfront}, summed over the three values of $j$, is
therefore bounded by
\[
 \begin{aligned}
 3\binom{k+r-1}{r}C\,\frac{r!}{\rho^r}\,3^{r-1}\varepsilon^r\,\frac{k!}{(k+r)!}
 &=C\Bigl(\frac{3\varepsilon}{\rho}\Bigr)^r\frac{(k+r-1)!}{(k-1)!}\,\frac{k!}{(k+r)!}\\
 &=C\Bigl(\frac{3\varepsilon}{\rho}\Bigr)^r\frac{k}{k+r}\leqslant C\Bigl(\frac{3\varepsilon}{\rho}\Bigr)^r ,
 \end{aligned}
\]
and the term of rank $0$ is $|A_i|\leqslant C$. Since $3\varepsilon/\rho<1$, the series
\eqref{eq:amplitudesfront} converges absolutely and uniformly on the polydisc $|p|,|q|\leqslant\varepsilon$;
its sum $\widetilde A_i$ is holomorphic there, by Weierstrass's theorem on uniform limits, and the
exchange of summations in Step~3 is justified.

\emph{Step 5: conclusion.} Steps~3 and~4 give $I^k(\cA)\subset\sum_i\OO\,I^k(z^i)$. Conversely,
$I^k(\cA)$ is an $\OO$-module by \cref{lem:module}, and it contains the three primitives $I^k(z^i)$, so
it contains $\sum_i\OO\,I^k(z^i)$. Together with Step~2 this proves \eqref{eq:twoexpressions}.
\end{proof}

The determinant \eqref{eq:detB} is not a unit, so the three primitives form a basis of the submodule
$I^k(\cA)$, not of $\cA$; this is why inverting $B_k$ gives the amplitudes in front only as quotients by
$(q\Delta)^k$, whose holomorphy is not visible, and why the series \eqref{eq:amplitudesfront} is needed. The two factors of the determinant have a
meaning, which the next proposition makes precise: the power of $\Delta$ measures the cost of $k$
holomorphic derivatives, and the power of $q$ measures the cost of the normalization on $z=0$.

\begin{proposition}[Regularity and normalization]\label{prop:regularpart}
For $k\geqslant1$ let $\cA^{(k)}\subset\cA$ be the set of $w$ such that $\partial_q^rw$ extends
holomorphically for $0\leqslant r\leqslant k$. Then $\cA^{(k)}$ is a free $\OO$-module with basis
$\bigl(1,I^k(z),I^k(z^2)\bigr)$, and
\[
 I^k(\cA)\subset\cA^{(k)}\subset\cA,\qquad
 \cA^{(k)}/I^k(\cA)\simeq\OO/(q^k),\qquad
 \det\bigl[\,1,I^k(z),I^k(z^2)\,\bigr]=\frac{2(-1)^kk!}{(3k+2)!}\,\Delta^k,
\]
where the last determinant is that of the coordinates of the three functions in the basis
$(1,z,z^2)$. Thus $\det B_k$ is the product of the index $q^k/k!$ of $I^k(\cA)$ in $\cA^{(k)}$ and of
the index $\det[\,1,I^k(z),I^k(z^2)\,]$ of $\cA^{(k)}$ in $\cA$.
\end{proposition}

A function with $k$ holomorphic derivatives in $q$ differs from an iterated primitive by its Taylor polynomial in $q$
along the curve $z=0$, which is a base function, and a base function is an iterated primitive exactly when $q^k$
divides it. These two facts give the quotient $\OO/(q^k)$, and dividing $\det B_k$ by its index $q^k/k!$ gives the
other one.

\begin{proof}
\emph{Step 1: a base function plus an iterated primitive.} The inclusion $I^k(\cA)\subset\cA^{(k)}$
is Step~2 of the proof of \cref{lem:module}, and $\cA^{(k)}\subset\cA$ holds by definition. Let
$w\in\cA^{(k)}$, let $w_r$ be the holomorphic extension of $\partial_q^rw$, and put
$\varphi_r(p)=w_r(p,0)$ for $0\leqslant r<k$, which are holomorphic functions of $p$. The base function
\[
 W(p,q)=\sum_{r=0}^{k-1}\varphi_r(p)\,\frac{q^r}{r!}
\]
satisfies $(\partial_q^rW)(p,0)=\varphi_r(p)$ for $0\leqslant r<k$. On the curve $z=0$ of $\Sigma$ one
has $q=Q(p,0)=0$, so the pull-back of $\partial_q^rW$ takes there the value $\varphi_r(p)$. The
difference $w-W$ therefore has holomorphic derivatives in $q$ of orders $0,\ldots,k$, as $w$ and $W$
have, and for $r<k$ the extension of $\partial_q^r(w-W)$ vanishes on $z=0$. By \cref{lem:module},
$w-W\in I^k(\cA)$. Conversely, every base function belongs to $\cA^{(k)}$, since its derivatives in
$q$ are base functions, and $\cA^{(k)}$ is closed under sums. Hence
\[
 \cA^{(k)}=\OO+I^k(\cA),
\]
and in particular $\cA^{(k)}$ is an $\OO$-module.

\emph{Step 2: the base functions among the iterated primitives.} Let $A\in\OO$. Its derivatives in
$q$ are base functions, hence holomorphic on $\Sigma$, and on the curve $z=0$ the function
$\partial_q^rA$ takes the value $(\partial_q^rA)(p,0)$. By \cref{lem:module}, $A\in I^k(\cA)$ if and
only if $(\partial_q^rA)(p,0)=0$ for $0\leqslant r<k$. Taylor's formula in $q$ with holomorphic
remainder gives
\[
 A(p,q)=\sum_{r=0}^{k-1}(\partial_q^rA)(p,0)\,\frac{q^r}{r!}+q^k\,A_k(p,q),\qquad A_k\in\OO ,
\]
so these conditions hold if and only if $A=q^kA_k$, that is, if and only if $q^k$ divides $A$ in
$\OO$. Thus $\OO\cap I^k(\cA)=q^k\OO$, and Step~1 and the second isomorphism theorem for modules give
\[
 \cA^{(k)}/I^k(\cA)=\bigl(\OO+I^k(\cA)\bigr)/I^k(\cA)\simeq\OO/\bigl(\OO\cap I^k(\cA)\bigr)=\OO/(q^k).
\]

\emph{Step 3: the generators.} By \cref{thm:twoexpressions},
$I^k(\cA)=\OO\,I^k(1)+\OO\,I^k(z)+\OO\,I^k(z^2)$, and $I^k(1)=w^{(k)}_0=q^k/k!$ belongs to $\OO$.
Step~1 therefore gives
\[
 \cA^{(k)}=\OO\cdot1+\OO\,I^k(z)+\OO\,I^k(z^2).
\]

\emph{Step 4: the independence and the determinant.} The first column of $B_k$ is the coordinate vector
$(q^k/k!,0,0)^{\mathsf T}$ of $I^k(1)$, and the matrix $[\,1,I^k(z),I^k(z^2)\,]$ of the coordinates of
the three generators is $B_k$ with this first column replaced by $(1,0,0)^{\mathsf T}$. Let $M_k$ be the
lower right $2\times2$ block of $B_k$. Expanding both determinants along their first columns gives
\[
 \det B_k=\frac{q^k}{k!}\,\det M_k,\qquad \det\bigl[\,1,I^k(z),I^k(z^2)\,\bigr]=\det M_k .
\]
Comparing the first identity with \eqref{eq:detB} gives
$q^k\bigl(\det M_k-2(-1)^kk!\,\Delta^k/(3k+2)!\bigr)=0$, and cancelling the nonzero factor $q^k$ in the
integral domain $\OO$,
\[
 \det M_k=\frac{2(-1)^kk!}{(3k+2)!}\,\Delta^k\neq0 .
\]
The argument of Step~2 of the proof of \cref{thm:twoexpressions}, with $\det M_k$ in place of
$\det B_k$, shows that the three generators are independent over $\OO$. So $\cA^{(k)}$ is free with
basis $(1,I^k(z),I^k(z^2))$.

\emph{Step 5: the two indices.} The basis $(q^k/k!,I^k(z),I^k(z^2))$ of $I^k(\cA)$ has, in the basis
$(1,I^k(z),I^k(z^2))$ of $\cA^{(k)}$, the coordinate matrix $\operatorname{diag}(q^k/k!,1,1)$, and the
coordinates of the latter basis in the basis $(1,z,z^2)$ of $\cA$ form the matrix
$[\,1,I^k(z),I^k(z^2)\,]$. The coordinates of the first basis in $(1,z,z^2)$, which form $B_k$, are the
product $[\,1,I^k(z),I^k(z^2)\,]\operatorname{diag}(q^k/k!,1,1)$, and taking determinants gives
$\det B_k=(q^k/k!)\,\det[\,1,I^k(z),I^k(z^2)\,]$.
\end{proof}

\begin{figure}[tbp]
\centering
\includegraphics[width=\textwidth]{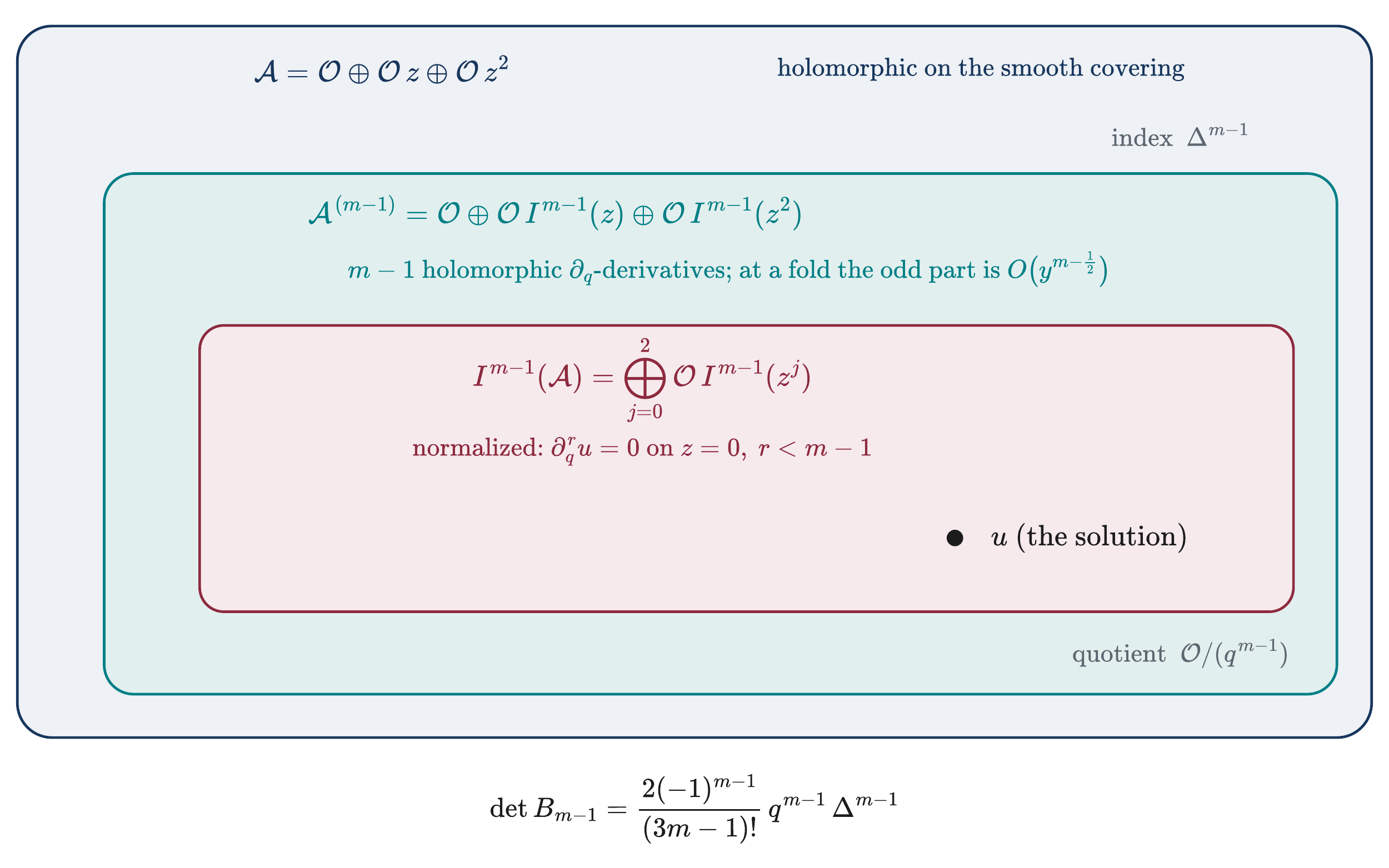}
\caption{The three modules of \cref{prop:regularpart} for $k=m-1$, the case used for the
solutions. The functions on the cubic covering contain those with $m-1$ holomorphic derivatives in
$q$, which contain the $(m-1)$-fold normalized primitives. The middle module has index
$\Delta^{m-1}$ in the largest one (one power of the discriminant for each derivative), and the
smallest module has quotient $\OO/(q^{m-1})$ in the middle one (one power of $q$ for each
normalization on $z=0$). The product of the two is, up to a nonzero constant, the determinant $(q\Delta)^{m-1}$ of the
coordinates of $I^{m-1}(1)$, $I^{m-1}(z)$, $I^{m-1}(z^2)$.}
\label{fig:modules}
\end{figure}

\Cref{fig:modules} summarizes the three modules of \cref{prop:regularpart} and the two factors of the determinant.
The algebra of this section is complete. The solutions will be iterated normalized primitives; the
normalization is the vanishing of the lower $q$-derivatives on $z=0$ (\cref{lem:module}); the other
derivation, like $\partial_q$, lowers the order of a normalized primitive by one (\cref{lem:otherderivative}); and the
amplitudes may be placed inside
or in front of the primitives (\cref{thm:twoexpressions}). It remains to construct the solutions,
and the geometry of jets is the natural place to start.

\section{Jet geometry and the regular Goursat problem}\label{sec:jets}

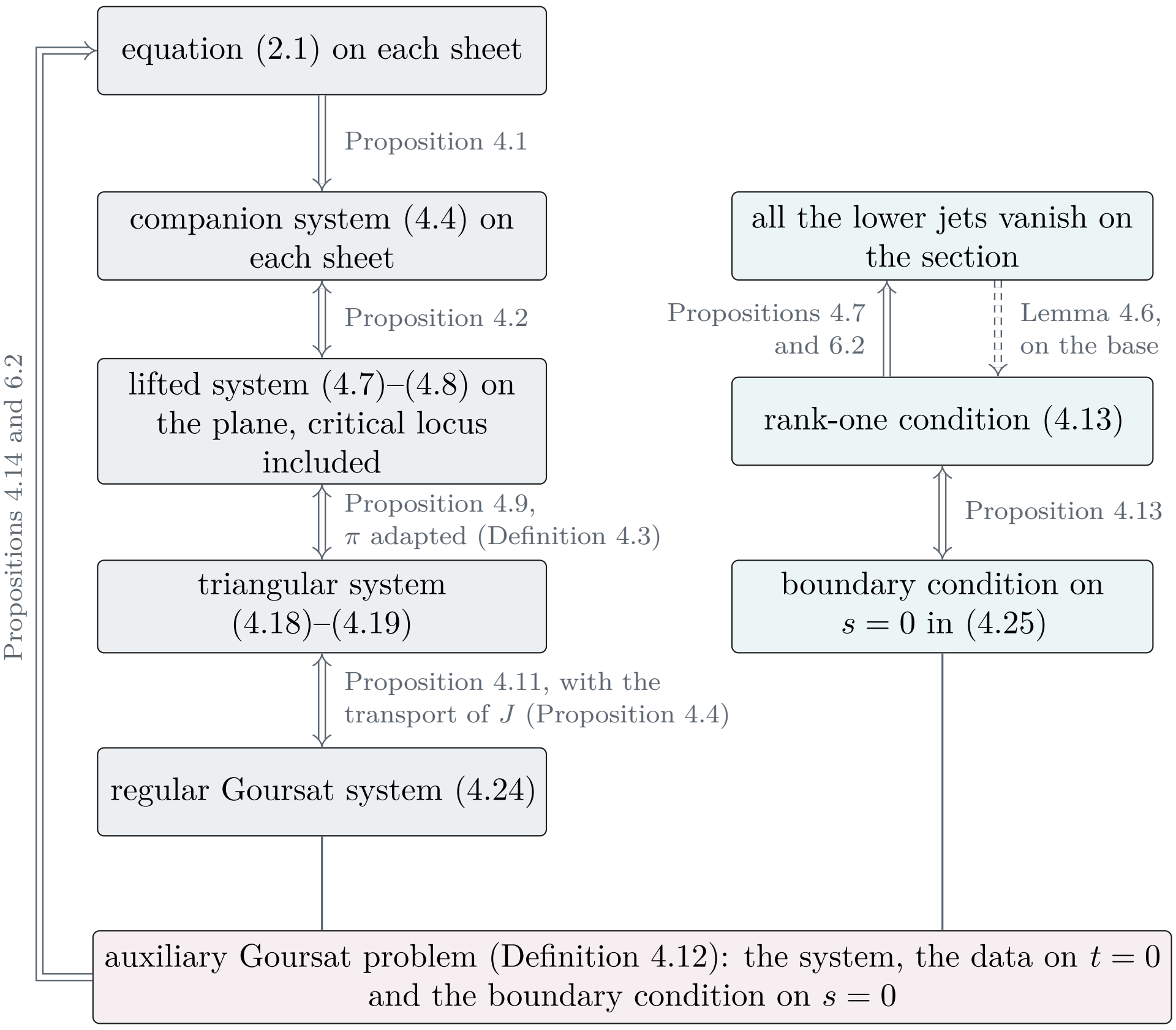
\begin{figure}[tbp]
\centering
\begin{tikzpicture}[
 box/.style={draw=ink,rounded corners=2pt,align=flush center,font=\small,inner sep=3.5pt,minimum height=0.95cm},
 eqn/.style={box,fill=navy!8,text width=4.6cm},
 sec/.style={box,fill=teal!8,text width=4.3cm},
 gou/.style={box,fill=wine!8,text width=11.4cm},
 lab/.style={font=\scriptsize,text=slate,align=left},
 eqv/.style={draw=slate,line width=0.45pt,double,double distance=1.6pt,{Implies[]}-{Implies[]}},
 imp/.style={draw=slate,line width=0.45pt,double,double distance=1.6pt,-{Implies[]}},
 impd/.style={imp,dash pattern=on 2.2pt off 1.6pt}]
 \node[eqn] (L1) at (0,0) {equation \eqref{eq:pde} on each sheet};
 \node[eqn] (L2) at (0,-2.0) {companion system \eqref{eq:companion} on each sheet};
 \node[eqn] (L3) at (0,-4.0) {lifted system \eqref{eq:lifted1}--\eqref{eq:lifted2} on the plane, critical locus
  included};
 \node[eqn] (L4) at (0,-6.0) {triangular system \eqref{eq:recurrence}--\eqref{eq:leftkernel}};
 \node[eqn] (L5) at (0,-8.0) {regular Goursat system \eqref{eq:goursat}};
 \node[sec] (R1) at (6.7,-2.0) {all the lower jets vanish on the section};
 \node[sec] (R2) at (6.7,-4.0) {rank-one condition \eqref{eq:rankone}};
 \node[sec] (R3) at (6.7,-6.0) {boundary condition on $s=0$ in \eqref{eq:goursatdata}};
 \node[gou] (B) at (3.35,-10.0) {auxiliary Goursat problem (\cref{def:goursatdata}): the system, the data on $t=0$
  and the boundary condition on $s=0$};
 \draw[imp] (L1) -- node[lab,right=3pt] {\cref{prop:companion}} (L2);
 \draw[eqv] (L2) -- node[lab,right=3pt] {\cref{prop:lifted}} (L3);
 \draw[eqv] (L3) -- node[lab,right=3pt] {\cref{prop:triangular},\\ $\pi$ adapted (\cref{def:adapted})} (L4);
 \draw[eqv] (L4) -- node[lab,right=3pt] {\cref{prop:goursatreduction}, with the\\ transport of $J$ (\cref{prop:compatibility})} (L5);
 \draw[imp] ([xshift=-0.6cm]R2.north) -- node[lab,left=3pt,align=right,text width=2.2cm]
  {\cref{prop:contact,prop:jettower}} ([xshift=-0.6cm]R1.south);
 \draw[impd] ([xshift=0.6cm]R1.south) -- node[lab,right=3pt] {\cref{lem:hadamard},\\ on the base}
  ([xshift=0.6cm]R2.north);
 \draw[eqv] (R2) -- node[lab,right=3pt] {\cref{prop:boundary}} (R3);
 \draw[slate,line width=0.6pt] (L5) -- (L5 |- B.north);
 \draw[slate,line width=0.6pt] (R3) -- (R3 |- B.north);
 \draw[imp] (B.west) -| (-3.05,-5.0) node[lab,rotate=90,above=2pt,align=center]
  {\cref{prop:return,prop:jettower}} |- (L1.west);
\end{tikzpicture}
\caption{The chain of reformulations of \cref{sec:jets}. Each arrow carries the statement that proves it and is drawn
in the direction proved; a double-headed arrow is an equivalence, and the dashed arrow is Hadamard's lemma, which
holds on the base. The left column concerns the equation, the right column the condition imposed on the section; the
two plain lines say that the auxiliary Goursat problem consists, by definition, of the system, the data on $t=0$ and
the boundary condition. It combines them, and the arrow on the left closes the loop: a solution of the auxiliary
problem gives back the lifted system with the rank-one condition, and then, by integration of the tower of jets, a
solution of \eqref{eq:pde} on each sheet.}
\label{fig:roadmap}
\end{figure}

A ramified solution is, geometrically, a smooth surface in the space of jets whose projection
to the base folds. This section makes this picture precise and turns it into a system of
equations that can be solved. We first describe the solutions as integral surfaces of the
Cartan distribution (\cref{sec:cartan}), then write the equation on the normalization plane
without dividing by the Jacobian of the projection (\cref{sec:lifted}), adapt the plane to the
selected characteristic family (\cref{sec:adapted}), and impose that all the lower jets vanish
on the distinguished section (\cref{sec:rankone}). In coordinates transverse to the
characteristic eigenvector, the problem becomes a regular Goursat problem with data on the two
axes $t=0$ and $s=0$ (\cref{sec:goursatreduction}). Each reformulation removes one difficulty. The
jets of order at most $m-1$ are bounded, whereas the equation involves derivatives of order $m$, which are infinite on
the critical locus; clearing the Jacobian gives equations that hold on the critical locus too; the adapted coordinates
make the characteristic field holomorphic there; the transverse coordinates isolate the only direction in which the
solution is singular; and the Goursat form is a regular system that can be solved by power series. \Cref{fig:roadmap}
shows the chain of these reformulations and the statement that proves each step. The section ends by locating the
source of the freedom that \cref{thm:classification} will measure (\cref{sec:freedom}). Throughout, $m$, the
admissible datum, the root $\lambda$, the branch $a$ and the germ $\mathfrak b$ are those of
\cref{sec:setting}.
\subsection{Jets, contact forms and integral surfaces}\label{sec:cartan}
Let $J^{m-1}$ be the space of jets of order $m-1$ of functions of $(t,x)$, with coordinates
$(t,x,u_{k,j})$, $0\leqslant j\leqslant k\leqslant m-1$, where $u_{k,j}$ stands for
$\partial_t^j\partial_x^{k-j}u$. Its \emph{Cartan distribution} is the common kernel of the
contact forms
\begin{equation}\label{eq:contactforms}
 \theta_{k,j}=du_{k,j}-u_{k+1,j+1}\,dt-u_{k+1,j}\,dx,\qquad 0\leqslant j\leqslant k<m-1 .
\end{equation}
The jet of order $m-1$ of a holomorphic function $u$ is a surface on which all $\theta_{k,j}$
vanish and on which $dt\wedge dx\ne0$. Conversely, on a surface with $dt\wedge dx\neq0$ the
coordinates are functions $u_{k,j}(t,x)$ of $(t,x)$, and the vanishing of $\theta_{k,j}$ says
$\partial_tu_{k,j}=u_{k+1,j+1}$ and $\partial_xu_{k,j}=u_{k+1,j}$. If
$u_{k,j}=\partial_t^j\partial_x^{k-j}u_{0,0}$ for all $j\leqslant k$, these relations give
$u_{k+1,j+1}=\partial_t^{j+1}\partial_x^{k-j}u_{0,0}$ and $u_{k+1,j}=\partial_t^j\partial_x^{k+1-j}u_{0,0}$,
which covers all the indices of level $k+1$; by induction on $k$, starting from $k=0$, the surface is
the jet of the function $u_{0,0}$. Write $V_j=u_{m-1,j}$ for the top coordinates. On the
jet of a function, \eqref{eq:pde} is the system
$\partial_tV_j=\partial_xV_{j+1}$ for $j<m-1$, which holds for every function, together with
$\partial_tV_{m-1}=V_0\,\partial_xV_0$. On a surface with $dt\wedge dx\ne0$ these are the
vanishing of the two-forms
\begin{equation}\label{eq:equationforms}
 \begin{aligned}
 \Omega_j&=dV_j\wedge dx+dV_{j+1}\wedge dt\qquad(0\leqslant j<m-1),\\
 \Omega_{m-1}&=dV_{m-1}\wedge dx+V_0\,dV_0\wedge dt,
 \end{aligned}
\end{equation}
since, on a graph, $dV=\partial_tV\,dt+\partial_xV\,dx$ for every coordinate function, so that
\[
 \begin{aligned}
 dV_j\wedge dx+dV_{j+1}\wedge dt&=(\partial_tV_j-\partial_xV_{j+1})\,dt\wedge dx,\\
 dV_{m-1}\wedge dx+V_0\,dV_0\wedge dt&=(\partial_tV_{m-1}-V_0\,\partial_xV_0)\,dt\wedge dx .
 \end{aligned}
\]
The forms \eqref{eq:contactforms} and \eqref{eq:equationforms}
generate an exterior differential system on $J^{m-1}$ whose integral surfaces satisfying the
independence condition $dt\wedge dx\ne0$ are exactly the jets of the solutions of \eqref{eq:pde}.

The solutions constructed in this paper are integral surfaces of this system \emph{without} the
independence condition. They are given by holomorphic maps
\begin{equation}\label{eq:jetmap}
 \Psi:(\C^2_{t,s},0)\longrightarrow J^{m-1},\qquad
 \Psi(t,s)=\bigl(t,X(t,s),\jj_{k,j}(t,s)\bigr),
\end{equation}
from the normalization plane, with $\Psi^*\theta_{k,j}=0$ and $\Psi^*\Omega_j=0$. Where the
Jacobian $J=X_s$ of the projection $\pi(t,s)=(t,X(t,s))$ does not vanish, $\pi$ is a local
biholomorphism, and the composition of $\Psi$ with a local inverse of $\pi$ is the jet of a
solution, one for each sheet. Along $J=0$ the surface remains smooth, its tangent plane contains a vertical direction,
and the projection has rank one there. For the solutions constructed below, its normal form $(p,z)\mapsto(p,z^3-pz)$ in
the coordinates of \cref{lem:cubic} gives a Whitney fold at each critical point other than the origin and a Whitney cusp
at the origin. With $\mathrm{pr}(t,x,u_{k,j})=(t,x)$ the
projection of the space of jets onto the base, and $j^{m-1}w=(t,x,\partial_t^j\partial_x^{k-j}w)_{0\leqslant
j\leqslant k\leqslant m-1}$ the jet of order $m-1$ of a function $w$, the two diagrams
\[
\begin{tikzcd}[column sep=3.2em,row sep=2.8em]
 & J^{m-1} \arrow[d,"\mathrm{pr}"] \\
 (\C^2_{t,s},0) \arrow[ru,"\Psi"] \arrow[r,"\pi"'] & (\C^2_{t,x},0)
\end{tikzcd}
\qquad\qquad
\begin{tikzcd}[column sep=3.2em]
 O \arrow[r,"\iota"] \arrow[rr,bend right=28,"j^{m-1}u_\iota"'] & \{X_s\neq0\} \arrow[r,"\Psi"] & J^{m-1}
\end{tikzcd}
\]
commute: the first because the first two components of $\Psi$ are those of $\pi$, the second for every holomorphic
local inverse $\iota$ of $\pi$ over an open set $O$ of the base, with $u_\iota=\jj_{0,0}\circ\iota$ the determination of
the solution on that sheet, which is the statement just made. The real surface of \cref{fig:pleat} is the simplest picture of the situation: a smooth
surface whose projection folds. Such surfaces are the
multivalued solutions of the geometric theory of nonlinear equations
\cite{Krasilshchik1986}, \cite[\S2.5, p.~145, and p.~148]{Lychagin1985}. Lychagin observed on a
first-order example that the order of the jet space carrying such a surface should not be tied to that
of the equation, the solution of his model equation existing completely in the space of jets of order
zero and only up to the gradient catastrophe in that of order one \cite[\S2.7, p.~147]{Lychagin1985};
the two-forms \eqref{eq:equationforms} impose our equation of order $m$ on such a surface in $J^{m-1}$,
the critical locus included. He also notes that, for a scalar equation of any order, the image of the
singular points of corank one satisfies the eikonal equation of the principal symbol, so that the folds
are characteristic \cite[\S4.8, p.~172]{Lychagin1985}. \Cref{prop:criticalcharacteristic} proves this in
our setting, where the derivatives of order $m$ are unbounded on the critical locus, and shows more
precisely that at a critical point the vertical direction is the power of order $m-1$ of a characteristic
covector. \Cref{sec:rankone} shows that the rank-one condition
imposed on the distinguished section is Hadamard's description of the jets of a function that
vanishes to order $m-1$ along a curve. The cusp of the branch locus is then the generic
singularity of the projection of such a surface \cite{Whitney1955}.

\subsection{The lifted equation}\label{sec:lifted}
\begin{proposition}[Companion system and characteristic directions]\label{prop:companion}
Let $u$ be a holomorphic solution of \eqref{eq:pde} on an open set $O\subset\C^2_{t,x}$, with
$\partial_x^{m-1}u(O)\subset D_\alpha$, and put $\widehat V_j=\partial_t^j\partial_x^{m-1-j}u$
for $0\leqslant j\leqslant m-1$. Then
\begin{equation}\label{eq:companion}
 \partial_t\widehat V_j=\partial_x\widehat V_{j+1}\quad(0\leqslant j<m-1),\qquad
 \partial_t\widehat V_{m-1}=\widehat V_0\,\partial_x\widehat V_0 .
\end{equation}
For $w\in D_\alpha$ let $\mathsf A(w)$ be the companion matrix acting on $h\in\C^m$ by
$(\mathsf A(w)h)_j=h_{j+1}$ for $j<m-1$ and $(\mathsf A(w)h)_{m-1}=w\,h_0$. Its eigenvalues are
the $m$ distinct roots of $\sigma^m=w$, and the eigenvalue $a(w)$ has the eigenvector
\begin{equation}\label{eq:eigenvector}
 \mathbf e_a(w)=\bigl(1,a(w),\ldots,a(w)^{m-1}\bigr)^{\mathsf T}.
\end{equation}
The characteristic covectors $\tau\,dt+\xi\,dx$ of the system $\partial_t\widehat{\mathbf V}=\mathsf A(\widehat V_0)\partial_x\widehat{\mathbf V}$
of the family selected by $\lambda$ are the multiples of $a(\widehat V_0)\,dt+dx$, and the
corresponding characteristic direction is spanned by $\partial_t-a(\widehat V_0)\partial_x$.
\end{proposition}

\begin{proof}
\emph{Step 1: the companion system.} For $j<m-1$ the symmetry of the second derivatives of the
holomorphic function $u$ gives
\[
 \partial_t\widehat V_j=\partial_t^{j+1}\partial_x^{m-1-j}u=\partial_x\bigl(\partial_t^{j+1}\partial_x^{m-2-j}u\bigr)
 =\partial_x\widehat V_{j+1},
\]
and for $j=m-1$ the equation \eqref{eq:pde} gives
$\partial_t\widehat V_{m-1}=\partial_t^mu=(\partial_x^{m-1}u)\,\partial_x^mu=\widehat V_0\,\partial_x\widehat V_0$.

\emph{Step 2: eigenvalues and eigenvectors.} Let $h\in\C^m$ be nonzero and $\sigma\in\C$ with
$\mathsf A(w)h=\sigma h$. Row by row this reads
\[
 h_{j+1}=\sigma h_j\quad(0\leqslant j<m-1),\qquad w\,h_0=\sigma h_{m-1}.
\]
By induction on $j$ the first relations give $h_j=\sigma^jh_0$; if $h_0$ were zero, all $h_j$
would vanish, so $h_0\neq0$, and the last relation becomes $w\,h_0=\sigma^mh_0$, that is $\sigma^m=w$.
Conversely, for every root $\sigma$ of $\sigma^m=w$ the vector $(1,\sigma,\ldots,\sigma^{m-1})^{\mathsf T}$
satisfies both relations, since $\sigma\cdot\sigma^{m-1}=\sigma^m=w$. Thus the eigenvalues of $\mathsf A(w)$
are the roots of $\sigma^m=w$, with the eigenvectors $(1,\sigma,\ldots,\sigma^{m-1})^{\mathsf T}$, which for
$\sigma=a(w)$ is \eqref{eq:eigenvector}. Since $0\notin D_\alpha$, every root $\sigma$ is nonzero, and
the derivative $m\sigma^{m-1}$ of $\sigma^m-w$ does not vanish there; the $m$ roots are simple, hence
distinct, and $\det(\sigma\Id-\mathsf A(w))=\sigma^m-w$.

\emph{Step 3: the characteristic covectors.} The principal symbol of
$\partial_t-\mathsf A(\widehat V_0)\partial_x$ at the covector $\tau\,dt+\xi\,dx$ is
$\tau\Id-\xi\mathsf A(\widehat V_0)$, and the covector is characteristic when its determinant
vanishes. By Step~2, for $\xi\neq0$,
\[
 \det\bigl(\tau\Id-\xi\mathsf A(\widehat V_0)\bigr)=\xi^m\det\Bigl(\frac\tau\xi\Id-\mathsf A(\widehat V_0)\Bigr)
 =\tau^m-\widehat V_0\,\xi^m=\prod_{\sigma^m=\widehat V_0}(\tau-\sigma\xi),
\]
and the identity extends to $\xi=0$ by continuity. The family selected by $\lambda$ is the factor
$\tau-\sigma\xi$ with $\sigma=a(\widehat V_0)$, which vanishes exactly on the multiples $\xi\,(a(\widehat V_0)\,dt+dx)$. The
direction annihilated by this covector, the characteristic direction, is spanned by
$\partial_t-a(\widehat V_0)\partial_x$, since the covector $a(\widehat V_0)\,dt+dx$ takes on this vector the value
$a(\widehat V_0)-a(\widehat V_0)=0$.
\end{proof}

The projected speed of the selected characteristics is therefore $dx/dt=-a(\widehat V_0)$. On the
normalization plane we use the projection $\pi(t,s)=(t,X(t,s))$ with $X(0,s)=s^3$ and its
Jacobian determinant $J=X_s$, so that $J(0,s)=3s^2$. On a small connected bidisc
$\mathcal N$ about the origin we put $\mathcal R=\{J=0\}$, the \emph{critical locus}, and
$\mathcal N^{\rm reg}=\mathcal N\setminus\mathcal R$, which is dense because $J$ is not
identically zero. The distinguished section is $\Sigma_0=\{s=0\}\cap\mathcal N$. On
$\mathcal N^{\rm reg}$ the inverse function theorem provides local inverses
$\iota=(\pi|_{\mathcal V})^{-1}:O\to\mathcal V$ of $\pi$, and the base derivations lift to
\begin{equation}\label{eq:physical}
 D_x=\frac1J\,\partial_s,\qquad D_t=\partial_t-\frac{X_t}{J}\,\partial_s ,
\end{equation}
since the chain rule gives $\partial_s(G\circ\pi)=J\,(\partial_xG)\circ\pi$ and
$\partial_t(G\circ\pi)=(\partial_tG)\circ\pi+X_t(\partial_xG)\circ\pi$. We call $D_x$ and $D_t$
the \emph{physical derivatives}.

The device that makes the equation usable on the critical locus is classical for the Burgers equation. A solution of
$\partial_tu=u\,\partial_xu$ can be described by its inverse function $x=X(t,u)$, which satisfies the regular equation
$X_t=-u$, since $u_t+u_xX_t=0$, even where $\partial_xu$ is infinite. On the normalization plane the coordinate $s$
plays the role of $u$, and the lifted system below is the companion system multiplied by the Jacobian $J$, so that no
physical derivative, which is singular on the critical locus, remains in it.

\begin{proposition}[The lifted companion system]\label{prop:lifted}
For holomorphic functions $V_0,\ldots,V_{m-1}$ on $\mathcal N$, with $v:=V_0$ taking values in
$D_\alpha$, the following are equivalent.
\begin{enumerate}[label=(\roman*),leftmargin=2.2em]
\item For every local inverse $\iota:O\to\mathcal V\subset\mathcal N^{\rm reg}$ of $\pi$, the
functions $V_j\circ\iota$ satisfy the companion system \eqref{eq:companion} on $O$.
\item On all of $\mathcal N$, including the critical locus,
\begin{align}
 J\,\partial_tV_j&=\partial_sV_{j+1}+X_t\,\partial_sV_j\qquad(0\leqslant j<m-1),\label{eq:lifted1}\\
 J\,\partial_tV_{m-1}&=v\,\partial_sv+X_t\,\partial_sV_{m-1}.\label{eq:lifted2}
\end{align}
\end{enumerate}
\end{proposition}

\begin{proof}
\emph{The physical derivatives.} Fix open sets $\mathcal V\subset\mathcal N^{\rm reg}$ and
$O\subset\C^2_{t,x}$ such that $\pi|_{\mathcal V}:\mathcal V\to O$ is biholomorphic, with inverse
$\iota$. For $g$ holomorphic on $O$, the pullback $G=g\circ\pi|_{\mathcal V}$ satisfies, by the
chain rule,
\[
 G_s(t,s)=J(t,s)\,g_x\bigl(t,X(t,s)\bigr),\qquad
 G_t(t,s)=g_t\bigl(t,X(t,s)\bigr)+X_t(t,s)\,g_x\bigl(t,X(t,s)\bigr).
\]
Since $J$ has no zero on $\mathcal V$, these identities give
\[
 D_xG=(\partial_xg)\circ\pi|_{\mathcal V},\qquad D_tG=(\partial_tg)\circ\pi|_{\mathcal V},
\]
which is \eqref{eq:physical} on the chart. The charts cover $\mathcal N^{\rm reg}$.

\emph{From (i) to (ii).} Apply this to $g=V_j\circ\iota$, so that $G=V_j|_{\mathcal V}$. For
$j<m-1$ the pullback of the corresponding equation of \eqref{eq:companion} is
\[
 \partial_tV_j-\frac{X_t}{J}\,\partial_sV_j=\frac1J\,\partial_sV_{j+1}\qquad\text{on }\mathcal V,
\]
and the last one is
$\partial_tV_{m-1}-(X_t/J)\,\partial_sV_{m-1}=(v/J)\,\partial_sv$. Multiplying by $J$ gives
\eqref{eq:lifted1}--\eqref{eq:lifted2} on $\mathcal V$, hence on $\mathcal N^{\rm reg}$. Consider
now on all of $\mathcal N$ the residuals
\[
 \begin{aligned}
 \mathscr R_j&=J\,\partial_tV_j-\partial_sV_{j+1}-X_t\,\partial_sV_j\qquad(0\leqslant j<m-1),\\
 \mathscr R_{m-1}&=J\,\partial_tV_{m-1}-v\,\partial_sv-X_t\,\partial_sV_{m-1}.
 \end{aligned}
\]
They are holomorphic on $\mathcal N$, being sums and products of holomorphic functions and their
derivatives, and they vanish on the dense open set $\mathcal N^{\rm reg}$. By continuity they
vanish identically, which is (ii), on the critical locus as well, without any division by $J$.

\emph{From (ii) to (i).} On a chart $\mathcal V$ the function $J$ does not vanish, and dividing
\eqref{eq:lifted1}--\eqref{eq:lifted2} by it gives $D_tV_j=D_xV_{j+1}$ for $j<m-1$ and
$D_tV_{m-1}=v\,D_xv$ on $\mathcal V$. Composing with $\iota$ gives \eqref{eq:companion} on $O$.
\end{proof}

In the language of \cref{sec:cartan}, \eqref{eq:lifted1}--\eqref{eq:lifted2} are the identities
$\Psi^*\Omega_j=0$. Indeed, with $dX=X_t\,dt+J\,ds$ and $dV=\partial_tV\,dt+\partial_sV\,ds$,
\[
 dV_j\wedge dX+dV_{j+1}\wedge dt
 =\bigl(J\,\partial_tV_j-X_t\,\partial_sV_j-\partial_sV_{j+1}\bigr)\,dt\wedge ds=\mathscr R_j\,dt\wedge ds,
\]
and, in the same way,
$dV_{m-1}\wedge dX+v\,dv\wedge dt=\bigl(J\,\partial_tV_{m-1}-X_t\,\partial_sV_{m-1}-v\,\partial_sv\bigr)\,dt\wedge ds
=\mathscr R_{m-1}\,dt\wedge ds$. On the critical locus the lifted
equations are not empty. At a point of $\mathcal R$ their left-hand sides vanish, and they say
\[
 \partial_sV_{j+1}+X_t\,\partial_sV_j=0\quad(0\leqslant j<m-1),\qquad
 v\,\partial_sv+X_t\,\partial_sV_{m-1}=0,
\]
relations among values of holomorphic functions and their derivatives that do not involve the
undefined physical derivatives. They do not determine $\partial_tV_j$ there, since no division by
$J$ is available. The extension concerns the equations with their denominators cleared; it does not
extend $D_x$ and $D_t$ as holomorphic vector fields. These physical derivatives are genuinely
singular on $\mathcal R$: since $v(0,s)=f_{m-1}(s)$, for $s\neq0$,
\[
 D_xv(0,s)=\frac{f_{m-1}'(s)}{3s^2}=\frac{\beta}{3s^2}+O(s^{-1}),\qquad\beta\neq0,
\]
which is unbounded near the corner although $v$ is holomorphic there.

\subsection{Parametrization adapted to the selected characteristics}\label{sec:adapted}
On a sheet, the characteristic field $\partial_t-a(v)\,\partial_x$ of the selected family lifts to
$D_t-a(v)\,D_x=\partial_t-J^{-1}\bigl(X_t+a(v)\bigr)\partial_s$, which is in general singular on the critical locus. The adaptation
below requires $X_t+a(v)=\mathfrak b(t)J$, and the lifted field becomes the holomorphic field
$\DD=\partial_t-\mathfrak b(t)\,\partial_s$. Differentiating this requirement in $s$ gives a transport equation for $J$
itself (\cref{prop:compatibility}): the Jacobian becomes one of the unknowns, the critical locus $\{J=0\}$ is computed
together with the solution instead of being prescribed, and $X$ is recovered from $v$ and $J$ by quadratures
\eqref{eq:Xconstruct}. This is why
the unknowns of the problem will be $v$, $J$ and the transverse coordinates, and not $X$.

\begin{definition}[Adapted projection]\label{def:adapted}
Let $v\in\C\{t,s\}$ with $v(0,0)=\alpha$. A projection $\pi(t,s)=(t,X(t,s))$ is \emph{adapted}
to $v$ and to the transport parameter $\mathfrak b\in\C\{t\}$ if
\begin{equation}\label{eq:chart}
 X_t=-a(v)+\mathfrak b(t)\,J,\qquad X(0,s)=s^3,\qquad J=X_s .
\end{equation}
We write $\DD=\partial_t-\mathfrak b(t)\partial_s$.
\end{definition}

\begin{proposition}[Transport and compatibility]\label{prop:compatibility}
If $\pi$ is adapted to $v$ and $\mathfrak b$, then $d\pi(\DD)=\partial_t-a(v)\,\partial_x$ along
$\pi$, and
\begin{equation}\label{eq:Jtransport}
 J_t-\mathfrak b(t)\,J_s=-a'(v)\,v_s,\qquad J(0,s)=3s^2.
\end{equation}
Conversely, if $v,J\in\C\{t,s\}$ satisfy \eqref{eq:Jtransport} and $v(0,0)=\alpha$, there is a
unique $X\in\C\{t,s\}$ satisfying \eqref{eq:chart}, namely
\begin{equation}\label{eq:Xconstruct}
 X(t,s)=\chi(t)+\int_0^sJ(t,\xi)\,d\xi,\qquad
 \chi(t)=\int_0^t\bigl(-a(v(\tau,0))+\mathfrak b(\tau)J(\tau,0)\bigr)\,d\tau .
\end{equation}
\end{proposition}

\begin{proof}
\emph{Step 1: the image of the transport field.} The differential of $\pi(t,s)=(t,X(t,s))$ maps
$\partial_t$ to $\partial_t+X_t\,\partial_x$ and $\partial_s$ to $X_s\,\partial_x=J\,\partial_x$. Hence, by
\eqref{eq:chart},
\[
 d\pi(\DD)=\partial_t+X_t\,\partial_x-\mathfrak b\,J\,\partial_x=\partial_t+\bigl(X_t-\mathfrak bJ\bigr)\partial_x
 =\partial_t-a(v)\,\partial_x .
\]

\emph{Step 2: the compatibility equation.} Differentiate $X_t=-a(v)+\mathfrak b(t)X_s$ with respect to
$s$. Since $J=X_s$, the symmetry of the mixed derivatives gives $\partial_sX_t=J_t$, and $\mathfrak b$
does not depend on $s$, so that
\[
 J_t=-a'(v)\,v_s+\mathfrak b(t)\,J_s ,
\]
which is \eqref{eq:Jtransport}; moreover $J(0,s)=\partial_s(s^3)=3s^2$.

\emph{Step 3: the converse.} Let $v,J$ satisfy \eqref{eq:Jtransport} with $v(0,0)=\alpha$, so that $a(v)$
is defined near the origin, and define $\chi$ and $X$ by \eqref{eq:Xconstruct}. By the fundamental
theorem of calculus $X_s=J$. Put $E=X_t+a(v)-\mathfrak bJ$. Then
\[
 \partial_sE=\partial_sX_t+a'(v)\,v_s-\mathfrak b\,J_s=J_t+a'(v)\,v_s-\mathfrak b\,J_s=0
\]
by \eqref{eq:Jtransport}, and at $s=0$ the definition of $\chi$ gives
$X_t(t,0)=\chi'(t)=-a(v(t,0))+\mathfrak b(t)J(t,0)$, that is $E(t,0)=0$. A germ whose derivative in $s$
vanishes depends on $t$ alone, so $E(t,s)=E(t,0)=0$, which is the first identity of \eqref{eq:chart}.
Finally $\chi(0)=0$ and $J(0,s)=3s^2$ give $X(0,s)=\int_0^s3\xi^2\,d\xi=s^3$.

\emph{Step 4: uniqueness.} If $X$ and $\widetilde X$ both satisfy \eqref{eq:chart} with
$X_s=\widetilde X_s=J$, their difference $E=X-\widetilde X$ satisfies $E_s=J-J=0$ and
$E_t=\bigl(-a(v)+\mathfrak bJ\bigr)-\bigl(-a(v)+\mathfrak bJ\bigr)=0$, so $E$ is constant; since
$X(0,0)=\widetilde X(0,0)=0$, it vanishes.
\end{proof}

Thus the lifted characteristic field is the holomorphic field $\DD$ on the normalization plane,
also on the critical locus, and its integral curves are the level curves of the label
$\varrho=s+\int_0^t\mathfrak b$. Along the distinguished section, \eqref{eq:chart} at $s=0$ gives the
projected speed $\chi'(t)=X_t(t,0)=-a(v(t,0))+\mathfrak b(t)J(t,0)$, which differs from the
characteristic speed $-a(v(t,0))$ unless $\mathfrak b(t)J(t,0)$ vanishes; we put
\begin{equation}\label{eq:kappa}
 \kappa(t):=-\chi'(t)=a\bigl(v(t,0)\bigr)-\mathfrak b(t)\,J(t,0).
\end{equation}
The covector $dx+\kappa\,dt$ is the conormal of the image $\Gamma_0=\{x=\chi(t)\}$ of the section, and it is the
covector that the rank-one condition of \cref{sec:rankone} uses.
When $v(0,s)=f_{m-1}(s)$ and $J(0,s)=3s^2$, evaluate \eqref{eq:Jtransport} at the origin: there
$J_s(0,0)=6s|_{s=0}=0$, $v_s(0,0)=f_{m-1}'(0)=\beta$ and $a'(\alpha)\beta=\mu$ by \eqref{eq:aprime} and
\eqref{eq:rootjet}, so that
\[
 J_t(0,0)=\mathfrak b(0)\,J_s(0,0)-a'(\alpha)\,v_s(0,0)=-\mu .
\]
Since $J(0,0)=0$, this gives $J(t,0)=-\mu t+O(t^2)$, which is not identically zero. The section is
characteristic for the selected family, $\chi'=-a(v(t,0))$, exactly when $\mathfrak b(t)J(t,0)\equiv0$,
that is, since $\C\{t\}$ is an integral domain, exactly when $\mathfrak b\equiv0$.

\subsection{The rank-one condition}\label{sec:rankone}
The normalized primitives of \cref{sec:primitives} vanish, together with their lower derivatives in $q$, on the curve
$z=0$, and this curve will be the section. The solution must therefore have all its jets of order less than $m-1$
vanishing on the section, and the next condition says what this requires of its jet of order $m-1$. It involves only
the top jets, which are the unknowns of the problem, and it consists of $m-1$ relations, one for each transverse
coordinate introduced in \cref{sec:goursatreduction}; this is why it can serve as the boundary condition of the Goursat
problem.

\begin{definition}[Rank-one condition]\label{def:rankone}
Functions $V_0=v,V_1,\ldots,V_{m-1}\in\C\{t,s\}$ satisfy the \emph{rank-one condition} on
$\Sigma_0$ if
\begin{equation}\label{eq:rankone}
 \boxed{\ V_j(t,0)=v(t,0)\,\kappa(t)^j,\qquad 0\leqslant j\leqslant m-1 .\ }
\end{equation}
Equivalently, the symmetric tensor of order $m-1$ with coordinates $V_j(t,0)$ is a pure power:
$\sum_j\binom{m-1}{j}V_j(t,0)\,\xi^{m-1-j}\tau^j=v(t,0)\,(\xi+\kappa(t)\tau)^{m-1}$.
\end{definition}

The meaning of this condition is given by Hadamard's lemma, in the following form.

\begin{lemma}[Jets of a function vanishing to order $m-1$ along a curve]\label{lem:hadamard}
Let $\phi$ be holomorphic near a point of $\C^2_{t,x}$, with $d\phi\neq0$ there, and let $u$ be
holomorphic near that point, with $\partial_t^j\partial_x^{k-j}u=0$ on $\{\phi=0\}$ for
$0\leqslant j\leqslant k<m-1$. Then $u=\phi^{m-1}H$ with $H$ holomorphic, and on $\{\phi=0\}$
\begin{equation}\label{eq:hadamardjet}
 \partial_t^j\partial_x^{m-1-j}u=c\,\phi_t^{\,j}\,\phi_x^{\,m-1-j}\quad(0\leqslant j\leqslant m-1),\qquad c=(m-1)!\,H .
\end{equation}
\end{lemma}

\begin{proof}
\emph{Step 1: adapted coordinates.} Since $d\phi\neq0$, one of $\phi_x$ and $\phi_t$ does not vanish at
the point; suppose first that $\phi_x\neq0$. By the inverse function theorem $(t,y)$, with $y=\phi(t,x)$, are local coordinates, the
curve is $\{y=0\}$, and the derivation $\partial_y$ at fixed $t$ is $\phi_x^{-1}\partial_x$. By induction
on $k$, $\partial_y^ku=(\phi_x^{-1}\partial_x)^ku$ is a combination, with holomorphic coefficients, of the
derivatives $\partial_x^iu$ with $i\leqslant k$; hence $\partial_y^ku=0$ on $\{y=0\}$ for $k<m-1$. If $\phi_x$ vanishes
at the point, then $\phi_t$ does not, and the same computation in the coordinates $(y,x)$, with
$\partial_y=\phi_t^{-1}\partial_t$ at fixed $x$, gives the same conclusion; Steps~2 and~3 are then unchanged.

\emph{Step 2: division by $\phi^{m-1}$.} Taylor's formula with integral remainder in $y$, at fixed $t$,
\[
 u(t,y)=\sum_{k=0}^{m-2}\frac{\partial_y^ku(t,0)}{k!}\,y^k+\frac{y^{m-1}}{(m-2)!}\int_0^1(1-\theta)^{m-2}\,
 \partial_y^{m-1}u(t,\theta y)\,d\theta ,
\]
has a vanishing sum by Step~1, so $u=y^{m-1}H=\phi^{m-1}H$, where $H$, the integral divided by
$(m-2)!$, is holomorphic.

\emph{Step 3: the jet of order $m-1$.} By the Leibniz rule, a derivative of order $m-1$ of
$\phi^{m-1}H$ is a sum of products of a derivative of order $i\leqslant m-1$ of $\phi^{m-1}$ with a
derivative of order $m-1-i$ of $H$. By induction on $i$, a derivative of order $i$ of $\phi^{m-1}$ is
a sum of terms of the form $\phi^{m-1-l}$ times a product of $l$ derivatives of $\phi$, with
$l\leqslant i$, and the only term with $l=m-1$ arises when $i=m-1$ and each of the $m-1$
differentiations falls on a different factor $\phi$; it equals $(m-1)!$ times the product of the
corresponding first derivatives of $\phi$. On $\{\phi=0\}$ every term with $l<m-1$ vanishes. Hence,
on $\{\phi=0\}$,
\[
 \partial_t^j\partial_x^{m-1-j}\bigl(\phi^{m-1}H\bigr)=(m-1)!\,\phi_t^{\,j}\,\phi_x^{\,m-1-j}\,H ,
\]
which is \eqref{eq:hadamardjet}.
\end{proof}

For the curve $\Gamma_0=\{x=\chi(t)\}$ take $\phi=x-\chi(t)$, so that $\phi_x=1$ and
$\phi_t=-\chi'=\kappa$. Then \eqref{eq:hadamardjet} reads
$\partial_t^j\partial_x^{m-1-j}u=c\,\kappa^j$, where $c$ is the value of $\partial_x^{m-1}u$ on the
curve, the case $j=0$. Thus a function whose lower jets vanish on $\Gamma_0$ has on $\Gamma_0$ a jet
of order $m-1$ of the form \eqref{eq:rankone}, with $c=v(t,0)$, that is, the symmetric tensor
$c\,(dx+\kappa\,dt)^{m-1}$. The next proposition proves the converse on the normalization plane, for lower jets
that are primitives and therefore determined up to constants of integration: the rank-one condition holds exactly when
the primitives of the jet of order $m-1$ can be chosen to vanish on the section, and \cref{prop:jettower} then makes
this choice at every level of the tower, which is what the normalized primitives require.

\begin{proposition}[Contact forms and the section]\label{prop:contact}
Let $\pi$ be adapted to $v$ and $\mathfrak b$, and let $V_0=v,\ldots,V_{m-1}$ satisfy
\eqref{eq:lifted1}. The one-forms $\omega_j=V_{j+1}\,dt+V_j\,dX$, $0\leqslant j<m-1$, are closed
on the normalization plane, including on the critical locus. Their pullbacks to $\Sigma_0$ by
$i_0(t)=(t,0)$ all vanish if and only if \eqref{eq:rankone} holds, and in that case the unique
primitives vanishing on $\Sigma_0$ are
\begin{equation}\label{eq:firstprimitives}
 W_j(t,s)=\int_0^sJ(t,\xi)\,V_j(t,\xi)\,d\xi,\qquad dW_j=\omega_j,\qquad W_j(t,0)=0 .
\end{equation}
\end{proposition}

\begin{proof}
\emph{Closedness.} Since $dX=X_t\,dt+J\,ds$, one has
$\omega_j=(V_{j+1}+X_tV_j)\,dt+JV_j\,ds$, and the coefficient of $dt\wedge ds$ in $d\omega_j$ is
\[
 \begin{aligned}
 \partial_t(JV_j)-\partial_s\bigl(V_{j+1}+X_tV_j\bigr)
 &=J\,\partial_tV_j-\partial_sV_{j+1}-X_t\,\partial_sV_j+\bigl(\partial_tJ-\partial_s\partial_tX\bigr)V_j\\
 &=J\,\partial_tV_j-\partial_sV_{j+1}-X_t\,\partial_sV_j=\mathscr R_j ,
 \end{aligned}
\]
because $\partial_tJ=\partial_t\partial_sX=\partial_s\partial_tX$. It vanishes by
\eqref{eq:lifted1}, with no division by $J$.

\emph{The section.} By \eqref{eq:kappa}, $X_t(t,0)=\chi'(t)=-\kappa(t)$, so the pullback is
\[
 i_0^*\omega_j=\bigl(V_{j+1}(t,0)+\chi'(t)V_j(t,0)\bigr)\,dt=\bigl(V_{j+1}(t,0)-\kappa(t)V_j(t,0)\bigr)\,dt .
\]
These vanish for all $j<m-1$ if and only if $V_{j+1}(t,0)=\kappa(t)V_j(t,0)$ for all $j<m-1$, which,
by induction on $j$ starting from $V_0=v$, is \eqref{eq:rankone}.

\emph{The primitives.} Under this condition the function $W_j$ of \eqref{eq:firstprimitives}
satisfies $\partial_sW_j=JV_j$ and $W_j(t,0)=0$, and, by closedness,
\[
 \partial_tW_j(t,s)=\int_0^s\partial_\xi\bigl(V_{j+1}+X_tV_j\bigr)(t,\xi)\,d\xi
 =V_{j+1}(t,s)+X_t(t,s)V_j(t,s),
\]
the boundary term at $\xi=0$ vanishing because $V_{j+1}(t,0)+X_t(t,0)V_j(t,0)=V_{j+1}(t,0)-\kappa V_j(t,0)=0$.
Hence $dW_j=\omega_j$. Conversely, if $dW_j=\omega_j$ and $W_j(t,0)=0$, then
$i_0^*\omega_j=d(W_j\circ i_0)=0$. Two primitives differ by a constant, which their restrictions
to $\Sigma_0$ make zero.
\end{proof}

The rank-one condition is therefore exactly what makes the jets of order $m-2$ integrable with zero
restriction to the section. The transverse coordinates introduced next turn the lifted system into a problem
that can be solved.

\subsection{Transverse coordinates and the regular Goursat system}\label{sec:goursatreduction}
\begin{figure}[tbp]
\centering
\includegraphics[width=\textwidth]{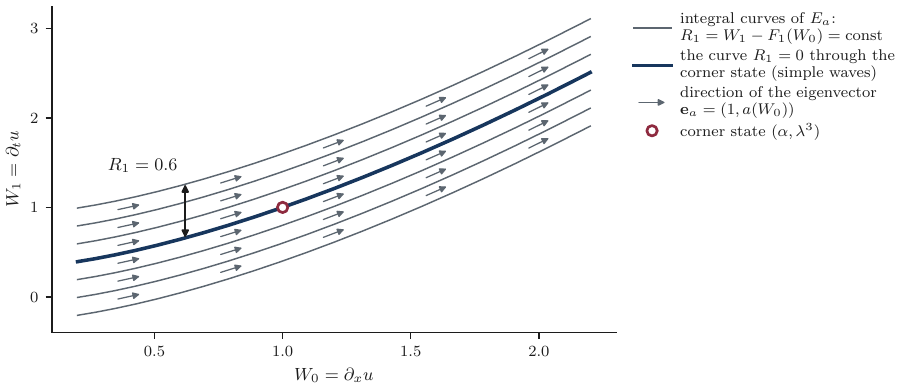}
\caption{Transverse coordinates for $m=2$ and $\lambda=\alpha=1$, in the plane of the companion states
$(W_0,W_1)=(\partial_xu,\partial_tu)$. The eigenvector field $E_a=\partial_{W_0}+a(W_0)\,\partial_{W_1}$ of the selected
eigenvalue $a(w)=\sqrt w$ (short arrows) has the integral curves $W_1=F_1(W_0)+c$, with $F_1(w)=\frac23w^{3/2}+\frac13$,
so that $R_1=W_1-F_1(W_0)$ is constant on each of them (\cref{prop:transverse}); the curves drawn are
$R_1=-0.6,-0.4,\ldots,0.6$. The thick curve $R_1=0$ passes through the corner state $(\alpha,\lambda^3)=(1,1)$ and carries
the states of the simple waves, and the double arrow shows that $R_1$ is the vertical offset of a state from it. At a
critical point the derivative $\partial_s$ of the state of a solution is tangent to these curves
(\cref{prop:criticalcharacteristic}).}
\label{fig:states}
\end{figure}

The eigenvector \eqref{eq:eigenvector} is a direction in the space of companion states; the next
coordinates separate it from the transverse directions. The reason for this separation is the following. At a critical
point the derivative of the state in the vertical direction $\partial_s$ is a multiple of the eigenvector of the
selected family, as \cref{prop:criticalcharacteristic} below shows. Functions of the state that are constant along the
integral curves of this eigenvector, the Riemann invariants of the selected family in the sense of Lax
\cite[Definition~8.1, p.~559]{Lax1957}, therefore have derivatives in $s$ that carry a factor $J$, and they satisfy a
regular equation; the singular behaviour of the solution is carried by the single coordinate $v$ along the eigenvector. \Cref{fig:states}
draws these coordinates for $m=2$. Put $F_0(w)=w$ and, for $1\leqslant j\leqslant m-1$,
\begin{equation}\label{eq:Fj}
 F_j(w)=\frac{m}{m+j}\,a(w)^{m+j}+\frac{j}{m+j}\,\lambda^{m+j},\qquad\text{so that}\quad
 F_j'=a^j,\quad F_j(\alpha)=\lambda^{m+j},
\end{equation}
where the two properties follow from $m\,a^{m-1}a'=1$ and $a(\alpha)=\lambda$:
\[
 \begin{aligned}
 F_j'&=\frac{m}{m+j}\,(m+j)\,a^{m+j-1}a'=a^j\,\bigl(m\,a^{m-1}a'\bigr)=a^j,\\
 F_j(\alpha)&=\frac{m}{m+j}\,\lambda^{m+j}+\frac{j}{m+j}\,\lambda^{m+j}=\lambda^{m+j}.
 \end{aligned}
\]
On the space of companion states $\mathcal S=D_\alpha\times\C^{m-1}$, with coordinates
$(W_0,\ldots,W_{m-1})$, consider the vector field
\[
 E_a=\partial_{W_0}+\sum_{j=1}^{m-1}a(W_0)^j\,\partial_{W_j},
\]
whose coordinate column is the eigenvector $\mathbf e_a(W_0)$, and the functions
$R_j=W_j-F_j(W_0)$, $1\leqslant j\leqslant m-1$.

\begin{proposition}[Transverse coordinates]\label{prop:transverse}
The map $(W_0,\ldots,W_{m-1})\mapsto(w,R_1,\ldots,R_{m-1})$, with $w=W_0$, is a holomorphic change of
coordinates on $\mathcal S$. In the new coordinates $E_a=\partial_w$, so that each $R_j$ is
constant along every integral curve of $E_a$, and the integral curve through the corner state
$(\alpha,\lambda^{m+1},\ldots,\lambda^{2m-1})$ is $w\mapsto(w,F_1(w),\ldots,F_{m-1}(w))$.
\end{proposition}

\begin{proof}
The inverse map is $(w,R_1,\ldots,R_{m-1})\mapsto(w,F_1(w)+R_1,\ldots,F_{m-1}(w)+R_{m-1})$, which is
holomorphic, so the map is a change of coordinates. Its derivative in $w$ at fixed $R_j$ is
$(1,F_1'(w),\ldots,F_{m-1}'(w))^{\mathsf T}=(1,a(w),\ldots,a(w)^{m-1})^{\mathsf T}=\mathbf e_a(w)$, that is,
$\partial_w=E_a$. Equivalently, $dR_j(E_a)=a(W_0)^j-F_j'(W_0)=0$. An integral curve of $E_a$
parametrized by $w$ satisfies $dW_j/dw=a(w)^j$, and its value at $w=\alpha$ fixes the constants of
integration; for the corner state these are those of \eqref{eq:Fj}, since $F_j(\alpha)=\lambda^{m+j}$.
\end{proof}

For companion functions on the normalization plane we pull back these coordinates by the map
$\mathbf V=(V_0,\ldots,V_{m-1})$, which does not change the independent variables $(t,s)$:
\begin{equation}\label{eq:rdef}
 r_j=R_j\circ\mathbf V=V_j-F_j(v)\quad(1\leqslant j\leqslant m-1),\qquad \rr=(r_1,\ldots,r_{m-1})^{\mathsf T},
 \qquad r_0=0 .
\end{equation}
A \emph{simple wave} is a solution with $\rr\equiv0$: its state stays on the integral curve. The
field $\DD$ acts on functions of $(t,s)$ and must not be confused with $E_a$, which acts on the
space of states.

\begin{proposition}[Triangular reduction]\label{prop:triangular}
Let $\pi$ be adapted to $v$ and $\mathfrak b$, and let $V_j=F_j(v)+r_j$. The lifted system
\eqref{eq:lifted1}--\eqref{eq:lifted2} is equivalent to
\begin{align}
 \partial_sr_j&=J\Bigl(j\,a^{j-1}\DD v+\sum_{k=1}^{j-1}a^{j-1-k}\DD r_k\Bigr),\qquad 1\leqslant j\leqslant m-1,\label{eq:recurrence}\\
 0&=m\,a^{m-1}\DD v+\sum_{k=1}^{m-1}a^{m-1-k}\DD r_k ,\label{eq:leftkernel}
\end{align}
where $a=a(v)$. The passage from the lifted system to \eqref{eq:leftkernel} cancels the nonzero
germ $J$ in the integral domain $\C\{t,s\}$; the reverse passage involves no division.
\end{proposition}

Substituting $V_j=F_j(v)+r_j$ into the lifted system, the terms in $\partial_sv$ cancel because the derivatives
$F_j'=a^j$ are the components of the eigenvector, and what remains carries the factor $J$.

\begin{proof}
\emph{Step 1: the first $m-1$ equations.} With $X_t=-a+\mathfrak bJ$, equation \eqref{eq:lifted1}
reads $J\,\partial_tV_j=\partial_sV_{j+1}-a\,\partial_sV_j+\mathfrak bJ\,\partial_sV_j$, that is,
\[
 \partial_sV_{j+1}=J\,\DD V_j+a\,\partial_sV_j,\qquad 0\leqslant j<m-1 .
\]
Substitute $V_j=F_j(v)+r_j$, with $F_0(v)=v$ and $r_0=0$. Since $F_j'=a^j$, the chain rule gives
$\partial_sV_j=a^j\partial_sv+\partial_sr_j$ and $\DD V_j=a^j\DD v+\DD r_j$, so that
\[
 a^{j+1}\partial_sv+\partial_sr_{j+1}=J\bigl(a^j\DD v+\DD r_j\bigr)+a^{j+1}\partial_sv+a\,\partial_sr_j .
\]
The terms $a^{j+1}\partial_sv$ cancel, and
\begin{equation}\label{eq:stepreduction}
 \partial_sr_{j+1}=J\,a^j\DD v+J\,\DD r_j+a\,\partial_sr_j,\qquad 0\leqslant j<m-1 .
\end{equation}
For $j=0$ this is $\partial_sr_1=J\DD v$, which is \eqref{eq:recurrence} for $j=1$. If
\eqref{eq:recurrence} holds at index $j$, inserting it into \eqref{eq:stepreduction} gives
\[
 \partial_sr_{j+1}=J\,a^j\DD v+J\,\DD r_j+J\Bigl(j\,a^{j}\DD v+\sum_{k=1}^{j-1}a^{j-k}\DD r_k\Bigr)
 =J\Bigl((j+1)\,a^j\DD v+\sum_{k=1}^{j}a^{j-k}\DD r_k\Bigr),
\]
which is \eqref{eq:recurrence} at index $j+1$. Conversely, subtracting $a$ times
\eqref{eq:recurrence} at index $j$ from \eqref{eq:recurrence} at index $j+1$ gives back
\eqref{eq:stepreduction} for $j\geqslant1$, and the case $j=0$ is the first instance of
\eqref{eq:recurrence}. Thus the first $m-1$ lifted equations are equivalent to \eqref{eq:recurrence}.

\emph{Step 2: the last equation.} In the same way, \eqref{eq:lifted2} is the vanishing of the residual
$J\DD V_{m-1}+a\,\partial_sV_{m-1}-v\,\partial_sv$. Assume \eqref{eq:recurrence}. Using
$a\cdot a^{m-1}=a^m=v$, which cancels the terms in $\partial_sv$, and then \eqref{eq:recurrence} at
$j=m-1$ multiplied by $a$,
\[
 \begin{aligned}
 J\DD V_{m-1}&+a\,\partial_sV_{m-1}-v\,\partial_sv
 =J\bigl(a^{m-1}\DD v+\DD r_{m-1}\bigr)+a\,\partial_sr_{m-1}\\
 &=J\bigl(a^{m-1}\DD v+\DD r_{m-1}\bigr)+J\Bigl((m-1)\,a^{m-1}\DD v+\sum_{k=1}^{m-2}a^{m-1-k}\DD r_k\Bigr)\\
 &=J\Bigl(m\,a^{m-1}\DD v+\sum_{k=1}^{m-1}a^{m-1-k}\DD r_k\Bigr).
 \end{aligned}
\]

\emph{Step 3: cancellation of $J$.} Since $J(0,s)=3s^2$, the germ $J$ is not zero. The ring
$\C\{t,s\}$ is an integral domain, so the product in the last line vanishes if and only if
\eqref{eq:leftkernel} holds. This is cancellation in a ring, not the assertion that $1/J$ is
holomorphic. Conversely, multiplying \eqref{eq:leftkernel} by $J$ makes the residual vanish at
every point, the critical locus included, and no division is involved.
\end{proof}

At a critical point the tangent plane of the integral surface contains a vertical direction, along which the state
varies while the base point does not. The lifted equations, restricted to the critical locus, say that this variation
satisfies $(\mathsf A(v)+X_t)\,\partial_s\mathbf V=0$: it is an eigenvector of the companion matrix, exactly as the jump
in the derivatives across a weak discontinuity of a hyperbolic system is an eigenvector, and the image of the critical
locus, the branch locus, moves with the corresponding characteristic speed.

\begin{proposition}[Critical points are characteristic]\label{prop:criticalcharacteristic}
Let $\pi$ be adapted to $v$ and $\mathfrak b$, and let $V_0=v$ and $V_j=F_j(v)+r_j$ satisfy the lifted
system \eqref{eq:lifted1}--\eqref{eq:lifted2}. Then, on the critical locus $\mathcal R$,
\[
 \partial_s\bigl(V_0,\ldots,V_{m-1}\bigr)=\partial_sv\;\mathbf e_a(v).
\]
Consequently, for an integral surface \eqref{eq:jetmap} whose components of order $m-1$ are the
$V_j$, at a point of $\mathcal R$ where $\partial_sv\ne0$ the tangent vector $\Psi_*\partial_s$ is
vertical, its components of order less than $m-1$ vanish, and its top component is the symmetric
tensor $\partial_sv\,(dx+a\,dt)^{m-1}$, the power of order $m-1$ of the selected characteristic
covector. If moreover $v(0,s)=f_{m-1}(s)$ and $J(0,s)=3s^2$, then near the corner the critical locus
is a smooth curve $t=\tau_{\rm c}(s)$, and its image under $\pi$, the branch locus, is tangent to the
characteristic direction $\partial_t-a(v)\partial_x$ at the image of each of its points other than the
corner: it is the envelope of the selected characteristics.
\end{proposition}

\begin{proof}
\emph{Step 1: the derivative of the state.} By \cref{prop:triangular} the identities
\eqref{eq:recurrence} hold. On $\mathcal R$ one has $J=0$, so each of them gives $\partial_sr_j=0$. Since $V_j=F_j(v)+r_j$ and $F_j'=a^j$ by \eqref{eq:Fj},
\[
 \partial_sV_j=a(v)^j\,\partial_sv+\partial_sr_j=a(v)^j\,\partial_sv\qquad\text{on }\mathcal R,
\]
for $1\leqslant j\leqslant m-1$, and $\partial_sV_0=\partial_sv$; this is the first assertion.

\emph{Step 2: the tangent vector of the jet surface.} The components of $\Psi_*\partial_s$ are
$\partial_st=0$, $\partial_sX=J$ and the derivatives $\partial_s\jj_{k,j}$. For $k<m-1$, the coefficient of
$ds$ in $\Psi^*\theta_{k,j}=d\jj_{k,j}-\jj_{k+1,j+1}\,dt-\jj_{k+1,j}\,dX=0$ gives
$\partial_s\jj_{k,j}=\jj_{k+1,j}\,\partial_sX=J\,\jj_{k+1,j}$. On $\mathcal R$ all these components vanish,
together with $\partial_sX$, so $\Psi_*\partial_s$ is vertical and only its components of order $m-1$
remain, namely $\partial_sV_j=a^j\partial_sv$. The coordinates of order $m-1$ represent the symmetric
tensor whose value on a vector $\xi\,\partial_x+\tau\,\partial_t$ is
$\sum_j\binom{m-1}{j}V_j\,\xi^{m-1-j}\tau^j$, the differential of order $m-1$; with the components
$a^j\partial_sv$ the binomial formula gives
\[
 \sum_{j=0}^{m-1}\binom{m-1}{j}a^j\,\partial_sv\;\xi^{m-1-j}\tau^j=\partial_sv\,(\xi+a\tau)^{m-1},
\]
the value of $\partial_sv\,(dx+a\,dt)^{m-1}$ on that vector. By \cref{prop:companion}, $dx+a\,dt$ is
the characteristic covector of the selected family.

\emph{Step 3: the critical curve.} Under the additional hypotheses, $J(0,s)=3s^2$ and
$J_t(0,0)=-\mu\neq0$, by the computation following \cref{prop:compatibility}. The implicit function
theorem gives $\mathcal R$ near the corner as the graph $t=\tau_{\rm c}(s)$ of a holomorphic function
with $\tau_{\rm c}(0)=0$. Writing $J(t,s)=3s^2+t\,\bigl(-\mu+O(s)\bigr)+O(t^2)$ and solving
$J(\tau_{\rm c}(s),s)=0$ gives $\tau_{\rm c}(s)=\frac3\mu s^2\bigl(1+O(s)\bigr)$, hence
$\tau_{\rm c}'(s)=\frac6\mu s\bigl(1+O(s)\bigr)\neq0$ for small $s\neq0$.

\emph{Step 4: the branch locus.} The branch locus near the vertex is $\pi(\mathcal R)$, the image of the
curve $s\mapsto(\tau_{\rm c}(s),s)$. The tangent vector of this curve is
$T=\tau_{\rm c}'\,\partial_t+\partial_s=\tau_{\rm c}'\,\DD+(1+\mathfrak b\,\tau_{\rm c}')\,\partial_s$, and by
Step~1 of the proof of \cref{prop:compatibility},
\[
 d\pi(T)=\tau_{\rm c}'(s)\,\bigl(\partial_t-a(v)\,\partial_x\bigr)+\bigl(1+\mathfrak b\,\tau_{\rm c}'(s)\bigr)\,J\,\partial_x
 =\tau_{\rm c}'(s)\,\bigl(\partial_t-a(v)\,\partial_x\bigr),
\]
because $J=0$ on $\mathcal R$. For $s\neq0$ this is a nonzero multiple of $\partial_t-a(v)\partial_x$. The
selected characteristic through the same base point is the image of the integral curve of $\DD$, whose
velocity is $d\pi(\DD)=\partial_t-a(v)\partial_x$. The branch locus is therefore tangent to the selected
characteristic through each of its points other than the vertex, which is the definition of an
envelope.
\end{proof}

The triangular system can be solved for $\DD v$ and $\partial_s\rr$. Define, for $w\in D_\alpha$,
\begin{equation}\label{eq:varpiD}
 \varpi_k(w)=-\frac{a(w)^{-k}}{m},\qquad
 D_{jk}(w)=\Bigl(\mathbf 1_{k<j}-\frac jm\Bigr)a(w)^{j-1-k},\qquad 1\leqslant j,k\leqslant m-1,
\end{equation}
a row $\varpi$ and a matrix $D$, and, for $(t,w,\jmath)$ near $(0,\alpha,0)$,
\begin{equation}\label{eq:EB}
 \mathsf M=\Id+\mathfrak b(t)\,\jmath\,D(w),\qquad
 \EE(t,w,\jmath)=D(w)\,\mathsf M^{-1},\qquad
 \BB(t,w,\jmath)=\varpi(w)\,\mathsf M^{-1},
\end{equation}
which are holomorphic because $\mathsf M=\Id$ at $\jmath=0$. Finally put
\begin{equation}\label{eq:Hboundary}
 \HH_j(t,w,\jmath)=w\bigl(a(w)-\mathfrak b(t)\jmath\bigr)^j-F_j(w),\qquad 1\leqslant j\leqslant m-1 .
\end{equation}
On the section, where $a(v)-\mathfrak bJ=\kappa$, the condition $r_j=\HH_j(t,v,J)$ reads $V_j=v\kappa^j$: it is the
rank-one condition \eqref{eq:rankone} written in the transverse coordinates (\cref{prop:boundary}).

\begin{proposition}[The regular Goursat system]\label{prop:goursatreduction}
Let $v,J\in\C\{t,s\}$ and $\rr\in\C\{t,s\}^{m-1}$ with $v(0,0)=\alpha$ and $J(0,0)=0$. Then
\eqref{eq:recurrence}, \eqref{eq:leftkernel} and the transport equation of \eqref{eq:Jtransport}, without its
initial condition, together are equivalent to
\begin{equation}\label{eq:goursat}
 \boxed{\begin{aligned}
 v_t-\mathfrak b(t)\,v_s&=\BB(t,v,J)\,\rr_t,\\
 J_t-\mathfrak b(t)\,J_s&=-a'(v)\,v_s,\\
 \rr_s&=J\,\EE(t,v,J)\,\rr_t .
 \end{aligned}}
\end{equation}
The coefficients of this system are holomorphic near the corner state $(v,J)=(\alpha,0)$,
including where $J=0$.
\end{proposition}

The proof solves \eqref{eq:leftkernel} for $\DD v$, substitutes the result into \eqref{eq:recurrence}, which gives
$\rr_s=J\,D\,\DD\rr$, and inverts the matrix $\Id+\mathfrak bJD$, which is a unit near $J=0$.

\begin{proof}
\emph{Step 1: solving the triangular system.} Dividing \eqref{eq:leftkernel} by the unit
$m\,a^{m-1}$ gives
\[
 \DD v=-\frac1m\sum_{k=1}^{m-1}a^{-k}\,\DD r_k=\varpi\,\DD\rr .
\]
Substituting this into \eqref{eq:recurrence}, the coefficient of $\DD r_k$ in the $j$-th equation is
$j\,a^{j-1}\varpi_k+\mathbf 1_{k<j}\,a^{j-1-k}=\bigl(\mathbf 1_{k<j}-\frac jm\bigr)a^{j-1-k}=D_{jk}$, so that
\[
 \partial_sr_j=J\sum_{k=1}^{m-1}D_{jk}\,\DD r_k,\qquad\text{that is,}\qquad \rr_s=J\,D\,\DD\rr .
\]

\emph{Step 2: solving for $\rr_s$.} Since $\DD\rr=\rr_t-\mathfrak b\,\rr_s$, the last identity reads
$\rr_s=JD\rr_t-\mathfrak bJD\rr_s$, that is,
\[
 \mathsf M\,\rr_s=J\,D\,\rr_t,\qquad \mathsf M=\Id+\mathfrak b\,J\,D .
\]
The matrix $\mathsf M$ is a polynomial in $D$ with scalar coefficients, so $D$, $\mathsf M$ and
$\mathsf M^{-1}$ commute. Multiplying by $\mathsf M^{-1}$ gives
$\rr_s=\mathsf M^{-1}JD\rr_t=JD\mathsf M^{-1}\rr_t=J\EE\rr_t$, the third equation of
\eqref{eq:goursat}. Then
\[
 \DD\rr=\rr_t-\mathfrak b\,\rr_s=\bigl(\Id-\mathfrak bJD\mathsf M^{-1}\bigr)\rr_t
 =\bigl(\mathsf M-\mathfrak bJD\bigr)\mathsf M^{-1}\rr_t=\mathsf M^{-1}\rr_t ,
\]
and Step~1 gives $\DD v=\varpi\mathsf M^{-1}\rr_t=\BB\rr_t$, the first equation of \eqref{eq:goursat}.
The second equation is the transport equation of \eqref{eq:Jtransport}.

\emph{Step 3: the converse.} Assume \eqref{eq:goursat}. Its third equation gives, as in Step~2,
$\DD\rr=\mathsf M^{-1}\rr_t$; its first equation then gives $\DD v=\varpi\mathsf M^{-1}\rr_t=\varpi\DD\rr$,
and its third gives $\rr_s=JD\mathsf M^{-1}\rr_t=JD\DD\rr$. Multiplying $\DD v=\varpi\DD\rr$ by
$m\,a^{m-1}$ gives \eqref{eq:leftkernel}, and expanding the entries of $D$ and of $\varpi$ in
$\rr_s=JD\DD\rr$, by the identity of Step~1 read backwards, gives \eqref{eq:recurrence}; the second
equation of \eqref{eq:goursat} is the transport equation of \eqref{eq:Jtransport}. Only the
holomorphic units $m\,a^{m-1}$ and $\mathsf M$ have been inverted. The coefficients $\BB$, $\EE$ and
$a'$ are holomorphic near $(t,v,J)=(0,\alpha,0)$ because $a$ is holomorphic and nonzero on $D_\alpha$
and $\mathsf M=\Id$ at $J=0$.
\end{proof}

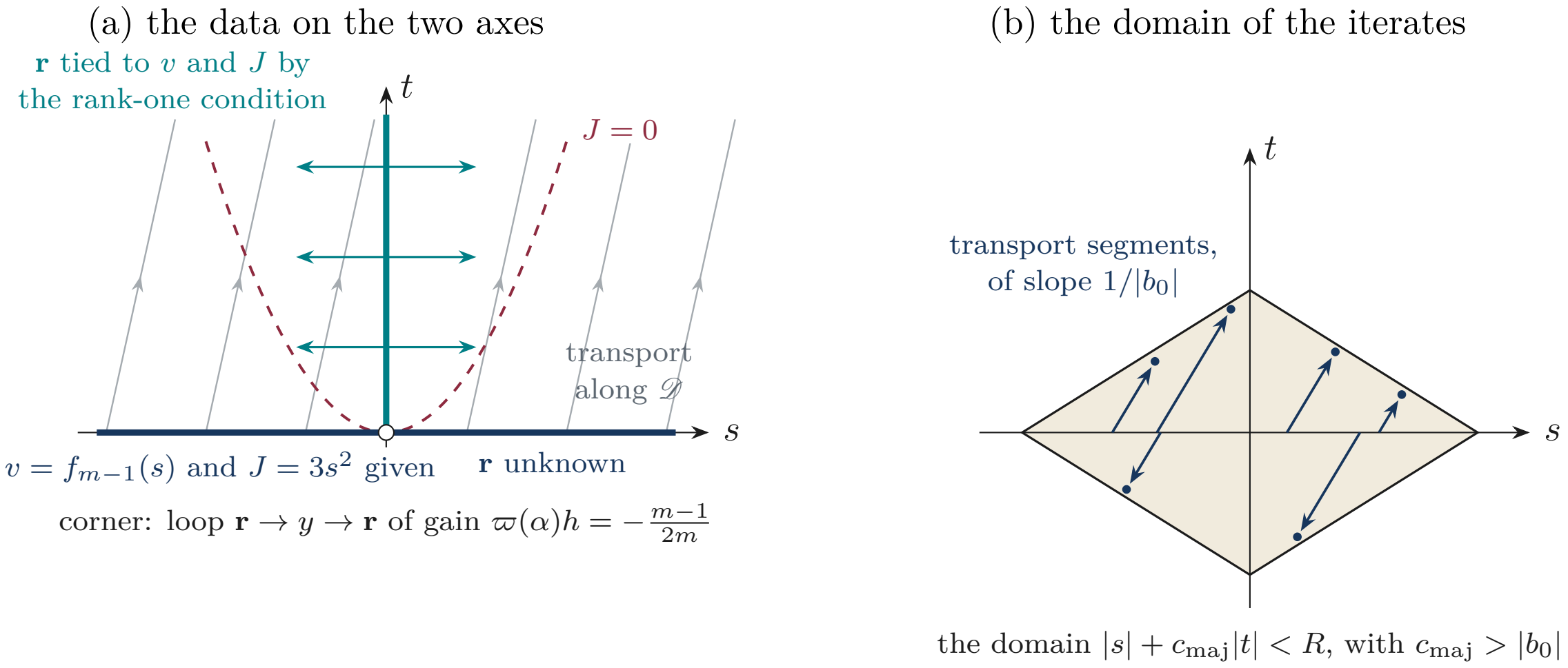
\begin{figure}[tbp]
\centering
\begin{tikzpicture}[scale=0.91,
 lab/.style={font=\scriptsize,align=center,fill=white,inner sep=1.2pt},
 arr/.style={-{Stealth[length=1.7mm]}}]
 \node[font=\small,anchor=west] at (-3.3,4.3) {(a) the data on the two axes};
 \foreach \c in {-2.95,-1.9,-0.85,0.85,1.9,2.95}
  \draw[slate!55,line width=0.45pt,postaction={decorate},
   decoration={markings,mark=at position 0.5 with {\arrow{Stealth[length=1.5mm]}}}]
   (\c,0) -- (\c+0.726,3.3);
 \draw[wine,dashed,line width=0.75pt,domain=-1.9:1.9,samples=80] plot (\x,{0.85*\x*\x});
 \draw[ink,arr] (-3.25,0) -- (3.4,0) node[right,font=\small] {$s$};
 \draw[ink,arr] (0,-0.35) -- (0,3.65) node[right,font=\small] {$t$};
 \draw[navy,line width=1.7pt] (-3.05,0) -- (3.05,0);
 \draw[teal,line width=1.7pt] (0,0) -- (0,3.35);
 \foreach \tt in {0.9,1.85,2.8} {
  \draw[teal,line width=0.6pt,arr] (0,\tt) -- (0.95,\tt);
  \draw[teal,line width=0.6pt,arr] (0,\tt) -- (-0.95,\tt);}
 \draw[ink,fill=white] (0,0) circle (2.3pt);
 \node[lab,text=navy,anchor=north] at (-1.75,-0.15) {$v=f_{m-1}(s)$ and $J=3s^2$ given};
 \node[lab,text=navy,anchor=north] at (1.75,-0.15) {$\rr$ unknown};
 \node[lab,text=teal] at (-2.25,3.72) {$\rr$ tied to $v$ and $J$ by\\ the rank-one condition};
 \node[lab,text=wine,anchor=west] at (2.0,3.2) {$J=0$};
 \node[lab,text=slate,fill=none] at (2.56,0.62) {transport\\ along $\DD$};
 \node[lab,text=ink] at (0,-0.95) {corner: loop $\rr\to y\to\rr$ of gain $\varpi(\alpha)h=-\frac{m-1}{2m}$};
 \begin{scope}[xshift=9.1cm]
  \node[font=\small,anchor=west] at (-2.9,4.3) {(b) the domain of the iterates};
  \fill[sand] (-2.4,0) -- (0,1.5) -- (2.4,0) -- (0,-1.5) -- cycle;
  \draw[ink,line width=0.6pt] (-2.4,0) -- (0,1.5) -- (2.4,0) -- (0,-1.5) -- cycle;
  \draw[ink,arr] (-2.85,0) -- (2.95,0) node[right,font=\small] {$s$};
  \draw[ink,arr] (0,-1.85) -- (0,3.0) node[right,font=\small] {$t$};
  \foreach \sx/\ty in {0.9/0.85,-1.0/0.75,1.6/0.4,-0.2/1.3,0.5/-1.1,-1.3/-0.6}
   {\draw[navy,line width=0.7pt,arr,shorten >=1.8pt] ({\sx-0.6*\ty},0) -- (\sx,\ty);
    \fill[navy] (\sx,\ty) circle (1.3pt);}
  \node[lab,text=navy] at (-1.75,1.75) {transport segments,\\ of slope $1/|b_0|$};
  \node[lab,text=ink] at (0,-2.25) {the domain $|s|+\cmaj|t|<R$, with $\cmaj>|b_0|$};
 \end{scope}
\end{tikzpicture}
\caption{The auxiliary Goursat problem. (a) The data: $v$ and $J$ are given on the initial line $t=0$ and transported
along the field $\DD$, while $\rr$ is given on the section $s=0$, where the rank-one condition ties it to the values of
$v$ and $J$, and propagated in $s$; on the initial line $\rr$ is unknown. The critical curve $\{J=0\}$ is tangent to
$t=0$ at the corner, and no step divides by $J$. At the corner the two kinds of data are coupled in a loop, whose gain
$\varpi(\alpha)h=-\frac{m-1}{2m}$ is never equal to one (\cref{lem:boundarymatrix}). (b) The real section of the domain
$|s|+\cmaj|t|<R$ on which the iterates of \cref{sec:convergence} converge: since $\cmaj>|b_0|$, the segment along which a
point is transported from the initial line stays in the domain. Here $y=v-\alpha$, $b_0=\mathfrak b(0)$, and $\cmaj$ is the
constant of \cref{sec:majorant}.}
\label{fig:goursat}
\end{figure}

The factor $J$ now multiplies the right-hand side of the transverse equation, and no later step
divides by $J$: the critical locus has been built into a regular system instead of being removed
from its domain. The data are imposed on the two axes, and the reason is visible on the system. Its first two
equations are transport equations along $\DD$ for $v$ and $J$, which carry information forward in time from the
initial line, where $v$ and $J$ are known. Its third equation is an evolution equation in $s$ for $\rr$, which carries
information away from the section $s=0$, where the rank-one condition ties $\rr$ to the values of $v$ and $J$. On the
initial line, on the other hand, $\rr$ is not known: by \eqref{eq:rdef} it carries the traces of the time derivatives
$\partial_t^j\partial_x^{m-1-j}u$, $j\geqslant1$, which the single datum does not prescribe and which the construction
determines. A Cauchy problem on $t=0$ is therefore not available, and the problem is of Goursat type, with data on the
two axes that are compatible at the corner, because the loop drawn in \cref{fig:goursat} has a gain different from one
(\cref{lem:boundarymatrix}).

\begin{definition}[The auxiliary Goursat problem]\label{def:goursatdata}
The \emph{auxiliary Goursat problem} with transport parameter $\mathfrak b$ is the system
\eqref{eq:goursat} together with
\begin{equation}\label{eq:goursatdata}
 v(0,s)=f_{m-1}(s),\qquad J(0,s)=3s^2,\qquad \rr(t,0)=\HH\bigl(t,v(t,0),J(t,0)\bigr).
\end{equation}
\end{definition}

The last condition is imposed on the section $s=0$; it is not an additional Cauchy datum on
$t=0$, where only $v$ and $J$ are given.

\begin{proposition}[Boundary condition and corner values]\label{prop:boundary}
For an adapted projection and $V_j=F_j(v)+r_j$, the boundary condition for $\rr$ in
\eqref{eq:goursatdata} is equivalent to the rank-one condition \eqref{eq:rankone}. A solution of
the auxiliary Goursat problem satisfies
\[
 v(0,0)=\alpha,\qquad J(0,0)=0,\qquad \rr(0,0)=0,\qquad V_j(0,0)=\lambda^{m+j},\qquad
 \rr(0,s)=O(s^3).
\]
\end{proposition}

\begin{proof}
\emph{The equivalence.} On $s=0$, the definitions \eqref{eq:Hboundary} and \eqref{eq:kappa} give
\[
 F_j\bigl(v(t,0)\bigr)+\HH_j\bigl(t,v(t,0),J(t,0)\bigr)=v(t,0)\bigl(a(v(t,0))-\mathfrak b(t)J(t,0)\bigr)^j
 =v(t,0)\,\kappa(t)^j .
\]
Since $V_j(t,0)=F_j(v(t,0))+r_j(t,0)$, the condition $r_j(t,0)=\HH_j(t,v(t,0),J(t,0))$ is equivalent
to $V_j(t,0)=v(t,0)\kappa(t)^j$ for $1\leqslant j\leqslant m-1$; for $j=0$ the rank-one condition
reads $V_0(t,0)=v(t,0)$ and always holds.

\emph{The corner.} The data give $v(0,0)=f_{m-1}(0)=\alpha$ and $J(0,0)=0$, and by \eqref{eq:Fj}
\[
 \HH_j(0,\alpha,0)=\alpha\lambda^j-F_j(\alpha)=\lambda^{m+j}-\lambda^{m+j}=0,
\]
so that $\rr(0,0)=0$ and $V_j(0,0)=F_j(\alpha)=\lambda^{m+j}$.

\emph{The initial line.} Restricting the third equation of \eqref{eq:goursat} to $t=0$ gives
\[
 \rr_s(0,s)=3s^2\,\EE\bigl(0,f_{m-1}(s),3s^2\bigr)\,\rr_t(0,s).
\]
The factor multiplying $3s^2$ is holomorphic, so $\rr_s(0,s)=O(s^2)$, and integrating from
$\rr(0,0)=0$ gives $\rr(0,s)=O(s^3)$.
\end{proof}

\begin{proposition}[Return to the lifted system]\label{prop:return}
Let $(v,J,\rr)$ solve the auxiliary Goursat problem, let $X$ be given by \eqref{eq:Xconstruct},
and put $V_0=v$, $V_j=F_j(v)+r_j$. Then $\pi=(t,X)$ is adapted to $v$ and $\mathfrak b$, the
functions $V_j$ satisfy the lifted system \eqref{eq:lifted1}--\eqref{eq:lifted2} on a
neighbourhood of the corner, including its critical locus, and they satisfy the rank-one
condition \eqref{eq:rankone}.
\end{proposition}

\begin{proof}
\emph{Step 1: the projection.} The second equation of \eqref{eq:goursat} is the transport equation of
\eqref{eq:Jtransport}, and the data \eqref{eq:goursatdata} give $J(0,s)=3s^2$ and
$v(0,0)=f_{m-1}(0)=\alpha$. The converse part of \cref{prop:compatibility} therefore shows that $X$,
defined by \eqref{eq:Xconstruct}, satisfies $X_s=J$, $X_t=-a(v)+\mathfrak bJ$ and $X(0,s)=s^3$: the
projection $\pi=(t,X)$ is adapted to $v$ and $\mathfrak b$.

\emph{Step 2: the triangular system.} The data also give $J(0,0)=0$, so \cref{prop:goursatreduction}
applies, and the converse part of its proof shows that \eqref{eq:recurrence} and \eqref{eq:leftkernel}
hold.

\emph{Step 3: the lifted system.} The reverse implication of \cref{prop:triangular} uses only the
identity $X_t=-a(v)+\mathfrak bJ$ of Step~1 and multiplications, never a division by $J$; it shows that
$V_0=v$ and $V_j=F_j(v)+r_j$ satisfy \eqref{eq:lifted1}--\eqref{eq:lifted2} on the common domain of the
germs, the critical locus included.

\emph{Step 4: the rank-one condition.} The last condition of \eqref{eq:goursatdata} is, by
\cref{prop:boundary}, equivalent to \eqref{eq:rankone}.
\end{proof}

The auxiliary Goursat problem thus contains the whole equation, the condition on the section and the
parametrization by characteristic labels. Before it is solved, the next subsection locates the freedom that it
contains.

\subsection{Where the freedom comes from}\label{sec:freedom}
For a linear equation the singularities of the solution lie on the characteristics issued from the
singularities of the data or tangent to the initial surface, as Leray proposed \cite[p.~389]{Leray1957}.
The second case is the uniformization theorem of Leray and of G\aa rding, Kotake and Leray
\cite{Leray1957,Garding1964}. For a ramified datum on a non-characteristic surface, Hamada and Wagschal showed
that the singularities propagate along the characteristics issued from the singular point of the datum,
so that the singular locus of the solution is determined by the operator and by that point alone
\cite{Hamada1969,Wagschal1974,Hamada1976}.
For a genuinely nonlinear equation the characteristics depend on the solution, and the singular
locus becomes an unknown. The construction above shows where, in the geometry of jets, the
classical well-posedness fails.

The datum is a curve in jet space: $s\mapsto(0,s^3,f_0(s),\ldots,f_{m-1}(s))$, completed by the
unknown time derivatives. It is an integral curve of the contact forms of the initial line, but
its projection $s\mapsto s^3$ to the line $t=0$ is not an immersion at $s=0$: the tangent of the
lifted curve is vertical there, as for the curve $p=0$ of \cref{fig:pleat}. The hypothesis of the theorem of Cauchy and Kovalevskaya in its
geometric form, that the initial manifold project diffeomorphically onto a non-characteristic
hypersurface of the base, fails at exactly one point. At every other point of the initial
covering the Cauchy problem with the full Cauchy data is well posed. At the singular point, the
missing $m-1$ traces are not prescribed, and the construction above produces them from the single
datum, the rank-one condition on a section and the transport parameter $\mathfrak b$. The
parameter is the only free object: for each $\mathfrak b$ the auxiliary Goursat problem has a
unique solution (\cref{thm:goursatexists}). \Cref{thm:classification} shows that the normalized
solutions are in bijection with the germs $\mathfrak b$ satisfying $\mathfrak b(0)=b_*$, so that the
freedom that the failure of the Cauchy--Kovalevskaya hypothesis creates at one point is, in the
normalized class, exactly one holomorphic function of one variable, whatever the order $m$. The formal theory of partial differential equations studies the space of solutions of a system through its
formal power series solutions, without integrating it \cite[Chapter~III]{Pommaret1994}, \cite{Seiler2010}. In these terms,
for each $\mathfrak b$ the Goursat system \eqref{eq:goursat} with its data on the two axes has exactly one formal power
series solution, because the boundary matrix at the corner is invertible, with determinant $(3m-1)/(2m)$, as the next
section shows (\cref{lem:boundarymatrix,rem:order,lem:gain}).

\section{Solution of the auxiliary Goursat problem}\label{sec:goursat}

This section proves that the auxiliary Goursat problem of \cref{def:goursatdata} has a unique
holomorphic solution for every transport parameter $\mathfrak b\in\C\{t\}$
(\cref{thm:goursatexists}). The proof has three ingredients. The linearized problem at the corner
is solved by explicit integrations, and its only algebraic condition is the invertibility of a
boundary matrix, whose determinant is $(3m-1)/(2m)$ (\cref{sec:linear}). The nonlinear problem is
then solved by iterating this linear inverse; a single convergent scalar majorant bounds all the
iterates, because each integration of the inverse compensates the derivative that appears in the
nonlinear terms (\cref{sec:majorant}). Finally, successive iterates agree to increasing order,
which together with the majorant gives normal convergence and uniqueness
(\cref{sec:convergence}). We write $b_0=\mathfrak b(0)$ and $\DD_0=\partial_t-b_0\partial_s$. The
difference $\DD-\DD_0=-(\mathfrak b(t)-b_0)\partial_s$ has a coefficient vanishing at $t=0$, and it
will be treated as part of the nonlinear sources. \Cref{fig:goursat} shows the data, the directions in which they
propagate and the corner where they meet.

\subsection{The linearized problem}\label{sec:linear}
We first compute the linear part of the boundary condition at the corner state
$(t,v,J)=(0,\alpha,0)$. In this section $\partial_w\HH$ and $\partial_\jmath\HH$ denote the
derivatives of the boundary map \eqref{eq:Hboundary} with respect to its second and third
arguments, not with respect to $t$ or $s$; at a point they are columns of length $m-1$, while
$\varpi$ of \eqref{eq:varpiD} is a row of the same length. Differentiating \eqref{eq:Hboundary}
gives
\[
 \begin{aligned}
 \partial_w\HH_j(t,w,\jmath)&=\bigl(a(w)-\mathfrak b(t)\jmath\bigr)^j
 +j\,w\,a'(w)\bigl(a(w)-\mathfrak b(t)\jmath\bigr)^{j-1}-F_j'(w),\\
 \partial_\jmath\HH_j(t,w,\jmath)&=-j\,\mathfrak b(t)\,w\,\bigl(a(w)-\mathfrak b(t)\jmath\bigr)^{j-1}.
 \end{aligned}
\]
At $w=\alpha$ and $\jmath=0$ we use $a(\alpha)=\lambda$, $F_j'(\alpha)=\lambda^j$ from
\eqref{eq:Fj}, and $\alpha\,a'(\alpha)=\lambda^m/(m\lambda^{m-1})=\lambda/m$ from \eqref{eq:aprime}.
The first two terms of $\partial_w\HH_j$ become $\lambda^j+(j/m)\lambda^j$ and the third cancels
$\lambda^j$, so that
\begin{equation}\label{eq:cornerconstants}
 h:=\partial_w\HH(t,\alpha,0)=\Bigl(\frac{j}{m}\,\lambda^j\Bigr)_{1\leqslant j\leqslant m-1},\qquad
 \partial_\jmath\HH(t,\alpha,0)=\bigl(-\mathfrak b(t)\,j\,\lambda^{m+j-1}\bigr)_{1\leqslant j\leqslant m-1}.
\end{equation}
The column $h$ does not depend on $t$, and at $t=0$ the second column is
$\partial_\jmath\HH(0,\alpha,0)=(-b_0\,j\,\lambda^{m+j-1})_j$. The row \eqref{eq:varpiD} takes the
value $\varpi(\alpha)=(-\lambda^{-j}/m)_j$. We call $h$ the \emph{corner vector}; it will reappear
in \cref{thm:classification}.

The corner is where the two kinds of data meet, and there they are coupled in a loop. On the section, the boundary
condition gives $\rr$ in terms of $y=v-\alpha$, through the column $h$; and the first equation of \eqref{eq:goursat},
in which $\rr$ enters through $\varpi(\alpha)\rr_t$, gives $y=\varpi(\alpha)\rr$ up to a term transported from the initial
line. The gain of this loop is the number $\varpi(\alpha)h$. If it were equal to one, the linear problem below with zero
data would have the nonzero solutions $(y,J,\rr)=(c(t),0,c(t)\,h)$, $c\in t\,\C\{t\}$, and the data on the two axes
could not be imposed together. The next lemma computes the gain.

\begin{lemma}[Boundary compatibility]\label{lem:boundarymatrix}
The boundary matrix $\Id-h\varpi(\alpha)$ has determinant
\begin{equation}\label{eq:boundarydet}
 \det\bigl(\Id-h\,\varpi(\alpha)\bigr)=1-\varpi(\alpha)h=1+\frac{m-1}{2m}=\frac{3m-1}{2m}\neq0 ,
\end{equation}
and its inverse is
\begin{equation}\label{eq:boundaryinverse}
 \bigl(\Id-h\,\varpi(\alpha)\bigr)^{-1}=\Id+\frac{2m}{3m-1}\,h\,\varpi(\alpha).
\end{equation}
\end{lemma}

\begin{proof}
\emph{The scalar product.} By \eqref{eq:cornerconstants} and the value of $\varpi(\alpha)$,
\[
 \varpi(\alpha)h=\sum_{j=1}^{m-1}\Bigl(-\frac{\lambda^{-j}}{m}\Bigr)\frac{j\,\lambda^j}{m}
 =-\frac1{m^2}\sum_{j=1}^{m-1}j=-\frac{m-1}{2m}.
\]

\emph{The determinant.} Put $R=h\varpi(\alpha)$; it maps a column $x$ to $(\varpi(\alpha)x)\,h$.
The column $h$ is not zero, since its first entry is $\lambda/m$. Complete it to a basis
$(h,e_2,\ldots,e_{m-1})$. In this basis $Rh=(\varpi(\alpha)h)\,h$ and
$Re_k=(\varpi(\alpha)e_k)\,h$, so the matrix of $R$ has a single nonzero row, the first, and the
matrix of $\Id-R$ is upper triangular with diagonal $(1-\varpi(\alpha)h,1,\ldots,1)$. Its
determinant is $1-\varpi(\alpha)h=1+(m-1)/(2m)=(3m-1)/(2m)$, which is positive for every
$m\geqslant2$.

\emph{The inverse.} By associativity and the scalar product,
\[
 R^2=h\bigl(\varpi(\alpha)h\bigr)\varpi(\alpha)=-\frac{m-1}{2m}\,R .
\]
Consequently
\[
 \begin{aligned}
 (\Id-R)\Bigl(\Id+\frac{2m}{3m-1}R\Bigr)
 &=\Id+\Bigl(\frac{2m}{3m-1}-1\Bigr)R-\frac{2m}{3m-1}R^2\\
 &=\Id+\frac{2m-(3m-1)+(m-1)}{3m-1}\,R=\Id .
 \end{aligned}
\]
The product in the opposite order is the same, since both factors are polynomials in $R$. Thus
\eqref{eq:boundaryinverse} is an explicit two-sided inverse.
\end{proof}

The determinant never vanishes, for any $m\geqslant2$ and any $\mathfrak b$; this is the
compatibility of the data on the two axes, and it is what allows the data on $t=0$ and the
condition on $s=0$ to be imposed simultaneously. We now solve the linear problem obtained by
freezing the coefficients of \eqref{eq:goursat} and of the boundary condition at the corner. Let
$\mathsf f_v,\mathsf f_J\in\C\{t,s\}$, $\mathsf f_r\in\C\{t,s\}^{m-1}$ and
$\mathsf f_\partial\in(t\,\C\{t\})^{m-1}$ be sources (the sans-serif letters are unrelated to the
datum $f$), and let $y_0,j_0\in s\,\C\{s\}$ be initial values. We seek $y,J\in\C\{t,s\}$ and
$\rr\in\C\{t,s\}^{m-1}$ with
\begin{equation}\label{eq:linearPDE}
 \DD_0y=\varpi(\alpha)\,\rr_t+\mathsf f_v,\qquad
 \DD_0J=-a'(\alpha)\,y_s+\mathsf f_J,\qquad
 \rr_s=\mathsf f_r,
\end{equation}
\begin{equation}\label{eq:linearBC}
 \begin{gathered}
 y(0,s)=y_0(s),\qquad J(0,s)=j_0(s),\\
 \rr(t,0)=h\,y(t,0)+\partial_\jmath\HH(0,\alpha,0)\,J(t,0)+\mathsf f_\partial(t).
 \end{gathered}
\end{equation}
Here $\rr_t$ is the componentwise derivative $\partial_t\rr$ at fixed $s$, and $y_s=\partial_sy$.
The inverse rests on one substitution: the combination $w=y-\varpi(\alpha)\rr$ removes the term $\varpi(\alpha)\rr_t$ from
the first equation and is simply transported from the initial line, so that the only coupling that remains is the loop
on the section, which the boundary matrix resolves. Two integration operators solve this problem:
\begin{equation}\label{eq:operators}
 \SSop\varphi(t,s)=\int_0^s\varphi(t,\xi)\,d\xi,\qquad
 \TT\varphi(t,s)=\int_0^t\varphi\bigl(\tau,s+b_0(t-\tau)\bigr)\,d\tau .
\end{equation}

\begin{lemma}[The linear inverse]\label{lem:linear}
The problem \eqref{eq:linearPDE}--\eqref{eq:linearBC} has a unique solution
$(y,J,\rr)\in\C\{t,s\}^{m+1}$, and it vanishes at the origin. It is given by the following
formulas, applied in this order:
\begin{align}
 w_0(s)&=y_0(s)-\varpi(\alpha)\,\SSop\mathsf f_r(0,s),\label{eq:linw0}\\
 w(t,s)&=w_0(s+b_0t)+\TT\bigl(\mathsf f_v+b_0\varpi(\alpha)\mathsf f_r\bigr)(t,s),\label{eq:linw}\\
 J(t,s)&=j_0(s+b_0t)+\TT\bigl(\mathsf f_J-a'(\alpha)w_s-a'(\alpha)\varpi(\alpha)\mathsf f_r\bigr)(t,s),\label{eq:linJ}\\
 \rr_\partial(t)&=\bigl(\Id-h\varpi(\alpha)\bigr)^{-1}
 \bigl(h\,w(t,0)+\partial_\jmath\HH(0,\alpha,0)\,J(t,0)+\mathsf f_\partial(t)\bigr),\label{eq:linrb}\\
 \rr(t,s)&=\rr_\partial(t)+\SSop\mathsf f_r(t,s),\qquad y=w+\varpi(\alpha)\,\rr .\label{eq:linyr}
\end{align}
In particular $\rr_\partial(t)=\rr(t,0)$ and $w=y-\varpi(\alpha)\rr$. We denote this solution by
$\LL(y_0,j_0;\mathsf f)$, where $\mathsf f=(\mathsf f_v,\mathsf f_J,\mathsf f_r,\mathsf f_\partial)$;
it depends linearly on the data.
\end{lemma}

\begin{proof}
\emph{Step 1: holomorphic integration and the scalar transport problem.} We first justify the
operations used in the formulas. For a germ $\varphi\in\C\{t,s\}$, taking the integrals
\eqref{eq:operators} along straight segments gives
\[
 \SSop\varphi(t,s)=s\int_0^1\varphi(t,\theta s)\,d\theta,\qquad
 \TT\varphi(t,s)=t\int_0^1\varphi\bigl(\theta t,s+b_0(1-\theta)t\bigr)\,d\theta .
\]
Choose a representative of $\varphi$ on a polydisc about the origin. For $(t,s)$ in a sufficiently
small polydisc, both families of arguments remain in a compact subpolydisc of it, uniformly for
$0\leqslant\theta\leqslant1$. The convergent Taylor series can therefore be integrated term by
term, so that $\SSop\varphi$ and $\TT\varphi$ are holomorphic germs; shrinking the representative
does not change them near the origin. The same holds componentwise for vectors. In particular
\[
 \partial_s\SSop\varphi=\varphi,\qquad(\SSop\varphi)(t,0)=0 .
\]
For the transport operator, use the linear change of coordinates $\xi=s+b_0t$. For a germ $u$ put
$\widehat u(t,\xi)=u(t,\xi-b_0t)$; the chain rule gives
\[
 \partial_t\widehat u(t,\xi)=u_t(t,\xi-b_0t)-b_0\,u_s(t,\xi-b_0t)=(\DD_0u)(t,\xi-b_0t).
\]
Hence, for $\phi\in\C\{s\}$ and $\varphi\in\C\{t,s\}$, the problem $\DD_0u=\varphi$,
$u(0,s)=\phi(s)$ is equivalent to the integration in $t$, at fixed $\xi$, of
$\partial_t\widehat u=\widehat\varphi$ with $\widehat u(0,\xi)=\phi(\xi)$. Its unique holomorphic
solution is $\widehat u(t,\xi)=\phi(\xi)+\int_0^t\varphi(\tau,\xi-b_0\tau)\,d\tau$, that is,
\begin{equation}\label{eq:transportsolution}
 u(t,s)=\phi(s+b_0t)+\TT\varphi(t,s).
\end{equation}
Taking $\phi=0$ shows that $\DD_0\TT\varphi=\varphi$ and $(\TT\varphi)(0,s)=0$.

\emph{Step 2: construction of the candidate solution.} We now use
\eqref{eq:linw0}--\eqref{eq:linyr} as definitions, without assuming that a solution exists. By
Step~1, \eqref{eq:linw0} defines a germ $w_0\in\C\{s\}$ and \eqref{eq:linw} a germ
$w\in\C\{t,s\}$. Since $w_s$ is a germ, \eqref{eq:linJ} then defines $J$. The matrix in
\eqref{eq:linrb} is invertible by \cref{lem:boundarymatrix}, so \eqref{eq:linrb} defines a
boundary germ $\rr_\partial\in\C\{t\}^{m-1}$, and \eqref{eq:linyr} defines $\rr$ and $y$. This is a
finite succession of integrations, one differentiation, restrictions to an axis and linear
operations; no implicit equation is left to solve. The assumptions
$y_0(0)=j_0(0)=\mathsf f_\partial(0)=0$ give successively
\[
 w_0(0)=0,\qquad w(0,0)=0,\qquad J(0,0)=0,\qquad \rr_\partial(0)=0,
\]
and since $(\SSop\mathsf f_r)(0,0)=0$, the germs $y$, $J$ and $\rr$ all vanish at the origin.

\emph{Step 3: the equations and the data.} By \eqref{eq:linyr} and Step~1,
\[
 \rr_s=\mathsf f_r,\qquad y_s=w_s+\varpi(\alpha)\,\mathsf f_r .
\]
The transport formula \eqref{eq:transportsolution}, applied to \eqref{eq:linw} and \eqref{eq:linJ},
gives
\[
 \DD_0w=\mathsf f_v+b_0\varpi(\alpha)\mathsf f_r,\qquad
 \DD_0J=\mathsf f_J-a'(\alpha)w_s-a'(\alpha)\varpi(\alpha)\mathsf f_r=\mathsf f_J-a'(\alpha)\,y_s .
\]
Moreover $\DD_0\rr=\rr_t-b_0\rr_s=\rr_t-b_0\mathsf f_r$, so that
\[
 \DD_0y=\DD_0w+\varpi(\alpha)\DD_0\rr
 =\mathsf f_v+b_0\varpi(\alpha)\mathsf f_r+\varpi(\alpha)\bigl(\rr_t-b_0\mathsf f_r\bigr)
 =\varpi(\alpha)\,\rr_t+\mathsf f_v .
\]
All three equations \eqref{eq:linearPDE} hold. At $t=0$, Step~2 gives $\rr_\partial(0)=0$, hence
$\rr(0,s)=\SSop\mathsf f_r(0,s)$, and
\[
 y(0,s)=w_0(s)+\varpi(\alpha)\,\SSop\mathsf f_r(0,s)=y_0(s),\qquad J(0,s)=j_0(s).
\]
At $s=0$ one has $\rr(t,0)=\rr_\partial(t)$ and $y(t,0)=w(t,0)+\varpi(\alpha)\rr_\partial(t)$.
Multiplying \eqref{eq:linrb} by the matrix $\Id-h\varpi(\alpha)$ and moving
$h\varpi(\alpha)\rr_\partial(t)$ to the right-hand side gives
\[
 \begin{aligned}
 \rr(t,0)&=h\bigl(w(t,0)+\varpi(\alpha)\rr_\partial(t)\bigr)+\partial_\jmath\HH(0,\alpha,0)J(t,0)+\mathsf f_\partial(t)\\
 &=h\,y(t,0)+\partial_\jmath\HH(0,\alpha,0)J(t,0)+\mathsf f_\partial(t),
 \end{aligned}
\]
which is the last condition of \eqref{eq:linearBC}. The germs of Step~2 therefore solve the whole
problem.

\emph{Step 4: uniqueness and linearity.} The equations and the conditions are linear, so
uniqueness reduces to the problem with $y_0=j_0=0$ and zero sources. Let $(y,J,\rr)$ solve it and put
$w=y-\varpi(\alpha)\rr$. Since $\rr_s=0$, $\rr(t,s)=\rr(t,0)$ for all $(t,s)$. The boundary
condition at the corner reads $\rr(0,0)=h\,y(0,0)+\partial_\jmath\HH(0,\alpha,0)J(0,0)=0$, because
$y(0,0)=y_0(0)=0$ and $J(0,0)=j_0(0)=0$; hence $\rr(0,s)=\rr(0,0)=0$ and $w(0,s)=0$. Moreover
\[
 \DD_0w=\DD_0y-\varpi(\alpha)\DD_0\rr=\varpi(\alpha)\rr_t-\varpi(\alpha)\bigl(\rr_t-b_0\rr_s\bigr)=0 ,
\]
so the uniqueness in Step~1 gives $w=0$. It follows that $y_s=w_s+\varpi(\alpha)\rr_s=0$, so that
$\DD_0J=0$ and $J(0,s)=0$, whence $J=0$. The boundary condition reduces to
\[
 \bigl(\Id-h\,\varpi(\alpha)\bigr)\rr(t,0)=0 ,
\]
and \cref{lem:boundarymatrix} gives $\rr(t,0)=0$, hence $\rr=0$ and $y=w+\varpi(\alpha)\rr=0$.
Finally, every operation in \eqref{eq:linw0}--\eqref{eq:linyr} is linear in the data, which proves
the linearity of $\LL$.
\end{proof}

The inverse gains one order, which is the source of the formal stabilization below. Let
$\mathfrak m=(t,s)$ be the maximal ideal of $\C\{t,s\}$.

\begin{remark}[Order gain of the linear inverse]\label{rem:order}
Let $r\geqslant0$. If $y_0=j_0=0$, $\mathsf f_v,\mathsf f_J\in\mathfrak m^r$,
$\mathsf f_r\in(\mathfrak m^r)^{m-1}$ and $\mathsf f_\partial\in(t^{r+1})^{m-1}$, then
$\LL(0,0;\mathsf f)\in(\mathfrak m^{r+1})^{m+1}$. Indeed, $\SSop$ and $\TT$ raise the total degree
of every monomial by one (for $\TT$ this is visible on \eqref{eq:transportmonomial} below), while
the substitution $s\mapsto s+b_0t$ maps homogeneous polynomials to homogeneous polynomials of the
same degree and the restrictions to the axes do not lower the order. With zero initial data,
$w_0=-\varpi(\alpha)\SSop\mathsf f_r(0,\cdot)\in(s^{r+1})$ and $w\in\mathfrak m^{r+1}$; hence
$w_s\in\mathfrak m^r$, and the integration $\TT$ in \eqref{eq:linJ} gives back
$J\in\mathfrak m^{r+1}$. The traces $w(t,0)$ and $J(t,0)$ lie in $(t^{r+1})$, so does
$\mathsf f_\partial$, and \eqref{eq:linrb} gives $\rr_\partial\in(t^{r+1})^{m-1}$; finally
\eqref{eq:linyr} gives $\rr\in(\mathfrak m^{r+1})^{m-1}$ and $y\in\mathfrak m^{r+1}$. The same
holds for formal series, and it will be applied to differences of iterates.
\end{remark}

The inverse is explicit. To iterate it on the nonlinear problem we need bounds that survive the
iteration, and series with nonnegative coefficients provide them.

\subsection{Majorants}\label{sec:majorant}
The sources contain first derivatives of the unknowns, so that a fixed-point argument in a space of bounded holomorphic
functions would lose one derivative at each step. Majorant series avoid this loss, as in the classical proof of the
theorem of Cauchy and Kovalevskaya \cite[Chapter~1, \S D]{Folland1995}. All the bounds are written in the single
variable $Z=s+\cmaj t$, with $\cmaj>|b_0|$, so that the transport along $\DD_0$, whose integral curves are the lines
$s+b_0t=\mathrm{const}$, is majorized by an integration in $Z$ and keeps the domains of convergence stable, and with
$\cmaj\geqslant1$, so that $t$ is majorized by $Z$; \cref{fig:goursat}(b) shows the real section of such a domain.

For $u=\sum u_{ij}t^is^j$ and a series $F=\sum F_{ij}t^is^j$ with $F_{ij}\geqslant0$ we write
$u\preceq F$ if $|u_{ij}|\leqslant F_{ij}$ for all $i,j$, and similarly in one variable and
componentwise for vectors. A one-variable majorant is compared with a series in $(t,s)$ only after
a stated substitution, such as $F(s+\cmaj t)$. The relation is preserved by sums, by products,
since $|\sum_ku_kv_{n-k}|\leqslant\sum_kU_kV_{n-k}$ when $u\preceq U$ and $v\preceq V$, by
differentiation and integration in either variable, and by restriction to an axis. If $u\preceq F$
and $F$ converges at $(|t|,|s|)$, then $u$ converges at $(t,s)$ and $|u(t,s)|\leqslant F(|t|,|s|)$.
Fix $\cmaj>\max(1,|b_0|)$ and put $Z=s+\cmaj t$. For a series $F$ of one variable,
$\mathcal IF(Z)=\int_0^ZF(\xi)\,d\xi$.

\begin{lemma}[Bound for the linear inverse]\label{lem:linearbound}
There is a constant $C_0\geqslant1$, depending only on $m$, $\lambda$, $b_0$ and $\cmaj$, with the
following property. Let $\mathcal D,F,F_\partial$ be convergent one-variable series with
nonnegative coefficients, $\mathcal D(0)=F_\partial(0)=0$, such that
\[
 \begin{gathered}
 y_0(s),\,j_0(s)\preceq\mathcal D(s),\qquad
 \mathsf f_v,\,\mathsf f_J,\,(\mathsf f_r)_j\preceq F(s+\cmaj t),\\
 (\mathsf f_\partial)_j(t)\preceq F_\partial(\cmaj t)\qquad(1\leqslant j\leqslant m-1).
 \end{gathered}
\]
Then every component of $\LL(y_0,j_0;\mathsf f_v,\mathsf f_J,\mathsf f_r,\mathsf f_\partial)$ is
majorized by
\begin{equation}\label{eq:linearbound}
 C_0\bigl(\mathcal D(Z)+\mathcal IF(Z)+F_\partial(Z)\bigr),\qquad Z=s+\cmaj t .
\end{equation}
An admissible value of $C_0$ is given in \eqref{eq:C0explicit}; it does not depend on the sources
or on the initial values.
\end{lemma}

Each formula of \cref{lem:linear} is majorized by the same formula applied to the majorants. The operations that need
care are the transport, of the initial values and of the sources, which \eqref{eq:transportbounds} below controls
because $\cmaj>|b_0|$, and the derivative $w_s$ in \eqref{eq:linJ}, which that transport integrates back.

\begin{proof}
\emph{Step 1: the integrations.} For a monomial, expanding $(s+b_0(t-\tau))^j$ by the binomial
formula and using the Beta integral $\int_0^t\tau^i(t-\tau)^l\,d\tau=\frac{i!\,l!}{(i+l+1)!}\,t^{i+l+1}$
gives
\begin{equation}\label{eq:transportmonomial}
 \TT(t^is^j)=\int_0^t\tau^i\bigl(s+b_0(t-\tau)\bigr)^j\,d\tau
 =\sum_{l=0}^j\binom jl\,b_0^l\,\frac{i!\,l!}{(i+l+1)!}\,t^{i+l+1}s^{j-l}.
\end{equation}
Each coefficient of $\TT u$ is therefore a sum of coefficients of $u$ multiplied by the numbers
$\binom jl b_0^l\,i!\,l!/(i+l+1)!$. By the triangle inequality, if $u\preceq G(s+\cmaj t)$ for a
series $G$ with nonnegative coefficients, then $\TT u$ is majorized by the same operator with
$|b_0|$ in place of $b_0$, applied to $G(s+\cmaj t)$. That operator is computed in closed form:
\[
 \begin{aligned}
 \int_0^tG\bigl(s+|b_0|(t-\tau)+\cmaj\tau\bigr)\,d\tau
 &=\int_0^tG\bigl(s+|b_0|t+(\cmaj-|b_0|)\tau\bigr)\,d\tau\\
 &=\frac{\mathcal IG(s+\cmaj t)-\mathcal IG(s+|b_0|t)}{\cmaj-|b_0|}.
 \end{aligned}
\]
The subtracted series $\mathcal IG(s+|b_0|t)$ has nonnegative coefficients, each at most the
corresponding coefficient of $\mathcal IG(s+\cmaj t)$, because $(s+|b_0|t)^k\preceq(s+\cmaj t)^k$.
Together with the integration in $s$, this gives
\begin{equation}\label{eq:transportbounds}
 \SSop\bigl[G(s+\cmaj t)\bigr]\preceq\mathcal IG(Z),\qquad
 \TT u\preceq\frac{\mathcal IG(Z)}{\cmaj-|b_0|}\quad\text{whenever }u\preceq G(s+\cmaj t).
\end{equation}
The same comparison of binomials gives $\mathcal D(s+b_0t)\preceq\mathcal D(s+|b_0|t)\preceq\mathcal D(Z)$
and $(\SSop\mathsf f_r)(0,s+b_0t)\preceq\mathcal IF(Z)$ componentwise.

\emph{Step 2: the constants.} Use the maximum norm $\|\cdot\|_\infty$ on columns and the induced
maximum row-sum norm on matrices, and put
\[
 \begin{aligned}
 C_\varpi&=\sum_{j=1}^{m-1}|\varpi_j(\alpha)|=\frac1m\sum_{j=1}^{m-1}|\lambda|^{-j},
 &C_{\rm tr}&=\frac1{\cmaj-|b_0|},\\
 C_H&=\max_{1\leqslant j\leqslant m-1}|h_j|=\max_{1\leqslant j\leqslant m-1}\frac jm|\lambda|^j,
 &C_{H,J}&=|b_0|\max_{1\leqslant j\leqslant m-1}j\,|\lambda|^{m+j-1}.
 \end{aligned}
\]
For the rank-one matrix $h\varpi(\alpha)$ the definition of the row-sum norm gives the exact value
\[
 \bigl\|h\,\varpi(\alpha)\bigr\|_\infty=\max_{1\leqslant i\leqslant m-1}\sum_{j=1}^{m-1}|h_i\,\varpi_j(\alpha)|
 =\Bigl(\max_{1\leqslant i\leqslant m-1}|h_i|\Bigr)\sum_{j=1}^{m-1}|\varpi_j(\alpha)|=C_HC_\varpi .
\]
Since $\|\Id\|_\infty=1$, the triangle inequality applied to \eqref{eq:boundaryinverse} gives
\[
 \Bigl\|\bigl(\Id-h\,\varpi(\alpha)\bigr)^{-1}\Bigr\|_\infty\leqslant C_{\rm inv}:=1+\frac{2m}{3m-1}\,C_HC_\varpi .
\]
Define further
\begin{equation}\label{eq:C0aux}
 \begin{aligned}
 C_w&=C_\varpi+C_{\rm tr}\bigl(1+|b_0|C_\varpi\bigr), &C_W&=\max(1,C_w),\\
 C_{J,D}&=1+C_{\rm tr}|a'(\alpha)|, &C_{J,F}&=C_{\rm tr}\bigl(1+|a'(\alpha)|(C_w+C_\varpi)\bigr),\\
 C_J&=\max(C_{J,D},C_{J,F}), &C_R&=1+C_{\rm inv}\bigl(C_HC_W+C_{H,J}C_J+1\bigr),
 \end{aligned}
\end{equation}
and
\begin{equation}\label{eq:C0explicit}
 \boxed{\ C_0=\max\bigl(1,\ C_J,\ C_R,\ C_W+C_\varpi C_R\bigr).\ }
\end{equation}
Every quantity here is expressed through $m$, $\lambda$, $b_0$ and $\cmaj$, since
$|a'(\alpha)|=1/(m|\lambda|^{m-1})$. No optimality of $C_0$ is intended.

\emph{Step 3: the estimates.} Write $\Sigma_{\rm lin}(Z)=\mathcal D(Z)+\mathcal IF(Z)+F_\partial(Z)$. By
\eqref{eq:linw0}, $w_0(s)\preceq\mathcal D(s)+C_\varpi\mathcal IF(s)$, and Step~1 applied to
\eqref{eq:linw} gives
\[
 w\preceq\mathcal D(Z)+C_\varpi\mathcal IF(Z)+C_{\rm tr}\bigl(1+|b_0|C_\varpi\bigr)\mathcal IF(Z)
 =\mathcal D(Z)+C_w\,\mathcal IF(Z)\preceq C_W\,\Sigma_{\rm lin}(Z).
\]
Differentiating the first bound coefficientwise in $s$, which turns $G(s+\cmaj t)$ into
$G'(s+\cmaj t)$, gives $w_s\preceq\mathcal D'(Z)+C_wF(Z)$. The integrand of $\TT$ in
\eqref{eq:linJ} is therefore majorized by
$F(Z)+|a'(\alpha)|\bigl(\mathcal D'(Z)+C_wF(Z)\bigr)+|a'(\alpha)|C_\varpi F(Z)$. Since
$\mathcal D(0)=0$, one has $\mathcal I\mathcal D'=\mathcal D$, and Step~1 gives
\[
 \begin{aligned}
 J&\preceq\mathcal D(Z)+C_{\rm tr}|a'(\alpha)|\,\mathcal D(Z)
 +C_{\rm tr}\bigl(1+|a'(\alpha)|(C_w+C_\varpi)\bigr)\mathcal IF(Z)\\
 &=C_{J,D}\,\mathcal D(Z)+C_{J,F}\,\mathcal IF(Z)\preceq C_J\,\Sigma_{\rm lin}(Z).
 \end{aligned}
\]
Restriction to $s=0$ preserves majorization, and a series in $\cmaj t$ with nonnegative
coefficients is majorized by the same series in $Z$. Each component of the vector in parentheses in
\eqref{eq:linrb} is therefore majorized by $(C_HC_W+C_{H,J}C_J+1)\,\Sigma_{\rm lin}(Z)$, where the last
$1$ accounts for the boundary source, since $F_\partial(\cmaj t)\preceq F_\partial(Z)$. Multiplying a
vector whose components are majorized by a common series by a matrix multiplies the bound by at
most the row-sum norm of the matrix; hence
\[
 (\rr_\partial)_j\preceq C_{\rm inv}\bigl(C_HC_W+C_{H,J}C_J+1\bigr)\Sigma_{\rm lin}(Z).
\]
Finally $\SSop(\mathsf f_r)_j\preceq\mathcal IF(Z)\preceq\Sigma_{\rm lin}(Z)$, and \eqref{eq:linyr}
yields
\[
 r_j\preceq C_R\,\Sigma_{\rm lin}(Z),\qquad y\preceq\bigl(C_W+C_\varpi C_R\bigr)\Sigma_{\rm lin}(Z).
\]
Together with the bound for $J$ this proves \eqref{eq:linearbound} with the value
\eqref{eq:C0explicit}.
\end{proof}

The constant $C_0$ depends only on the corner and on $\cmaj$, not on the sources, and this is what
allows a single majorant for all the iterates.

\subsection{The nonlinear iteration and its convergence}\label{sec:convergence}
Write $v=\alpha+y$ and $\auxY=(y,J,\rr)$, and put
\begin{equation}\label{eq:nonlink0}
 \mathcal K(t,y,\jmath):=\HH(t,\alpha+y,\jmath)-h\,y-\partial_\jmath\HH(0,\alpha,0)\,\jmath .
\end{equation}
Define, for $\auxY\in\mathfrak m^{\oplus(m+1)}$, the sources
\begin{align}
 \mathsf f_v[\auxY]&=\bigl(\mathfrak b(t)-b_0\bigr)y_s+\bigl(\BB(t,\alpha+y,J)-\varpi(\alpha)\bigr)\rr_t,\label{eq:nonlinf}\\
 \mathsf f_J[\auxY]&=\bigl(\mathfrak b(t)-b_0\bigr)J_s-\bigl(a'(\alpha+y)-a'(\alpha)\bigr)y_s,\label{eq:nonling}\\
 \mathsf f_r[\auxY]&=J\,\EE(t,\alpha+y,J)\,\rr_t,\label{eq:nonlinh}\\
 \mathsf f_\partial[\auxY](t)&=\mathcal K\bigl(t,y(t,0),J(t,0)\bigr).\label{eq:nonlink}
\end{align}
The auxiliary Goursat problem is the linear problem \eqref{eq:linearPDE}--\eqref{eq:linearBC}
with $y_0=f_{m-1}-\alpha$, $j_0=3s^2$ and these sources. Indeed, the first equation of
\eqref{eq:goursat} reads $y_t-\mathfrak b\,y_s=\BB\,\rr_t$, that is,
\[
 \DD_0y=y_t-b_0y_s=\bigl(\mathfrak b(t)-b_0\bigr)y_s+\BB(t,\alpha+y,J)\,\rr_t
 =\varpi(\alpha)\,\rr_t+\mathsf f_v[\auxY];
\]
the second reads
\[
 \DD_0J=\bigl(\mathfrak b(t)-b_0\bigr)J_s-a'(\alpha+y)\,y_s=-a'(\alpha)\,y_s+\mathsf f_J[\auxY];
\]
the third is $\rr_s=\mathsf f_r[\auxY]$. In \eqref{eq:goursatdata}, $v(0,s)=f_{m-1}(s)$ is
$y(0,s)=y_0(s)$, which vanishes at $s=0$ because $f_{m-1}(0)=\alpha$, and the boundary condition is
$\rr(t,0)=h\,y(t,0)+\partial_\jmath\HH(0,\alpha,0)J(t,0)+\mathcal K(t,y(t,0),J(t,0))$ by the
definition \eqref{eq:nonlink0}.

Every coefficient multiplying a derivative in \eqref{eq:nonlinf}--\eqref{eq:nonlinh} is a
holomorphic function of $(t,y,J)$ vanishing at the origin. The function $\mathcal K$ has no term of
total degree zero or one in $(t,y,\jmath)$. Indeed, $\HH_j(t,\alpha,0)=\alpha\lambda^j-F_j(\alpha)=0$
for every $t$ by \eqref{eq:Fj}, so that $\mathcal K(t,0,0)=0$; and by \eqref{eq:cornerconstants},
\[
 \begin{aligned}
 \partial_y\mathcal K(t,0,0)&=\partial_w\HH(t,\alpha,0)-h=0,\\
 \partial_\jmath\mathcal K(t,0,0)&=\partial_\jmath\HH(t,\alpha,0)-\partial_\jmath\HH(0,\alpha,0)
 =-\bigl(j\lambda^{m+j-1}\bigr)_j\bigl(\mathfrak b(t)-b_0\bigr).
 \end{aligned}
\]
Hence $\mathcal K$ and its first derivatives in $y$ and $\jmath$ vanish at $(0,0,0)$, and so does
$\partial_t\mathcal K(0,0,0)$, since $\mathcal K(t,0,0)=0$. In particular
$\mathsf f_\partial[\auxY]\in(t^2\C\{t\})^{m-1}$ whenever $\auxY$ vanishes at the origin. We define
the iteration
\begin{equation}\label{eq:iteration}
 \auxY^{(0)}=0,\qquad
 \auxY^{(n+1)}=\LL\bigl(y_0,j_0;\mathsf f_v[\auxY^{(n)}],\mathsf f_J[\auxY^{(n)}],
 \mathsf f_r[\auxY^{(n)}],\mathsf f_\partial[\auxY^{(n)}]\bigr).
\end{equation}
By \cref{lem:linear} every iterate vanishes at the origin, so that all the compositions in the
sources are defined as germs. The iteration uses $m+1$ scalar unknowns, first derivatives,
holomorphic compositions, the two integrals \eqref{eq:operators} and one constant matrix inverse.

Choose a convergent series $\mathcal D$ with nonnegative coefficients such that
\[
 \mathcal D(0)=0,\qquad y_0(s),\,j_0(s)\preceq\mathcal D(s),\qquad \mathcal D(Z)\succeq Z .
\]
Such a series exists. If $y_0$ and $j_0$ are holomorphic on a neighbourhood of the closed disc
$|s|\leqslant1/R_0$ and bounded there by $B_0$, Cauchy's inequalities bound their coefficients of
$s^k$ by $B_0R_0^k$, and $\mathcal D(Z)=M_0Z/(1-R_0Z)=\sum_{k\geqslant1}M_0R_0^{k-1}Z^k$ with
$M_0=\max(1,B_0R_0)$ satisfies the three conditions.

\begin{lemma}[Bound for the nonlinear sources]\label{lem:nonlinearbound}
There is $M\geqslant1$, depending only on the coefficient functions of
\eqref{eq:nonlinf}--\eqref{eq:nonlink}, on $m$ and on $\cmaj$, such that, with
\begin{equation}\label{eq:PQmajor}
 P_{\rm maj}(w)=\frac{Mw}{1-Mw},\qquad Q_{\rm maj}(w)=\frac{Mw^2}{1-Mw},
\end{equation}
the following holds. If $\mathcal M\in Z\,\mathbb R[[Z]]$ has nonnegative coefficients,
$\mathcal M(Z)\succeq Z$, and every component of $\auxY$ is majorized by $\mathcal M(Z)$, then,
componentwise as formal series,
\begin{equation}\label{eq:nonlinbound}
 \mathsf f_v[\auxY],\ \mathsf f_J[\auxY],\ \mathsf f_r[\auxY]\preceq P_{\rm maj}\bigl(\mathcal M(Z)\bigr)\,\mathcal M'(Z),\qquad
 \mathsf f_\partial[\auxY](t)\preceq Q_{\rm maj}\bigl(\mathcal M(\cmaj t)\bigr).
\end{equation}
No smallness of the initial values $y_0$, $j_0$ is required.
\end{lemma}

The coefficient functions vanish at the origin, and those of the boundary source to the second order, so that the
majorants $P_{\rm maj}(\mathcal M)\,\mathcal M'$ and $Q_{\rm maj}(\mathcal M)$ of the sources have no term of degree less
than two in $\mathcal M$ and $\mathcal M'$; and a derivative in $t$ of a series majorized by $\mathcal M(Z)$ is majorized by
$\cmaj\,\mathcal M'(Z)$, the derivative that the integration of the linear inverse will pay back.

\begin{proof}
\emph{Step 1: Cauchy bounds for the coefficient functions.} Consider the finite collection of
scalar functions of $(t,y,\jmath)$ formed by $\mathfrak b(t)-b_0$, the entries of
$\BB(t,\alpha+y,\jmath)-\varpi(\alpha)$, the function $a'(\alpha+y)-a'(\alpha)$ and the entries of
$\jmath\,\EE(t,\alpha+y,\jmath)$, all vanishing at the origin (the first kind), and the components of
$\mathcal K$, which have no term of degree at most one (the second kind). Choose $\rho\leqslant1$
such that all of them are holomorphic on a neighbourhood of the closed polydisc
$|t|,|y|,|\jmath|\leqslant\rho$, and $C\geqslant1$ bounding all their moduli there. For any one
of them, $\Phi=\sum\Phi_{abc}t^ay^b\jmath^c$, Cauchy's inequalities on the polydisc give
\[
 |\Phi_{abc}|\leqslant C\rho^{-a-b-c}.
\]
There are $\binom{d+2}{2}=\frac{(d+1)(d+2)}{2}$ monomials of degree $d$ in three variables, and
$\binom{d+2}{2}\leqslant4^d$ for $d\geqslant1$: the inequality holds at $d=1$, and from $d$ to
$d+1$ the left-hand side is multiplied by $(d+3)/(d+1)\leqslant2$, the right-hand side by $4$.

\emph{Step 2: composition.} Since $\cmaj\geqslant1$ and $\mathcal M(Z)\succeq Z$, one has
$t\preceq Z\preceq\mathcal M(Z)$, and $y,J\preceq\mathcal M(Z)$ by assumption. Each product
$t^ay^bJ^c$ lies in $\mathfrak m^{a+b+c}$, so only finitely many of them contribute to a given
coefficient, and the rules for sums and products give, with $L=4/\rho\geqslant1$,
\[
 \Phi(t,y,J)\preceq\sum_{d\geqslant1}\ \sum_{a+b+c=d}C\rho^{-d}\,\mathcal M(Z)^d
 \preceq\sum_{d\geqslant1}C\,L^d\,\mathcal M(Z)^d
\]
for a function of the first kind; for a function of the second kind the sum starts at $d=2$.

\emph{Step 3: the derivatives.} Differentiating in $s$ gives $y_s,J_s\preceq\mathcal M'(Z)$. For
the derivative in $t$, suppose that $r_j\preceq\mathcal M(s+\cmaj t)$ with
$\mathcal M=\sum_ku_kZ^k$. The coefficient of $t^{i+1}s^j$ in $\mathcal M(s+\cmaj t)$ is
$u_{i+j+1}\binom{i+j+1}{i+1}\cmaj^{i+1}$, so that the coefficient of $t^is^j$ in $\partial_tr_j$ is
at most $(i+1)u_{i+j+1}\binom{i+j+1}{i+1}\cmaj^{i+1}$. The identity
\[
 (i+1)\binom{i+j+1}{i+1}\cmaj^{i+1}=\frac{(i+j+1)!}{i!\,j!}\,\cmaj^{i+1}=\cmaj\,(i+j+1)\binom{i+j}{i}\cmaj^{i}
\]
shows that this is the coefficient of $t^is^j$ in $\cmaj\,\mathcal M'(s+\cmaj t)$. Hence
$\partial_tr_j\preceq\cmaj\,\mathcal M'(Z)$: the gain supplied by one integration compensates the
derivative in the majorant.

\emph{Step 4: the interior sources.} The source $\mathsf f_v$ is a sum of $m$ products, namely
$(\mathfrak b-b_0)y_s$ and the $m-1$ products of an entry of $\BB-\varpi(\alpha)$ with a component
of $\rr_t$; the source $\mathsf f_J$ is a sum of two products; each component of $\mathsf f_r$ is a
sum of $m-1$ products of an entry of $J\EE$ with a component of $\rr_t$. Each product is the
product of a function of the first kind with one of the derivatives of Step~3. Put
$H=2C\max\bigl(1,(m-1)\cmaj\bigr)$, which is at least $C(1+(m-1)\cmaj)$, $2C$ and
$C(m-1)\cmaj$. Steps~2 and~3 give, for each of the three interior sources,
\[
 \mathsf f\preceq\sum_{d\geqslant1}H\,L^d\,\mathcal M(Z)^d\,\mathcal M'(Z).
\]

\emph{Step 5: the boundary source.} Restricting to $s=0$, one has
$y(t,0),J(t,0)\preceq\mathcal M(\cmaj t)$, and $t\preceq\cmaj t\preceq\mathcal M(\cmaj t)$. Since
the components of $\mathcal K$ are of the second kind, Step~2 gives
\[
 \mathsf f_\partial[\auxY](t)\preceq\sum_{d\geqslant2}C\,L^d\,\mathcal M(\cmaj t)^d .
\]

\emph{Step 6: the constants.} Put $M=HL^2\geqslant1$. Since $H\geqslant C\geqslant1$ and
$L\geqslant1$, one has $HL^d\leqslant H^dL^{2d}=M^d$ for $d\geqslant1$, and
$CL^d\leqslant H^{d-1}L^{2d-2}=M^{d-1}$ for $d\geqslant2$, because then $H^{d-1}\geqslant C$ and
$2d-2\geqslant d$. Since $P_{\rm maj}(w)=\sum_{d\geqslant1}M^dw^d$ and
$Q_{\rm maj}(w)=\sum_{d\geqslant2}M^{d-1}w^d$, Steps~4 and~5 give \eqref{eq:nonlinbound}. The
constants depend only on the fixed coefficient functions, not on the size of the initial values.
\end{proof}

The majorant common to all the iterates is the solution of the scalar problem in which every coefficient is replaced by
its majorant and every operation by its bound. It exists by the implicit function theorem, because this scalar problem
has no linear term at the origin.

\begin{lemma}[A convergent majorant]\label{lem:implicitmajorant}
Let $C_0$ be the constant of \cref{lem:linearbound}, and $\Pi_{\rm maj}(w)=\int_0^wP_{\rm maj}(\xi)\,d\xi$.
There is a unique germ $\mathcal M\in\C\{Z\}$ with $\mathcal M(0)=0$ and
\begin{equation}\label{eq:majorant}
 \boxed{\ \mathcal M(Z)=C_0\Bigl(\mathcal D(Z)+\Pi_{\rm maj}\bigl(\mathcal M(Z)\bigr)+Q_{\rm maj}\bigl(\mathcal M(Z)\bigr)\Bigr).\ }
\end{equation}
Its Taylor coefficients are nonnegative, and $\mathcal M\succeq C_0\mathcal D\succeq Z$.
\end{lemma}

\begin{proof}
\emph{Step 1: the hypotheses of the implicit function theorem.} Let $\mathcal D$ be holomorphic on
$|Z|<R_{\mathcal D}$. The functions $P_{\rm maj}$ and $Q_{\rm maj}$ are holomorphic on $|w|<1/M$,
and integrating the series of $P_{\rm maj}$ term by term defines $\Pi_{\rm maj}$ on the same disc,
with $\Pi_{\rm maj}(0)=0$ and $\Pi_{\rm maj}'=P_{\rm maj}$. The function
\[
 F(Z,w)=w-C_0\bigl(\mathcal D(Z)+\Pi_{\rm maj}(w)+Q_{\rm maj}(w)\bigr)
\]
is holomorphic on $|Z|<R_{\mathcal D}$, $|w|<1/M$. It vanishes at $(0,0)$ because
$\mathcal D(0)=0$, and
\[
 \partial_wF(Z,w)=1-C_0\bigl(P_{\rm maj}(w)+Q_{\rm maj}'(w)\bigr),\qquad\partial_wF(0,0)=1,
\]
because $P_{\rm maj}(0)=Q_{\rm maj}'(0)=0$. Here $Z$ is the parameter and $w$ the unknown.

\emph{Step 2: a convergent solution.} The holomorphic implicit function theorem
\cite[Theorem~1.3.8]{Lebl2026} at $(0,0)$ gives $r>0$, $0<\eta<1/M$ and a holomorphic function
$\mathcal M$ on $|Z|<r$, with $\mathcal M(0)=0$ and $|\mathcal M|<\eta$, such that for $|Z|<r$ and
$|w|<\eta$,
\[
 F(Z,w)=0\quad\Longleftrightarrow\quad w=\mathcal M(Z).
\]
The identity $F(Z,\mathcal M(Z))=0$ is \eqref{eq:majorant}. The theorem provides a holomorphic
function, so its Taylor series converges near $0$; no convergence of a formal implicit series is
assumed. A second holomorphic solution vanishing at $0$ takes values in $|w|<\eta$ on a smaller disc,
and agrees there with $\mathcal M$; this is the uniqueness of the germ. No smallness of
$\mathcal D$ is needed: $\partial_wF(0,0)=1$ does not depend on it, while the radius $r$ may.

\emph{Step 3: nonnegativity.} For $|w|<1/M$,
\[
 \Pi_{\rm maj}(w)+Q_{\rm maj}(w)=\sum_{l\geqslant2}\frac{M^{l-1}}{l}\,w^l+\sum_{l\geqslant2}M^{l-1}w^l
 =\sum_{l\geqslant2}M^{l-1}\Bigl(1+\frac1l\Bigr)w^l .
\]
Write $\mathcal M=\sum_{d\geqslant1}u_dZ^d$ and $\mathcal D=\sum_{d\geqslant1}D_dZ^d$. The coefficient
of $Z^d$ in \eqref{eq:majorant} gives
\[
 u_d=C_0D_d+C_0\sum_{l=2}^{d}M^{l-1}\Bigl(1+\frac1l\Bigr)
 \sum_{\substack{d_1+\cdots+d_l=d\\ d_i\geqslant1}}u_{d_1}\cdots u_{d_l},
\]
where the sum over $l$ is empty for $d=1$. For $l\geqslant2$ every $d_i$ is at most $d-1$, so the
right-hand side involves only earlier coefficients. Starting from $u_1=C_0D_1\geqslant0$, induction
on $d$ shows that every $u_d$ is real and $u_d\geqslant C_0D_d\geqslant0$. Hence
$\mathcal M\succeq C_0\mathcal D\succeq\mathcal D\succeq Z$, since $C_0\geqslant1$.
\end{proof}

The iteration also fixes one more order of the Taylor coefficients at each step. Each interior source is a coefficient
vanishing at the origin multiplied by a first derivative of the unknowns: when two arguments agree to the order $r$,
the derivative loses one order, the coefficient restores it, and the linear inverse gains one (\cref{rem:order}); the
boundary source has no term of degree less than two.

\begin{lemma}[Order gain of the iteration]\label{lem:gain}
Let $\auxY,\widetilde\auxY\in\mathfrak m^{\oplus(m+1)}$ with
$\auxY-\widetilde\auxY\in(\mathfrak m^r)^{m+1}$, $r\geqslant1$. Then the right-hand sides of
\eqref{eq:iteration} evaluated at $\auxY$ and at $\widetilde\auxY$, with the same initial values,
differ by an element of $(\mathfrak m^{r+1})^{m+1}$. Consequently
\begin{equation}\label{eq:stabilization}
 \auxY^{(n+1)}-\auxY^{(n)}\in(\mathfrak m^{n+1})^{m+1}\qquad(n\geqslant0).
\end{equation}
\end{lemma}

\begin{proof}
\emph{The interior sources.} Each interior source is a finite sum of terms $A(t,\auxY)\,\partial Y_k$
with $A(0,0)=0$ and $\partial\in\{\partial_t,\partial_s\}$. The difference of such terms is
\[
 A(t,\auxY)\,\partial Y_k-A(t,\widetilde\auxY)\,\partial\widetilde Y_k
 =A(t,\auxY)\,\partial\bigl(Y_k-\widetilde Y_k\bigr)+\bigl(A(t,\auxY)-A(t,\widetilde\auxY)\bigr)\,\partial\widetilde Y_k .
\]
In the first term, $A(t,\auxY)\in\mathfrak m$ because $A(0,0)=0$ and $\auxY$ vanishes at the
origin, and $\partial(Y_k-\widetilde Y_k)\in\mathfrak m^{r-1}$; the product lies in $\mathfrak m^r$.
For the second term, Hadamard's formula
\[
 A(t,\auxY)-A(t,\widetilde\auxY)=\int_0^1\nabla_{\auxY}A\bigl(t,\widetilde\auxY+\theta(\auxY-\widetilde\auxY)\bigr)\,d\theta\cdot(\auxY-\widetilde\auxY)
\]
exhibits the difference as a vector of holomorphic germs times an element of
$(\mathfrak m^r)^{m+1}$, so it lies in $\mathfrak m^r$, and so does its product with
$\partial\widetilde Y_k$.

\emph{The boundary source.} The same formula, applied to $\mathcal K$ at fixed $t$, gives
\[
 \mathsf f_\partial[\auxY]-\mathsf f_\partial[\widetilde\auxY]
 =\int_0^1\nabla_{(y,\jmath)}\mathcal K\bigl(t,\widetilde y+\theta(y-\widetilde y),\widetilde J+\theta(J-\widetilde J)\bigr)\,d\theta\cdot
 \begin{pmatrix}y(t,0)-\widetilde y(t,0)\\ J(t,0)-\widetilde J(t,0)\end{pmatrix},
\]
where the arguments of $\nabla\mathcal K$ are evaluated at $s=0$. The first factor vanishes at
$t=0$, because $\mathcal K$ has no term of degree at most one and the traces vanish at $t=0$. The
second factor lies in $(t^r)$. The product lies in $(t^{r+1})^{m-1}$.

\emph{Conclusion.} The fixed initial values cancel in the difference, and the linear inverse is
applied to sources in $\mathfrak m^r$ and a boundary source in $(t^{r+1})$; \cref{rem:order} gives the
first assertion. Since $\auxY^{(1)}-\auxY^{(0)}=\auxY^{(1)}\in\mathfrak m^{\oplus(m+1)}$, induction on
$n$ gives \eqref{eq:stabilization}.
\end{proof}

The two mechanisms are independent. \Cref{lem:implicitmajorant} provides a single convergent
scalar majorant common to all iterates, and \cref{lem:gain} gives the stabilization of their Taylor
coefficients. Neither alone proves analytic convergence: a common majorant does not make a sequence
converge, and a formally stabilizing sequence may have a divergent limit. Together they give normal
convergence on a common neighbourhood.

\begin{theorem}[Existence and uniqueness for the auxiliary problem]\label{thm:goursatexists}
For every admissible datum, every root $\lambda$ and every $\mathfrak b\in\C\{t\}$, the auxiliary
Goursat problem \eqref{eq:goursat}--\eqref{eq:goursatdata} has a unique solution
$(v,J,\rr)\in\C\{t,s\}^{m+1}$. The iterates \eqref{eq:iteration} converge normally to
$(v-\alpha,J,\rr)$ on a neighbourhood of the origin, which may depend on $m$, on the datum, on
$\lambda$ and on $\mathfrak b$.
\end{theorem}

\begin{proof}
\emph{Step 1: a common bound.} Let $\mathcal M$ be the germ of \cref{lem:implicitmajorant}. The
iterate $\auxY^{(0)}=0$ is majorized by $\mathcal M(Z)$. If every component of $\auxY^{(n)}$ is
majorized by $\mathcal M(Z)$, \cref{lem:nonlinearbound} applies with this $\mathcal M$, and
\cref{lem:linearbound} applies with $F=P_{\rm maj}(\mathcal M)\,\mathcal M'$ and
$F_\partial=Q_{\rm maj}(\mathcal M)$; they give
\[
 \auxY^{(n+1)}\preceq C_0\Bigl(\mathcal D(Z)+\int_0^ZP_{\rm maj}\bigl(\mathcal M(\xi)\bigr)\mathcal M'(\xi)\,d\xi
 +Q_{\rm maj}\bigl(\mathcal M(Z)\bigr)\Bigr)=\mathcal M(Z),
\]
since the integral is $\Pi_{\rm maj}(\mathcal M(Z))$, by the substitution $w=\mathcal M(\xi)$ and
$\mathcal M(0)=0$, and by \eqref{eq:majorant}. By induction every component of every iterate is
majorized by $\mathcal M(Z)$. The integrations of the linear inverse have compensated the first
derivatives in the sources, and no uncontrolled derivative remains in the bound.

\emph{Step 2: a common domain.} Let $\rho$ be the radius of Step~1 of the proof of
\cref{lem:nonlinearbound}. Choose $R>0$ inside the discs of convergence of $\mathcal M$ and of
$\mathcal D$, with
\[
 M\,\mathcal M(R)<1,\qquad \mathcal M(R)<\rho,\qquad R/\cmaj<\rho .
\]
On $\Omega_R=\{(t,s)\in\C^2:|s|+\cmaj|t|<R\}$ a series majorized by $\mathcal M(s+\cmaj t)$
converges, and its modulus is at most $\mathcal M(|s|+\cmaj|t|)\leqslant\mathcal M(R)$. Hence all
iterates are holomorphic on $\Omega_R$, and there $|t|<\rho$, $|y|<\rho$ and $|J|<\rho$, so that
the coefficient functions are evaluated inside the polydisc where they are holomorphic. The
operations of \eqref{eq:iteration} are defined on $\Omega_R$. For the transport along
$\tau=\upsilon t$ with $0\leqslant\upsilon\leqslant1$,
\[
 \bigl|s+b_0(t-\tau)\bigr|+\cmaj|\tau|\leqslant|s|+|b_0|(1-\upsilon)|t|+\cmaj\upsilon|t|\leqslant|s|+\cmaj|t|,
\]
because $|b_0|<\cmaj$; so the transport stays in $\Omega_R$, and so do the integration from $0$ to
$s$, the substitution $s\mapsto s+b_0t$ and the restrictions to the axes. The iterates therefore
satisfy \eqref{eq:iteration} as holomorphic functions on $\Omega_R$, not merely as formal series.

\emph{Step 3: normal convergence.} The difference $\Delta_n=\auxY^{(n+1)}-\auxY^{(n)}$ is majorized
componentwise by $2\,\mathcal M(s+\cmaj t)$, and by \cref{lem:gain} it contains only monomials of
total degree at least $n+1$. Let $0<\theta<1$ and $(t,s)\in\Omega_{\theta R}$, and write
$(t,s)=\theta(t',s')$ with $(t',s')\in\Omega_R$. A monomial of degree $i+j\geqslant n+1$ takes at
$(t,s)$ its value at $(t',s')$ multiplied by $\theta^{i+j}\leqslant\theta^{n+1}$, so that
\begin{equation}\label{eq:geometric}
 \bigl|\Delta_n(t,s)\bigr|\leqslant\theta^{n+1}\,2\,\mathcal M\bigl(|s'|+\cmaj|t'|\bigr)\leqslant2\,\theta^{n+1}\,\mathcal M(R)
\end{equation}
componentwise. The geometric series $\sum_n2\theta^{n+1}\mathcal M(R)$ converges, so the series of
differences converges uniformly on $\Omega_{\theta R}$. Every compact subset of $\Omega_R$ lies in
some $\Omega_{\theta R}$, and the iterates converge normally on $\Omega_R$ to a holomorphic tuple
$\auxY$. By Cauchy's integral formula their first derivatives converge uniformly on every compact
subset as well.

\emph{Step 4: the limit solves the problem.} Each operation in \eqref{eq:iteration} (composition with
the holomorphic coefficient functions, first derivatives, the integrals $\SSop$ and $\TT$, the
restrictions to the axes and the constant matrices) commutes with locally uniform limits of
holomorphic functions whose first derivatives also converge. Passing to the limit,
$\auxY=\LL(y_0,j_0;\mathsf f_v[\auxY],\mathsf f_J[\auxY],\mathsf f_r[\auxY],\mathsf f_\partial[\auxY])$. By
\cref{lem:linear}, $\auxY$ solves \eqref{eq:linearPDE}--\eqref{eq:linearBC} with the sources
\eqref{eq:nonlinf}--\eqref{eq:nonlink}, and the computation preceding \eqref{eq:iteration} shows that
$(v,J,\rr)=(\alpha+y,J,\rr)$ solves \eqref{eq:goursat}--\eqref{eq:goursatdata}.

\emph{Step 5: uniqueness.} Let $(v,J,\rr)$ be any solution. The data give $v(0,0)=f_{m-1}(0)=\alpha$,
$J(0,0)=0$ and $\rr(0,0)=\HH(0,\alpha,0)=0$, so $\auxY=(v-\alpha,J,\rr)$ lies in
$\mathfrak m^{\oplus(m+1)}$. By the same computation, $\auxY$ solves the linear problem with the
sources evaluated at $\auxY$, and by the uniqueness in \cref{lem:linear} it is a fixed point of
\eqref{eq:iteration}. If $\auxY$ and $\widetilde\auxY$ are two fixed points, their difference lies in
$\mathfrak m^{\oplus(m+1)}$; since the right-hand sides of \eqref{eq:iteration} at $\auxY$ and
$\widetilde\auxY$ are $\auxY$ and $\widetilde\auxY$ themselves, \cref{lem:gain} shows that a
difference in $(\mathfrak m^r)^{m+1}$ lies in $(\mathfrak m^{r+1})^{m+1}$. By induction it lies in
$(\mathfrak m^N)^{m+1}$ for every $N$, so all its Taylor coefficients vanish and the two germs
coincide.
\end{proof}

The uniqueness concerns the complete auxiliary data: the germ $\mathfrak b$, the branch $a$, the two
traces on $t=0$ and the boundary condition on $s=0$. It is not a uniqueness statement for the
equation with the single datum $f$, and \cref{sec:classification} shows how the solutions vary with
$\mathfrak b$. The next section turns the solution of the auxiliary problem into a ramified solution
of the equation.

\section{The ramified solution on the normalization plane}\label{sec:reconstruction}

From the solution $(v,J,\rr)$ of the auxiliary problem we now build the ramified solution: the
projection $\pi$, a finite representative of degree three of the covering it defines, and the whole
tower of jets down to the solution itself, each lower jet vanishing on the distinguished section.
At the end of this section the ramified solution exists, for every transport parameter, before any
cubic normal form has been chosen (\cref{thm:ramified}). The parameter $\mathfrak b\in\C\{t\}$ is arbitrary
throughout.

\subsection{The projection}\label{sec:projection}
Let $X$ be defined by \eqref{eq:Xconstruct}. By \cref{prop:compatibility,prop:return}, $X_s=J$,
$X_t=-a(v)+\mathfrak bJ$, $X(0,s)=s^3$, and the functions $V_0=v$, $V_j=F_j(v)+r_j$ satisfy the
lifted system and the rank-one condition. At $t=0$, \eqref{eq:Xtinitial} and $X_{ts}=J_t$ give
\begin{equation}\label{eq:Xjets}
 X_t(0,0)=-\lambda,\qquad X_{ts}(0,0)=-\mu,\qquad
 X_{tss}(0,0)=6\,\mathfrak b(0)-2\nu .
\end{equation}
The last coefficient vanishes exactly when $\mathfrak b(0)=b_*=\nu/3$.

\begin{proposition}[A finite representative]\label{prop:finite}
There are connected open neighbourhoods $M\subset\C^2_{t,s}$ and $B\subset\C^2_{t,x}$ of the
origins, $B$ a bidisc, such that $\pi:M\to B$ is proper and surjective with finite fibres of total multiplicity three. Its critical locus is $\mathcal R=\{J=0\}$, its branch locus
$\Delta_B=\pi(\mathcal R)$ is a proper analytic curve of $B$, the set $B\setminus\Delta_B$ is
connected, and $M\setminus\pi^{-1}(\Delta_B)\to B\setminus\Delta_B$ is an unramified covering of degree three.
\end{proposition}

The model is the initial covering $X(0,s)=s^3$: for $(t,x)$ near the origin, Weierstrass preparation and Rouch\'e's
theorem keep exactly three roots of $X(t,\cdot)=x$ near $s=0$, as for $s^3=x$, and the rest of the proof checks the
topological properties of the resulting map.

\begin{proof}
\emph{Step 1: preparation and control of all roots.} Since $X(0,s)=s^3$, the function $X(t,s)-x$
is regular of order three in $s$ at the origin of $\C^3_{t,x,s}$, and the Weierstrass preparation
theorem \cite[Theorem~6.2.3]{Lebl2026} gives
\begin{equation}\label{eq:weierstrass}
 X(t,s)-x=E_W(t,x,s)\,W(t,x,s),\qquad
 W=s^3+\alpha_2(t,x)s^2+\alpha_1(t,x)s+\alpha_0(t,x),
\end{equation}
with a holomorphic unit $E_W$ and holomorphic coefficients $\alpha_j$ vanishing at the origin.
At $t=0$ the function $s^3-x$ is already a Weierstrass polynomial, so the uniqueness of the
preparation gives
\begin{equation}\label{eq:weierstrassinitial}
 E_W(0,x,s)=1,\qquad \alpha_2(0,x)=\alpha_1(0,x)=0,\qquad \alpha_0(0,x)=-x .
\end{equation}
Choose representatives on a product $B_0\times D_{\rho_1}$, $D_{\rho_1}=\{|s|<\rho_1\}$, on which
$E_W$ has no zero, and fix $0<\rho<\rho_1$. Since all $\alpha_j$ vanish at the origin, there is a
bidisc $B\subset B_0$ centred at the origin with
\[
 \bigl|\alpha_2(t,x)s^2+\alpha_1(t,x)s+\alpha_0(t,x)\bigr|<\rho^3=|s^3|\qquad\bigl((t,x)\in B,\ |s|=\rho\bigr).
\]
For each $(t,x)\in B$, Rouch\'e's theorem on the circle $|s|=\rho$, applied to $s^3$ and to
$W(t,x,s)=s^3+(\alpha_2s^2+\alpha_1s+\alpha_0)$, shows that $W(t,x,\cdot)$ has exactly three zeros
in $|s|<\rho$, counted with multiplicity. Since $W(t,x,\cdot)$ has degree three, these are all its
zeros; none lies in $\rho\leqslant|s|<\rho_1$.

\emph{Step 2: the graph and properness.} Let
\[
 \mathcal H_W=\bigl\{(t,x,s)\in B\times D_{\rho_1}:W(t,x,s)=0\bigr\}.
\]
Differentiating \eqref{eq:weierstrass} in $x$ gives $-1=E_W\,W_x$ on $\mathcal H_W$, so $W_x\neq0$
there and $\mathcal H_W$ is a smooth hypersurface; since $E_W$ has no zero, $\mathcal H_W$ is the
graph $x=X(t,s)$ inside this product. Put
\[
 M=\bigl\{(t,s):|s|<\rho_1,\ (t,X(t,s))\in B\bigr\}.
\]
The map $(t,s)\mapsto(t,X(t,s),s)$ is a biholomorphism from $M$ onto $\mathcal H_W$, with inverse
$(t,x,s)\mapsto(t,s)$, and under it $\pi$ becomes the projection of $\mathcal H_W$ onto $B$. The
root count of Step~1 gives surjectivity, finite fibres and total multiplicity three over every point
of $B$. For a compact $K\subset B$, the part of $\mathcal H_W$ over $K$ is a closed subset of
$K\times\{|s|\leqslant\rho\}$, hence compact, so $\pi^{-1}(K)$ is compact and $\pi$ is proper.

\emph{Step 3: openness and connectedness.} The map $\pi$ is open. Indeed, let $(t_0,s_0)\in M$ lie
over $(t_0,x_0)$, and choose a small circle about $s_0$ enclosing no other root of
$W(t_0,x_0,\cdot)$. For $(t,x)$ near $(t_0,x_0)$, Rouch\'e's theorem keeps a positive number of
roots inside that circle; taking the circle and the neighbourhood of $(t_0,x_0)$ small, the
corresponding points $(t,s)$ lie in any prescribed neighbourhood of $(t_0,s_0)$. Now let $M_1$ be a
connected component of $M$. It is open and closed in $M$; its image is open by openness, and closed
in $B$ because $\pi$ is proper. Since $B$ is connected, $\pi(M_1)=B$. But
$\pi^{-1}(0,0)=\{(0,0)\}$, because $W(0,0,s)=s^3$, so every component contains the origin and $M$
is connected.

\emph{Step 4: the branch locus and the covering.} The Jacobian determinant of $\pi$ is $J=X_s$, so
the critical locus is $\mathcal R=\{J=0\}$. Differentiating \eqref{eq:weierstrass} in $s$ and
restricting to the graph gives $J=E_W\,W_s$, so a fibre contains a critical point exactly when
$W(t,x,\cdot)$ has a multiple root. Hence $\Delta_B$ is the zero set of the discriminant of $W$,
a holomorphic function on $B$. By \eqref{eq:weierstrassinitial} its restriction to $t=0$ is the
discriminant of $s^3-x$, namely $-27x^2$, which is not identically zero, so $\Delta_B$ is a proper
analytic curve. Off $\Delta_B$ the three roots are simple; the holomorphic implicit function theorem
gives three disjoint local root functions, and the root count leaves no further sheet. This is the
unramified covering of degree three.

\emph{Step 5: $B\setminus\Delta_B$ is connected.} Let two points of $B\setminus\Delta_B$ be given.
The complex affine line through them meets the convex bidisc $B$ in a convex planar domain, and the
discriminant restricted to it is a holomorphic function that does not vanish at the two points, so
its zeros there are isolated. The segment joining the points is compact, meets finitely many of
these zeros, and small arcs inside the line avoid them while staying in $B$. This gives a path in
$B\setminus\Delta_B$.
\end{proof}

Whenever finitely many further germs must be represented, $M$ and $B$ may be shrunk without losing
a sheet. Let the germs be holomorphic on a neighbourhood $N\subset M$ of the origin. Since $\pi$ is
proper, $\pi(M\setminus N)$ is closed in $B$, and it does not contain the origin, whose only preimage
is $(0,0)\in N$. A smaller bidisc $B'$ centred at the origin and disjoint from $\pi(M\setminus N)$
gives $M'=\pi^{-1}(B')\subset N$, and $\pi:M'\to B'$ is again proper, surjective, of degree three and,
by the argument of Step~3, with connected source. We always shrink in this way and keep the
notation $M$, $B$.

The covering defines the algebra
\begin{equation}\label{eq:coveringalgebra}
 \OO_B=\C\{t,x\},\qquad \cA_B=\C\{t,s\}\simeq\OO_B[S]/(W),
\end{equation}
where $\OO_B$ acts on $\cA_B$ by $\varphi\mapsto\varphi(t,X(t,s))$. It is a free $\OO_B$-module with basis $(1,s,s^2)$. Indeed, for $\phi\in\C\{t,s\}$, Weierstrass division of $\phi$, regarded as a
function of $(t,x,s)$, by $W$ gives $\phi=QW+\sum_{j<3}R_j(t,x)s^j$, and restricting to the graph,
where $W=0$, gives $\phi=\sum_jR_j(t,X)s^j$. If $\sum_jR_j(t,X)s^j=0$, the polynomial
$\sum_jR_j(t,x)S^j$ of degree less than three vanishes at the three distinct roots of $W(t,x,\cdot)$ for
$(t,x)\notin\Delta_B$, so all $R_j$ vanish off $\Delta_B$, hence everywhere. Traces and norms in
$\cA_B$ are those of the multiplication endomorphisms of this free module; base functions are always
pulled back by $\pi$.

\subsection{The tower of jets}\label{sec:jettower}
The lower jets are obtained by integration, never by differentiation. The physical derivative $D_x=J^{-1}\partial_s$,
defined on the regular part of the plane, is singular on the critical locus, but its inverse, the multiplication by $J$
followed by an integration in $s$ from the section, is regular: it is the integration $dx=J\,ds$ along the covering.
The forms of the first level are closed, and the rank-one condition on the top jets makes their restrictions to the
section vanish, so that their primitives can be taken to vanish there (\cref{prop:contact}); at each further level the
forms are closed because of the level above, and the vanishing of that level on the section does the same. For $m=3$
the tower is the triangle
\[
\begin{tikzcd}[column sep=1.3em,row sep=2.6em]
 V_0=\jj_{2,0} & & V_1=\jj_{2,1} & & V_2=\jj_{2,2} & & \text{rank one on }\Sigma_0\\
 & \jj_{1,0} \arrow[lu,"D_x"] \arrow[ru,"D_t"'] & & \jj_{1,1} \arrow[lu,"D_x"] \arrow[ru,"D_t"'] & & &
  \text{zero on }\Sigma_0\\
 & & \jj_{0,0}=U \arrow[lu,"D_x"] \arrow[ru,"D_t"'] & & & & \text{zero on }\Sigma_0
\end{tikzcd}
\]
in which each arrow up is a physical derivative, defined on the regular part of the plane, and the diamond commutes
because mixed derivatives are symmetric, which is the closedness of the forms used in the proof; the construction runs
downward, by the integrations \eqref{eq:jetintegral}.

\begin{proposition}[The tower of jets]\label{prop:jettower}
There is a unique family of germs $\jj_{k,j}\in\C\{t,s\}$, $0\leqslant j\leqslant k\leqslant m-1$, with
\begin{equation}\label{eq:jettower}
 \jj_{m-1,j}=V_j,\qquad d\jj_{k,j}=\jj_{k+1,j+1}\,dt+\jj_{k+1,j}\,dX\quad(k<m-1),
\end{equation}
\begin{equation}\label{eq:allzero}
 \jj_{k,j}(t,0)=0\qquad(0\leqslant j\leqslant k<m-1).
\end{equation}
For every local inverse $\iota:O\to M$ of $\pi$ over an open set $O\subset B\setminus\Delta_B$, the
function $u_\iota=\jj_{0,0}\circ\iota$ satisfies \eqref{eq:pde} on $O$, and
$\jj_{k,j}=(\partial_t^j\partial_x^{k-j}u_\iota)\circ\pi$ on $\iota(O)$. Moreover
$\jj_{0,0}(0,s)=\widehat f(s)$, and more generally $\jj_{k,0}(0,s)=f_k(s)$.
\end{proposition}

\begin{proof}
\emph{Level $m-2$.} By \cref{prop:contact}, the forms $\omega_j=V_{j+1}dt+V_jdX$ are closed and
their pullbacks to $\Sigma_0$ vanish; their primitives vanishing on $\Sigma_0$ are
$\jj_{m-2,j}=\int_0^sJV_j\,d\xi$.

\emph{Descending induction.} Suppose the levels $k+1$ and $k+2$ are constructed, with
$k<m-2$. The form $\jj_{k+1,j+1}\,dt+\jj_{k+1,j}\,dX$ is closed. Indeed, by \eqref{eq:jettower} at
level $k+1$,
\[
 \begin{aligned}
 d\bigl(\jj_{k+1,j+1}\,dt+\jj_{k+1,j}\,dX\bigr)
 &=d\jj_{k+1,j+1}\wedge dt+d\jj_{k+1,j}\wedge dX\\
 &=\bigl(\jj_{k+2,j+2}\,dt+\jj_{k+2,j+1}\,dX\bigr)\wedge dt\\
 &\quad+\bigl(\jj_{k+2,j+1}\,dt+\jj_{k+2,j}\,dX\bigr)\wedge dX\\
 &=\jj_{k+2,j+1}\,\bigl(dX\wedge dt+dt\wedge dX\bigr)=0,
 \end{aligned}
\]
since $dt\wedge dt=dX\wedge dX=0$. Its pullback to $\Sigma_0$ vanishes because both coefficients
vanish there by \eqref{eq:allzero} at level $k+1<m-1$. Hence it has a unique primitive vanishing on
$\Sigma_0$, namely
\begin{equation}\label{eq:jetintegral}
 \jj_{k,j}(t,s)=\int_0^sJ(t,\xi)\,\jj_{k+1,j}(t,\xi)\,d\xi ,
\end{equation}
by the computation in the proof of \cref{prop:contact}. Uniqueness at each level follows from the
vanishing on $\Sigma_0$.

\emph{Identification on the sheets.} On $\iota(O)$ the forms $dt,dX$ are a coframe, since
$J\neq0$, and for a function $G$ there $dG=(D_tG)\,dt+(D_xG)\,dX$ by \eqref{eq:physical}. Hence
\eqref{eq:jettower} says
\[
 D_x\jj_{k,j}=\jj_{k+1,j},\qquad D_t\jj_{k,j}=\jj_{k+1,j+1}\qquad(k<m-1).
\]
Since $D_x$ and $D_t$ are the lifts of $\partial_x$ and $\partial_t$, induction on $k$ from
$\jj_{0,0}=u_\iota\circ\pi$ shows that $\jj_{k,j}=(\partial_t^j\partial_x^{k-j}u_\iota)\circ\pi$ on
$\iota(O)$; in particular $V_0=(\partial_x^{m-1}u_\iota)\circ\pi$ and
$V_{m-1}=(\partial_t^{m-1}u_\iota)\circ\pi$. The lifted equation \eqref{eq:lifted2}, divided by
$J\neq0$, and \eqref{eq:physical} then give
\[
 (\partial_t^mu_\iota)\circ\pi=D_tV_{m-1}=V_0\,D_xV_0
 =\bigl((\partial_x^{m-1}u_\iota)\,\partial_x^mu_\iota\bigr)\circ\pi .
\]

\emph{The datum.} At $t=0$, $J(0,s)=3s^2$, so \eqref{eq:jetintegral} with $j=0$ reads
\[
 \jj_{k,0}(0,s)=\int_0^s3\xi^2\,\jj_{k+1,0}(0,\xi)\,d\xi ,
\]
which is integration with respect to $x=s^3$ from the point $s=0$. By \eqref{eq:liftedderivatives},
$f_k'(s)=3s^2f_{k+1}(s)$, and $f_k(0)=0$ for $k<m-1$, so that
$f_k(s)=\int_0^s3\xi^2f_{k+1}(\xi)\,d\xi$. Starting from $\jj_{m-1,0}(0,s)=v(0,s)=f_{m-1}(s)$,
descending induction gives $\jj_{k,0}(0,s)=f_k(s)$ for every $k$, and $\jj_{0,0}(0,s)=f_0(s)=\widehat f(s)$.
\end{proof}

In the language of \cref{sec:cartan}, the map $\Psi=(t,X,\jj_{k,j})$ is an integral surface of the
exterior differential system of \eqref{eq:pde}: equation \eqref{eq:jettower} says that $\Psi^*\theta_{k,j}=0$,
and the lifted system says that $\Psi^*\Omega_j=0$. We now collect what has been obtained.

\begin{theorem}[Ramified solutions for every transport parameter]\label{thm:ramified}
Let $\widehat f$ be an admissible datum of order $m$, $\lambda$ a root of $\lambda^m=\alpha$ and
$\mathfrak b\in\C\{t\}$. Put
$U=\jj_{0,0}$. Then $(\pi,U)$ is a ramified solution of \eqref{eq:pde} with initial datum $f$: on
the finite covering $\pi:M\to B$ of degree three with smooth connected source, every determination
$U\circ\iota$ over $B\setminus\Delta_B$ satisfies \eqref{eq:pde}, and $U(0,s)=\widehat f(s)$ on the
initial covering. All its physical jets of order at most $m-1$ have holomorphic lifts to $M$, those of
order less than $m-1$ vanish on the section $\Sigma_0=\{s=0\}$, and its jet of order $m-1$ satisfies
the rank-one condition there. The jets of order $m$ are singular on the critical curve: on every
sheet,
\begin{equation}\label{eq:pole}
 (\partial_x^mu)\circ\pi=\frac{v_s}{J},\qquad v_s(0,0)=\beta\neq0 .
\end{equation}
\end{theorem}

\begin{proof}
All assertions except the last were proved in \cref{prop:finite,prop:jettower,prop:return}. On a
sheet, $\partial_x^mu=D_xV_0=v_s/J$ by \eqref{eq:physical}, and $v_s(0,s)=f_{m-1}'(s)$ gives
$v_s(0,0)=\beta$.
\end{proof}

The numerator $v_s$ does not vanish near the origin, so every point of the critical curve carries a
genuine pole of the lift of $\partial_x^mu$: the branch locus $\Delta_B$ is the effective singular
locus of the multivalued solution. The solution exists at this stage for every $\mathfrak b$, but it
is described only by its normalization plane. The next section finds the cubic normal form of its covering and writes it as an iterated normalized primitive.

\section{The cubic normal form and the proof of \texorpdfstring{\cref{thm:main}}{Theorem A}}\label{sec:normalform}

The ramified solution of \cref{thm:ramified} lives on the normalization plane. To write it in the
form conjectured in \cite{Dutykh2025}, two things remain: a presentation of the covering by a
depressed cubic $z^3=pz+q$ whose generator vanishes exactly on the distinguished section, and the
identification of the solution with an iterated normalized primitive in the coordinates $(p,q)$.
The first is an algebraic correction of the generator given by Weierstrass preparation
(\cref{sec:depressed}); it works for every transport parameter, and the initial normalization
$p(0,x)=0$, $q(0,x)=x$ holds precisely when $\mathfrak b(0)=\nu/3$. The second uses the tower of
jets: the derivatives in $q$ of the solution of order at most $m-1$ are combinations of physical jets, hence
holomorphic, and those of order less than $m-1$ vanish on the section, which fixes all the constants of integration at
once
(\cref{sec:qderivatives}). We then prove \cref{thm:main} and its consequences for the conjectures
(\cref{sec:proofA}), work out an example with $m=3$, and give an explicit family of algebraic
solutions (\cref{sec:explicit}).

\subsection{A depressed cubic preserving the section}\label{sec:depressed}
\begin{lemma}[First jets of the Weierstrass coefficients]\label{lem:weierstrassjets}
The coefficients of the Weierstrass polynomial \eqref{eq:weierstrass} satisfy
\[
 \partial_t\alpha_0(0,0)=-\lambda,\qquad \partial_t\alpha_1(0,0)=-\mu,\qquad
 \partial_t\alpha_2(0,0)=3\,\mathfrak b(0)-\nu .
\]
\end{lemma}

\begin{proof}
\emph{Step 1: the initial velocity of the projection.} By \eqref{eq:chart} at $t=0$, where
$J(0,s)=3s^2$ and $v(0,s)=f_{m-1}(s)$, and by \eqref{eq:rootjet},
\[
 X_t(0,s)=-a\bigl(f_{m-1}(s)\bigr)+3\,\mathfrak b(0)\,s^2=-\lambda-\mu s+\bigl(3\mathfrak b(0)-\nu\bigr)s^2+O(s^3),
\]
which is \eqref{eq:Xtinitial}.

\emph{Step 2: the same velocity from the preparation.} The identity \eqref{eq:weierstrass} holds for
all $(t,x,s)$ near the origin. Differentiating it with respect to $t$ at fixed $(x,s)$ gives
\[
 X_t(t,s)=\partial_tE_W(t,x,s)\,W(t,x,s)
 +E_W(t,x,s)\bigl(\partial_t\alpha_2(t,x)\,s^2+\partial_t\alpha_1(t,x)\,s+\partial_t\alpha_0(t,x)\bigr).
\]
At $(t,x)=(0,0)$, \eqref{eq:weierstrassinitial} gives $E_W(0,0,s)=1$ and $W(0,0,s)=s^3$, hence
\[
 X_t(0,s)=\partial_tE_W(0,0,s)\,s^3+\partial_t\alpha_2(0,0)\,s^2+\partial_t\alpha_1(0,0)\,s+\partial_t\alpha_0(0,0).
\]

\emph{Step 3: comparison.} The first term of the last expression is $O(s^3)$. Comparing the
coefficients of $1$, $s$ and $s^2$ in the two expressions of $X_t(0,s)$ gives the three values of
the lemma.
\end{proof}

In the algebra $\cA_B$ of \eqref{eq:coveringalgebra} put
\begin{equation}\label{eq:PQ}
 \zeta=s+\frac{\alpha_2}{3},\qquad
 P=\frac{\alpha_2^2}{3}-\alpha_1,\qquad
 Q=-\alpha_0+\frac{\alpha_1\alpha_2}{3}-\frac{2\alpha_2^3}{27},
\end{equation}
with the base coefficients pulled back by $\pi$. Substituting $s=\zeta-\alpha_2/3$ into $W$ and
expanding, the terms in $\zeta^2$ cancel, since $-\alpha_2\zeta^2+\alpha_2\zeta^2=0$, and
\[
 \begin{aligned}
 W&=\Bigl(\zeta-\frac{\alpha_2}3\Bigr)^3+\alpha_2\Bigl(\zeta-\frac{\alpha_2}3\Bigr)^2+\alpha_1\Bigl(\zeta-\frac{\alpha_2}3\Bigr)+\alpha_0\\
 &=\zeta^3+\Bigl(\alpha_1-\frac{\alpha_2^2}3\Bigr)\zeta+\Bigl(\alpha_0-\frac{\alpha_1\alpha_2}3+\frac{2\alpha_2^3}{27}\Bigr)
 =\zeta^3-P\zeta-Q .
 \end{aligned}
\]
Since $W=0$ on the graph $x=X(t,s)$, that is in $\cA_B$, one has $\zeta^3=P\zeta+Q$. The translation
preserves the basis of $\cA_B$: the family $(1,\zeta,\zeta^2)=(1,\,s+\alpha_2/3,\,s^2+\frac23\alpha_2s+\alpha_2^2/9)$
is obtained from $(1,s,s^2)$ by a unitriangular matrix with entries in $\OO_B$. By
\eqref{eq:weierstrassinitial}, $\alpha_1(0,x)=\alpha_2(0,x)=0$ and $\alpha_0(0,x)=-x$, so that $P(0,x)=0$
and $Q(0,x)=x$. Differentiating \eqref{eq:PQ} in $t$ at the origin, where $\alpha_1$ and $\alpha_2$
vanish, every term containing a factor $\alpha_1$ or $\alpha_2$ drops, and \cref{lem:weierstrassjets} gives
$P_t(0,0)=-\partial_t\alpha_1(0,0)=\mu$ and $Q_t(0,0)=-\partial_t\alpha_0(0,0)=\lambda$. Altogether
\begin{equation}\label{eq:PQdata}
 P(0,x)=0,\quad Q(0,x)=x,\quad P_t(0,0)=\mu,\quad Q_t(0,0)=\lambda .
\end{equation}
Traces are taken in the free $\OO_B$-module $\cA_B$. In the basis $(1,\zeta,\zeta^2)$, multiplication
by $\zeta$ sends $1\mapsto\zeta$, $\zeta\mapsto\zeta^2$, $\zeta^2\mapsto\zeta^3=Q+P\zeta$, and multiplication by
$\zeta^2$ sends $1\mapsto\zeta^2$, $\zeta\mapsto Q+P\zeta$, $\zeta^2\mapsto\zeta^4=Q\zeta+P\zeta^2$; their matrices
\[
 \begin{pmatrix}0&0&Q\\1&0&P\\0&1&0\end{pmatrix},\qquad
 \begin{pmatrix}0&Q&0\\0&P&Q\\1&0&P\end{pmatrix}
\]
give
\begin{equation}\label{eq:zetatraces}
 \Tr1=3,\qquad \Tr\zeta=0,\qquad \Tr\zeta^2=2P,\qquad \Tr\bigl(c_0+c_1\zeta+c_2\zeta^2\bigr)=3c_0+2P\,c_2
\end{equation}
for $c_0,c_1,c_2\in\OO_B$. The generator $\zeta$ thus has trace zero, but in general it does not
vanish on the section $s=0$. Put
\begin{equation}\label{eq:deltadef}
 \delta(t)=\zeta(t,0)=\frac13\,\alpha_2\bigl(t,\chi(t)\bigr),\qquad P_\Sigma(t)=P\bigl(t,\chi(t)\bigr),
\end{equation}
the values on the section and on its image $\Gamma_0$.

The correction of $\zeta$ is dictated by these traces. The obvious candidate $\zeta-\delta(t)$ vanishes on the section,
but its trace is $-3\delta$, and the cubic it satisfies is not depressed. By \eqref{eq:zetatraces}, the elements of
trace zero are the combinations of $\zeta$ and $\zeta^2-\frac23P$ with coefficients in $\OO_B$, and on the section the
second one takes the value $\delta^2-\frac23P_\Sigma=-\frac23\mu t+O(t^2)$, which does not vanish for small $t\neq0$. A multiple
$\ealg(t)$ of it, with a coefficient depending on $t$ alone because the section is parametrized by $t$, can therefore
cancel $\delta$. This is the simplest correction, not the only one: the product of $z$ by a unit of $\OO_B$ also has
trace zero, vanishes exactly on the section and satisfies a depressed cubic. The quotient that defines
$\ealg$ is of the form $0/0$ at $t=0$, both functions vanishing because the section starts at the vertex, and it is
holomorphic because its denominator has the nonzero slope $-\frac23\mu$.

\begin{lemma}[A holomorphic correction]\label{lem:sectioncorrection}
One has $\delta(t)=(\mathfrak b(0)-\nu/3)\,t+O(t^2)$ and $P_\Sigma(t)=\mu t+O(t^2)$. The quotient
\begin{equation}\label{eq:ealg}
 \ealg(t)=-\frac{\delta(t)}{\delta(t)^2-\frac23P_\Sigma(t)}
\end{equation}
extends holomorphically to $t=0$, with
\begin{equation}\label{eq:ealgzero}
 \ealg(0)=\frac{3}{2\mu}\Bigl(\mathfrak b(0)-\frac\nu3\Bigr).
\end{equation}
\end{lemma}

\begin{proof}
\emph{Step 1: the values on the section.} Since $\alpha_2(0,x)=0$ for every $x$, also
$\partial_x\alpha_2(0,0)=0$, and $\chi(0)=0$. The chain rule and \cref{lem:weierstrassjets} give
$\delta(0)=\frac13\alpha_2(0,0)=0$ and
\[
 \delta'(0)=\frac13\bigl(\partial_t\alpha_2(0,0)+\partial_x\alpha_2(0,0)\,\chi'(0)\bigr)=\frac13\,\partial_t\alpha_2(0,0)
 =\mathfrak b(0)-\frac\nu3 .
\]
In the same way $P(0,x)=0$ gives $P_x(0,0)=0$, so that $P_\Sigma(0)=0$ and, by \eqref{eq:PQdata},
$P_\Sigma'(0)=P_t(0,0)+P_x(0,0)\,\chi'(0)=\mu$.

\emph{Step 2: division by $t$.} A germ of one variable vanishing at $0$ is $t$ times a germ. Write
$\delta(t)=t\,\delta_1(t)$ and $P_\Sigma(t)=t\,P_1(t)$ with $\delta_1,P_1\in\C\{t\}$, $\delta_1(0)=\mathfrak b(0)-\nu/3$
and $P_1(0)=\mu$. Then
\[
 \delta^2-\frac23P_\Sigma=t\Bigl(t\,\delta_1^2-\frac23P_1\Bigr),
\]
and the second factor takes the value $-\frac23\mu\neq0$ at $t=0$, so it is a unit of $\C\{t\}$.
Hence
\[
 \ealg=-\frac{t\,\delta_1}{t\bigl(t\,\delta_1^2-\frac23P_1\bigr)}=-\frac{\delta_1}{t\,\delta_1^2-\frac23P_1}
\]
is holomorphic, and at $t=0$ it equals $-\delta_1(0)/(-\frac23\mu)=\frac3{2\mu}(\mathfrak b(0)-\frac\nu3)$, which is
\eqref{eq:ealgzero}.
\end{proof}

Define the corrected generator
\begin{equation}\label{eq:znew}
 \boxed{\ z=\zeta+\ealg(t)\Bigl(\zeta^2-\frac23P\Bigr)\in\cA_B .\ }
\end{equation}
On the section $\zeta(t,0)=\delta(t)$ and $P(t,X(t,0))=P_\Sigma(t)$, so that
$z(t,0)=\delta+\ealg\,(\delta^2-\frac23P_\Sigma)=\delta-\delta=0$, by \eqref{eq:ealg}. By \eqref{eq:zetatraces},
\[
 \Tr z=\Tr\zeta+\ealg\Bigl(\Tr\zeta^2-\frac23P\,\Tr1\Bigr)=0+\ealg\,(2P-2P)=0 .
\]
Reducing the powers of $\zeta$ by $\zeta^3=P\zeta+Q$ and $\zeta^4=Q\zeta+P\zeta^2$, one finds
\[
 \begin{aligned}
 z^2&=\Bigl(2\ealg Q+\frac49\ealg^2P^2\Bigr)+\Bigl(\frac23\ealg P+\ealg^2Q\Bigr)\zeta+\Bigl(1-\frac13\ealg^2P\Bigr)\zeta^2,\\
 z^3&=\Bigl(Q-\ealg^2PQ+\ealg^3\Bigl(Q^2-\frac8{27}P^3\Bigr)\Bigr)+\Bigl(P+3\ealg Q+\frac13\ealg^2P^2\Bigr)\zeta\\
 &\quad+\Bigl(\ealg P+3\ealg^2Q+\frac13\ealg^3P^2\Bigr)\zeta^2 ,
 \end{aligned}
\]
and the trace rule \eqref{eq:zetatraces} gives
\[
 \Tr z^2=2P+6\ealg Q+\frac23\ealg^2P^2,\qquad
 \Tr z^3=3Q+2\ealg P^2+3\ealg^2PQ+3\ealg^3\Bigl(Q^2-\frac2{27}P^3\Bigr).
\]
For an endomorphism $N$ of a free module of rank three, Newton's identities express the
characteristic polynomial $\det(\sigma\Id-N)=\sigma^3-e_1\sigma^2+e_2\sigma-e_3$ through the traces:
\[
 e_1=\Tr N,\qquad e_2=\frac12\Bigl((\Tr N)^2-\Tr N^2\Bigr),\qquad
 e_3=\frac16\Bigl((\Tr N)^3-3\,\Tr N\,\Tr N^2+2\,\Tr N^3\Bigr).
\]
For the multiplication $N$ by $z$ one has
$\Tr N=0$, so the characteristic polynomial is $\sigma^3-p\sigma-q$ with $p=\frac12\Tr z^2$ and
$q=\frac13\Tr z^3$, that is,
\begin{align}
 p&=P+3\ealg Q+\frac13\ealg^2P^2,\label{eq:pnew}\\
 q&=Q+\frac23\ealg P^2+\ealg^2PQ+\ealg^3\Bigl(Q^2-\frac{2}{27}P^3\Bigr).\label{eq:qnew}
\end{align}
By the Cayley--Hamilton theorem $N^3-pN-q\Id=0$, and applying this endomorphism to the element $1$,
which $N^k$ sends to $z^k$, gives $z^3=pz+q$ in $\cA_B$.

\begin{lemma}[The cubic normal form]\label{lem:cubic}
For every transport parameter $\mathfrak b$ the following holds.
\begin{enumerate}[label=(\roman*),leftmargin=2.2em]
\item The triple $(1,z,z^2)$ is an $\OO_B$-basis of $\cA_B$, and $z^3=pz+q$ with $p,q\in\C\{t,x\}$ given by
\eqref{eq:pnew}--\eqref{eq:qnew}.
\item The ideals $(z)$ and $(s)$ of $\C\{t,s\}$ are equal: $z$ vanishes exactly on $\Sigma_0$.
\item The functions $(p,q)$ are coordinates on the base; more precisely
$\det\partial(p,q)/\partial(t,x)(0,0)=\mu$. The map $\Theta=(p\circ\pi,z)$ is a coordinate system on
the normalization plane, and $\pi_{\rm cub}\circ\Theta=\Phi\circ\pi$, where $\Phi=(p,q)$ and
$\pi_{\rm cub}(p,z)=(p,z^3-pz)$.
\item The branch locus is $\Delta_B=\{(t,x):4p(t,x)^3=27q(t,x)^2\}$, an ordinary cusp in the
coordinates $(p,q)$.
\item The initial normalization
\begin{equation}\label{eq:pqdata}
 p(0,x)=0,\qquad q(0,x)=x,\qquad z(0,s)=s
\end{equation}
holds if and only if $\mathfrak b(0)=\nu/3$, and then $p_t(0,0)=\mu$ and $q_t(0,0)=\lambda$.
\end{enumerate}
\end{lemma}

\begin{proof}
\emph{(i) The basis.} By \eqref{eq:znew} and the reduction of $z^2$ above, the coordinates of
$(1,z,z^2)$ in the basis $(1,\zeta,\zeta^2)$ are the columns of
\[
 C=\begin{pmatrix}
 1&-\frac23\ealg P&2\ealg Q+\frac49\ealg^2P^2\\
 0&1&\frac23\ealg P+\ealg^2Q\\
 0&\ealg&1-\frac13\ealg^2P
 \end{pmatrix}.
\]
Expanding along the first column,
\[
 \det C=\Bigl(1-\frac13\ealg^2P\Bigr)-\ealg\Bigl(\frac23\ealg P+\ealg^2Q\Bigr)=1-\ealg^2P-\ealg^3Q .
\]
Since $P$ and $Q$ vanish at the origin, $\det C$ equals one there and is a unit of $\OO_B$, whatever
the value of $\ealg(0)$. A square matrix over a commutative ring whose determinant is a unit is
invertible, its inverse being the adjugate divided by the determinant; hence $(1,z,z^2)$ is again an
$\OO_B$-basis of $\cA_B$. The relation $z^3=pz+q$, with $p$ and $q$ given by
\eqref{eq:pnew}--\eqref{eq:qnew}, was obtained above from the Cayley--Hamilton theorem.

\emph{(ii) The zero set of $z$.} Since $z(t,0)=0$ for every $t$, Hadamard's lemma in $s$ at fixed $t$
gives $z(t,s)=s\,w(t,s)$ with $w(t,s)=\int_0^1z_s(t,\theta s)\,d\theta$ holomorphic and
$w(0,0)=z_s(0,0)$. By \eqref{eq:PQ}, $\zeta=s+\frac13\alpha_2(t,X)$, so that
$\zeta_s=1+\frac13(\partial_x\alpha_2)(t,X)\,J$ and $\partial_s(P\circ\pi)=P_x(t,X)\,J$; at the origin $J=0$ and
$\zeta=0$, hence $\zeta_s(0,0)=1$ and $\partial_s(P\circ\pi)(0,0)=0$. Differentiating \eqref{eq:znew} in $s$,
\[
 z_s(0,0)=\zeta_s(0,0)+\ealg(0)\Bigl(2\,\zeta(0,0)\,\zeta_s(0,0)-\frac23\,\partial_s(P\circ\pi)(0,0)\Bigr)=1 .
\]
Thus $w$ is a unit, the ideals $(z)$ and $(s)$ coincide, and near the origin $z$ vanishes exactly on
$\Sigma_0=\{s=0\}$.

\emph{(iii) The coordinates.} By \eqref{eq:qnew},
$q-Q=\frac23\ealg P^2+\ealg^2PQ+\ealg^3\bigl(Q^2-\frac2{27}P^3\bigr)$ is a sum of terms each containing at
least two factors among $P$ and $Q$, which vanish at the origin; hence $q-Q\in\mathfrak m_B^2$, where
$\mathfrak m_B=(t,x)$. By \eqref{eq:pnew},
\[
 p-P-3\ealg(0)\,Q=3\bigl(\ealg-\ealg(0)\bigr)Q+\frac13\ealg^2P^2 ,
\]
and $\ealg-\ealg(0)\in(t)\subset\mathfrak m_B$, so $p-P-3\ealg(0)Q\in\mathfrak m_B^2$. The differentials of $p$ and $q$ at the origin are therefore those of
$P+3\ealg(0)Q$ and of $Q$. By \eqref{eq:PQdata}, $\nabla Q(0,0)=(Q_t,Q_x)(0,0)=(\lambda,1)$, because
$Q(0,x)=x$, and $\nabla P(0,0)=(\mu,0)$, because $P(0,x)=0$. Hence
\[
 \frac{\partial(p,q)}{\partial(t,x)}(0,0)=\begin{pmatrix}\mu+3\ealg(0)\lambda&3\ealg(0)\\ \lambda&1\end{pmatrix},
 \qquad\det=\mu+3\ealg(0)\lambda-3\ealg(0)\lambda=\mu\neq0 ,
\]
and the inverse function theorem makes $(p,q)$ coordinates near the origin of the base. For $\Theta$,
use $X_t(0,0)=-\lambda$, by \eqref{eq:Xtinitial}, and $J(0,0)=0$: at the origin
\[
 \partial_t(p\circ\pi)=p_t+p_x\,X_t=\mu+3\ealg(0)\lambda-3\ealg(0)\lambda=\mu,\qquad
 \partial_s(p\circ\pi)=p_x\,J=0,
\]
while $z_t(0,0)=0$, because $z(t,0)=0$ for every $t$, and $z_s(0,0)=1$ by~(ii). Hence
$D\Theta(0,0)=\bigl(\begin{smallmatrix}\mu&0\\0&1\end{smallmatrix}\bigr)$, with determinant $\mu\neq0$, and $\Theta$ is
a local biholomorphism. On the normalization plane $z^3=(p\circ\pi)\,z+q\circ\pi$ by~(i), that is,
$\pi_{\rm cub}(\Theta)=(p\circ\pi,\,z^3-(p\circ\pi)z)=(p\circ\pi,\,q\circ\pi)=\Phi\circ\pi$. By the inverse function
theorem $\Theta$ is injective on a neighbourhood of the origin, and by the shrinking argument following
\cref{prop:finite} we may assume that $M$ lies in it.

\emph{(iv) The branch locus.} The chain rule applied to $\pi_{\rm cub}\circ\Theta=\Phi\circ\pi$ gives
$D\pi_{\rm cub}(\Theta)\,D\Theta=D\Phi(\pi)\,D\pi$. The Jacobian determinant of $\pi_{\rm cub}(p,z)=(p,z^3-pz)$
is $\det\bigl(\begin{smallmatrix}1&0\\-z&3z^2-p\end{smallmatrix}\bigr)=3z^2-p$, and that of $\pi$ is $J$, so
\begin{equation}\label{eq:criticalchange}
 \bigl(3z^2-p\circ\pi\bigr)\det D\Theta=\bigl(\det D\Phi\circ\pi\bigr)\,J .
\end{equation}
Both $\det D\Theta$ and $\det D\Phi\circ\pi$ equal $\mu\neq0$ at the origin, so they are units, and the
critical locus $\{J=0\}$ of $\pi$ is the critical locus $\{3z^2=p\circ\pi\}$ of $\pi_{\rm cub}$, read in
the coordinates $\Theta$. The branch locus $\Delta_B=\pi(\{J=0\})$ is therefore the inverse image under
$\Phi$ of the set of points $(p,q)$ over which $z^3-pz-q$ has a multiple root. A multiple root $z$
satisfies $z^3-pz-q=0$ and $3z^2-p=0$, hence $p=3z^2$, $q=z^3-pz=-2z^3$ and
$4p^3-27q^2=108z^6-108z^6=0$; conversely, $4p^3-27q^2$ is the discriminant of $z^3-pz-q$, and its
vanishing gives a multiple root. Hence $\Delta_B=\{4p^3=27q^2\}$, the image of
$w\mapsto(3w^2,-2w^3)$, an ordinary cusp in the coordinates $(p,q)$.

\emph{(v) The initial normalization.} At $t=0$, \eqref{eq:PQdata} gives $P(0,x)=0$ and $Q(0,x)=x$, and
$\zeta(0,s)=s$ because $\alpha_2(0,x)=0$. Substituting in \eqref{eq:pnew}, \eqref{eq:qnew} and
\eqref{eq:znew},
\[
 p(0,x)=3\ealg(0)\,x,\qquad q(0,x)=x+\ealg(0)^3x^2,\qquad z(0,s)=s+\ealg(0)\,s^2 .
\]
If $\ealg(0)=0$ the three identities \eqref{eq:pqdata} hold, and if the first one holds then
$\ealg(0)=0$. By \eqref{eq:ealgzero}, $\ealg(0)=0$ exactly when $\mathfrak b(0)=\nu/3$. In that case the
Jacobian matrix of~(iii) is $\bigl(\begin{smallmatrix}\mu&0\\\lambda&1\end{smallmatrix}\bigr)$, that is,
$p_t(0,0)=\mu$, $p_x(0,0)=0$, $q_t(0,0)=\lambda$ and $q_x(0,0)=1$.
\end{proof}

The correction \eqref{eq:znew} thus exists for every germ $\mathfrak b$, and the only effect of the
normalized choice $\mathfrak b(0)=\nu/3$ is $\ealg(0)=0$. The change of generator changes neither the solution nor the
covering; it changes the presentation of the covering, and makes the curve $z=0$, on which the
primitives will be normalized, coincide with the section on which the lower jets vanish.

Part~(iii) of the lemma says that the square
\[
\begin{tikzcd}[column sep=6em,row sep=3.2em]
 (\C^2_{t,s},0) \arrow[r,"{\Theta=(p\circ\pi,\,z)}"] \arrow[d,"\pi"'] & (\C^2_{p,z},0) \arrow[d,"\pi_{\rm cub}"] \\
 (\C^2_{t,x},0) \arrow[r,"{\Phi=(p,q)}"'] & (\C^2_{p,q},0)
\end{tikzcd}
\]
commutes, with biholomorphisms $\Theta$ and $\Phi$ near the origin, and part~(ii) that $\Theta$ sends the section
$\Sigma_0$ onto the curve $z=0$. Up to these changes of coordinates, the projection of the normalization plane is
therefore the cusp map $\pi_{\rm cub}(p,z)=(p,z^3-pz)$ of \cref{sec:primitives}, the algebra $\cA_B$ over $\OO_B$ is
the algebra $\cA=\C\{p,z\}$ over $\OO=\C\{p,q\}$, and the section is the curve on which the normalized primitives
vanish. This is why the algebra of \cref{sec:primitives}, developed on the model surface, applies to the solution. The
image $\Gamma_0$ of the section is the curve $q=0$, and the inverse image of $\Gamma_0$ has a second component, the
curve $z^2=p\circ\pi$, which carries no condition. \Cref{fig:geometry} shows the two planes of the construction for the
explicit solutions.

\subsection{The derivatives in \texorpdfstring{$q$}{q} and the normalization of the primitives}\label{sec:qderivatives}
Let $(T,\mathcal Y)$ denote the inverse of the base coordinates, $(t,x)=(T(p,q),\mathcal Y(p,q))$.
On a regular sheet, the derivation $\partial_q$ at fixed $p$ is $T_q\partial_t+\mathcal Y_q\partial_x$.
Iterating $(3z^2-p)^{-1}\partial_z$ could introduce poles on the critical locus, so we compute the
iterated derivatives from the tower of jets instead.

\begin{lemma}[Iterated derivatives in $q$]\label{lem:qcoefficients}
For every $r\geqslant0$ there are germs $\varphi^{(r)}_{k,j}\in\C\{p,q\}$, $0\leqslant j\leqslant k\leqslant r$,
depending only on $(T,\mathcal Y)$, such that for every holomorphic function $u$ on an open set of the
base
\begin{equation}\label{eq:qoperator}
 \partial_q^r\bigl[u\circ(T,\mathcal Y)\bigr]
 =\sum_{0\leqslant j\leqslant k\leqslant r}\varphi^{(r)}_{k,j}\,\bigl(\partial_t^j\partial_x^{k-j}u\bigr)\circ(T,\mathcal Y).
\end{equation}
The coefficients of the top order are $\varphi^{(r)}_{r,j}=\binom rjT_q^{\,j}\mathcal Y_q^{\,r-j}$,
and $\varphi^{(r)}_{0,0}=0$ for $r\geqslant1$.
\end{lemma}

\begin{proof}
\emph{The chain rule.} Write $u_{k,j}=(\partial_t^j\partial_x^{k-j}u)\circ(T,\mathcal Y)$. Since
$\partial_q$ at fixed $p$ is $T_q\partial_t+\mathcal Y_q\partial_x$,
\[
 \partial_qu_{k,j}=T_q\,u_{k+1,j+1}+\mathcal Y_q\,u_{k+1,j}.
\]

\emph{Induction on $r$.} Put $\varphi^{(0)}_{0,0}=1$, which gives \eqref{eq:qoperator} for $r=0$,
and agree that $\varphi^{(r)}_{k,j}=0$ unless $0\leqslant j\leqslant k\leqslant r$. If
\eqref{eq:qoperator} holds at stage $r$, differentiating it in $q$ and using the chain rule gives
\[
 \partial_q^{r+1}\bigl[u\circ(T,\mathcal Y)\bigr]
 =\sum_{j\leqslant k\leqslant r}\Bigl(\bigl(\partial_q\varphi^{(r)}_{k,j}\bigr)u_{k,j}
 +\varphi^{(r)}_{k,j}\,T_q\,u_{k+1,j+1}+\varphi^{(r)}_{k,j}\,\mathcal Y_q\,u_{k+1,j}\Bigr).
\]
Shifting the indices in the last two sums and collecting the coefficient of $u_{k,j}$ gives
\eqref{eq:qoperator} at stage $r+1$ with
\begin{equation}\label{eq:qcoefficientrec}
 \varphi^{(r+1)}_{k,j}=\partial_q\varphi^{(r)}_{k,j}+T_q\,\varphi^{(r)}_{k-1,j-1}+\mathcal Y_q\,\varphi^{(r)}_{k-1,j},
\end{equation}
which are holomorphic germs depending only on $(T,\mathcal Y)$, not on $u$.

\emph{The top and bottom coefficients.} For $k=r+1$ the first term of \eqref{eq:qcoefficientrec}
vanishes, and if $\varphi^{(r)}_{r,j}=\binom rjT_q^{\,j}\mathcal Y_q^{\,r-j}$, then
\[
 \varphi^{(r+1)}_{r+1,j}=T_q\binom r{j-1}T_q^{\,j-1}\mathcal Y_q^{\,r-j+1}+\mathcal Y_q\binom rjT_q^{\,j}\mathcal Y_q^{\,r-j}
 =\binom{r+1}{j}T_q^{\,j}\mathcal Y_q^{\,r+1-j}
\]
by Pascal's rule. For $k=0$ only the first term remains, so $\varphi^{(r+1)}_{0,0}=\partial_q\varphi^{(r)}_{0,0}$,
and $\varphi^{(r)}_{0,0}=\partial_q^r1=0$ for $r\geqslant1$.
\end{proof}

Applied to the lifted solution, the formula \eqref{eq:qoperator} involves only physical jets of order at most $r$,
which are holomorphic on the normalization plane when $r\leqslant m-1$ (\cref{prop:jettower}): the derivatives of the
solution in $q$ are therefore holomorphic up to the order $m-1$, and the lower ones inherit the vanishing on the section.

\begin{proposition}[Holomorphic derivatives and their vanishing on the section]\label{prop:qholomorphic}
Write the lifted solution $U=\jj_{0,0}$ in the coordinates $(p,z)$ of \cref{lem:cubic}. For
$0\leqslant r\leqslant m-1$ the function $\partial_q^rU=((3z^2-p)^{-1}\partial_z)^rU$, defined on the
regular locus, extends holomorphically to the normalization plane; call $G_r$ the extension. For
$r<m-1$, $G_r(p,0)=0$.
\end{proposition}

\begin{proof}
\emph{A holomorphic candidate.} Define on all of $M$
\begin{equation}\label{eq:Gj}
 G_r=\sum_{0\leqslant j\leqslant k\leqslant r}\varphi^{(r)}_{k,j}(p\circ\pi,q\circ\pi)\,\jj_{k,j},
 \qquad 0\leqslant r\leqslant m-1,
\end{equation}
which is holomorphic, including on the critical locus, since every term is.

\emph{Identification.} On a regular sheet, with a local inverse $\iota$ of $\pi$ and the branch
$u_\iota=U\circ\iota$, put $g_\iota=u_\iota\circ(T,\mathcal Y)$, the branch written in the coordinates
$(p,q)$. On the corresponding sheet of the cubic surface $U(p,z)=g_\iota(p,z^3-pz)$, and
differentiating at fixed $p$ gives
\[
 \partial_zU=(3z^2-p)\,(\partial_qg_\iota)(p,z^3-pz),\qquad\text{so}\qquad
 \Bigl(\frac{1}{3z^2-p}\,\partial_z\Bigr)^rU=(\partial_q^rg_\iota)(p,z^3-pz)
\]
by induction on $r$, since $3z^2-p\neq0$ on a regular sheet. By \cref{lem:qcoefficients} with
$u=u_\iota$, and by \cref{prop:jettower}, which identifies $(\partial_t^j\partial_x^{k-j}u_\iota)\circ\pi$
with $\jj_{k,j}$, the right-hand side is \eqref{eq:Gj}. The regular sheets cover a dense open set, so
the holomorphic extension is unique.

\emph{Vanishing.} If $r<m-1$, every jet in \eqref{eq:Gj} has order $k\leqslant r<m-1$ and vanishes on
$s=0$ by \eqref{eq:allzero}, so $G_r$ vanishes on the section. By \cref{lem:cubic}~(ii) the section
$s=0$ is the curve $z=0$, and along it $p$ is a coordinate: at $t=0$ one has
$\frac{d}{dt}p(t,\chi(t))=p_t+p_x\chi'=\mu+3\ealg(0)\lambda-3\ealg(0)\lambda=\mu\neq0$, by \cref{lem:cubic}~(iii) and
$\chi'(0)=-\lambda$. Hence $G_r(p,0)=0$ for all small $p$.
\end{proof}

The number of holomorphic derivatives is optimal, for every transport parameter. To see it,
evaluate $G_{m-1}$ and its derivative at the origin. Differentiating the identity
$q(T(p,q),\mathcal Y(p,q))=q$ in $q$ at fixed $p$ gives $q_t\,T_q+q_x\,\mathcal Y_q=1$, and at the origin
$q_t=\lambda$ and $q_x=1$ by the Jacobian matrix of \cref{lem:cubic}~(iii); hence
\[
 \mathcal Y_q(0,0)+\lambda\,T_q(0,0)=1 .
\]
In \eqref{eq:Gj} with $r=m-1$, the jets of order $k<m-1$ vanish on $s=0$, by \eqref{eq:allzero}, and so do
their derivatives in $s$ at the origin, since $\partial_s\jj_{k,j}=J\,\jj_{k+1,j}$ and $J(0,0)=0$. The
coefficients $\varphi^{(m-1)}_{k,j}(p\circ\pi,q\circ\pi)$ have zero derivative in $s$ at the origin, since
$\partial_s(p\circ\pi)=p_xJ$ and $\partial_s(q\circ\pi)=q_xJ$ vanish there. Only the top terms remain, with
$V_j(0,0)=\lambda^{m+j}$ by \cref{prop:boundary} and $\partial_sV_j(0,0)=\lambda^j\beta$ by
\cref{prop:criticalcharacteristic}, the origin being a critical point. By \cref{lem:qcoefficients} and the
binomial formula,
\[
 G_{m-1}(0,0)=\sum_{j=0}^{m-1}\binom{m-1}jT_q^{\,j}\mathcal Y_q^{\,m-1-j}\lambda^{m+j}=\lambda^m\bigl(\mathcal Y_q+\lambda T_q\bigr)^{m-1}=\alpha,
\]
\[
 \partial_sG_{m-1}(0,0)=\sum_{j=0}^{m-1}\binom{m-1}jT_q^{\,j}\mathcal Y_q^{\,m-1-j}\lambda^j\beta=\beta\bigl(\mathcal Y_q+\lambda T_q\bigr)^{m-1}=\beta .
\]
At the origin $D\Theta=\bigl(\begin{smallmatrix}\mu&0\\0&1\end{smallmatrix}\bigr)$, by \cref{lem:cubic}~(iii), so the
derivation $\partial_z$ at fixed $p$ is $\partial_s$ there, and $\partial_zG_{m-1}(0,0)=\beta\neq0$. On the
regular locus $\partial_q^mU=(3z^2-p)^{-1}\partial_zG_{m-1}$; near the origin the numerator is close to
$\beta$, while the denominator vanishes at the origin and takes arbitrarily small nonzero values on the
regular locus. This quotient is therefore unbounded near the origin: the derivative of order $m$ in $q$
does not extend, in agreement with \eqref{eq:pole}.

For $r<m-1$, on the regular locus $G_{r+1}=\partial_qG_r=(3z^2-p)^{-1}\partial_zG_r$, by the definition of
the $G_r$ as the extensions of $\partial_q^rU$ and by \eqref{eq:dq}; thus $\partial_zG_r=(3z^2-p)\,G_{r+1}$
there. Both sides are holomorphic on the normalization plane and agree on the dense regular locus, so
the identity holds everywhere. The two functions $G_r$ and $I\,G_{r+1}$ then have the same derivative
$G_{r+1}$ in $q$ on the regular locus, and both vanish on $z=0$, the first by
\cref{prop:qholomorphic}, since $r<m-1$, and the second by \cref{def:primitive}. By \cref{lem:uniqueness}
they are equal:
\begin{equation}\label{eq:iterateI}
 G_r=I\,G_{r+1}\quad(0\leqslant r<m-1),\qquad\text{hence}\qquad \boxed{\ U=G_0=I^{m-1}G_{m-1}.\ }
\end{equation}
No function of $p$ is added at any of the $m-1$ integrations: each constant of integration is zero
because each $G_r$ with $r<m-1$ vanishes on the section. Finally, $(1,z,z^2)$ is a basis of $\cA_B$
over $\OO_B=\C\{t,x\}$ by \cref{lem:cubic}~(i), and $\C\{t,x\}=\C\{p,q\}$ by \cref{lem:cubic}~(iii), so
\begin{equation}\label{eq:amplitudes}
 G_{m-1}=A_0(p,q)+A_1(p,q)\,z+A_2(p,q)\,z^2
\end{equation}
with unique $A_j\in\C\{p,q\}$.

\subsection{Proof of \texorpdfstring{\cref{thm:main}}{Theorem A} and the conjectures of \texorpdfstring{\cite{Dutykh2025}}{[DL]}}\label{sec:proofA}
The first four steps of the proof assemble what has been built. The monodromy then comes from two model loops: on
the initial line, where the cubic is $z^3=x$, a turn around $x=0$ permutes the three roots cyclically, and near a point
of the cusp other than its vertex, where two roots meet like $w_0\pm(3w_0)^{-1/2}\sqrt{q-q_0}$, a small turn exchanges
them. The
determinations are distinct for a reason that goes back to the datum: if two of them coincided, the monodromy would
make $u$ single-valued and holomorphic, and $v_s=((\partial_x^mu)\circ\pi)\,J$ would vanish at the origin of the
normalization plane, where $J=0$, against $v_s(0,0)=\beta\neq0$.

\begin{proof}[Proof of \cref{thm:main}]
\emph{Step 1: the ramified solution.} Take the constant transport parameter $\mathfrak b\equiv b_*=\nu/3$.
By \cref{thm:goursatexists,thm:ramified} there is a ramified solution $(\pi,U)$ of \eqref{eq:pde} with
$U(0,s)=\widehat f(s)$, defined on the finite covering $\pi:M\to B$ of degree three with smooth connected
source of \cref{prop:finite}; its lifted jets of order less than $m-1$ vanish on $\Sigma_0$, and
$\partial_x^mu$ has the pole \eqref{eq:pole} along the critical curve.

\emph{Step 2: the cubic coordinates and the datum.} Since $\mathfrak b(0)=\nu/3$, \cref{lem:cubic} gives
coordinates $(p,q)$ on the base with $p(0,x)=0$, $q(0,x)=x$, $p_t(0,0)=\mu$ and $q_t(0,0)=\lambda$, and a
generator $z$ with $z^3=pz+q$ and $z(0,s)=s$. On the initial covering the coordinate $z$ is therefore $s$,
and $u(0,s^3)=U(0,s)=\widehat f(s)$.

\emph{Step 3: the branch locus and its tangent.} By \cref{lem:cubic}~(iv) the branch locus is the cusp
$\{4p^3=27q^2\}$. Its tangent cone at the vertex is given by the terms of lowest degree of $4p^3-27q^2$,
namely $-27q^2$, so it is the line $q=0$. Since $dq(0,0)=\lambda\,dt+dx$, this line is $x+\lambda t=0$ in
the coordinates $(t,x)$.

\emph{Step 4: the two expressions.} By \eqref{eq:iterateI} and \eqref{eq:amplitudes}, with $a_j=A_j\circ\Phi$,
the lifted solution is $U=I^{m-1}(a_0+a_1z+a_2z^2)$, the amplitudes being expressed in $(p,q)$ before $I$ is
applied. \Cref{thm:twoexpressions} with $k=m-1$ gives the second expression
$u=\sum_j\widetilde a_jI^{m-1}(z^j)$, with the same $p$, $q$ and $z$ and holomorphic $\widetilde a_j$.

\emph{Step 5: fibres and roots.} Let $(t_1,x_1)\in B\setminus\Delta_B$. Its fibre consists of three points of $M$
(\cref{prop:finite}). They have the same value $p(t_1,x_1)$ of $p\circ\pi$ and, $\Theta=(p\circ\pi,z)$ being
injective on $M$ by \cref{lem:cubic}~(iii), three distinct values of $z$; each of them satisfies
$z^3=p(t_1,x_1)\,z+q(t_1,x_1)$, so these are the three roots. The monodromy of the covering
$M\setminus\pi^{-1}(\Delta_B)\to B\setminus\Delta_B$ is thus the permutation of the roots by analytic
continuation, and the determinations of $u$ over $(t_1,x_1)$, the values of $U$ at the three points, are
permuted in the same way.

\emph{Step 6: a three-cycle.} On the line $t=0$, \eqref{eq:pqdata} gives $4p^3-27q^2=-27x^2$, so the
circle $\{t=0,\ |x|=\varepsilon\}$ lies in $B\setminus\Delta_B$ for small $\varepsilon>0$. Over the point
$x=\varepsilon e^{i\theta}$ the roots of $z^3=x$ are $\varepsilon^{1/3}e^{i(\theta+2\pi k)/3}$, $k=0,1,2$, and one turn,
$\theta$ going from $0$ to $2\pi$, replaces $k$ by $k+1$ modulo three. The monodromy group contains a
three-cycle.

\emph{Step 7: a transposition.} Choose $w_0\neq0$ so small that the point $b_0=(p_0,q_0)=(3w_0^2,-2w_0^3)$
of the cusp, written in the coordinates $(p,q)$, lies in the image of $B$ together with the disc
$\{p=p_0,\ |q-q_0|\leqslant\rho_0\}$, where $0<\rho_0<2|q_0|$; on this disc the only point of the
cusp is $b_0$, since $27q^2=4p_0^3$ has the roots $\pm q_0$. At $p=p_0$,
\[
 z^3-p_0z-q_0=(z-w_0)^2(z+2w_0),
\]
so $w_0$ is a double root and $-2w_0\neq w_0$ a simple one. Near $w_0$ put
$y=(z-w_0)\sqrt{z+2w_0}$, with a holomorphic branch of the square root near $3w_0\neq0$; then
$z^3-p_0z-q_0=y^2$, and $z\mapsto y$ is a local biholomorphism, since $dy/dz(w_0)=\sqrt{3w_0}\neq0$. The
equation $z^3-p_0z=q$ becomes $y^2=q-q_0$, whose two solutions $y=\pm\sqrt{q-q_0}$ are exchanged when $q$
turns once around the circle $|q-q_0|=\rho_0$, while the simple root near $-2w_0$ depends
holomorphically on $q$ in the disc and returns to itself. The monodromy group contains a transposition.

\emph{Step 8: the group $S_3$.} A subgroup of $S_3$ that contains a three-cycle and a transposition has an
order divisible by three and by two, hence equal to six: it is $S_3$. The braid group of which this action
is the image is described in \cref{prop:trefoil}.

\emph{Step 9: the determinations are distinct.} Suppose that two determinations coincide on an open set of
$B\setminus\Delta_B$. Continuing both along a loop based there, whose monodromy is a permutation
$\sigma$, the identity of the two holomorphic functions persists by the identity theorem, so the
determinations with indices permuted by $\sigma$ coincide as well; since $S_3$ acts transitively on the
pairs of indices, all three determinations coincide near the base point. Continuing along paths in the
connected set $B\setminus\Delta_B$, they coincide everywhere, so $u=U\circ\pi^{-1}$ is a single-valued
holomorphic function on $B\setminus\Delta_B$. It is locally bounded near $\Delta_B$, because $U$ is
continuous on $M$ and $\pi$ is proper, so by Riemann's extension theorem it extends holomorphically to $B$,
and $U=u\circ\pi$ on $M$, both sides being continuous and equal off $\pi^{-1}(\Delta_B)$. Then
$v=(\partial_x^{m-1}u)\circ\pi$, and the chain rule gives $v_s=\bigl((\partial_x^mu)\circ\pi\bigr)\,X_s=\bigl((\partial_x^mu)\circ\pi\bigr)\,J$,
which vanishes at the origin, where $J=0$. This contradicts $v_s(0,0)=f_{m-1}'(0)=\beta\neq0$. Hence no two
determinations coincide on any open set.
\end{proof}

\begin{corollary}[Existence statements of Conjectures~7.1 and~7.4 of \cite{Dutykh2025}]\label{cor:conjectures}
For every datum \eqref{eq:data74} and every root $\lambda^m=(m-1)!\,c_1$, and, when $m=2$, for every
datum of Conjecture~7.1, there are holomorphic $p,q,a_0,a_1,a_2$ with $p(0,x)=0$, $q(0,x)=x$ such that
$u=I^{m-1}(a_0+a_1z+a_2z^2)$, $z^3=pz+q$, solves \eqref{eq:pde} with $u(0,x)=f(x)$. The choice of
the root is the value $q_t(0,0)=\lambda$, and the amplitudes may also be placed in front of the
primitives.
\end{corollary}

\begin{proof}
By \cref{prop:conjecturedata}, the datum \eqref{eq:data74} is admissible with $\alpha=(m-1)!\,c_1$, and,
for $m=2$, the datum of Conjecture~7.1 is admissible with $\alpha=c_1$. For every root $\lambda$ of
$\lambda^m=\alpha$, \cref{thm:main} gives holomorphic $p,q,a_0,a_1,a_2$ with $p(0,x)=0$, $q(0,x)=x$ and
$q_t(0,0)=\lambda$, such that $u=I^{m-1}(a_0+a_1z+a_2z^2)$, $z^3=pz+q$, solves \eqref{eq:pde} on every
regular branch and satisfies $u(0,s^3)=\widehat f(s)$, which is $u(0,x)=f(x)$ on the initial covering. The
root is recorded by the value $q_t(0,0)=\lambda$, and the second expression of \cref{thm:main} places the
amplitudes in front of the primitives.
\end{proof}

The corollary contains, and is slightly more precise than, the existence statements of the two
conjectures, which do not state that $(p,q)$ are coordinates; and it records the chosen root as the value
$q_t(0,0)=\lambda$, which the paragraph following Remark~7.2 of \cite{Dutykh2025} relates to the choice of the root. In the
notation of Conjecture~9.2 of \cite{Dutykh2025}, \cref{thm:main} is the case of one space variable
($n=1$) and cubic ramification ($p=2$) for the operator $\partial_t^mu-(\partial_x^{m-1}u)\partial_x^mu$.
For one space variable and ramification of higher order the statement of that conjecture needs a
modification, since its functions $q_0,\ldots,q_{p-1}$ cannot then all be coordinates; these cases are
not considered here.

\subsection{An example with two normalized primitives}\label{sec:example}
For $m=3$ take $f(x)=\frac12x^2+\frac{9}{28}x^{7/3}$, that is $\widehat f(s)=s^6\bigl(\frac12+\frac9{28}s\bigr)$. By
\cref{lem:admissible}, $\alpha=2!\cdot\frac12=1$ and $\beta=\frac9{28}\cdot\frac43\cdot\frac73=1$, and $\gamma=0$
because $\widehat f$ has no term in $s^8$; directly, $f_1(s)=(3s^2)^{-1}\bigl(3s^5+\frac94s^6\bigr)=s^3+\frac34s^4$
and $f_2(s)=(3s^2)^{-1}\bigl(3s^2+3s^3\bigr)=1+s$. With the root $\lambda=1$, \eqref{eq:rootjet} gives
$\mu=\beta/(3\lambda^2)=\frac13$ and $\nu=\gamma/(3\lambda^2)-\mu^2/\lambda=-\frac19$, so that $b_*=-\frac1{27}$. With the
normalized constant parameter $\mathfrak b\equiv-\frac1{27}$, the iteration \eqref{eq:iteration} gives, through
total degree two,
\begin{align*}
 y&=s-\frac{t}{54}-\frac{st}{162}-\frac{t^2}{34992}+O((t,s)^3),&
 J&=-\frac t3+3s^2-\frac{t^2}{972}+O((t,s)^3),\\
 r_1&=-\frac t{54}-\frac{st}{162}+\frac{7t^2}{34992}+O((t,s)^3),&
 r_2&=-\frac t{27}-\frac{st}{162}+\frac{13t^2}{17496}+O((t,s)^3),
\end{align*}
with $v=1+y$, and the reconstruction \eqref{eq:Xconstruct}, \eqref{eq:jetintegral} gives
\begin{align*}
 X(t,s)&=-t-\frac13ts+\frac1{108}t^2+s^3-\frac1{972}t^2s+\frac1{34992}t^3+O((t,s)^4),\\
 U(t,s)&=\frac1{18}t^2s^2-\frac13ts^4+\frac1{54}t^2s^3-\frac1{1458}t^3s^2+O((t,s)^6).
\end{align*}
The omitted terms of the auxiliary unknowns affect $X$ only from degree four and $U$ from degree six.
Indeed, terms of total degree at least three in $v$ and $J$ change the integrands of $\chi$ and of
$\int_0^sJ\,d\xi$ in \eqref{eq:Xconstruct} by terms of degree at least three, and one integration raises
this to four. For $U=\jj_{0,0}$, the jets $V_j=F_j(v)+r_j$ change by terms $\delta V_j$ of degree at least
three, so $\jj_{1,j}=\int_0^sJ\,V_j\,d\xi$ changes by $\int_0^s(J\,\delta V_j+\delta J\,V_j)\,d\xi$, of degree at
least four; then $U=\int_0^sJ\,\jj_{1,0}\,d\xi$ changes by $\int_0^s(J\,\delta\jj_{1,0}+\delta J\,\jj_{1,0})\,d\xi$, where
$J\,\delta\jj_{1,0}$ has degree at least five and so does $\delta J\,\jj_{1,0}$, because $\jj_{1,0}$, the integral
of $J\,V_0$ with $J\in\mathfrak m$, has degree at least two; one integration gives six. The coefficient of
$ts^2$ in $X$ vanishes, as \eqref{eq:Xjets} requires for the normalized parameter:
$X_{tss}(0,0)=6\,\mathfrak b(0)-2\nu=-\frac6{27}+\frac29=0$. The solution belongs to the class $I^2(\cA)$ and not
merely to the functions vanishing on $z=0$. Besides $U(t,0)=0$, the two jets of order one also vanish on
the section, $\jj_{1,0}(t,0)=\jj_{1,1}(t,0)=0$, by \eqref{eq:allzero}; by \cref{lem:qcoefficients} with $r=1$,
$G_1=\mathcal Y_q\,\jj_{1,0}+T_q\,\jj_{1,1}$, so that $U(p,0)=G_1(p,0)=0$, and \eqref{eq:iterateI} gives
$U=I^2(G_2)=I^2(a_0+a_1z+a_2z^2)$.

\subsection{An explicit family of algebraic solutions}\label{sec:explicit}
The simplest instance of the construction is the simple wave of the Burgers type. When $a(f_{m-1}(s))=\lambda+\mu s$
exactly, the leading-order picture of the introduction is exact: the characteristics are the straight lines
$x=\varrho^3-(\lambda+\mu\varrho)t$, the jet $v=(\lambda+\mu\varrho)^m$ is constant along each of them, and the solution
is its normalized $(m-1)$-fold primitive. The next proposition checks that this primitive solves the equation of order
$m$, which requires that its whole jet of order $m-1$ be that of a simple wave.

\begin{proposition}[Explicit solutions]\label{prop:explicit}
Let $\lambda,\mu\in\C\setminus\{0\}$, and let $z$ be a root of $z^3=\mu t\,z+x+\lambda t$, so that
$p=\mu t$ and $q=x+\lambda t$. Then
\begin{equation}\label{eq:explicit}
 u=I^{m-1}\bigl[(\lambda+\mu z)^m\bigr]
\end{equation}
solves \eqref{eq:pde} on every regular branch, with $\partial_x^{m-1}u=(\lambda+\mu z)^m$. It is the
solution of \cref{thm:main} for its own initial datum, for which $\nu=0$, constructed with
$\mathfrak b\equiv0$; it is a simple wave. For $m=2$,
\begin{equation}\label{eq:explicitm2}
 u=\lambda^2q+\lambda\mu z^2\Bigl(\frac32z^2-\mu t\Bigr)+\mu^2z^3\Bigl(\frac35z^2-\frac{\mu t}{3}\Bigr).
\end{equation}
\end{proposition}

\begin{proof}
\emph{Step 1: the characteristics.} On a regular branch, differentiating
$z^3-\mu t\,z-x-\lambda t=0$ with respect to $x$ and to $t$ gives
\[
 (3z^2-\mu t)\,z_x=1,\qquad (3z^2-\mu t)\,z_t=\lambda+\mu z ,
\]
so that $z_t=(\lambda+\mu z)\,z_x$, and $z$ is constant along the curves $dx/dt=-(\lambda+\mu z)$:
$\frac{d}{dt}z(t,x(t))=z_t-(\lambda+\mu z)z_x=0$. Put $v=(\lambda+\mu z)^m$. For $z$ near $0$, both
$a(v)$ and $\lambda+\mu z$ are $m$th roots of $v$; their quotient is a continuous function with values among
the $m$th roots of unity, equal to $1$ at $z=0$, hence $a(v)=\lambda+\mu z$, and
\[
 v_t=m(\lambda+\mu z)^{m-1}\mu\,z_t=(\lambda+\mu z)\,m(\lambda+\mu z)^{m-1}\mu\,z_x=a(v)\,v_x .
\]

\emph{Step 2: the jet of order $m-1$.} Since $p=\mu t$ and $q=x+\lambda t$, at fixed $t$ the coordinate $p$
is fixed and $q$ changes like $x$, so that $\partial_x=\partial_q$; and at fixed $x$,
$\partial_t=\mu\,\partial_p+\lambda\,\partial_q$, where $\partial_p$ is the derivation at fixed $q$. Hence
$\partial_x^{m-1}u=\partial_q^{m-1}I^{m-1}[v]=v$, because $\partial_qI$ is the identity.

\emph{Step 3: the lower jets.} Let $k\leqslant m-1$. By Step~2, $\partial_t^j\partial_x^{k-j}u=(\mu\partial_p+\lambda\partial_q)^j\partial_q^{k-j}u$
is a combination with constant coefficients of the derivatives $\partial_q^a\partial_p^bu$ with $a+b=k$. Since
$u\in I^{m-1}(\cA)$, \cref{lem:otherderivative} shows that these extend holomorphically to the cubic surface,
and that they vanish on $z=0$ when $k<m-1$. In particular the functions
$W_j=\partial_t^j\partial_x^{m-1-j}u$, $0\leqslant j\leqslant m-1$, extend holomorphically.

\emph{Step 4: the transverse coordinates vanish.} We show $W_j=F_j(v)$ by induction on $j$, with $F_j$ as in
\eqref{eq:Fj}. For $j=0$ this is Step~2. If $W_j=F_j(v)$, the symmetry of the mixed derivatives, Step~1 and
$F_j'=a^j$ give
\[
 \partial_xW_{j+1}=\partial_tW_j=a(v)^j\,v_t=a(v)^{j+1}\,v_x=\partial_x\bigl(F_{j+1}(v)\bigr),
\]
so $c=W_{j+1}-F_{j+1}(v)$ is a holomorphic function on the surface with $\partial_xc=0$. At fixed $t$ this is
$\partial_qc=(3z^2-p)^{-1}\partial_zc=0$, so $\partial_zc=0$ on the regular locus and, by density, everywhere:
$c$ is a function of $p$ alone, that is of $t$ alone. To find it, fix $t\neq0$ and use the point $z=0$ of the
surface, which is regular since $3\cdot0^2-\mu t\neq0$. On the corresponding sheet, the curve $z=0$ is the curve
$q=0$, that is $x=-\lambda t$, and by Step~3 all jets of $u$ of order less than $m-1$ vanish on it.
\Cref{lem:hadamard} with $\phi=x+\lambda t$, for which $\phi_x=1$ and $\phi_t=\lambda$, gives on this curve
$W_{j+1}=\partial_x^{m-1}u\cdot\lambda^{j+1}=v\,\lambda^{j+1}=\lambda^m\lambda^{j+1}$, because $v=\lambda^m$ where
$z=0$; and $F_{j+1}(v)=F_{j+1}(\lambda^m)=\lambda^{m+j+1}$ by \eqref{eq:Fj}. Hence $c(t)=0$ for $t\neq0$, and
$c\equiv0$ by continuity.

\emph{Step 5: the equation.} With $W_{m-1}=F_{m-1}(v)$, Step~1 and $a(v)^m=v$,
\[
 \partial_t^mu=\partial_tW_{m-1}=a(v)^{m-1}\,v_t=a(v)^m\,v_x=v\,\partial_x^mu=(\partial_x^{m-1}u)\,\partial_x^mu .
\]

\emph{Step 6: the case $m=2$.} By \cref{def:primitive},
\[
 I(1)=\int_0^z(3\xi^2-p)\,d\xi=z^3-pz=q,\qquad I(z)=\frac34z^4-\frac12pz^2,\qquad I(z^2)=\frac35z^5-\frac13pz^3,
\]
and $u=I\bigl[(\lambda+\mu z)^2\bigr]=\lambda^2I(1)+2\lambda\mu\,I(z)+\mu^2I(z^2)$ with $p=\mu t$ is
\eqref{eq:explicitm2}.

\emph{Step 7: identification with the solution of \cref{thm:main}.} At $t=0$, $v(0,s)=(\lambda+\mu s)^m$, so
$a(f_{m-1}(s))=\lambda+\mu s$ exactly, and $\nu=0$ by \eqref{eq:rootjet}; thus $b_*=0$. With $\mathfrak b\equiv0$,
the germs $v(t,s)=(\lambda+\mu s)^m$, $J=3s^2-\mu t$ and $\rr\equiv0$ solve the auxiliary problem: the first and
third equations of \eqref{eq:goursat} hold because $v_t=0$ and $\rr=0$; the second holds because
$J_t=-\mu$ and $a'(v)\,v_s=\bigl(m(\lambda+\mu s)^{m-1}\bigr)^{-1}m(\lambda+\mu s)^{m-1}\mu=\mu$; and in
\eqref{eq:goursatdata}, $v(0,s)=f_{m-1}(s)$, $J(0,s)=3s^2$, while
$\HH_j(t,\lambda^m,J)=\lambda^m\lambda^j-F_j(\lambda^m)=0=r_j(t,0)$, since $v(t,0)=\lambda^m$ and $\mathfrak b=0$. By the
uniqueness in \cref{thm:goursatexists} this is the constructed solution, and \eqref{eq:Xconstruct} gives
$X(t,s)=s^3-(\lambda+\mu s)t$. The Weierstrass polynomial of $X-x$ is $s^3-\mu t\,s-(x+\lambda t)$, with no term in
$s^2$, so $\zeta=s$, $\delta=0$, $\ealg=0$ and $z=s$, with $p=\mu t$ and $q=x+\lambda t$; the solution is a simple
wave, since $\rr\equiv0$.
\end{proof}

These solutions are the simplest instances of the phenomenon, and their real traces are used in
\cref{sec:real} to illustrate the birth of the shock. For a general datum the solution of
\cref{thm:main} is not a simple wave, and the next section shows that it is one member of a family of
solutions with the same datum, root and normalization.

\section{Classification of the normalized solutions}\label{sec:classification}

\Cref{thm:main} produces one solution of the conjectured form for each admissible datum and each
root. The construction, however, contains a free germ: the transport parameter $\mathfrak b$, the
speed at which the distinguished section crosses the characteristics. This section shows that this
germ is exactly the freedom of the problem. Every solution of the conjectured form is obtained from
one and only one $\mathfrak b$ with $\mathfrak b(0)=\nu/3$ (\cref{thm:classification}), and the effect
of a change of $\mathfrak b$ on the solution is computed explicitly, through the spectrum of a matrix of
the corner (\cref{thm:leading,prop:spectrum}). In particular the uniqueness that \cite{Dutykh2025}
expected once the root is chosen fails for every admissible datum (\cref{cor:nonuniqueness}).
Throughout, the datum and the root $\lambda$ are fixed, and for $\mathfrak b\in\C\{t\}$ we write
$(v_{\mathfrak b},J_{\mathfrak b},\rr_{\mathfrak b})$ for the solution of the auxiliary problem
(\cref{thm:goursatexists}), $u_{\mathfrak b}$ for the ramified solution of \cref{thm:ramified}, and
$V^{\mathfrak b}_j=F_j(v_{\mathfrak b})+r^{\mathfrak b}_j$ for its lifted jets of order $m-1$.

\subsection{The normalized class}\label{sec:class}
\begin{definition}[Normalized solutions]\label{def:normalized}
A \emph{normalized solution} with datum $f$ and root $\lambda$ is given by germs
$p,q,a_0,a_1,a_2\in\C\{t,x\}$ such that $(p,q)$ are local coordinates, $p(0,x)=0$, $q(0,x)=x$,
$q_t(0,0)=\lambda$, and the function $u=I^{m-1}(a_0+a_1z+a_2z^2)$, $z^3=pz+q$, with the amplitudes
expressed in $(p,q)$, satisfies \eqref{eq:pde} on every regular branch and $u(0,s^3)=\widehat f(s)$ on
the initial covering $z=s$. Two normalized solutions are equal when they define the same
multivalued function, that is, the same determinations over the regular points near the initial line.
\end{definition}

This is the class of Conjecture~7.4 of \cite{Dutykh2025}, made precise: the conjecture asks for $p,q,a_j$
with $p(0,x)=0$ and $q(0,x)=x$ and integrates with $\partial_q^{-1}$, which we take in local coordinates $(p,q)$, and
in the normalized class the chosen root is recorded by $q_t(0,0)=\lambda$. By \cref{lem:cubic} and \eqref{eq:iterateI},
$u_{\mathfrak b}$ is a normalized solution whenever $\mathfrak b(0)=\nu/3$. The value of $\mathfrak b(0)$ is
forced, by the following proposition.

\begin{proposition}[The value of the parameter at $t=0$]\label{prop:bnecessary}
Let $\mathfrak b\in\C\{t\}$, and suppose that the covering of $u_{\mathfrak b}$ admits a generator $z$
of the algebra $\cA_B$ with $z^3=pz+q$, $p(0,x)=0$, $q(0,x)=x$ and $z(t,0)=0$. Then $\mathfrak b(0)=\nu/3$.
\end{proposition}

A generator that satisfies a depressed cubic has trace zero, so it is a combination $c_1\zeta+c_2(\zeta^2-\frac23P)$;
the normalization at $t=0$ forces $c_2$ to vanish at $t=0$, and the value of the generator on the section is then
$\omega\,(\mathfrak b(0)-\nu/3)\,t$ at the first order, for a cube root of unity $\omega$. It vanishes only if
$\mathfrak b(0)=\nu/3$.

\begin{proof}
\emph{Step 1: the trace of $z$ vanishes.} Since $z$ generates $\cA_B$ as an $\OO_B$-algebra, every
element of $\cA_B$ is a polynomial in $z$ with coefficients in $\OO_B$, and the relation $z^3=pz+q$
reduces every power $z^k$ with $k\geqslant3$ to a combination of $1$, $z$ and $z^2$. Hence $(1,z,z^2)$
generates the $\OO_B$-module $\cA_B$, which is free with basis $(1,s,s^2)$ by \eqref{eq:coveringalgebra}.
Let $T$ be the $3\times3$ matrix over $\OO_B$ whose columns are the coordinates of $1,z,z^2$ in the basis
$(1,s,s^2)$. Since $(1,z,z^2)$ generates, each of $1,s,s^2$ is a combination of $1,z,z^2$, which gives a
matrix $S$ over $\OO_B$ with $TS=\Id$. Then $\det T\cdot\det S=1$, so $\det T$ is a unit of $\OO_B$, and
$(1,z,z^2)$ is a basis. In this basis the multiplication by $z$ sends $1\mapsto z$, $z\mapsto z^2$ and
$z^2\mapsto z^3=q+pz$, so its matrix is
\[
 \begin{pmatrix}0&0&q\\1&0&p\\0&1&0\end{pmatrix},
\]
the companion matrix of $Z^3-pZ-q$. Its trace is zero: $\Tr z=0$.

\emph{Step 2: the coordinates of $z$.} The generator $\zeta$ of \eqref{eq:PQ} satisfies
$\zeta^3=P\zeta+Q$, and $(1,\zeta,\zeta^2)$ is a basis of $\cA_B$, because $\zeta=s+\alpha_2/3$ is a
translate of $s$ by an element of $\OO_B$, so that the change from $(1,s,s^2)$ to $(1,\zeta,\zeta^2)$ is
triangular with ones on the diagonal. Step~1 applied to $\zeta$ gives $\Tr\zeta=0$. In the basis
$(1,\zeta,\zeta^2)$ the multiplication by $\zeta^2$ sends $1\mapsto\zeta^2$, $\zeta\mapsto\zeta^3=Q+P\zeta$
and $\zeta^2\mapsto\zeta^4=Q\zeta+P\zeta^2$, so its trace is $0+P+P=2P$. Therefore the three elements
\[
 1,\qquad \zeta,\qquad \zeta^2-\frac23P
\]
form a basis of $\cA_B$, the change from $(1,\zeta,\zeta^2)$ being again triangular with ones on the
diagonal, and their traces are $3$, $0$ and $2P-\frac23P\cdot3=0$. Write
$z=c_0+c_1\zeta+c_2(\zeta^2-\frac23P)$ with $c_0,c_1,c_2\in\OO_B$. Taking traces, $0=\Tr z=3c_0$, so
\[
 z=c_1\,\zeta+c_2\Bigl(\zeta^2-\frac23P\Bigr).
\]

\emph{Step 3: the initial line.} At $t=0$, \eqref{eq:weierstrassinitial} gives
$\alpha_2(0,x)=\alpha_1(0,x)=0$, hence $\zeta(0,s)=s$ and $P(0,x)=0$, and $x=s^3$ on the initial line.
The hypotheses $p(0,x)=0$ and $q(0,x)=x$ give $z(0,s)^3=s^3$. In the integral domain $\C\{s\}$,
\[
 \bigl(z(0,s)-s\bigr)\bigl(z(0,s)-\omega_3s\bigr)\bigl(z(0,s)-\omega_3^2s\bigr)=z(0,s)^3-s^3=0,
 \qquad \omega_3=e^{2\pi i/3},
\]
so one factor vanishes: $z(0,s)=\omega s$ for a cube root of unity $\omega$. Restricting Step~2 to $t=0$
gives $c_1(0,s^3)\,s+c_2(0,s^3)\,s^2=\omega s$. Since $(1,s,s^2)$ is a basis of $\C\{s\}$ over $\C\{x\}$,
$x=s^3$, comparing coordinates gives $c_1(0,x)=\omega$ and $c_2(0,x)=0$.

\emph{Step 4: the section.} On $s=0$ one has $\zeta(t,0)=\delta(t)$, and the base coefficients are
evaluated at $(t,\chi(t))$, so that $P$ becomes $P_\Sigma(t)$, by \eqref{eq:deltadef}. The hypothesis
$z(t,0)=0$ therefore reads
\[
 c_1\bigl(t,\chi(t)\bigr)\,\delta(t)+c_2\bigl(t,\chi(t)\bigr)\Bigl(\delta(t)^2-\frac23P_\Sigma(t)\Bigr)=0 .
\]
By Step~3, $c_2(0,x)=0$, so $c_2(t,x)=t\,\widetilde c_2(t,x)$ with $\widetilde c_2$ holomorphic and $c_2(t,\chi(t))=O(t)$; by
\cref{lem:sectioncorrection}, $\delta=O(t)$ and $P_\Sigma=O(t)$. The second term is therefore $O(t^2)$.
In the first term, $c_1(t,\chi(t))=\omega+O(t)$, because $c_1(0,0)=\omega$ and $\chi(0)=0$, and
$\delta(t)=(\mathfrak b(0)-\nu/3)\,t+O(t^2)$ by \cref{lem:sectioncorrection}. The coefficient of $t$ in
the left-hand side is therefore $\omega\,(\mathfrak b(0)-\nu/3)$, which must vanish. Since $\omega\neq0$,
$\mathfrak b(0)=\nu/3$.
\end{proof}

Within the normalized class only the derivatives of $\mathfrak b$ at $t=0$ remain free, and the next subsection
measures how they act on the solution.

\subsection{The effect of the transport parameter}\label{sec:effect}
The comparison of two solutions uses a weight in which time counts three times as much as the
normalization variable, as the initial covering $x=s^3$ suggests: the monomial $t^is^j$ has
\emph{weight} $3i+j$. It is the weight for which the leading part of the transverse equation, $\rr_s=3s^2D(\alpha)\,\rr_t$,
is homogeneous: if $t$ has the weight $a$ and $s$ the weight $b$, both sides lower the weight by the same amount exactly
when $a=3b$. For a germ $\varphi=\sum\varphi_{ij}t^is^j\in\C\{t,s\}$ let
$[\varphi]_w=\sum_{3i+j=w}\varphi_{ij}t^is^j$ be the sum of its monomials of weight $w$, a polynomial,
since $3i+j=w$ has finitely many solutions in nonnegative integers, and let $\mathfrak F_w$ be the set
of germs whose monomials all have weight at least $w$; parts of negative weight are zero. Four elementary
rules are used below. First, the weight is additive on monomials, so that
\[
 [\varphi\psi]_w=\sum_{w_1+w_2=w}[\varphi]_{w_1}[\psi]_{w_2},\qquad
 \mathfrak F_w\,\mathfrak F_{w'}\subset\mathfrak F_{w+w'},
\]
and $[\varphi\psi]_{w+w'}=[\varphi]_w[\psi]_{w'}$ when $\varphi\in\mathfrak F_w$ and $\psi\in\mathfrak F_{w'}$. Second,
$\partial_s(t^is^j)=j\,t^is^{j-1}$ has weight $3i+j-1$ and $\partial_t(t^is^j)=i\,t^{i-1}s^j$ has weight $3i+j-3$, so that
\[
 [\partial_s\varphi]_{w-1}=\partial_s[\varphi]_w,\qquad [\partial_t\varphi]_{w-3}=\partial_t[\varphi]_w,\qquad
 \partial_s\mathfrak F_w\subset\mathfrak F_{w-1},\qquad \partial_t\mathfrak F_w\subset\mathfrak F_{w-3}.
\]
Third, a germ vanishing at the origin lies in $\mathfrak F_1$, a germ of $t$ alone vanishing at $t=0$ lies in
$\mathfrak F_3$, and for $\varphi\in\mathfrak F_w$ the restriction $\varphi(t,0)$ contains only the powers
$t^i$ with $3i\geqslant w$; its part of weight $w$ is the term in $t^{w/3}$ when $3$ divides $w$, and
zero otherwise. Fourth, if $\mathcal A(y)$ is holomorphic in finitely many variables $y$, and $Y$,
$\widetilde Y$ are vectors of germs at which $\mathcal A$ can be evaluated, with $Y-\widetilde Y\in\mathfrak F_w$, then
Hadamard's formula
\[
 \mathcal A(Y)-\mathcal A(\widetilde Y)=\int_0^1\nabla\mathcal A\bigl(\widetilde Y+\theta(Y-\widetilde Y)\bigr)\,d\theta\cdot(Y-\widetilde Y)
\]
exhibits the difference as a sum of products of germs with elements of $\mathfrak F_w$, so that it lies in
$\mathfrak F_w$.

The parameter enters the coefficients of the auxiliary problem only through the product $\mathfrak b(t)\jmath$.
To keep track of it we write, for a scalar $b$,
\[
 \begin{gathered}
 \BB_b(w,\jmath)=\varpi(w)\bigl(\Id+b\jmath D(w)\bigr)^{-1},\qquad
 \EE_b(w,\jmath)=D(w)\bigl(\Id+b\jmath D(w)\bigr)^{-1},\\
 \HH_{b,j}(w,\jmath)=w\bigl(a(w)-b\jmath\bigr)^j-F_j(w),
 \end{gathered}
\]
so that, by \eqref{eq:EB} and \eqref{eq:Hboundary}, the coefficients of \eqref{eq:goursat} and of
\eqref{eq:goursatdata} with the parameter $\mathfrak b$ are $\BB_{\mathfrak b(t)}$, $\EE_{\mathfrak b(t)}$ and
$\HH_{\mathfrak b(t)}$. The derivative of $(\Id+b\jmath D)^{-1}$ in $b$ is $-(\Id+b\jmath D)^{-1}\jmath D(\Id+b\jmath D)^{-1}$, hence
\begin{equation}\label{eq:bderivatives}
 \begin{gathered}
 \partial_b\BB_b=-\jmath\,\BB_b\,D\,\bigl(\Id+b\jmath D\bigr)^{-1},\qquad
 \partial_b\EE_b=-\jmath\,\EE_b\,D\,\bigl(\Id+b\jmath D\bigr)^{-1},\\
 \partial_b\HH_{b,j}=-j\,w\,\bigl(a(w)-b\jmath\bigr)^{j-1}\jmath ,
 \end{gathered}
\end{equation}
and all three carry the factor $\jmath$. Recall the corner vector $h=(j\lambda^j/m)_j$ of \eqref{eq:cornerconstants},
which satisfies $\partial_w\HH_b(\alpha,0)=h$ for every $b$, and the matrix $D(\alpha)$ of \eqref{eq:varpiD}.

\begin{theorem}[Leading effect of the transport parameter]\label{thm:leading}
Let $\mathfrak b,\mathfrak b'\in\C\{t\}$ with $\mathfrak b'-\mathfrak b=k t^n+O(t^{n+1})$,
$k\neq0$, $n\geqslant0$. Then $v_{\mathfrak b'}-v_{\mathfrak b}$ and $\rr_{\mathfrak b'}-\rr_{\mathfrak b}$
lie in $\mathfrak F_{3n+3}$, $J_{\mathfrak b'}-J_{\mathfrak b}$ lies in $\mathfrak F_{3n+4}$, and
\begin{equation}\label{eq:leading}
 \begin{gathered}
 \rr_{\mathfrak b'}(0,s)-\rr_{\mathfrak b}(0,s)=c_{m,n}\,k\,D(\alpha)^{n+1}h\;s^{3n+3}+O(s^{3n+4}),\\
 c_{m,n}=\frac{2m^2(n+2)\,\lambda^{m-1}\mu}{(3m-1)(n+1)} .
 \end{gathered}
\end{equation}
\end{theorem}

The leading effect $c_{m,n}k\,D(\alpha)^{n+1}h$ is the product of three factors, and the proof follows them. First,
the change $k\,t^n$ of the parameter enters the boundary condition on the section at the order $t^{n+1}$, in two ways
of the same order: the section slides across the labels by $k\,t^{n+1}/(n+1)$, which changes $v$ on the section by
$\beta k\,t^{n+1}/(n+1)$, and the speed $\kappa$ of its image changes by $-k\,t^nJ(t,0)=k\mu\,t^{n+1}+O(t^{n+2})$, which
changes the rank-one condition by $\beta k\,h\,t^{n+1}$; together, the boundary trace of $\rr$ receives
$\tfrac{n+2}{n+1}\beta k\,h\,t^{n+1}$, with $\beta=m\lambda^{m-1}\mu$. Second, the loop at the corner multiplies this
vector by $\bigl(1-\varpi(\alpha)h\bigr)^{-1}=\tfrac{2m}{3m-1}$, which gives the coefficient $\rho_{n+1}=c_{m,n}k\,h$ of
$t^{n+1}$ in the change of $\rr$. Third, the homogeneous polynomial solutions of the leading transverse equation
$\rr_s=3s^2D(\alpha)\,\rr_t$ are the functions $(t+s^3D(\alpha))^l\rho$, of weight $3l$, and there are none at the other
weights; the change of $\rr$ is therefore, at its leading weight, $(t+s^3D(\alpha))^{n+1}\rho_{n+1}$, whose trace on the
initial line is $s^{3n+3}D(\alpha)^{n+1}\rho_{n+1}$. Below the weight $3n+3$ nothing changes: at the weights not divisible
by three the transverse equation has no nonzero polynomial solution, and at the others the boundary matrix leaves
none.

\begin{proof}
Write $\delta v=v_{\mathfrak b'}-v_{\mathfrak b}$, $\delta J=J_{\mathfrak b'}-J_{\mathfrak b}$,
$\delta\rr=\rr_{\mathfrak b'}-\rr_{\mathfrak b}$ and $\delta\mathfrak b=\mathfrak b'-\mathfrak b$, and drop the
index $\mathfrak b$ of the unprimed solution, the primed one being $(v',J',\rr')$.

\emph{Step 1: the equations of the differences.} The two solutions satisfy \eqref{eq:goursat}, with the
parameters $\mathfrak b$ and $\mathfrak b'$. Write $\BB=\BB_{\mathfrak b(t)}(v,J)$, $\BB'=\BB_{\mathfrak b'(t)}(v',J')$,
$\EE=\EE_{\mathfrak b(t)}(v,J)$ and $\EE'=\EE_{\mathfrak b'(t)}(v',J')$. The differences of the products that occur are
\[
 \begin{aligned}
 \mathfrak b'\,\partial_sv'-\mathfrak b\,\partial_sv&=\mathfrak b\,\partial_s\delta v+\delta\mathfrak b\,\partial_sv',\\
 \BB'\,\partial_t\rr'-\BB\,\partial_t\rr&=\BB\,\partial_t\delta\rr+\bigl(\BB'-\BB\bigr)\partial_t\rr',\\
 \mathfrak b'\,\partial_sJ'-\mathfrak b\,\partial_sJ&=\mathfrak b\,\partial_s\delta J+\delta\mathfrak b\,\partial_sJ',\\
 a'(v')\,\partial_sv'-a'(v)\,\partial_sv&=a'(v)\,\partial_s\delta v+\bigl(a'(v')-a'(v)\bigr)\partial_sv',
 \end{aligned}
\]
and $J'\EE'\,\partial_t\rr'-J\EE\,\partial_t\rr=J\EE\,\partial_t\delta\rr+(J'\EE'-J\EE)\,\partial_t\rr'$. Subtracting the two systems
therefore gives
\begin{align}
 \partial_t\delta v&=\mathfrak b\,\partial_s\delta v+\delta\mathfrak b\,\partial_sv'+\BB\,\partial_t\delta\rr
 +\bigl(\BB'-\BB\bigr)\partial_t\rr',\label{eq:dv}\\
 \partial_t\delta J&=\mathfrak b\,\partial_s\delta J+\delta\mathfrak b\,\partial_sJ'
 -a'(v)\,\partial_s\delta v-\bigl(a'(v')-a'(v)\bigr)\partial_sv',\label{eq:dJ}\\
 \partial_s\delta\rr&=J\EE\,\partial_t\delta\rr+\bigl(J'\EE'-J\EE\bigr)\partial_t\rr'.\label{eq:dr}
\end{align}
The data give $\delta v(0,s)=\delta J(0,s)=0$ and
\[
 \delta\rr(t,0)=\HH_{\mathfrak b'(t)}\bigl(v'(t,0),J'(t,0)\bigr)-\HH_{\mathfrak b(t)}\bigl(v(t,0),J(t,0)\bigr).
\]

\emph{Step 2: the orders of the coefficients.} We collect the weights of all the functions that occur.

\emph{The unknowns.} The germs $v-\alpha$ and $v'-\alpha$ vanish at the origin, so they lie in $\mathfrak F_1$. Since
$J(0,s)=3s^2$, the only monomial of $J$ without $t$ is $3s^2$, of weight two, and every monomial containing $t$
has weight at least three; hence $J\in\mathfrak F_2$, $[J]_2=3s^2$ and $J-3s^2\in\mathfrak F_3$, and the same holds
for $J'$. By \cref{prop:boundary}, $\rr(0,s)=O(s^3)$, so the monomials of $\rr$ without $t$ have weight at least
three, and $\rr,\rr'\in\mathfrak F_3$. Consequently $\partial_t\rr'\in\mathfrak F_0$, $\partial_sJ'\in\mathfrak F_1$, and
$[\partial_sv']_0=\partial_sv'(0,0)=f_{m-1}'(0)=\beta$.

\emph{The coefficients.} At the origin $(v,J)=(\alpha,0)$, and $\BB_b(\alpha,0)=\varpi(\alpha)$ and
$\EE_b(\alpha,0)=D(\alpha)$ for every $b$. Hence $\BB-\varpi(\alpha)$, $\EE-D(\alpha)$ and $a'(v)-a'(\alpha)$, and
their primed versions, vanish at the origin and lie in $\mathfrak F_1$.

\emph{The differences of the coefficients.} Hadamard's formula along the segment from $(\mathfrak b,v,J)$ to
$(\mathfrak b',v',J')$ gives
\[
 \BB'-\BB=\mathsf B_b\,\delta\mathfrak b+\mathsf B_v\,\delta v+\mathsf B_J\,\delta J,\qquad
 \EE'-\EE=\mathsf E_b\,\delta\mathfrak b+\mathsf E_v\,\delta v+\mathsf E_J\,\delta J,\qquad
 a'(v')-a'(v)=\mathsf a\,\delta v,
\]
where each coefficient is the integral over $\theta\in[0,1]$ of the corresponding partial derivative of $\BB_b(w,\jmath)$,
$\EE_b(w,\jmath)$ or $a'(w)$, evaluated at $(b,w,\jmath)=(\mathfrak b+\theta\delta\mathfrak b,\,v+\theta\delta v,\,J+\theta\delta J)$; all
these coefficients are germs. By \eqref{eq:bderivatives} the integrands of $\mathsf B_b$ and $\mathsf E_b$ contain the factor
$\jmath=J+\theta\delta J=(1-\theta)J+\theta J'$, which lies in $\mathfrak F_2$; hence $\mathsf B_b,\mathsf E_b\in\mathfrak F_2$.
Moreover $J'\EE'-J\EE=\delta J\,\EE'+J\,(\EE'-\EE)$.

\emph{The boundary condition.} Hadamard's formula along the segment from $(\mathfrak b(t),v(t,0),J(t,0))$ to
$(\mathfrak b'(t),v'(t,0),J'(t,0))$ gives
\[
 \delta\rr(t,0)=\mathsf h_b(t)\,\delta\mathfrak b(t)+\mathsf h_v(t)\,\delta v(t,0)+\mathsf h_J(t)\,\delta J(t,0),
\]
with germs $\mathsf h_b,\mathsf h_v,\mathsf h_J$ of $t$, the integrals of $\partial_b\HH_b$, $\partial_w\HH_b$ and
$\partial_\jmath\HH_b$ along this segment. At $t=0$ the points of the segment are $(b,\alpha,0)$, and
$\partial_w\HH_b(\alpha,0)=h$ for every $b$, because $b$ enters $\HH_b$ only through the product $b\jmath$; hence
$\mathsf h_v(0)=h$ and $\mathsf h_v-h\in\mathfrak F_3$, also when $n=0$, that is, when $\mathfrak b(0)\neq\mathfrak b'(0)$. The component $j$ of
$\mathsf h_b$ is $-j\int_0^1w_\theta(a(w_\theta)-b_\theta\jmath_\theta)^{j-1}\jmath_\theta\,d\theta$, with $w_\theta=v(t,0)+\theta\delta v(t,0)$,
$b_\theta=\mathfrak b(t)+\theta\delta\mathfrak b(t)$ and $\jmath_\theta=J(t,0)+\theta\delta J(t,0)$. By \eqref{eq:Jtransport} at the
origin, $J_t(0,0)=\mathfrak b(0)J_s(0,0)-a'(\alpha)\beta=-\mu$, because $J_s(0,0)=0$, and likewise $J'_t(0,0)=-\mu$; hence
$\jmath_\theta=-\mu t+O(t^2)$, while $w_\theta=\alpha+O(t)$ and $a(w_\theta)-b_\theta\jmath_\theta=\lambda+O(t)$. Therefore
$\mathsf h_b\in\mathfrak F_3$ and, since $j\alpha\lambda^{j-1}=j\lambda^{m+j-1}=m\lambda^{m-1}h_j$,
\begin{equation}\label{eq:hbleading}
 \mathsf h_{b,j}(t)=j\,\alpha\lambda^{j-1}\mu\,t+O(t^2)=m\lambda^{m-1}\mu\,h_j\,t+O(t^2).
\end{equation}

\emph{The parameter.} Finally $\delta\mathfrak b\in\mathfrak F_{3n}$ and $[\delta\mathfrak b]_{3n}=k t^n$.

\emph{Step 3: the statement proved by induction.} For an integer $w$ let $\mathcal P(w)$ be the statement:
$\delta v\in\mathfrak F_w$, $\delta\rr\in\mathfrak F_w$ and $\delta J\in\mathfrak F_{w+1}$. The monomials of weight at most two
are $1$, $s$ and $s^2$, which do not contain $t$. Since $\delta v(0,s)=\delta J(0,s)=0$ and
$\delta\rr(0,s)=\rr'(0,s)-\rr(0,s)=O(s^3)$, the parts of weight at most two of $\delta v$, $\delta J$ and $\delta\rr$
vanish, so $\mathcal P(2)$ holds; in particular $[\delta v]_0=\delta v(0,0)=0$ and $[\delta\rr]_0=\delta\rr(0,0)=0$, since both
solutions take the corner values $v(0,0)=\alpha$ and $\rr(0,0)=0$ of \cref{prop:boundary}. We now show that $\mathcal P(w)$ implies $\mathcal P(w+1)$ for
$2\leqslant w\leqslant3n+2$, that is, $[\delta v]_w=0$, $[\delta\rr]_w=0$ and $[\delta J]_{w+1}=0$.

\emph{Step 4: the induction.} Fix $w$ with $2\leqslant w\leqslant3n+2$, and assume $\mathcal P(w)$.

\emph{The transport of $v$.} Take the part of weight $w-3$ of \eqref{eq:dv}. On the left it is $\partial_t[\delta v]_w$, by the
second rule. On the right, $\mathfrak b\,\partial_s\delta v\in\mathfrak F_{w-1}$ has no part of weight $w-3$; the term
$\delta\mathfrak b\,\partial_sv'$ lies in $\mathfrak F_{3n}$, and $w-3<3n$; the term $\BB\,\partial_t\delta\rr$ equals
$\varpi(\alpha)\partial_t\delta\rr+(\BB-\varpi(\alpha))\partial_t\delta\rr$, whose second part lies in
$\mathfrak F_1\mathfrak F_{w-3}\subset\mathfrak F_{w-2}$; and
$(\BB'-\BB)\partial_t\rr'=(\mathsf B_b\delta\mathfrak b+\mathsf B_v\delta v+\mathsf B_J\delta J)\partial_t\rr'$ lies in
$\mathfrak F_{\min(3n+2,\,w,\,w+1)}=\mathfrak F_w$. Hence
\begin{equation}\label{eq:E1}
 \partial_t[\delta v]_w=\varpi(\alpha)\,\partial_t[\delta\rr]_w .
\end{equation}
When $w=2$ both sides vanish, a polynomial of weight two being a multiple of $s^2$.

\emph{The transport of $J$.} Take the part of weight $w-2$ of \eqref{eq:dJ}. On the left it is $\partial_t[\delta J]_{w+1}$. On the
right, $\mathfrak b\,\partial_s\delta J\in\mathfrak F_w$; $\delta\mathfrak b\,\partial_sJ'\in\mathfrak F_{3n}\mathfrak F_1=\mathfrak F_{3n+1}$, and
$w-2<3n+1$; $a'(v)\,\partial_s\delta v\in\mathfrak F_{w-1}$; and $(a'(v')-a'(v))\partial_sv'=\mathsf a\,\delta v\,\partial_sv'\in\mathfrak F_w$.
None of them has a part of weight $w-2$, so $\partial_t[\delta J]_{w+1}=0$. The polynomial $[\delta J]_{w+1}$ is therefore
a multiple of $s^{w+1}$, and $\delta J(0,s)=0$ shows that it vanishes: $[\delta J]_{w+1}=0$.

\emph{The transverse equation.} Take the part of weight $w-1$ of \eqref{eq:dr}. On the left it is $\partial_s[\delta\rr]_w$. On the
right, write
\[
 J\EE=3s^2D(\alpha)+\bigl(J-3s^2\bigr)\EE+3s^2\bigl(\EE-D(\alpha)\bigr),
\]
whose last two terms lie in $\mathfrak F_3$; multiplied by $\partial_t\delta\rr\in\mathfrak F_{w-3}$ they give elements of
$\mathfrak F_w$. The remaining term is $(J'\EE'-J\EE)\partial_t\rr'=\bigl(\delta J\,\EE'+J(\mathsf E_b\delta\mathfrak b+\mathsf E_v\delta v+\mathsf E_J\delta J)\bigr)\partial_t\rr'$,
which lies in $\mathfrak F_{\min(w+1,\,3n+4,\,w+2,\,w+3)}=\mathfrak F_{w+1}$. Hence
\begin{equation}\label{eq:E3}
 \partial_s[\delta\rr]_w=3s^2D(\alpha)\,\partial_t[\delta\rr]_w .
\end{equation}

\emph{The boundary condition.} Take the part of weight $w$ of the identity for $\delta\rr(t,0)$ in Step~2. The term
$\mathsf h_b\,\delta\mathfrak b$ lies in $\mathfrak F_3\mathfrak F_{3n}=\mathfrak F_{3n+3}$, and $w<3n+3$. The term
$\mathsf h_v\,\delta v(t,0)=h\,\delta v(t,0)+(\mathsf h_v-h)\,\delta v(t,0)$ contributes $h\,[\delta v]_w(t,0)$, its second part
lying in $\mathfrak F_{w+3}$. The term $\mathsf h_J\,\delta J(t,0)$ lies in $\mathfrak F_{w+1}$. Hence
\begin{equation}\label{eq:E4}
 [\delta\rr]_w(t,0)=h\,[\delta v]_w(t,0).
\end{equation}

\emph{Solution of the homogeneous relations.} Write $[\delta\rr]_w=\sum_{0\leqslant i\leqslant i_*}\rho_i\,t^is^{w-3i}$ with
$\rho_i\in\C^{m-1}$ and $i_*=\lfloor w/3\rfloor$. Then
\[
 \partial_s[\delta\rr]_w=\sum_{i=0}^{i_*}(w-3i)\,\rho_i\,t^is^{w-3i-1},\qquad
 3s^2D(\alpha)\,\partial_t[\delta\rr]_w=\sum_{i=1}^{i_*}3i\,D(\alpha)\rho_i\,t^{i-1}s^{w-3i+2}.
\]
The monomial $t^{i-1}s^{w-3i+2}$ occurs on the left with the index $i-1$, so that \eqref{eq:E3} gives
\begin{equation}\label{eq:rhorec}
 (w-3i+3)\,\rho_{i-1}=3i\,D(\alpha)\,\rho_i,\qquad 1\leqslant i\leqslant i_*,
\end{equation}
and the monomial $t^{i_*}s^{w-3i_*-1}$, which does not occur on the right, gives $(w-3i_*)\rho_{i_*}=0$. In
\eqref{eq:rhorec} the factor $w-3i+3$ is at least $3$, so $\rho_{i_*}=0$ implies, by descending induction, that every
$\rho_i$ vanishes. On the other hand, \eqref{eq:E1} says that $[\delta v]_w-\varpi(\alpha)[\delta\rr]_w$ does not depend on $t$;
being homogeneous of weight $w$, it is a multiple of $s^w$, and its value at $t=0$, where $[\delta v]_w(0,s)=0$, is
$-\varpi(\alpha)\rho_0s^w$. Hence
\[
 [\delta v]_w=\varpi(\alpha)[\delta\rr]_w-\varpi(\alpha)\rho_0\,s^w .
\]
If $3$ does not divide $w$, then $w-3i_*\in\{1,2\}$, so $\rho_{i_*}=0$, hence $[\delta\rr]_w=0$, and then $[\delta v]_w=0$. If
$3$ divides $w$, then $i_*=w/3$, and the restriction to $s=0$ of the last display gives
$[\delta v]_w(t,0)=\varpi(\alpha)\rho_{w/3}t^{w/3}$, since $w>0$; inserted in \eqref{eq:E4}, it gives
\[
 \bigl(\Id-h\,\varpi(\alpha)\bigr)\rho_{w/3}=0,
\]
so $\rho_{w/3}=0$ by \cref{lem:boundarymatrix}, hence $[\delta\rr]_w=0$ and $[\delta v]_w=0$ again. Together with
$[\delta J]_{w+1}=0$ this is $\mathcal P(w+1)$.

\emph{Step 5: the weight $3n+3$.} By Steps~3 and~4, $\mathcal P(3n+3)$ holds: $\delta v,\delta\rr\in\mathfrak F_{3n+3}$ and
$\delta J\in\mathfrak F_{3n+4}$, which are the first assertions of the theorem. We now compute the parts of weight $3n+3$,
where the parameter enters.

In the part of weight $3n$ of \eqref{eq:dv}, the term $\mathfrak b\,\partial_s\delta v$ lies in $\mathfrak F_{3n+2}$; the term
$\delta\mathfrak b\,\partial_sv'$ contributes $[\delta\mathfrak b]_{3n}[\partial_sv']_0=k\beta\,t^n$, by the first rule and Step~2; the
term $\BB\,\partial_t\delta\rr$ contributes $\varpi(\alpha)\partial_t[\delta\rr]_{3n+3}$, the rest lying in $\mathfrak F_{3n+1}$; and
$(\BB'-\BB)\partial_t\rr'$ lies in $\mathfrak F_{\min(3n+2,\,3n+3,\,3n+4)}=\mathfrak F_{3n+2}$. Hence
\[
 \partial_t[\delta v]_{3n+3}=\varpi(\alpha)\,\partial_t[\delta\rr]_{3n+3}+k\beta\,t^n .
\]
Integrating in $t$, and using as in Step~4 that $[\delta v]_{3n+3}(0,s)=0$,
\begin{equation}\label{eq:dvlead}
 [\delta v]_{3n+3}=\varpi(\alpha)\bigl([\delta\rr]_{3n+3}-\rho_0\,s^{3n+3}\bigr)+\frac{k\beta}{n+1}\,t^{n+1},
\end{equation}
where now $[\delta\rr]_{3n+3}=\sum_{i=0}^{n+1}\rho_it^is^{3n+3-3i}$. In the part of weight $3n+2$ of \eqref{eq:dr}, the
decomposition of $J\EE$ used in Step~4 gives $3s^2D(\alpha)\partial_t[\delta\rr]_{3n+3}$ plus elements of $\mathfrak F_{3n+3}$, and
$(J'\EE'-J\EE)\partial_t\rr'$ lies in $\mathfrak F_{\min(3n+4,\,3n+4,\,3n+5,\,3n+6)}=\mathfrak F_{3n+4}$, the term carrying the parameter
being $J\,\mathsf E_b\,\delta\mathfrak b\,\partial_t\rr'\in\mathfrak F_{2+2+3n}$. Hence \eqref{eq:E3}, and with it \eqref{eq:rhorec}, hold at
$w=3n+3$. There $w-3i+3=3(n+2-i)$, so \eqref{eq:rhorec} reads $\rho_{i-1}=\frac{i}{n+2-i}D(\alpha)\rho_i$ for
$1\leqslant i\leqslant n+1$, and the product of the factors is $\prod_{i=1}^{n+1}\frac{i}{n+2-i}=\frac{(n+1)!}{(n+1)!}=1$:
\begin{equation}\label{eq:rhopath}
 \rho_{i-1}=\frac{i}{n+2-i}\,D(\alpha)\,\rho_i\quad(1\leqslant i\leqslant n+1),\qquad\text{hence}\qquad
 \rho_0=D(\alpha)^{n+1}\rho_{n+1}.
\end{equation}
At $w=3n+3$ the top coefficient $\rho_{n+1}$ is not forced to vanish, since $w-3i_*=0$; it is determined by the boundary
condition. The coefficient of $t^{n+1}$ in $\delta\rr(t,0)$ is $\rho_{n+1}$. In the identity of Step~2 for $\delta\rr(t,0)$, the
term $\mathsf h_v\,\delta v(t,0)$ contributes $h$ times the coefficient of $t^{n+1}$ in $[\delta v]_{3n+3}(t,0)$, which is
$\varpi(\alpha)\rho_{n+1}+k\beta/(n+1)$ by \eqref{eq:dvlead}; the term $\mathsf h_J\,\delta J(t,0)$ is $O(t^{n+2})$, because
$\delta J\in\mathfrak F_{3n+4}$ contains only the powers $t^i$ with $3i\geqslant3n+4$ on $s=0$; and the term $\mathsf h_b\,\delta\mathfrak b$
equals $m\lambda^{m-1}\mu k\,h\,t^{n+1}+O(t^{n+2})$, by \eqref{eq:hbleading}. Hence, with $\beta=m\lambda^{m-1}\mu$,
\[
 \bigl(\Id-h\,\varpi(\alpha)\bigr)\rho_{n+1}=k\Bigl(\frac{\beta}{n+1}+m\lambda^{m-1}\mu\Bigr)h
 =\frac{n+2}{n+1}\,m\lambda^{m-1}\mu\,k\,h .
\]
By \eqref{eq:boundaryinverse} and $\varpi(\alpha)h=-(m-1)/(2m)$,
\[
 \bigl(\Id-h\,\varpi(\alpha)\bigr)^{-1}h=h+\frac{2m}{3m-1}\,h\,\bigl(\varpi(\alpha)h\bigr)
 =\Bigl(1-\frac{m-1}{3m-1}\Bigr)h=\frac{2m}{3m-1}\,h,
\]
so that $\rho_{n+1}=\frac{2m}{3m-1}\cdot\frac{n+2}{n+1}\,m\lambda^{m-1}\mu\,k\,h=c_{m,n}\,k\,h$.

\emph{Step 6: the trace on the initial line.} The monomials $s^j$ of $\delta\rr$ have weight $j$, and
$\delta\rr\in\mathfrak F_{3n+3}$, so $\delta\rr(0,s)=\rho_0\,s^{3n+3}+O(s^{3n+4})$, the coefficient of $s^{3n+3}$ being the
coefficient $\rho_0$ of the part of weight $3n+3$. By \eqref{eq:rhopath} and Step~5,
$\rho_0=D(\alpha)^{n+1}\rho_{n+1}=c_{m,n}\,k\,D(\alpha)^{n+1}h$, which is \eqref{eq:leading}.
\end{proof}

\begin{figure}[tbp]
\centering
\includegraphics[width=\textwidth]{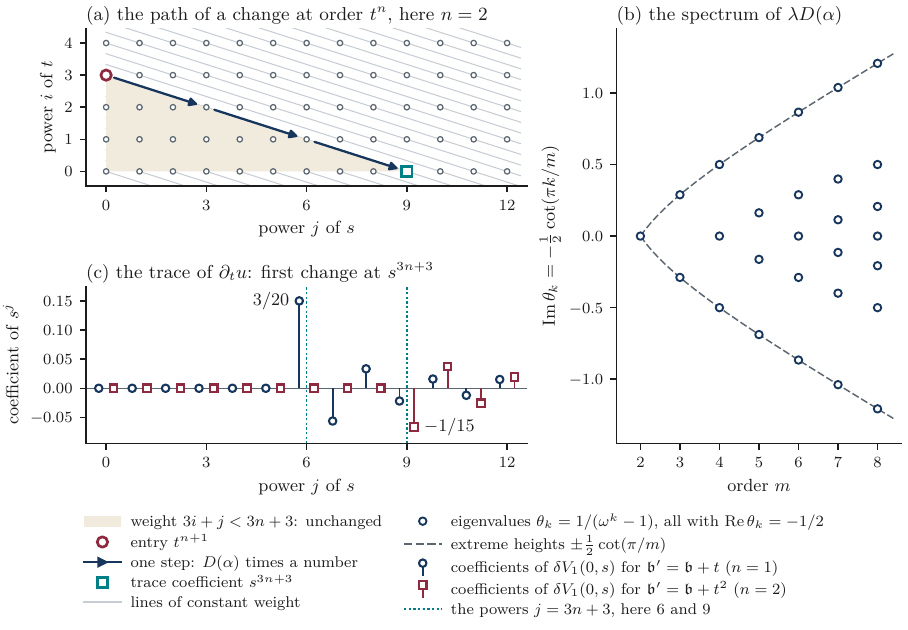}
\caption{Why different parameters give different solutions. (a) The Taylor coefficients $t^is^j$ of the
auxiliary unknowns, ordered by the weight $3i+j$. A change $\mathfrak b\mapsto\mathfrak b+k t^n$ leaves
every coefficient of weight below $3n+3$ unchanged; it enters at $t^{n+1}$ and is carried along the line
of weight $3n+3$ to the trace coefficient $s^{3n+3}$, each step multiplying by $D(\alpha)$
and a number, the numbers having product one (\cref{thm:leading}; here $n=2$). (b) The eigenvalues $\theta_k=1/(\omega^k-1)$ of $\lambda D(\alpha)$,
$\omega=e^{2\pi i/m}$, all on the line $\operatorname{Re}\theta=-\frac12$ (\cref{prop:spectrum}). (c) The change of the trace
of $\partial_tu$ for $m=2$, $\lambda=1$ and the datum $x+\frac34x^{4/3}$: the coefficients of $s^j$ in
$\delta V_1(0,s)=V_1^{\mathfrak b'}(0,s)-V_1^{\mathfrak b}(0,s)$, with $\mathfrak b=-\frac1{24}$ and
$\mathfrak b'=\mathfrak b+t^n$, computed exactly, for $n=1$ (circles) and $n=2$ (squares), the two series being drawn
slightly apart. They vanish for $j<3n+3$, and
the first nonzero one, $\frac3{20}$ for $n=1$ and $-\frac1{15}$ for $n=2$, is the value
$c_{2,n}\bigl(D(\alpha)^{n+1}h\bigr)_1$ given by \cref{thm:leading} with $k=1$.}
\label{fig:classification}
\end{figure}

\Cref{fig:classification}(a) shows the path of the change, from $t^{n+1}$ on the section to $s^{3n+3}$ on the initial
line, and \cref{fig:classification}(c) the resulting change of the traces for one datum. The leading effect is governed by the spectrum of
$D(\alpha)$, which is remarkably explicit, and can be predicted. On a sheet the transverse equation
$\rr_s=J\,D\,\DD\rr$ reads $\partial_x\rr=D(v)\,(\partial_t-a(v)\,\partial_x)\rr$, and at the corner, linearized,
$\partial_x\rr=D(\alpha)(\partial_t-\lambda\partial_x)\rr$. For each $k=1,\ldots,m-1$ the root $\sigma=\lambda\omega^k$,
$\omega=e^{2\pi i/m}$, of $\sigma^m=\alpha$ differs from $\lambda$, and the linearized companion system has a wave $\mathbf e_\sigma\,\phi(x+\sigma t)$,
with $\mathbf e_\sigma=(1,\sigma,\ldots,\sigma^{m-1})^{\mathsf T}$; its transverse part is the vector
$x^{(k)}=(\sigma^j-\lambda^j)_{1\leqslant j\leqslant m-1}$, and on such a wave
$\partial_t-\lambda\partial_x=(\sigma-\lambda)\partial_x$. The transverse equation therefore forces
$D(\alpha)x^{(k)}=x^{(k)}/(\sigma-\lambda)$, and $D(\alpha)$ is diagonalizable because these roots are distinct. The
map $\eta\mapsto1/(\eta-1)$ sends the unit circle without the point $1$ onto the line of real part $-\frac12$, which is where the eigenvalues
of $\lambda D(\alpha)$ lie.

\begin{proposition}[The spectrum of the transverse matrix]\label{prop:spectrum}
Let $\omega=e^{2\pi i/m}$ and $\theta_k=1/(\omega^k-1)$, $1\leqslant k\leqslant m-1$. The matrix
$D(\alpha)$ is diagonalizable, with eigenvalues $\theta_k/\lambda$ and eigenvectors
$x^{(k)}=(\lambda^j(\omega^{kj}-1))_{1\leqslant j\leqslant m-1}$. All eigenvalues of $\lambda D(\alpha)$ lie on
the line $\operatorname{Re}\theta=-\frac12$, at the heights $-\frac12\cot(\pi k/m)$. In particular
$D(\alpha)$ is invertible, and $D(\alpha)^{n+1}h\neq0$ for every $n$. The corner vector decomposes as
$h=\sum_k\frac{\overline{\theta_k}}{m}x^{(k)}$, and the first component of the leading effect is
\begin{equation}\label{eq:firstcomponent}
 \bigl(D(\alpha)^{n+1}h\bigr)_1=\frac{1}{m\lambda^n}\sum_{k=1}^{m-1}\overline{\theta_k}\,\theta_k^{\,n};
\end{equation}
for instance $\bigl(D(\alpha)h\bigr)_1=-\frac{m-1}{2m}$ and $\bigl(D(\alpha)^2h\bigr)_1=\frac{m^2-1}{12m\lambda}$.
\end{proposition}

\begin{proof}
\emph{Step 1: the eigenvectors.} Fix $k$ and put $\eta=\omega^k$, so that $\eta^m=1$ and $\eta\neq1$. By
\eqref{eq:varpiD} at $w=\alpha$, $D_{jl}(\alpha)=(\mathbf 1_{l<j}-\frac jm)\lambda^{j-1-l}$, and the component $j$ of
$D(\alpha)x^{(k)}$ is
\[
 \sum_{l=1}^{m-1}\Bigl(\mathbf 1_{l<j}-\frac jm\Bigr)\lambda^{j-1-l}\,\lambda^l(\eta^l-1)
 =\lambda^{j-1}\Bigl[\sum_{l=1}^{j-1}(\eta^l-1)-\frac jm\sum_{l=1}^{m-1}(\eta^l-1)\Bigr].
\]
By the sum of a geometric progression, $\sum_{l=1}^{j-1}(\eta^l-1)=\frac{\eta^j-1}{\eta-1}-1-(j-1)=\frac{\eta^j-1}{\eta-1}-j$
and $\sum_{l=1}^{m-1}(\eta^l-1)=\frac{\eta^m-1}{\eta-1}-m=-m$. The bracket is therefore
$\frac{\eta^j-1}{\eta-1}-j+j=\frac{\eta^j-1}{\eta-1}$, and
\[
 \bigl(D(\alpha)x^{(k)}\bigr)_j=\frac{\lambda^{j-1}(\eta^j-1)}{\eta-1}=\frac{1}{\lambda(\eta-1)}\,x^{(k)}_j,
 \qquad\text{that is,}\qquad D(\alpha)x^{(k)}=\frac{\theta_k}{\lambda}\,x^{(k)} .
\]

\emph{Step 2: a basis.} Let $\mathsf F=(\omega^{kj})_{0\leqslant j,k\leqslant m-1}$ be the matrix of the discrete Fourier transform,
which is invertible, being the Vandermonde matrix of the distinct numbers $1,\omega,\ldots,\omega^{m-1}$. Subtracting its
column $k=0$, whose entries are all equal to one, from each of the other columns does not change the determinant, and
produces the entries $\omega^{kj}-1$ in the columns $k\geqslant1$; the row $j=0$ becomes $(1,0,\ldots,0)$. Expanding the
determinant along this row,
\[
 \det\mathsf F=\det\bigl(\omega^{kj}-1\bigr)_{1\leqslant j,k\leqslant m-1}\neq0 .
\]
The eigenvectors $x^{(k)}$ are the columns of this matrix multiplied on the left by the invertible diagonal matrix
$\operatorname{diag}(\lambda^j)$, so they form a basis of $\C^{m-1}$, and $D(\alpha)$ is diagonalizable.

\emph{Step 3: the eigenvalues.} With $\varphi=\pi k/m\in(0,\pi)$, one has
$\omega^k-1=e^{2i\varphi}-1=e^{i\varphi}(e^{i\varphi}-e^{-i\varphi})=2i\sin\varphi\,e^{i\varphi}$, hence
\[
 \theta_k=\frac{e^{-i\varphi}}{2i\sin\varphi}=\frac{\cos\varphi-i\sin\varphi}{2i\sin\varphi}=-\frac12-\frac i2\cot\varphi .
\]
All the $\theta_k$ lie on the line $\operatorname{Re}\theta=-\frac12$, and none vanishes, so $D(\alpha)$ is invertible. Since
$h_1=\lambda/m\neq0$, the vector $h$ is not zero, and neither is $D(\alpha)^{n+1}h$.

\emph{Step 4: the corner vector.} We look for coefficients $c_k$ with $\sum_{k=1}^{m-1}c_kx^{(k)}=h$, that is, after division
of the component $j$ by $\lambda^j$, with $\sum_{k=1}^{m-1}c_k(\omega^{kj}-1)=j/m$ for $1\leqslant j\leqslant m-1$. Put
$c_0=-\sum_{k\geqslant1}c_k$. Then $\sum_{k=0}^{m-1}c_k\omega^{kj}=\sum_{k\geqslant1}c_k(\omega^{kj}-1)$, and the system becomes
\[
 \sum_{k=0}^{m-1}c_k\,\omega^{kj}=\frac jm\qquad(0\leqslant j\leqslant m-1),
\]
the equation for $j=0$ being the definition of $c_0$. The inverse discrete Fourier transform gives
$c_k=\frac1m\sum_{j=0}^{m-1}\frac jm\,\omega^{-kj}$. For $\eta^m=1\neq\eta$, the sum $S=\sum_{j=0}^{m-1}j\eta^j$ satisfies
\[
 (\eta-1)S=\sum_{j=1}^{m}(j-1)\eta^j-\sum_{j=0}^{m-1}j\eta^j=(m-1)\eta^m-\sum_{j=1}^{m-1}\eta^j=(m-1)+1=m,
\]
since $\sum_{j=1}^{m-1}\eta^j=-1$; hence $S=m/(\eta-1)$. With $\eta=\omega^{-k}$ this gives
$c_k=\frac{1}{m}\cdot\frac{1}{\omega^{-k}-1}=\frac{\overline{\theta_k}}{m}$ for $1\leqslant k\leqslant m-1$, because
$\overline{\omega^k}=\omega^{-k}$.

\emph{Step 5: the first component.} By Steps~1 and~4,
$D(\alpha)^{n+1}h=\sum_k\frac{\overline{\theta_k}}{m}\bigl(\frac{\theta_k}{\lambda}\bigr)^{n+1}x^{(k)}$, and
$x^{(k)}_1=\lambda(\omega^k-1)=\lambda/\theta_k$. The first component is therefore
$\sum_k\frac{\overline{\theta_k}}{m}\,\frac{\theta_k^{n+1}}{\lambda^{n+1}}\,\frac{\lambda}{\theta_k}$, which is \eqref{eq:firstcomponent}.

\emph{Step 6: the first two values.} The first row of $D(\alpha)$ is $D_{1l}(\alpha)=-\lambda^{-l}/m=\varpi_l(\alpha)$, and the
components of $D(\alpha)h$ are, by the sums $\sum_{l<j}l=\frac{j(j-1)}2$ and $\sum_{l=1}^{m-1}l=\frac{m(m-1)}2$,
\[
 \bigl(D(\alpha)h\bigr)_j=\frac{\lambda^{j-1}}{m}\Bigl[\sum_{l=1}^{j-1}l-\frac jm\sum_{l=1}^{m-1}l\Bigr]
 =\frac{\lambda^{j-1}}m\Bigl[\frac{j(j-1)}2-\frac{j(m-1)}2\Bigr]=-\frac{j(m-j)}{2m}\,\lambda^{j-1}.
\]
For $j=1$ this is $-\frac{m-1}{2m}$. Then, with $\sum_{j=1}^{m-1}j(m-j)=m\cdot\frac{m(m-1)}2-\frac{(m-1)m(2m-1)}6=\frac{m(m^2-1)}6$,
\[
 \bigl(D(\alpha)^2h\bigr)_1=\varpi(\alpha)\,D(\alpha)h=\sum_{j=1}^{m-1}\frac{\lambda^{-j}}{m}\,\frac{j(m-j)}{2m}\,\lambda^{j-1}
 =\frac{1}{2m^2\lambda}\cdot\frac{m(m^2-1)}6=\frac{m^2-1}{12m\lambda}.
\]
Compared with \eqref{eq:firstcomponent}, the value for $n=0$ is $\frac1m\sum_k\overline{\theta_k}=\frac1m\sum_k(-\frac12+\frac i2\cot\frac{\pi k}m)$,
in which the cotangents cancel in the pairs $k\leftrightarrow m-k$; and the value for $n=1$ gives
$\sum_k|\theta_k|^2=\sum_k\frac1{4\sin^2(\pi k/m)}=\frac{m^2-1}{12}$, which is the classical identity
$\sum_{k=1}^{m-1}\csc^2(\pi k/m)=(m^2-1)/3$, recovered here from the elementary sum above.
\end{proof}

The sums \eqref{eq:firstcomponent} are cotangent sums of Dedekind type. For every admissible datum, the first component of
\eqref{eq:leading} is, for $n=0$, $c_{m,0}k\bigl(-\frac{m-1}{2m}\bigr)s^3=-\frac{2m(m-1)}{3m-1}\lambda^{m-1}\mu k\,s^3$, and for $n=1$ it is
$c_{m,1}k\,\frac{m^2-1}{12m\lambda}\,s^6=\frac{m(m^2-1)}{4(3m-1)}\lambda^{m-2}\mu k\,s^6$. For $m=2$, where $D(\alpha)=-1/(2\lambda)$
and $h=\lambda/2$, \eqref{eq:leading} reads
$\delta r_1(0,s)=\frac{8(n+2)}{5(n+1)}\lambda\mu k\,(-2\lambda)^{-n-1}\frac\lambda2\,s^{3n+3}+O(s^{3n+4})$, which for $n=1$ is
$\frac{12}{5}\lambda\mu k\cdot\frac{1}{4\lambda^2}\cdot\frac\lambda2\,s^6=\frac3{10}\mu k\,s^6$.

The first component may vanish while the vector does not. For $m=3$, $\omega-1=-\frac32+\frac{\sqrt3}2i=\sqrt3\,e^{5\pi i/6}$, so
$\theta_1=3^{-1/2}e^{-5\pi i/6}=3^{-1/2}e^{7\pi i/6}$ and $\theta_2=\overline{\theta_1}$. The sum in \eqref{eq:firstcomponent} is then
\[
 \overline{\theta_1}\,\theta_1^{\,n}+\theta_1\,\overline{\theta_1}^{\,n}=2|\theta_1|^2\operatorname{Re}\theta_1^{\,n-1}
 =\frac23\cdot3^{-(n-1)/2}\cos\frac{7\pi(n-1)}6,
\]
which vanishes exactly when $\frac{7(n-1)}6\in\frac12+\Z$, that is, $7(n-1)\equiv3\pmod 6$, or, since $7\equiv1\pmod6$,
$n\equiv4\pmod6$. For the second component, $x^{(k)}_2=\lambda^2(\omega^{2k}-1)=\lambda^2(\omega^k+1)/\theta_k$ and $\omega+1=e^{\pi i/3}$, so
that $\bigl(D(\alpha)^{n+1}h\bigr)_2=\frac{\lambda^{1-n}}3\bigl(\overline{\theta_1}\theta_1^{\,n}e^{\pi i/3}+\theta_1\overline{\theta_1}^{\,n}e^{-\pi i/3}\bigr)$ is
proportional to $\cos\bigl(\frac{7\pi(n-1)}6+\frac\pi3\bigr)$, which vanishes exactly when $n\equiv2\pmod6$; the two components never
vanish together, as \cref{prop:spectrum} requires. For $m=3$ the lifted jets $V_1$ and $V_2$ are the traces of $\partial_t\partial_xu$ and of
$\partial_t^2u$: when $n\equiv4\pmod6$, the trace of $\partial_t\partial_xu$ on the initial covering does not see the change of parameter at
the order $s^{3n+3}$, but the trace of $\partial_t^2u$ does.

\subsection{The classification}\label{sec:classtheorem}
\begin{theorem}[Classification of the normalized solutions]\label{thm:classification}
The map $\mathfrak b\mapsto u_{\mathfrak b}$ is a bijection from the set of germs $\mathfrak b\in\C\{t\}$
with $\mathfrak b(0)=\nu/3$ onto the set of normalized solutions with datum $f$ and root $\lambda$. For a
normalized solution $u=u_{\mathfrak b}$, the germ $\mathfrak b$ is the speed at which the curve $z=0$,
where all the lower jets of $u$ vanish, crosses the characteristic labels.
\end{theorem}

The proof has two halves, which the following diagram shows as a loop:
\[
\begin{tikzcd}[column sep=7.2em,row sep=3.4em]
 \mathfrak b \arrow[r,"\text{\cref{thm:goursatexists}}"] & (v_{\mathfrak b},J_{\mathfrak b},\rr_{\mathfrak b})
  \arrow[r,"{\substack{\text{\cref{thm:ramified}}\\ \text{\cref{lem:cubic}}}}"] & u \arrow[d,"\text{Steps 3--5}"] \\
 \varrho \arrow[u,"{\mathfrak b=\partial_t\varrho(t,0)}"] & L \arrow[l,"\text{Step 7}"] &
  \Sigma_B \arrow[l,"\text{Step 6}"]
\end{tikzcd}
\]
The upper row is the construction, and it is injective, because different parameters give different traces of the
jets of order $m-1$ on the initial covering (\cref{thm:leading,prop:spectrum}). The lower row starts from any
normalized solution $u$: on its covering surface $\Sigma_B$ the jets of $u$ of order at most $m-1$ lift holomorphically
and satisfy the rank-one condition on the curve $z=0$ (Steps~3 to~5); the critical curve is characteristic, a fact that
uses $\beta\neq0$, so that the characteristic field lifts to a holomorphic field $L$ (Step~6); the labels $\varrho$ of
this field are rebuilt from the initial line, and the speed at which the curve $z=0$ crosses them defines the germ
$\mathfrak b$ (Step~7); the uniqueness of the auxiliary problem then identifies $u$ with $u_{\mathfrak b}$ (Step~8).

\begin{proof}
\emph{Step 1: the map is well defined.} Let $\mathfrak b(0)=\nu/3$. By \cref{lem:cubic}, the covering of $u_{\mathfrak b}$ is
presented by $z^3=pz+q$ with $(p,q)$ local coordinates, $p(0,x)=0$, $q(0,x)=x$, $q_t(0,0)=\lambda$ and $z(0,s)=s$. By
\eqref{eq:iterateI} and \eqref{eq:amplitudes}, the lifted solution is $U=I^{m-1}(A_0+A_1z+A_2z^2)$ with amplitudes expressed in
$(p,q)$; every regular determination satisfies \eqref{eq:pde} by \cref{thm:ramified}, and $U(0,s)=\widehat f(s)$ on $z=s$ by
\cref{prop:jettower}. Hence $u_{\mathfrak b}$ is a normalized solution.

\emph{Step 2: injectivity.} Let $\mathfrak b\neq\mathfrak b'$ satisfy $\mathfrak b(0)=\mathfrak b'(0)=\nu/3$, and write
$\mathfrak b'-\mathfrak b=k t^n+O(t^{n+1})$ with $k\neq0$ and $n\geqslant1$. By \cref{thm:leading},
\[
 \rr_{\mathfrak b'}(0,s)-\rr_{\mathfrak b}(0,s)=c_{m,n}\,k\,D(\alpha)^{n+1}h\;s^{3n+3}+O(s^{3n+4}),
\]
where $c_{m,n}\neq0$ because $\lambda\neq0$ and $\mu\neq0$, and $D(\alpha)^{n+1}h\neq0$ by \cref{prop:spectrum}. Hence there is an index $j$
with $r^{\mathfrak b'}_j(0,\cdot)\neq r^{\mathfrak b}_j(0,\cdot)$, and, since $V^{\mathfrak b}_j(0,s)=F_j(f_{m-1}(s))+r^{\mathfrak b}_j(0,s)$
with the same first term for both parameters, the germs $V^{\mathfrak b'}_j(0,\cdot)$ and $V^{\mathfrak b}_j(0,\cdot)$ differ. A
nonzero germ of one variable has isolated zeros, so there are points $s_0\neq0$, arbitrarily close to $0$, with
$V^{\mathfrak b'}_j(0,s_0)\neq V^{\mathfrak b}_j(0,s_0)$. The point $(0,x_0)$, $x_0=s_0^3\neq0$, is a regular point of the base,
since the branch locus meets the line $t=0$ only at $x=0$. Near it, each solution has three determinations, lifted through the
three points $(0,\omega_3^ls_0)$, $l=0,1,2$, and they take at $t=0$ the values $\widehat f(\omega_3^ls)$, where $s$ is the local
inverse of $s\mapsto s^3$ near $s_0$. These three values are distinct: $\widehat f(\omega_3^ls)=s^{3(m-1)}\psi(\omega_3^ls)$, and
$\psi(\omega_3^ls)-\psi(\omega_3^{l'}s)=\psi'(0)(\omega_3^l-\omega_3^{l'})s+O(s^2)\neq0$ for $l\neq l'$ and small $s\neq0$, since
$\psi'(0)\neq0$. Suppose that $u_{\mathfrak b}=u_{\mathfrak b'}$. Then the determination of $u_{\mathfrak b'}$ that equals the
determination of $u_{\mathfrak b}$ lifted through $(0,s_0)$ has the same values on $t=0$, hence is also lifted through
$(0,s_0)$. The two equal functions have equal derivatives $\partial_t^j\partial_x^{m-1-j}$ at $(0,x_0)$, whose values are
$V^{\mathfrak b}_j(0,s_0)$ and $V^{\mathfrak b'}_j(0,s_0)$ by \cref{prop:jettower}. This contradicts the choice of $s_0$, so
$u_{\mathfrak b}\neq u_{\mathfrak b'}$.

\emph{Step 3: a coordinate system on the covering surface.} Let $u=I^{m-1}(a_0+a_1z+a_2z^2)$ be a normalized solution,
with covering surface $\Sigma_B=\{z^3=p(t,x)z+q(t,x)\}$. Since $p(0,x)=0$ and $q(0,x)=x$, one has $p_x(0,0)=0$ and
$q_x(0,0)=1$, so the Jacobian matrix of $(p,q)$ at the origin is $\bigl(\begin{smallmatrix}p_t&0\\\lambda&1\end{smallmatrix}\bigr)$,
with determinant $p_t(0,0)$, which is not zero because $(p,q)$ are coordinates. The inverse
$(t,x)=(T(p,q),\mathcal Y(p,q))$ has the Jacobian matrix
$\frac1{p_t}\bigl(\begin{smallmatrix}1&0\\-\lambda&p_t\end{smallmatrix}\bigr)$ at the origin, so that $T_p(0,0)=1/p_t(0,0)$ and
$T_q(0,0)=0$. On $\Sigma_B$ the functions $(p,z)$ are coordinates, with $q=z^3-pz$, and the function $t=T(p,z^3-pz)$ has, at the
origin, the derivative $T_p(0,0)\neq0$ in $p$ and the derivative $T_q\cdot(3z^2-p)=0$ in $z$. Hence $(t,z)$ are also coordinates on
$\Sigma_B$. Write the projection as $x=\widehat X(t,z)$; at $t=0$ the relation $z^3=q(0,x)=x$ gives $\widehat X(0,z)=z^3$.

\emph{Step 4: holomorphic lifts of the jets.} On a regular sheet the derivations of the base are
$\partial_t=p_t\partial_p+q_t\partial_q$ and $\partial_x=p_x\partial_p+q_x\partial_q$, with holomorphic coefficients, and $\partial_p$,
$\partial_q$ commute. Expanding $\partial_t^j\partial_x^{r-j}u$ by the Leibniz rule gives a finite sum of terms
$c\,\partial_q^a\partial_p^bu$ with $1\leqslant a+b\leqslant r$ when $r\geqslant1$, and $c$ a polynomial in the derivatives of
$p_t,q_t,p_x,q_x$. Since $u\in I^{m-1}(\cA)$, \cref{lem:otherderivative} shows that $\partial_q^a\partial_p^bu$ extends
holomorphically for $a+b\leqslant m-1$ and vanishes on $z=0$ for $a+b<m-1$. Hence all the physical jets of order at most
$m-1$ have holomorphic lifts $\widehat\jj_{r,j}$ to $\Sigma_B$, and those of order $r<m-1$ vanish on $z=0$, the case
$r=0$ being $u=I^{m-1}(\cdot)$ itself. We write $\widehat V_j=\widehat\jj_{m-1,j}$ and $\widehat v=\widehat V_0$, so that
$\widehat v(0,z)=f_{m-1}(z)$, because $u(0,s^3)=\widehat f(s)$ on $z=s$ and $f_{m-1}$ is the lift of $\partial_x^{m-1}f$.

\emph{Step 5: the lifted system and the rank-one condition.} Every regular determination satisfies \eqref{eq:pde}, so
\cref{prop:lifted}, applied to the parametrization $(t,z)\mapsto(t,\widehat X(t,z))$, shows that the $\widehat V_j$ satisfy the
lifted system \eqref{eq:lifted1}--\eqref{eq:lifted2} with $\widehat X$ and $\widehat J=\partial_z\widehat X$ in place of $X$ and $J$,
the critical locus included. On a regular sheet the chain rule gives
$d\widehat\jj_{m-2,j}=\widehat V_{j+1}\,dt+\widehat V_j\,d\widehat X$, and both sides are holomorphic one-forms, so the identity holds
everywhere. Restricting it to the curve $z=0$, parametrized by $t$, where $\widehat\jj_{m-2,j}$ vanishes, gives
$\widehat V_{j+1}(t,0)+\partial_t\widehat X(t,0)\,\widehat V_j(t,0)=0$, and by induction on $j$
\[
 \widehat V_j(t,0)=\widehat v(t,0)\,\widehat\kappa(t)^j,\qquad \widehat\kappa(t)=-\partial_t\widehat X(t,0),
\]
which is the rank-one condition \eqref{eq:rankone} on the curve $z=0$.

\emph{Step 6: the characteristic field lifts.} Differentiating $z^3-p(t,\widehat X)z-q(t,\widehat X)=0$ in $z$ gives
$\widehat J=(3z^2-p)/(p_xz+q_x)$, so $\widehat J(0,z)=3z^2$ and $\partial_t\widehat J(0,0)=-p_t(0,0)\neq0$; differentiating in $t$ at the
origin gives $q_t(0,0)+q_x(0,0)\partial_t\widehat X(0,0)=0$, that is $\partial_t\widehat X(0,0)=-\lambda$. By the implicit function theorem
the critical locus $\{\widehat J=0\}$ is a smooth curve through the origin, and $(\widehat J,z)$ are coordinates near the origin. On
this curve the lifted system reduces to
$\partial_z\widehat V_{j+1}=-\partial_t\widehat X\,\partial_z\widehat V_j$ and $\widehat v\,\partial_z\widehat v=-\partial_t\widehat X\,\partial_z\widehat V_{m-1}$, so that
$\partial_z\widehat V_j=(-\partial_t\widehat X)^j\partial_z\widehat v$ by induction, and
\[
 \widehat v\,\partial_z\widehat v=(-\partial_t\widehat X)^m\,\partial_z\widehat v .
\]
Since $\partial_z\widehat v(0,0)=f_{m-1}'(0)=\beta\neq0$, the factor $\partial_z\widehat v$ does not vanish near the origin, and
$(-\partial_t\widehat X)^m=\widehat v$ on the critical curve. The $m$th roots of $w\in D_\alpha$ are $a(w)\omega^l$, $0\leqslant l<m$,
which are distinct; the quotient $-\partial_t\widehat X/a(\widehat v)$ is therefore a continuous function on the connected curve
with values among the $m$th roots of unity, and it equals $1$ at the origin, where $-\partial_t\widehat X=\lambda=a(\alpha)$. Hence
$\partial_t\widehat X+a(\widehat v)$ vanishes on the curve $\{\widehat J=0\}$, and Hadamard's lemma in the coordinate $\widehat J$ shows that
$c=(\partial_t\widehat X+a(\widehat v))/\widehat J$ is holomorphic. The holomorphic field $L=\partial_t-c\,\partial_z$ satisfies
\[
 d\pi(L)=\partial_t+\bigl(\partial_t\widehat X-c\,\widehat J\bigr)\partial_x=\partial_t-a(\widehat v)\,\partial_x ,
\]
because $d\pi(\partial_t)=\partial_t+\partial_t\widehat X\,\partial_x$ and $d\pi(\partial_z)=\widehat J\,\partial_x$: it is the lifted characteristic field.

\emph{Step 7: the parameter.} Let $\varrho$ be the solution of the linear equation $\partial_t\varrho=c\,\partial_z\varrho$ with
$\varrho(0,z)=z$, given by the theorem of Cauchy and Kovalevskaya, the line $t=0$ being non-characteristic; then $L\varrho=0$,
and $(t,\varrho)$ are coordinates, since $\partial_z\varrho(0,0)=1$. Put $\sigma(t)=\varrho(t,0)$, so that $\sigma(0)=0$, and
\[
 \mathfrak b=\sigma',\qquad s=\varrho-\sigma(t).
\]
Since $\varrho(t,\cdot)$ is injective near $0$, the curve $s=0$ is the curve $z=0$. At $t=0$, $s=\varrho=z$, so the projection
$X(t,s)=\widehat X(t,z)$ satisfies $X(0,s)=s^3$. In the coordinates $(t,\varrho)$ the field $L$ is $\partial_t$ at fixed $\varrho$, and in
the coordinates $(t,s)$, since $\partial s/\partial t$ at fixed $\varrho$ is $-\sigma'(t)$, it is $\partial_t-\mathfrak b(t)\partial_s$. Applying
$L$ to the function $X$ gives the $\partial_x$-component of $d\pi(L)$, so that $X_t-\mathfrak b\,X_s=-a(v)$, with $v=\widehat v$ in the new
coordinates: the projection is adapted to $v$ and $\mathfrak b$ in the sense of \cref{def:adapted}, with $J=X_s$.

\emph{Step 8: identification with $u_{\mathfrak b}$.} In the coordinates $(t,s)$ put $V_j=\widehat V_j$ and $r_j=V_j-F_j(v)$. The lifted
system holds in these coordinates, by \cref{prop:lifted}, since the parametrization is again of the form $(t,s)\mapsto(t,X(t,s))$.
By \cref{prop:compatibility}, $J_t-\mathfrak bJ_s=-a'(v)v_s$ and $J(0,s)=3s^2$; by \cref{prop:triangular}, \eqref{eq:recurrence} and
\eqref{eq:leftkernel} hold; and by \cref{prop:goursatreduction}, $(v,J,\rr)$ solves \eqref{eq:goursat}. The data hold too:
$v(0,s)=f_{m-1}(s)$, $J(0,s)=3s^2$, and the rank-one condition of Step~5 on $s=0$, with $\kappa=-\partial_tX(t,0)$ as in
\eqref{eq:kappa}, is the boundary condition of \eqref{eq:goursatdata} by \cref{prop:boundary}. The uniqueness in
\cref{thm:goursatexists} gives $(v,J,\rr)=(v_{\mathfrak b},J_{\mathfrak b},\rr_{\mathfrak b})$. The projection is then that of
$u_{\mathfrak b}$, by the uniqueness in \cref{prop:compatibility}, and the lifted lower jets, which satisfy \eqref{eq:jettower} by the
chain rule on the regular sheets and vanish on $s=0$ by Step~4, are those of $u_{\mathfrak b}$ by the uniqueness in
\cref{prop:jettower}. In particular the lifted solutions coincide, and $u=u_{\mathfrak b}$.

\emph{Step 9: the value of the parameter.} The function $z$ generates the algebra of the covering: the local ring of the smooth
surface $\Sigma_B$ is $\C\{t,x,z\}/(z^3-pz-q)$, which is $\OO_B[z]/(z^3-pz-q)$ by the Weierstrass division theorem, $z^3-pz-q$ being a
Weierstrass polynomial in $z$. Moreover $z^3=pz+q$, $p(0,x)=0$, $q(0,x)=x$, and $z$ vanishes on $s=0$, which is the curve $z=0$. By
\cref{prop:bnecessary}, $\mathfrak b(0)=\nu/3$, which proves surjectivity. The construction of Step~7 also shows that $\mathfrak b$ is the
speed at which the curve $z=0$ crosses the characteristic labels $\varrho$.
\end{proof}

By \cref{sec:adapted}, $\mathfrak b\equiv0$ exactly when the section is characteristic. It is then the characteristic
through the vertex, along which a simple wave carries the corner state, and this state satisfies the rank-one
condition, since $F_j(\alpha)=\alpha\lambda^j$. The solution with $\mathfrak b\equiv0$ is therefore the simple wave, every
other parameter changes the transverse coordinates (\cref{thm:leading}), and the normalization allows
$\mathfrak b\equiv0$ exactly when $\nu=0$; the next corollary makes this precise.

\begin{corollary}[Non-uniqueness and simple waves]\label{cor:nonuniqueness}
For every admissible datum and every root, the normalized solutions form a family parametrized by one
holomorphic germ of one variable, $\mathfrak b\in\nu/3+t\,\C\{t\}$. The solution $u_{\mathfrak b}$ is a
simple wave if and only if $\mathfrak b\equiv0$; consequently the normalized class contains a simple
wave if and only if $\nu=0$, and then exactly one.
\end{corollary}

\begin{proof}
\emph{The family.} The first assertion is \cref{thm:classification}.

\emph{The parameter zero gives a simple wave.} Let $\mathfrak b\equiv0$, and consider $v(t,s)=f_{m-1}(s)$, $\rr\equiv0$, and
$J(t,s)=3s^2-t\,a'(f_{m-1}(s))f_{m-1}'(s)$. The first equation of \eqref{eq:goursat} holds because $v_t=0$, $\mathfrak b=0$ and $\rr=0$, so that both
of its sides vanish; the third holds because $\rr=0$, so that $\rr_s=0=J\EE\,\rr_t$; and the second holds because $J_t=-a'(v)v_s$
by the definition of $J$, while the term $\mathfrak bJ_s$ vanishes. On $s=0$, $v(t,0)=f_{m-1}(0)=\alpha$, and with
$\mathfrak b=0$ the boundary map is $\HH_{0,j}(\alpha,J)=\alpha\,a(\alpha)^j-F_j(\alpha)=\alpha\lambda^j-\lambda^{m+j}=0$, so that the
condition $\rr(t,0)=0$ of \eqref{eq:goursatdata} holds. By the uniqueness in \cref{thm:goursatexists}, this is the solution with
$\mathfrak b\equiv0$; its transverse coordinates vanish identically, so $u_0$ is a simple wave.

\emph{Every other parameter gives a solution that is not a simple wave.} Let $\mathfrak b\not\equiv0$ and write
$\mathfrak b=k t^n+O(t^{n+1})$ with $k\neq0$. \Cref{thm:leading}, with the unprimed parameter $0$ and the primed parameter
$\mathfrak b$, gives $\rr_{\mathfrak b}(0,s)=\rr_{\mathfrak b}(0,s)-\rr_0(0,s)=c_{m,n}k D(\alpha)^{n+1}h\,s^{3n+3}+O(s^{3n+4})$, which is not
zero by \cref{prop:spectrum}. The functions $r^{\mathfrak b}_j=V^{\mathfrak b}_j-F_j(v_{\mathfrak b})$ are the lifts of
$\partial_t^j\partial_x^{m-1-j}u_{\mathfrak b}-F_j(\partial_x^{m-1}u_{\mathfrak b})$, which do not depend on the parametrization, so
$u_{\mathfrak b}$ is not a simple wave.

\emph{The normalized simple waves.} By \cref{thm:classification} the normalized solutions are the $u_{\mathfrak b}$ with
$\mathfrak b(0)=\nu/3$. The only simple wave among all the $u_{\mathfrak b}$ is $u_0$, and it is normalized if and only if $0=\nu/3$,
that is, $\nu=0$.
\end{proof}

This corrects a published expectation. In \cite{Dutykh2025} the conjectured existence was accompanied by the expectation that,
once a root of the characteristic equation is chosen, which fixes $q_t(0,0)$, the solution of the conjectured form is unique:
the preface states that the solution is ``morally'' unique once the root is fixed \cite[p.~64]{Dutykh2025}, and the paragraph
following Remark~7.2 that ``it is very likely that the solution under the form (7.2) will be unique'' \cite[p.~110]{Dutykh2025}.
By \cref{thm:classification,cor:nonuniqueness} this fails for every admissible datum and every root. The correct statement is that
the normalized solutions with a given datum and root are in bijection with the germs $\mathfrak b\in\nu/3+t\,\C\{t\}$, and that two
different germs give different solutions, already distinguished by the traces of the derivatives of order $m-1$ on the initial
covering (\cref{thm:leading}); the freedom cannot be removed by a change of presentation, since these traces do not depend on the
presentation. For the datum $x+\frac34x^{4/3}$ of the first numerical experiment of \cite[(7.5)]{Dutykh2025}, with $m=2$ and the root
$\lambda=1$, one has $f_1(s)=1+s$, $\mu=\frac12$ and $\nu=-\frac18$, and the normalized solutions with
$\mathfrak b=-\frac1{24}+k t+O(t^2)$ satisfy, by the case $m=2$, $n=1$ above,
\[
 \partial_tu(0,s^3)=\frac23(1+s)^{3/2}+\frac13+r^{(0)}_1(s)+\frac3{20}\,k\,s^6+O(s^7),
\]
where $r^{(0)}_1(s)=r_1(0,s)$ for the parameter $\mathfrak b\equiv-\frac1{24}$; different values of $k$ give different solutions
with this very datum. The numerical
experiments of \cite{Dutykh2025} concern the fixed points of a map that also imposes the conditions (7.4b) of that paper on the
coefficients, and they are not contradicted: they suggest that this map selects one member of the family, and which one is an open
question. The classification also measures the freedom created by the failure, at one point, of the hypothesis of the theorem of
Cauchy and Kovalevskaya (\cref{sec:freedom}): it is one function of one variable, whatever the order $m$, whereas a Cauchy problem at a
regular point of the initial line with the single datum $u(0,x)$ would leave the $m-1$ traces $\partial_t^ju(0,x)$,
$1\leqslant j\leqslant m-1$, free. The next section leaves the complex domain and reads the real traces of these solutions.

\section{From complex ramification to the real cusp}\label{sec:real}

The solutions of \cref{thm:main} are holomorphic on their normalization; what fails, on the real
slice, is their projection as a single-valued classical solution. This section and the next show
how the complex covering explains where and how the real classical description breaks down, and how
the same covering determines the leading states, strength and direction of a conservative shock.
The mechanism is the following, as \cref{fig:birth} of the introduction shows. For real compressive data, two conjugate complex
branch points approach the real axis while the real solution still has one regular sheet; they meet
at $t=0$, where a derivative of order $m$ becomes infinite although the jet of order $m-1$ stays
bounded; for $t>0$ the cubic opens into a real cusp containing three real sheets, whose two outer
sheets supply distinct incoming states separated by order $\sqrt t$. A shock is then a jump of the
jet of order $m-1$, the potential and its lower jets staying continuous, and \cref{sec:shock}
constructs one inside the cusp from the outer sheets, correcting them by $O(t^{3/2})$ so that
conservation holds exactly.

The scope of these two sections is stated once here. All results are local near the vertex of the
cusp. The time $t=0$ is the singular time prescribed by the ramified datum; we do not compute a first
singular time for smooth data. The shock of \cref{thm:shock} is a conservative compressive weak
solution on a shrinking neighbourhood of the front, with jets matched to the incident sheets; no
initial trace on an interval, no entropy selection for $m>2$, and no uniqueness are asserted, and for
$m>2$ the companion system is not hyperbolic, so compression refers to the selected family only. In
these sections $u$ is the solution of \cref{thm:main}, constructed with $\mathfrak b\equiv\nu/3$.

\subsection{The Burgers benchmark, and a correction}\label{sec:burgers}
For this subsection only take $m=1$, the equation $\partial_tu=u\,\partial_xu$, and the real datum
$u(0,x)=\sqrt[3]{x}$, outside the admissible framework but transparent; the same example is treated in
\cite[\S4.3.1]{Dutykh2025}, and, up to a sign, in \cite[Section~2.1]{Caflisch1993}. Its complex characteristic
solution is $x=\varrho^3-t\varrho$, $u=\varrho$, that is $u^3-tu-x=0$; the critical locus
$3\varrho^2=t$ has image the cusp $4t^3=27x^2$, and the exact factorization
\begin{equation}\label{eq:burgersfactor}
 \bigl(4t^3-27x^2\bigr)\big|_{x=\varrho^3-t\varrho}=(3\varrho^2-t)^2(4t-3\varrho^2)
\end{equation}
(with $a=\varrho^2$, both sides equal $4t^3-27a^3+54a^2t-27at^2$, since $27x^2=27a(a-t)^2$ and
$(3a-t)^2(4t-3a)=(9a^2-6at+t^2)(4t-3a)$) separates two events along a real label $\varrho\neq0$: at $t=3\varrho^2/4$ the other two roots
collide while $u=\varrho$ stays simple, and at $t=3\varrho^2$ the root $\varrho$ itself becomes double;
for $\varrho>0$ it passes there from the largest real root to the middle one. Two labels
$0<\varrho_1<\varrho_0$ have projected characteristics meeting at
\begin{equation}\label{eq:burgersmeeting}
 T=\varrho_0^2+\varrho_0\varrho_1+\varrho_1^2,\qquad
 x=-\varrho_0\varrho_1(\varrho_0+\varrho_1),\qquad 3\varrho_1^2<T<3\varrho_0^2 .
\end{equation}
Indeed, the equation $\varrho_0^3-T\varrho_0=\varrho_1^3-T\varrho_1$ gives $T=(\varrho_0^3-\varrho_1^3)/(\varrho_0-\varrho_1)$, which is the
first formula, and then $x=\varrho_0^3-T\varrho_0=-\varrho_0^2\varrho_1-\varrho_0\varrho_1^2$; the inequalities follow from
$T-3\varrho_1^2=(\varrho_0-\varrho_1)(\varrho_0+2\varrho_1)>0$ and $3\varrho_0^2-T=(\varrho_0-\varrho_1)(2\varrho_0+\varrho_1)>0$. The smaller label has
therefore passed its own fold before the meeting, and the larger one has not.

The conservative entropy solution is, however, not described by these meetings. For $t>0$ take the
smallest real root on $x<0$ and the largest on $x>0$; the traces at $x=0$ are $u_\mp=\mp\sqrt t$. The
flux $\mathfrak f(u)=-u^2/2$ takes the same value on both, so $x=0$ is a stationary conservative
shock, and $\mathfrak f'(u_-)=\sqrt t>0>-\sqrt t=\mathfrak f'(u_+)$. For a convex entropy $\mathscr E$
with flux $\mathfrak q'=\mathscr E'\mathfrak f'$, the production on the front is
\[
 [\mathfrak q]=-\int_{-\sqrt t}^{\sqrt t}w\,\mathscr E'(w)\,dw
 =-\int_0^{\sqrt t}w\bigl(\mathscr E'(w)-\mathscr E'(-w)\bigr)\,dw\leqslant0 .
\]
The smallest root is smooth on $x<2(t/3)^{3/2}$ and the largest on $x>-2(t/3)^{3/2}$, and both tend to
$\sqrt[3]{x}$ as $t\downarrow0$; by Kru\v{z}kov's uniqueness theorem \cite{Kruzkov1970}, applied in the cones of dependence,
on which both solutions are bounded, this is the entropy solution.
Its shock is present from $t=0^+$, at $x=0$. A positive label reaches it at $t=\varrho^2$, before its
own fold at $3\varrho^2$, and the meeting point in \eqref{eq:burgersmeeting} lies at $x<0$, off the
shock: for $\varrho_0=1$, $\varrho_1=\frac12$ the meeting is at $(t,x)=(\frac74,-\frac34)$, where the
entropy solution is the smooth root $-\frac32$ of $u^3-\frac74u+\frac34$, both characteristics having
been absorbed by the stationary shock at the times $1$ and $\frac14$. This corrects the formulation of
\cite[\S4.3.1, pp.~90--92]{Dutykh2025}, which states that the real solution with datum $x^{1/3}$ ``will
have a shock at time $t_0$'' at the meeting point of two characteristics, the appearance of the shock
being explained by the earlier change of determination of one of them. What the meeting shows is that
no classical solution persists up to the time $t_0$; the shock of the entropy solution is stationary
at $x=0$ from the initial time, and the characteristics followed beyond their absorption are
continuations of the multivalued solution, not characteristics of the entropy solution. The same
caveat applies to the corresponding sentence of Appendix~C of \cite{Dutykh2025}. \Cref{fig:burgers} draws
this benchmark: the characteristics, the stationary shock, the cusp and the meeting point.

\begin{figure}[tbp]
\centering
\includegraphics[width=\textwidth]{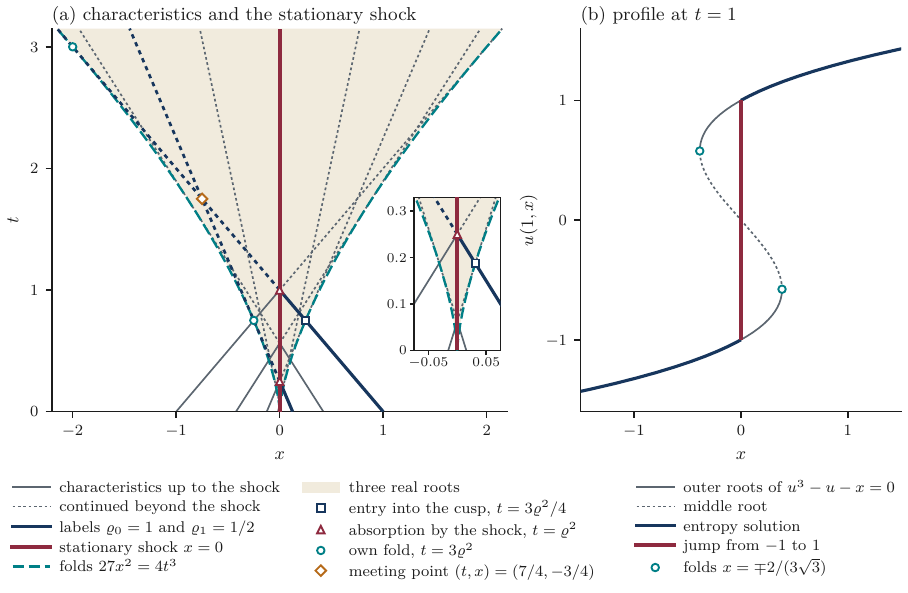}
\caption{The Burgers benchmark of \cref{sec:burgers}, the case $m=1$: $\partial_tu=u\,\partial_xu$ with $u(0,x)=\sqrt[3]{x}$.
(a) The characteristics $x=\varrho^3-t\varrho$, drawn solid up to the stationary shock $x=0$ and dotted beyond it, as
characteristics of the multivalued solution, and the cusp $27x^2=4t^3$. The label $\varrho_0=1$ enters the cusp at
$t=\frac34$, is absorbed by the shock at $t=1$ and reaches its own fold at $t=3$; the label $\varrho_1=\frac12$ does so at
$t=\frac3{16}$, $\frac14$ (inset) and $\frac34$. The two labels meet at $(t,x)=(\frac74,-\frac34)$, off the shock, after
the fold of the smaller label and before that of the larger one, as \cref{thm:ordering} states near the vertex for
every $m\geqslant2$. (b) At
$t=1$: the three roots of $u^3-u-x=0$, the entropy solution, made of the smallest root for $x<0$ and the largest for
$x>0$, and its jump from $-1$ to $1$ at $x=0$.}
\label{fig:burgers}
\end{figure}

\subsection{The effective singularities}\label{sec:effective}
Return to $m\geqslant2$. Straighten the characteristic field by the labels
$\varrho=s+\frac{\nu}{3}t$, and write $Y(t,\varrho)=X(t,\varrho-\frac\nu3t)$, $K=Y_\varrho$, and
$\widetilde{\jj}_{k,j}$, $\widetilde V_j$, $\widetilde v$, $\widetilde z$ for the functions of
\cref{sec:reconstruction,sec:normalform} in these coordinates. Then, with subscripts $t$ at fixed
$\varrho$,
\begin{equation}\label{eq:Yredresse}
 Y_t=-a(\widetilde v),\qquad Y(0,\varrho)=\varrho^3,\qquad K_t=-a'(\widetilde v)\,\widetilde v_\varrho,
\end{equation}
so that $\varrho$ is a characteristic label: $t\mapsto(t,Y(t,\varrho))$ has the selected
characteristic speed. Unlike the Burgers case, $\widetilde v_t\neq0$ in general: the characteristics
need not be straight and $\widetilde v$ need not be constant along them.

The pole that the next proposition exhibits has a transparent meaning: at fixed $t$, neighbouring labels are
separated by $dx=K\,d\varrho$, while their states are separated by $dv=\widetilde v_\varrho\,d\varrho$. The gradient
becomes infinite because the projected separation collapses while the separation of states does not; nothing is
singular on the normalization.

\begin{proposition}[Sheetwise ramification and a genuine pole]\label{prop:effective}
There is a nowhere vanishing holomorphic function $e_\pi$ with $e_\pi(0,0)=1$ such that
\begin{equation}\label{eq:criticalfactor}
 K=e_\pi\bigl(3\widetilde z^2-p\circ\pi\bigr),\qquad
 \Delta\circ\pi=\bigl(3\widetilde z^2-p\circ\pi\bigr)^2\bigl(4p\circ\pi-3\widetilde z^2\bigr).
\end{equation}
All physical jets of $u$ of order at most $m-1$ have holomorphic lifts, while on every sheet
$(\partial_x^mu)\circ\pi=\widetilde v_\varrho/K$ with $\widetilde v_\varrho(0,0)=\beta\neq0$. A preimage of
a smooth point of the branch locus is either critical, and the two determinations through it ramify,
or regular, and the determination through it is holomorphic at that base point.
\end{proposition}

\begin{proof}
\emph{Step 1: the factor of $K$.} The change of variables $(t,\varrho)\mapsto(t,s)=(t,\varrho-\frac\nu3t)$ has Jacobian
determinant one, and $\partial_\varrho$ at fixed $t$ is $\partial_s$ at fixed $t$; hence $K=Y_\varrho$ is the function $J=X_s$
written in the labels. By \eqref{eq:criticalchange},
\[
 K=e_\pi\,\bigl(3\widetilde z^2-p\circ\pi\bigr),\qquad e_\pi=\frac{\det D\Theta}{\det D\Phi\circ\pi},
\]
a quotient of two holomorphic functions that do not vanish near the origin, both equal to $\mu$ at the origin by
\cref{lem:cubic}; so $e_\pi$ has no zero and $e_\pi(0,0)=1$.

\emph{Step 2: the discriminant.} On the normalization, $q\circ\pi=\widetilde z^3-(p\circ\pi)\,\widetilde z$. Writing $P=p\circ\pi$ and
$a=\widetilde z^2$, so that $(q\circ\pi)^2=a(a-P)^2$,
\[
 \Delta\circ\pi=4P^3-27\,a(a-P)^2=(3a-P)^2(4P-3a),
\]
by the identity verified after \eqref{eq:burgersfactor}, with $(P,a)$ in place of $(t,\varrho^2)$. This is the second
relation of \eqref{eq:criticalfactor}.

\emph{Step 3: the jets.} The physical jets of order at most $m-1$ have the holomorphic lifts $\jj_{k,j}$ of
\cref{prop:jettower}. By \eqref{eq:pole}, $(\partial_x^mu)\circ\pi=v_s/J$ on every sheet, which is $\widetilde v_\varrho/K$ in
the labels, and $\widetilde v_\varrho(0,0)=v_s(0,0)=f_{m-1}'(0)=\beta\neq0$.

\emph{Step 4: preimages of smooth points of the branch locus.} At a regular preimage, $K\neq0$, and the inverse
function theorem gives a holomorphic local inverse of $\pi$ near it; every lifted function composed with this inverse
is holomorphic at the base point, and so is the determination through the preimage. A critical preimage of a smooth
point of the branch locus has $\widetilde z\neq0$, since $3\widetilde z^2=p\circ\pi$ there and $q\circ\pi=-2\widetilde z^3$, while the vertex
is the only singular point of the branch locus. On the critical curve $\partial_\varrho(p\circ\pi)=(p_x\circ\pi)\,K=0$, so Step~1
gives $K_\varrho=6e_\pi\widetilde z\,\widetilde z_\varrho$, which does not vanish, because $\widetilde z_\varrho(0,0)=1$. Hence
$K_\varrho\neq0$ and $\pi$ is a fold: in the coordinates of Step~1 of the proof of
\cref{thm:fold}, it is $(t,r)\mapsto(t,r^2)$ up to a change of base coordinates, and the two local inverses, exchanged
by $r\mapsto-r$, are the two determinations that ramify there; their germs are distinct by Step~9 of the proof of
\cref{thm:main}, so that the exchange acts on them.
\end{proof}

At a point of the critical curve, the state varies with the label in a prescribed direction. By
\cref{prop:criticalcharacteristic}, at the
critical points the jet of order $m-1$ varies along the selected eigenvector:
$\widetilde{\mathbf V}_\varrho=\widetilde v_\varrho\,\mathbf e_a(\widetilde v)$ on $\{K=0\}$, and
$\partial_\varrho\widetilde r_j=K\,H_j$ with holomorphic $H_j$, by \eqref{eq:recurrence}.

\subsection{The real cusp and the approach of complex branch points}\label{sec:realcusp}
From now on the datum has real coefficients, the root $\lambda$ is real, and the selected family is
compressive:
\begin{equation}\label{eq:compressive}
 \mu=\frac{\beta}{m\lambda^{m-1}}>0 .
\end{equation}
All coefficients and data of the auxiliary problem are then invariant under complex conjugation, and
uniqueness makes $v$, $J$, $\rr$, $X$, $U$, $p$, $q$ and $z$ real on the real normalization. Let
$\mathcal J\ni\alpha$ be a real interval on which $a$ is real and has no zero. The initial trace and
\eqref{eq:Yredresse} give
\begin{equation}\label{eq:Kexp}
 Y(t,\varrho)=\varrho^3-\lambda t-\mu t\varrho+O(t\varrho^2)+O(t^2),\qquad
 K(t,\varrho)=3\varrho^2-\mu t+O(t\varrho)+O(t^2).
\end{equation}

The real picture is that of the cubic $\varrho^3-\mu t\varrho$ of the introduction: monotone in $\varrho$ for $t<0$,
with the two critical points $\pm\sqrt{\mu t/3}$ for $t>0$. The earlier encounter in the last assertion of the next proposition comes
from the other factor, $4p\circ\pi-3\widetilde z^2$, of the discriminant in \eqref{eq:criticalfactor}.

\begin{proposition}[Opening of the real cusp]\label{prop:realcusp}
The critical curve is the graph $t=\tau_{\rm c}(\varrho)=\frac3\mu\varrho^2+O(\varrho^3)$. For
small $t>0$ the two real critical labels are $\varrho^\pm_{\rm c}(t)=\pm\sqrt{\mu t/3}+O(t)$, with
critical values
\begin{equation}\label{eq:cuspvalues}
 x_{\min}(t)=-\lambda t-2\Bigl(\frac\mu3\Bigr)^{3/2}t^{3/2}+O(t^2),\qquad
 x_{\max}(t)=-\lambda t+2\Bigl(\frac\mu3\Bigr)^{3/2}t^{3/2}+O(t^2),
\end{equation}
and there are three real sheets for $x_{\min}(t)<x<x_{\max}(t)$, one for $x<x_{\min}(t)$ and for
$x>x_{\max}(t)$, and two on each fold, where the middle sheet merges with an outer one. For small $t<0$
there is one real sheet, and the two critical values form the conjugate pair
\begin{equation}\label{eq:complexapproach}
 x_{{\rm br},\pm}(t)=-\lambda t\pm2i\Bigl(\frac\mu3\Bigr)^{3/2}|t|^{3/2}+O(t^2).
\end{equation}
Along a real label $\varrho\neq0$, the branch locus is met first at
$t=\tau_{\rm o}(\varrho)=\frac{3}{4\mu}\varrho^2+O(\varrho^3)<\tau_{\rm c}(\varrho)$, where only the other
two sheets collide.
\end{proposition}

\begin{proof}
\emph{Step 1: the critical curve.} Since $K(0,0)=0$ and $K_t(0,0)=-\mu\neq0$ by \eqref{eq:Kexp}, the
implicit function theorem gives the zero set of $K$ as a graph $t=\tau_{\rm c}(\varrho)$; substituting
$t=\tau_{\rm c}(\varrho)$ in $K=3\varrho^2-\mu t+O(t\varrho)+O(t^2)=0$ gives
$\tau_{\rm c}(\varrho)=\frac3\mu\varrho^2+O(\varrho^3)$. Since $K(0,\varrho)=3\varrho^2$, the function $K$
is regular of order two in $\varrho$, and Weierstrass preparation writes it as a unit times a monic
polynomial of degree two in $\varrho$; so for each small $t$ there are at most two critical labels.

\emph{Step 2: the critical labels and values.} Put $t=\vartheta^2$ and $\varrho=\vartheta r$. By
\eqref{eq:Kexp} the function
\[
 \vartheta^{-2}K(\vartheta^2,\vartheta r)=3r^2-\mu+O(\vartheta)
\]
is holomorphic in $(\vartheta,r)$, and at $\vartheta=0$ its roots $r=\pm\sqrt{\mu/3}$ are simple. The
implicit function theorem gives two holomorphic branches $r_\pm(\vartheta)=\pm\sqrt{\mu/3}+O(\vartheta)$,
that is, the critical labels $\varrho^\pm_{\rm c}(t)=\pm\sqrt{\mu t/3}+O(t)$. Write
$\varrho_0=\pm\sqrt{\mu t/3}$. Since $3\varrho_0^2-\mu t=0$, the function $\varrho^3-\mu t\varrho$ has a
critical point at $\varrho_0$, and replacing $\varrho^\pm_{\rm c}$ by $\varrho_0$ changes it by
$O(\varrho_0\,t^2)=O(t^{5/2})$. The first relation of \eqref{eq:Kexp} therefore gives
\[
 \begin{aligned}
 Y\bigl(t,\varrho^\pm_{\rm c}(t)\bigr)&=\varrho_0^3-\mu t\varrho_0-\lambda t+O(t^2)
 =\pm\Bigl(\frac{\mu t}3\Bigr)^{3/2}\mp\mu t\Bigl(\frac{\mu t}3\Bigr)^{1/2}-\lambda t+O(t^2)\\
 &=-\lambda t\mp2\Bigl(\frac\mu3\Bigr)^{3/2}t^{3/2}+O(t^2),
 \end{aligned}
\]
which is \eqref{eq:cuspvalues}, the positive label giving $x_{\min}$.

\emph{Step 3: the real sheets for $t>0$.} Fix a real interval $[\varrho_{\rm l},\varrho_{\rm r}]$ about $0$
inside the domain of Step~1. For small $t>0$ the real function $K(t,\cdot)$ has on it, by Steps~1 and~2,
exactly the two zeros $\varrho^-_{\rm c}(t)<\varrho^+_{\rm c}(t)$, and they are simple, because
$K_\varrho=6\varrho+O(t)=\pm6\sqrt{\mu t/3}+O(t)$ there; at the ends, $K(t,\varrho_{\rm l})$ and
$K(t,\varrho_{\rm r})$ are close to $3\varrho_{\rm l}^2>0$ and $3\varrho_{\rm r}^2>0$. Hence $K>0$ to the left
of $\varrho^-_{\rm c}(t)$ and to the right of $\varrho^+_{\rm c}(t)$, and $K<0$ between them. Since
$K=\partial_\varrho Y$, the function $Y(t,\cdot)$ is strictly increasing on $[\varrho_{\rm l},\varrho^-_{\rm c}(t)]$,
strictly decreasing on $[\varrho^-_{\rm c}(t),\varrho^+_{\rm c}(t)]$ and strictly increasing on
$[\varrho^+_{\rm c}(t),\varrho_{\rm r}]$, with the local maximum $x_{\max}(t)$ at $\varrho^-_{\rm c}(t)$ and the
local minimum $x_{\min}(t)$ at $\varrho^+_{\rm c}(t)$, by Step~2. Each of the three monotone pieces maps its
interval one to one onto the interval between its end values, that is, onto $[Y(t,\varrho_{\rm l}),x_{\max}(t)]$,
$[x_{\min}(t),x_{\max}(t)]$ and $[x_{\min}(t),Y(t,\varrho_{\rm r})]$. As $t\downarrow0$, $Y(t,\varrho_{\rm l})+\lambda t$
and $Y(t,\varrho_{\rm r})+\lambda t$ tend to $\varrho_{\rm l}^3<0$ and $\varrho_{\rm r}^3>0$ by \eqref{eq:Kexp},
while $x_{\min}(t)+\lambda t$ and $x_{\max}(t)+\lambda t$ tend to $0$ by \eqref{eq:cuspvalues}. Hence, for small
$t>0$, the two critical values and every real $x$ with $2|x+\lambda t|<\min(|\varrho_{\rm l}|^3,\varrho_{\rm r}^3)$
lie strictly between $Y(t,\varrho_{\rm l})$ and $Y(t,\varrho_{\rm r})$, and such an $x$ has three preimage labels
when $x_{\min}(t)<x<x_{\max}(t)$, one on each piece; two when $x=x_{\max}(t)$, namely $\varrho^-_{\rm c}(t)$, where
the first two pieces meet, and one label of the third piece; two when $x=x_{\min}(t)$, namely
$\varrho^+_{\rm c}(t)$, where the last two pieces meet, and one label of the first piece; and one when
$x<x_{\min}(t)$ or $x>x_{\max}(t)$, on the first or on the third piece. A critical label is a double root of
$Y(t,\cdot)=x$, since $Y-x$ and $K=\partial_\varrho Y$ vanish there while $K_\varrho$ does not. The coordinate
changes of \cref{sec:normalform} are real, so these labels give the real roots of $z^3-pz-q$: three simple
real roots where $\Delta>0$, one where $\Delta<0$, and, on the folds, a double root and a simple one. Indeed
$p=t\,(\mu+O(t,x))>0$ for small $t>0$, as in Step~4, and $\Delta=4p^3-27q^2=0$ with $p>0$ gives $p=3w^2$ and
$q=-2w^3$ for a real $w\neq0$, so that
\[
 z^3-pz-q=z^3-3w^2z+2w^3=(z-w)^2(z+2w).
\]

\emph{Step 4: one real sheet for $t<0$, and the complex branch points.} Since $p(0,x)=0$ and
$p_t(0,0)=\mu$, one has $p(t,x)=t\,(\mu+O(t,x))$, so $p<0$ for small $t<0$; then
$z\mapsto z^3-pz-q$ has derivative $3z^2-p>0$, it is strictly increasing on the real line, and there is
one real root. In Step~2 take $\vartheta=i\sqrt{|t|}$, so that $\vartheta^3=-i|t|^{3/2}$; the two
critical values become $-\lambda t\pm2i(\mu/3)^{3/2}|t|^{3/2}+O(t^2)$, and they are conjugate because all
coefficients are real. This is \eqref{eq:complexapproach}.

\emph{Step 5: the earlier encounter.} Put $L=4p\circ\pi-3\widetilde z^2$, so that
$\Delta\circ\pi=(3\widetilde z^2-p\circ\pi)^2L$ by \eqref{eq:criticalfactor}. At $t=0$, $p=0$ and
$\widetilde z=\varrho$, so $L(0,\varrho)=-3\varrho^2$; and $L_t(0,0)=4\,\partial_t(p\circ\pi)(0,0)=4\mu$,
because $p_x(0,0)=0$ and $\widetilde z(0,0)=0$. The implicit function theorem gives the zero set of
$L$ as the graph $t=\tau_{\rm o}(\varrho)=\frac{3}{4\mu}\varrho^2+O(\varrho^3)$, so that
$0<\tau_{\rm o}(\varrho)<\tau_{\rm c}(\varrho)$ for small $\varrho\neq0$. On it,
$p\circ\pi=\frac34\widetilde z^2$ and $3\widetilde z^2-p\circ\pi=\frac94\widetilde z^2\neq0$, since
$\widetilde z=\varrho+O(\varrho^2)\neq0$; by \eqref{eq:criticalfactor} $K\neq0$ there, so the selected
lift is regular while its base point lies on $\Delta_B$: only the other two sheets collide.
\end{proof}

\begin{figure}[tbp]
\centering
\includegraphics[width=\textwidth]{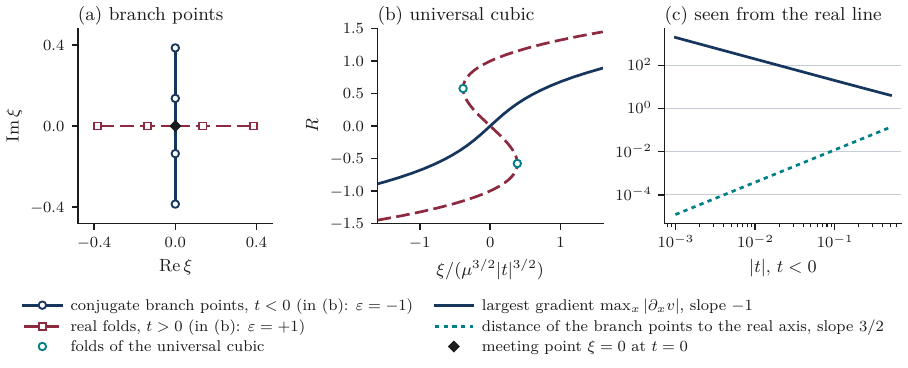}
\caption{Complex branch points reaching the real axis. (a) For the explicit solutions of \cref{prop:explicit}, in
the plane of $\xi=x+\lambda t$, the two branch points $\xi=\pm2i(\mu|t|/3)^{3/2}$ for $t<0$ meet at $t=0$ and leave
along the real axis as the
two folds $\xi=\mp2(\mu t/3)^{3/2}$ for $t>0$. (b) The two real slices $\xi/(\mu|t|)^{3/2}=R^3-\varepsilon R$,
$\varepsilon=\mp1$, of the universal cubic of \cref{prop:universal}, in the scaled label $R=z/\sqrt{\mu|t|}$. (c) Before $t=0$ the largest
gradient of the bounded jet grows like $1/|t|$ while the distance of the branch points to the real axis
decays like $|t|^{3/2}$.}
\label{fig:complex}
\end{figure}

On the single real sheet for $t<0$, along $x=Y(t,0)$, the pole gives
$\partial_x^mu=-\beta/(\mu t)+O(1)$ as $t\uparrow0$, while at $t=0$
\begin{equation}\label{eq:cuspexponents}
 \partial_x^{m-1}u(0,x)=\alpha+\beta\sqrt[3]{x}+O(|x|^{2/3}),\qquad
 \partial_x^mu(0,x)=\frac{\beta}{3|x|^{2/3}}+O(|x|^{-1/3}).
\end{equation}
The bounded jets approach a single corner state while the next derivatives become unbounded as the
complex branch points reach the real axis, at the distance $O(|t|^{3/2})$; this is the mechanism
familiar from analyticity studies of the Burgers equation \cite{Sulem1983}, here for every
order $m$ (\cref{fig:complex}).

\subsection{One cubic at every order}\label{sec:universal}
Let $\mathbf V_*=(\alpha,\lambda^{m+1},\ldots,\lambda^{2m-1})^{\mathsf T}$ be the corner state, and
let $\mathbf e_*=(1,\lambda,\ldots,\lambda^{m-1})^{\mathsf T}$ be the selected eigenvector there.

The universal profile comes from a weighting. Give the label the weight one and time the weight two; then
$\varrho^3$ and $\mu t\varrho$ have the weight three, and every other term of $Y(t,\varrho)-Y(t,0)$ has a higher weight.
This weighting differs from that of \cref{sec:effect}, where time weighs three times the normalization variable: there
the balance is that of the transverse equation near the initial line, here it is the balance $\varrho^3\sim t\varrho$
that creates the folds.

\begin{proposition}[The Burgers profile in the physical jet]\label{prop:universal}
For $\varepsilon\in\{-1,1\}$ and $\vartheta>0$ put $t=\varepsilon \vartheta^2$ and $\varrho=\sqrt\mu\,\vartheta R$. As $\vartheta\downarrow0$,
uniformly for $R$ in compact sets of $\C$,
\begin{equation}\label{eq:universal}
 \frac{Y(t,\varrho)-Y(t,0)}{\mu^{3/2}\vartheta^3}=R^3-\varepsilon R+O(\vartheta),\qquad
 \frac{\widetilde{\mathbf V}(t,\varrho)-\mathbf V_*}{\beta\sqrt\mu\,\vartheta}=R\,\mathbf e_*+O(\vartheta),
\end{equation}
and, for $R$ in compact sets avoiding $\pm\sqrt{\varepsilon/3}$,
$\partial_x^mu(t,Y(t,\varrho))=\frac{\beta}{\mu \vartheta^2}\bigl(\frac{1}{3R^2-\varepsilon}+O(\vartheta)\bigr)$.
\end{proposition}

\begin{proof}
\emph{Step 1: the projection.} Integrating the second relation of \eqref{eq:Kexp} in $\varrho$ from $0$ gives
\[
 Y(t,\varrho)-Y(t,0)=\varrho^3-\mu t\varrho+O(t\varrho^2)+O(t^2\varrho).
\]
With $t=\varepsilon\vartheta^2$ and $\varrho=\sqrt\mu\,\vartheta R$ one has $\varrho^3=\mu^{3/2}\vartheta^3R^3$, $\mu t\varrho=\varepsilon\mu^{3/2}\vartheta^3R$,
$t\varrho^2=O(\vartheta^4)$ and $t^2\varrho=O(\vartheta^5)$, uniformly for $R$ in a compact set; dividing by $\mu^{3/2}\vartheta^3$
gives the first relation of \eqref{eq:universal}.

\emph{Step 2: the jet.} At the corner $\widetilde{\mathbf V}(0,0)=\mathbf V_*$, and the origin is a critical point, $K(0,0)=0$. By
\cref{prop:criticalcharacteristic}, $\widetilde{\mathbf V}_\varrho(0,0)=\widetilde v_\varrho(0,0)\,\mathbf e_a(\alpha)=\beta\,\mathbf e_*$. Taylor's
formula at the origin gives $\widetilde{\mathbf V}(t,\varrho)=\mathbf V_*+\beta\,\mathbf e_*\,\varrho+O(|t|+\varrho^2)=\mathbf V_*+\beta\sqrt\mu\,\vartheta R\,\mathbf e_*+O(\vartheta^2)$,
and dividing by $\beta\sqrt\mu\,\vartheta$ gives the second relation.

\emph{Step 3: the gradient.} By \cref{prop:effective}, $\partial_x^mu=\widetilde v_\varrho/K$ on every sheet. By \eqref{eq:Kexp},
$K=3\mu\vartheta^2R^2-\varepsilon\mu\vartheta^2+O(\vartheta^3)=\mu\vartheta^2\bigl(3R^2-\varepsilon+O(\vartheta)\bigr)$, and $\widetilde v_\varrho=\beta+O(\vartheta)$. For $R$ in a
compact set avoiding $\pm\sqrt{\varepsilon/3}$, the factor $3R^2-\varepsilon$ is bounded away from zero, and the quotient is
$\frac\beta{\mu\vartheta^2}\bigl(\frac1{3R^2-\varepsilon}+O(\vartheta)\bigr)$.
\end{proof}

For $t<0$ the limiting relation $\xi=R^3+R$ is monotone on the real line, its critical points
$R=\pm i/\sqrt3$ being complex; for $t>0$, $\xi=R^3-R$ has the real critical points $\pm1/\sqrt3$, and
$|\xi|<2/(3\sqrt3)$ carries three real roots. The one-sheet and three-sheet pictures are the two real
slices of one complex unfolding, the fold and cusp geometry of caustics \cite[Chapter~1, \S1.3, pp.~18--19]{Arnold1990}. At the centre
$\xi=0$ the outer roots are $R=\pm1$, so the outer incident states are separated by
\begin{equation}\label{eq:predictedstrength}
 \mathbf V^u_+-\mathbf V^u_-=2\beta\sqrt\mu\,\sqrt t\,\mathbf e_*+O(t)\qquad\text{at }x=Y(t,0),
\end{equation}
which predicts the $\sqrt t$ strength of the shock and its polarization along the characteristic
eigenvector. The labels and the jet amplitudes are $O(\sqrt{|t|})$, the spatial scale is $O(|t|^{3/2})$,
and their ratio is the $O(|t|^{-1})$ gradient before the cusp, the familiar scaling of the Burgers
preshock \cite{Bec2007,Eggers2009}; the order $m$ does not change this geometry, only which derivative of
the potential carries it. For the explicit solutions of \cref{prop:explicit} the geometry is exactly the
Burgers geometry, $Y=\varrho^3-(\lambda+\mu\varrho)t$, $\widetilde v=(\lambda+\mu\varrho)^m$, at every order.

\subsection{Folds and the discriminant of the solution}\label{sec:folds}
At a point of the critical curve other than the vertex, $K_\varrho\neq0$: this is a fold. Near it write
$\varrho_{\rm c}(t)$ for the critical label, $x_{\rm c}(t)=Y(t,\varrho_{\rm c}(t))$ for the fold curve,
$v_{\rm c}(t)=\widetilde v(t,\varrho_{\rm c}(t))$, $a_{\rm c}=a(v_{\rm c})$ and $y=x-x_{\rm c}(t)$.

\begin{figure}[tbp]
\centering
\includegraphics[width=\textwidth]{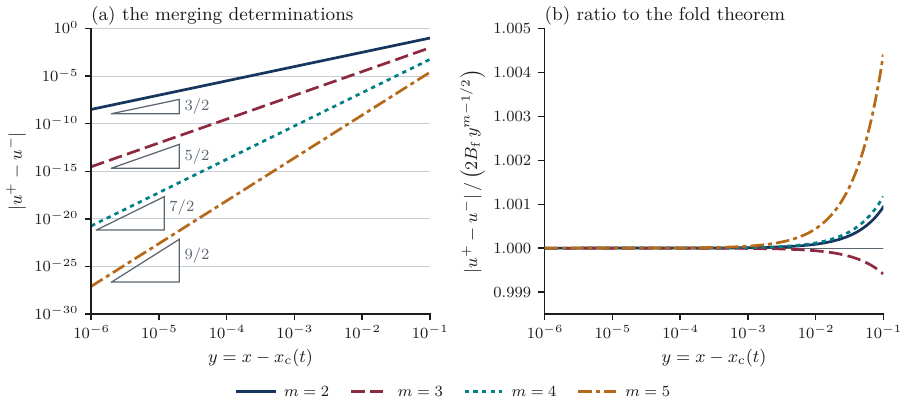}
\caption{The singularity at a fold (\cref{thm:fold}), for the explicit solutions of \cref{prop:explicit} with
$\lambda=\mu=1$ at $t=1$, and $m=2,3,4,5$; $y=x-x_{\rm c}(t)$ is the distance to the fold. (a) The difference $u^+-u^-$
of the two determinations that merge at the fold, computed from \cref{prop:branchdifference}: the slopes are
$m-\frac12$. (b) The same difference divided by its predicted leading term $2B_{\rm f}(t,0)\,y^{m-1/2}$, with
$B_{\rm f}(t,0)$ given by \eqref{eq:foldpuiseux}: the ratio tends to one, with a deviation of the order of $y$.}
\label{fig:foldexponent}
\end{figure}

The exponent of the next theorem can be predicted. At a fold the projection is, in suitable coordinates,
$(t,r)\mapsto(t,r^2)$, so that a generic function on the covering is a function of $\sqrt y$, with a square-root
singularity. The solution is not generic: its jets of order at most $m-1$ are holomorphic on the covering, so that
its odd part in $r$ cannot start before $r^{2m-1}$. The $m-1$ normalized primitives thus postpone the first unbounded
derivative to the order $m$, and the two determinations that meet at the fold differ by a nonzero multiple of
$y^{m-1/2}$; this is where the
primitive structure becomes visible on the real line. \Cref{fig:foldexponent} shows the exponent and its constant for
the explicit solutions.

\begin{theorem}[The singularity at a fold]\label{thm:fold}
The two determinations of $u$ that ramify at the fold are
\begin{equation}\label{eq:foldpuiseux}
 \begin{gathered}
 u^\pm=u_{\rm hol}\pm y^{m-1/2}B_{\rm f}(t,y),\\
 B_{\rm f}(t,0)=\frac{b_{\rm f}(t)}{\prod_{\ell=1}^{m-1}(\ell+\frac12)}\neq0,\qquad
 b_{\rm f}=\frac{\widetilde v_\varrho}{\sqrt{K_\varrho/2}}\Big|_{\varrho=\varrho_{\rm c}(t)},
 \end{gathered}
\end{equation}
with $u_{\rm hol}$ and $B_{\rm f}$ holomorphic and a local choice of $\sqrt y$. Consequently
\begin{equation}\label{eq:foldjets}
 \partial_t^j\partial_x^{m-1-j}u^\pm=\widetilde V_j\big|_{\rm c}\pm a_{\rm c}^jb_{\rm f}\sqrt y+O(y),\qquad
 \partial_t^j\partial_x^{m-j}u^\pm=\pm\frac{a_{\rm c}^jb_{\rm f}}{2\sqrt y}+O(1),
\end{equation}
and the fold curve is characteristic for its limiting state: $x_{\rm c}'=-a_{\rm c}$.
\end{theorem}

\begin{proof}
\emph{Step 1: fold coordinates.} Fix $t$ and put $\delta=\varrho-\varrho_{\rm c}(t)$. Since $K=Y_\varrho$
vanishes at $\varrho_{\rm c}(t)$, Taylor's formula in $\varrho$ gives
\[
 Y(t,\varrho)-x_{\rm c}(t)=\frac12K_\varrho\bigl(t,\varrho_{\rm c}(t)\bigr)\,\delta^2+O(\delta^3)
 =\delta^2\,Q_{\rm f}(t,\varrho),\qquad Q_{\rm f}\bigl(t,\varrho_{\rm c}(t)\bigr)=\frac12K_\varrho\bigl(t,\varrho_{\rm c}(t)\bigr)\neq0,
\]
with $Q_{\rm f}$ holomorphic. Choose a holomorphic square root of the unit $Q_{\rm f}$ and put
$r=\delta\sqrt{Q_{\rm f}}$. Then $(t,r)$ are coordinates on the normalization, $y=x-x_{\rm c}(t)=r^2$,
and the local exchange of the two sheets is $r\mapsto-r$. At $r=0$,
$\partial r/\partial\varrho=\sqrt{K_\varrho/2}$, so the chain rule gives
\[
 \partial_r\widetilde v\big|_{r=0}=\frac{\widetilde v_\varrho\bigl(t,\varrho_{\rm c}(t)\bigr)}{\sqrt{K_\varrho\bigl(t,\varrho_{\rm c}(t)\bigr)/2}}=b_{\rm f}(t)\neq0 .
\]

\emph{Step 2: the exponent.} At fixed $t$, $dx=2r\,dr$, so spatial differentiation is
$\partial_x=(2r)^{-1}\partial_r$; it maps functions even in $r$ to even functions and odd ones to odd
ones, and $(2r)^{-1}\partial_r\,r^n=\frac n2\,r^{n-2}$. Decompose $\widetilde U$ into its parts even and odd
in $r$; the even part is a holomorphic function of $(t,y)$. Suppose that the odd part contains
$r^{2\ell+1}$ with $\ell<m-1$, and take the smallest such $\ell$. Its derivative of order $\ell+1$ in
$x$ is
\[
 \bigl((2r)^{-1}\partial_r\bigr)^{\ell+1}r^{2\ell+1}=\frac{2\ell+1}{2}\cdot\frac{2\ell-1}{2}\cdots\frac12\;r^{-1},
\]
a nonzero multiple of $r^{-1}$, while the even powers and the higher odd powers produce no $r^{-1}$.
Since $\ell+1\leqslant m-1$, this contradicts the holomorphy of the lifted jets of order at most $m-1$
(\cref{prop:jettower}). Hence the odd part of $\widetilde U$ is $r^{2m-1}B_{\rm f}(t,r^2)$ with $B_{\rm f}$
holomorphic, which is \eqref{eq:foldpuiseux} with $r=\pm\sqrt y$ on the two sheets. Applying
$\partial_x^{m-1}$,
\[
 \bigl((2r)^{-1}\partial_r\bigr)^{m-1}r^{2m-1}=\frac{2m-1}{2}\cdot\frac{2m-3}{2}\cdots\frac32\;r
 =\prod_{\ell=1}^{m-1}\Bigl(\ell+\frac12\Bigr)\,r ,
\]
so the odd part of $\widetilde v=\partial_x^{m-1}\widetilde U$ is $\prod_{\ell}(\ell+\frac12)B_{\rm f}(t,0)\,r+O(r^3)$.
By Step~1 it is $b_{\rm f}r+O(r^3)$, which gives the value of $B_{\rm f}(t,0)$.

\emph{Step 3: the jets.} On the critical locus $\partial_\varrho\widetilde V_j=a^j\partial_\varrho\widetilde v$, by
\cref{prop:criticalcharacteristic}; at $r=0$ the factor $\partial\varrho/\partial r$ is common to both
sides, so $\partial_r\widetilde V_j|_{r=0}=a_{\rm c}^jb_{\rm f}$, and
$\widetilde V_j=\widetilde V_j|_{\rm c}+a_{\rm c}^jb_{\rm f}\,r+O(r^2)$. With $r=\pm\sqrt y$ this is the first
relation of \eqref{eq:foldjets}. Applying $\partial_x=(2r)^{-1}\partial_r$ gives
$\pm a_{\rm c}^jb_{\rm f}/(2\sqrt y)+O(1)$ for $j\leqslant m-1$; for $j=m$ the equation gives
$\partial_t^mu^\pm=(v_{\rm c}+O(\sqrt y))\bigl(\pm b_{\rm f}/(2\sqrt y)+O(1)\bigr)=\pm a_{\rm c}^mb_{\rm f}/(2\sqrt y)+O(1)$,
since $v_{\rm c}=a_{\rm c}^m$. Finally, differentiating $x_{\rm c}(t)=Y(t,\varrho_{\rm c}(t))$ and using
$K(t,\varrho_{\rm c}(t))=0$ gives $x_{\rm c}'=Y_t+K\varrho_{\rm c}'=-a_{\rm c}$, by \eqref{eq:Yredresse}.
\end{proof}

The exponent also follows in one line from the branch-difference formula of \cref{prop:branchdifference}: near a fold the
two merging roots satisfy $z_i-z_j=O(\sqrt y)$, the vanishing path has length $O(\sqrt y)$, and the
integrand carries $(q-Q)^{m-1}=O(y^{m-1})$. A fold is not a jump of the bounded jet: the two
determinations have the same limiting jet of order $m-1$ and are one-sided of class $C^{m-1,1/2}$.

The branch-difference formula also gives a global object: the discriminant of the three determinations
of the solution, which vanishes where two of them coincide. The count just made at a fold holds
everywhere: each difference $u_i-u_j$ is an integral over a path of length $|z_i-z_j|$ of a function that carries the
factor $(q-Q)^{m-1}$, of size $|z_i-z_j|^{2m-2}$ on the path, so that it is divisible by $(z_i-z_j)^{2m-1}$, and the product
of the squares of the three differences is divisible by the power $2m-1$ of the discriminant of the cubic.

\begin{proposition}[The discriminant of the solution]\label{prop:discriminant}
The function $\operatorname{Disc}(u)=\prod_{i<j}(u_i-u_j)^2$ is holomorphic on the base, and
\begin{equation}\label{eq:discu}
 \operatorname{Disc}(u)=\Delta^{2m-1}\,C^2,\qquad
 C(0,x)^2=\frac{\psi'(0)^6}{27^{2(m-1)}}\,x^{2m-2}+O(x^{2m-1}),
\end{equation}
with $C$ holomorphic on the base and $\Delta=4p^3-27q^2$. Thus two determinations of $u$ coincide
exactly on the branch locus, to the order $2m-1$ of the fold, and on the curve $C=0$.
\end{proposition}

\begin{proof}
\emph{Factorization.} We parametrize the segment from $z_j$ to $z_i$ by $\xi=z_j+\tau(z_i-z_j)$ with
$0\leqslant\tau\leqslant1$. Then $\xi-z_j=\tau(z_i-z_j)$ and $\xi-z_i=-(1-\tau)(z_i-z_j)$, so that
\[
 q-Q(\xi)=-(\xi-z_i)(\xi-z_j)(\xi-z_k)=\tau(1-\tau)(z_i-z_j)^2(\xi-z_k),
\]
and the formula of \cref{prop:branchdifference}, with $d\xi=(z_i-z_j)\,d\tau$, becomes
\[
 u_i-u_j=(z_i-z_j)^{2m-1}E_{ij},\qquad
 E_{ij}=\frac{1}{(m-1)!}\int_0^1\bigl(\tau(1-\tau)\bigr)^{m-1}(\xi-z_k)^{m-1}\,\partial_\xi G(p,\xi)\,d\tau ,
\]
where $G=G_{m-1}$ and $k$ is the third index. The function $E_{ij}$ depends holomorphically on $p$ and the
roots, and the substitution $\tau\mapsto1-\tau$ shows $E_{ij}=E_{ji}$. Hence $C=\prod_{i<j}E_{ij}$ is a
symmetric holomorphic function of the three roots; it is holomorphic off the branch locus, as a function
of $(p,q)$, and bounded near it, so it extends holomorphically by Riemann's theorem. Since
$\prod_{i<j}(z_i-z_j)^2=\Delta$ is the discriminant of $z^3-pz-q$, $\operatorname{Disc}(u)=\Delta^{2m-1}C^2$.

\emph{At $t=0$.} There $p=0$ and $q=x$. With $s=x^{1/3}$ and $\omega_3=e^{2\pi i/3}$, the three determinations and
their differences are
\[
 u_a=\widehat f(\omega_3^as)=x^{m-1}\psi(\omega_3^as)\quad(a=0,1,2),\qquad
 u_i-u_j=x^{m-1}\bigl(\psi'(0)(\omega_3^i-\omega_3^j)\,s+O(s^2)\bigr).
\]
Since $\prod_{i<j}(\omega_3^i-\omega_3^j)^2=-27$ is the discriminant of $z^3-1$, and $s^6=x^2$,
\[
 \operatorname{Disc}(u)(0,x)=-27\,\psi'(0)^6x^{6m-4}+O(x^{6m-4+1/3}).
\]
On the line $t=0$ the cubic has the discriminant $\Delta(0,x)=-27x^2$. For $x\neq0$ we may divide, and since
$(-27)^{2m-2}=27^{2(m-1)}$, the exponent being even,
\[
 \begin{aligned}
 C(0,x)^2=\frac{\operatorname{Disc}(u)(0,x)}{\Delta(0,x)^{2m-1}}
 &=\frac{-27\,\psi'(0)^6x^{6m-4}}{(-27)^{2m-1}x^{4m-2}}+O(x^{2m-2+1/3})\\
 &=\frac{\psi'(0)^6}{27^{2(m-1)}}\,x^{2m-2}+O(x^{2m-2+1/3}).
 \end{aligned}
\]
Since $C$ is holomorphic, the expansion of $C(0,x)^2$ contains only integer powers of $x$, so the remainder is
$O(x^{2m-1})$.
\end{proof}

Off the branch locus, the curve $\{C=0\}$ consists of the points where two determinations of the potential take the
same value without ramifying; it also passes through the vertex, since $C(0,0)=0$ by \eqref{eq:discu}. Inside the real cusp it contains, for even $m$, the curve where the two outer
determinations agree (\cref{prop:outerjump}); for $m=2$ and the explicit solutions it is
$x=-\lambda t-\frac{2}{15}\frac{\mu^3}{\lambda}t^2+O(t^3)$ near the vertex.

\subsection{Ramification before intersection}\label{sec:ordering}
The ordering \eqref{eq:burgersmeeting} of the Burgers benchmark persists at every order, as a statement
about the continued multivalued characteristics.

\begin{theorem}[Ramification before intersection]\label{thm:ordering}
Every sufficiently small pair $0<\varrho_1<\varrho_0$ of real labels has a unique local meeting time
$T$, with $Y(T,\varrho_0)=Y(T,\varrho_1)$,
\begin{equation}\label{eq:ordering}
 \tau_{\rm c}(\varrho_1)<T<\tau_{\rm c}(\varrho_0),\qquad
 T=\frac{\varrho_0^2+\varrho_0\varrho_1+\varrho_1^2}{\mu}+O\bigl((\varrho_0+\varrho_1)^3\bigr).
\end{equation}
At the meeting both lifts are regular, they lie on different real sheets, and
$\widetilde v(T,\varrho_0)\neq\widetilde v(T,\varrho_1)$: the characteristic with the smaller label has
passed from the largest to the middle real sheet at its own fold, and the other has not.
\end{theorem}

Two characteristics meet when the divided difference of their positions vanishes. This divided difference is the
mean of $K=Y_\varrho$ over the labels between them; since $K$ decreases in time, changes sign at the fold time of
each label, and the fold time increases with the label, the mean is positive at the fold time of the smaller label and negative at that of the larger one, and it vanishes
once in between.

\begin{proof}
\emph{Step 1: existence and uniqueness of the meeting.} Shrink so that $K_t<0$, $\widetilde v_\varrho$ has
the sign of $\beta$, and $\tau_{\rm c}'>0$ for small $\varrho>0$. The divided difference
\[
 G(t)=\frac{Y(t,\varrho_0)-Y(t,\varrho_1)}{\varrho_0-\varrho_1}=\frac{1}{\varrho_0-\varrho_1}\int_{\varrho_1}^{\varrho_0}K(t,\varrho)\,d\varrho
\]
is strictly decreasing, its derivative being the mean of $K_t<0$. Since $K(\tau_{\rm c}(\varrho),\varrho)=0$
and $K_t<0$, one has $K(t,\varrho)>0$ for $t<\tau_{\rm c}(\varrho)$ and $K(t,\varrho)<0$ for
$t>\tau_{\rm c}(\varrho)$. As $\tau_{\rm c}$ is increasing, $K(\tau_{\rm c}(\varrho_1),\varrho)>0$ for
$\varrho_1<\varrho\leqslant\varrho_0$ and $K(\tau_{\rm c}(\varrho_0),\varrho)<0$ for
$\varrho_1\leqslant\varrho<\varrho_0$; hence $G(\tau_{\rm c}(\varrho_1))>0>G(\tau_{\rm c}(\varrho_0))$, and $G$
has exactly one zero $T$, with $\tau_{\rm c}(\varrho_1)<T<\tau_{\rm c}(\varrho_0)$. The same sign rule gives
$K(T,\varrho_1)<0<K(T,\varrho_0)$, so both lifts are regular at the meeting.

\emph{Step 2: the expansion of $T$.} Integrating the second relation of \eqref{eq:Kexp} over
$[\varrho_1,\varrho_0]$ and dividing by $\varrho_0-\varrho_1$, which is legitimate for the polynomial part
and bounds the means of the remainders without dividing them, gives
\[
 G(t)=\varrho_0^2+\varrho_0\varrho_1+\varrho_1^2-\mu t+O\bigl(t(\varrho_0+\varrho_1)\bigr)+O(t^2),
\]
uniformly as the labels tend to zero, also when their difference does. Since
$T<\tau_{\rm c}(\varrho_0)=O(\varrho_0^2)$, the equation $G(T)=0$ gives \eqref{eq:ordering}. The values of
$\widetilde v$ at the meeting differ because $\widetilde v$ is strictly monotone in the label.

\emph{Step 3: the change of sheet.} Fix a positive label $\varrho_*$, put $t_*=\tau_{\rm c}(\varrho_*)$,
and use the fold coordinates of \cref{thm:fold} at $(t_*,\varrho_*)$, with $r$ increasing in $\varrho$,
which is possible because $K_\varrho(t_*,\varrho_*)>0$. Implicit differentiation of
$K(t,\varrho_{\rm c}(t))=0$ gives $\varrho_{\rm c}'(t_*)=-K_t/K_\varrho>0$, and along the fixed label
\[
 \begin{aligned}
 r(t,\varrho_*)&=\frac{K_t(t_*,\varrho_*)}{\sqrt{2K_\varrho(t_*,\varrho_*)}}\,(t-t_*)+O\bigl((t-t_*)^2\bigr),\\
 Y(t,\varrho_*)-x_{\rm c}(t)&=\frac{K_t(t_*,\varrho_*)^2}{2K_\varrho(t_*,\varrho_*)}\,(t-t_*)^2+O\bigl((t-t_*)^3\bigr),
 \end{aligned}
\]
because $r=(\varrho_*-\varrho_{\rm c}(t))\sqrt{Q_{\rm f}}$ and $\sqrt{Q_{\rm f}}=\sqrt{K_\varrho/2}$ at the
fold. Since $K_t<0$, the lift crosses $r=0$ transversely, from $r>0$ to $r<0$, while its base curve
touches the fold curve with quadratic contact. Its real root label is thereby exchanged with the other
merging root: for $\tau_{\rm o}(\varrho_*)<t<t_*$ the base point of $\varrho_*$ lies inside the cusp, by
\cref{prop:realcusp}, the label $\varrho_*$ exceeds $\varrho^+_{\rm c}(t)$, and it is the largest of the three real labels over
its base point; after $t_*$ it lies between $\varrho^-_{\rm c}(t)$ and
$\varrho^+_{\rm c}(t)$ and is the middle one. Since $\widetilde z$ is increasing in $\varrho$ near the real
corner, the ordering of the roots of the cubic is that of the labels. Applying this at $\varrho_1$, whose
fold time precedes $T$, and at $\varrho_0$, whose fold time follows $T$, proves the last assertion.
\end{proof}

As in the Burgers benchmark, these meetings show that no classical solution persists, but they do not
locate a shock: \eqref{eq:predictedstrength} and the construction of the next section place the shock
strictly inside the cusp, joining two regular outer sheets whose labels reach the front before their
own folds. Monodromy records which real continuations belong to the same complex solution; it is a rule
for exchanging determinations, not a law prescribing the location or the speed of a jump. The next
section turns the outer sheets into an actual conservative shock.

\section{A conservative shock built from the outer sheets}\label{sec:shock}

The real cusp of \cref{sec:real} contains three real determinations, and a single-valued real
solution beyond $t=0$ that continues the smooth one on both sides of the cusp must jump from one outer determination to
the other. This section states the
jump conditions that conservation imposes (\cref{sec:jump}), shows that the two outer determinations
of $u$ cannot simply be glued, because they violate these conditions at the third order in the jump
and because the curve where their potentials agree is not a conservative front (\cref{sec:obstruction}),
and constructs a conservative compressive shock inside the cusp whose jets of order $m-1$ on the two sides are those
of the outer sheets corrected by $O(t^{3/2})$ (\cref{thm:shock}). These two jets turn out to be the two
determinations of one analytic function of $\sqrt t$ and of the scaled distance to the front, as are the two outer
sheets of the cubic (\cref{prop:reflection}); for $m=2$ the shock dissipates the energy of the nonlinear string
(\cref{prop:energy}). The assumptions \eqref{eq:compressive} and the conventions of \cref{sec:real} are
in force.

\subsection{Jump conditions}\label{sec:jump}
For an open set $\Omega\subset\R^2$ and a potential $w\in W^{m-1,\infty}_{\rm loc}(\Omega)$ put
\begin{equation}\label{eq:weakjet}
 \begin{gathered}
 P_j=\partial_t^j\partial_x^{m-1-j}w,\qquad \mathbf P=(P_0,\ldots,P_{m-1})^{\mathsf T},\\
 \mathcal F(\mathbf P)=\bigl(-P_1,\ldots,-P_{m-1},-\tfrac12P_0^2\bigr)^{\mathsf T}.
 \end{gathered}
\end{equation}
We call $w$ a \emph{conservative weak solution} if
\begin{equation}\label{eq:weakpde}
 \partial_t\mathbf P+\partial_x\mathcal F(\mathbf P)=0\qquad\text{in }\mathcal D'(\Omega;\R^m).
\end{equation}
The first $m-1$ components hold for every such $w$, and the last is
$\partial_t^mw=\frac12\partial_x\bigl((\partial_x^{m-1}w)^2\bigr)$, the natural conservative form of
\eqref{eq:pde} for the potential, which does not multiply a discontinuous jet by a distribution. Other conservation laws of the smooth system would give other jump conditions, and a front built from a
multivalued solution depends on the law chosen \cite[\S4.8, p.~171]{Lychagin1985}; this choice is the one made here. A shock is then a jump of the jet of order $m-1$; for $m\geqslant2$ the potential and its lower jets
stay continuous. For a smooth front $x=\varsigma(t)$ with one-sided traces, write $[h]=h_+-h_-$,
$A=-\varsigma'$, $\delta_0=[P_0]$, $M=\frac12(P_{0,+}+P_{0,-})$ and
$\mathbf e(A)=(1,A,\ldots,A^{m-1})^{\mathsf T}$; we take the family with $A$ near $\lambda$.

\begin{proposition}[Jump conditions]\label{prop:RH}
For piecewise classical jets with traces, a jump with $\delta_0\neq0$ satisfies \eqref{eq:weakpde}
across the front if and only if
\begin{equation}\label{eq:RH}
 [P_j]=A^j\delta_0\quad(0\leqslant j\leqslant m-1),\qquad A^m=M .
\end{equation}
Two regular determinations of $u$ can be glued along the front into a potential in
$W^{m-1,\infty}_{\rm loc}$ solving \eqref{eq:weakpde} if and only if, in addition,
\begin{equation}\label{eq:lowermatching}
 [\partial_t^j\partial_x^{k-j}u]=0\qquad(0\leqslant j\leqslant k\leqslant m-2).
\end{equation}
\end{proposition}

\begin{proof}
\emph{Step 1: derivatives of a piecewise smooth function.} Let $h$ equal $h_-$ on $\{x<\varsigma(t)\}$ and $h_+$ on
$\{x>\varsigma(t)\}$, with $h_\pm$ of class $C^1$ up to the front, and write $\{\partial h\}$ for the derivative computed
off the front. For a test function $\psi$, integrating by parts in $x$ at fixed $t$ on each side of the front gives
\[
 -\iint h\,\partial_x\psi\,dx\,dt=\iint\{\partial_xh\}\,\psi\,dx\,dt+\int[h](t)\,\psi\bigl(t,\varsigma(t)\bigr)\,dt ,
\]
and the same computation in the coordinates $(t,y)=(t,x-\varsigma(t))$, in which $\partial_t|_x=\partial_t|_y-\varsigma'\partial_y$,
gives the singular term $-\varsigma'(t)[h](t)$ for $\partial_th$. In the sense of distributions, therefore,
\[
 \partial_xh=\{\partial_xh\}+[h]\,\delta\bigl(x-\varsigma(t)\bigr),\qquad
 \partial_th=\{\partial_th\}-\varsigma'\,[h]\,\delta\bigl(x-\varsigma(t)\bigr).
\]

\emph{Step 2: the jump conditions.} Off the front the jets are classical solutions, so the regular part of
$\partial_t\mathbf P+\partial_x\mathcal F(\mathbf P)$ vanishes, and by Step~1 this distribution equals
$\bigl(A[\mathbf P]+[\mathcal F]\bigr)\,\delta(x-\varsigma(t))$, with $A=-\varsigma'$ and
$[\mathcal F]=(-[P_1],\ldots,-[P_{m-1}],-\frac12[P_0^2])^{\mathsf T}$. Hence \eqref{eq:weakpde} holds across the front if and
only if
\[
 A[P_j]-[P_{j+1}]=0\quad(0\leqslant j\leqslant m-2),\qquad A[P_{m-1}]-\tfrac12[P_0^2]=0 .
\]
The first $m-1$ relations give $[P_{j+1}]=A[P_j]$, hence $[P_j]=A^j\delta_0$ by induction on $j$. Since
$\frac12[P_0^2]=\frac12(P_{0,+}-P_{0,-})(P_{0,+}+P_{0,-})=M\delta_0$, the last relation becomes $A\cdot A^{m-1}\delta_0=M\delta_0$,
that is, $A^m=M$ when $\delta_0\neq0$. Conversely, \eqref{eq:RH} makes every component of $A[\mathbf P]+[\mathcal F]$ vanish.

\emph{Step 3: gluing two determinations.} Let $w$ be equal to one regular determination of $u$ on the left of the
front and to another on the right. If $w\in W^{m-1,\infty}_{\rm loc}$, its derivatives of order at most $m-2$ are locally
Lipschitz, hence continuous, and their traces from the two sides agree, which is \eqref{eq:lowermatching}. Conversely,
assume \eqref{eq:lowermatching}. A derivative of order $k\leqslant m-1$ of $w$ is the derivative of a derivative of order
$k-1\leqslant m-2$, which is continuous across the front; by Step~1 it has no singular part. Hence all distributional
derivatives of $w$ of order at most $m-1$ are the piecewise derivatives, which are locally bounded, so that
$w\in W^{m-1,\infty}_{\rm loc}$ and its jet of order $m-1$ is the piecewise jet. Step~2 then applies.
\end{proof}

The jump conditions have a transparent form in the potential itself.

\begin{corollary}[The shock in the potential]\label{cor:potentialform}
Let $w$ be a conservative weak solution which, near a point of an analytic front $x=\varsigma(t)$ with
$t>0$, coincides on the left with an analytic function $w_-$ and on the right with an analytic function
$w_+$, both defined on a full neighbourhood of the point. Put $y_{\rm sh}=x-\varsigma(t)$ and
$(y_{\rm sh})_+=\max(y_{\rm sh},0)$. Then, locally,
\begin{equation}\label{eq:potentialform}
 w=w_-+(y_{\rm sh})_+^{m-1}H(t,y_{\rm sh}),\qquad H(t,0)=\frac{\delta_0(t)}{(m-1)!},
\end{equation}
with $H$ analytic, and the jump of the jet of order $m-1$ is directed by the conormal $dx+A\,dt$:
\begin{equation}\label{eq:conormaljump}
 \bigl[\partial_t^j\partial_x^{m-1-j}w\bigr]=A^j\delta_0\qquad(0\leqslant j\leqslant m-1).
\end{equation}
A nontrivial shock is therefore a kink of $w$ for $m=2$, a jump of its second derivatives for $m=3$, and in
general a jump of its jet of order $m-1$, all lower jets being continuous.
\end{corollary}

\begin{proof}
\emph{Step 1: divisibility.} Use the analytic coordinates $(t,y)$ with $y=y_{\rm sh}=x-\varsigma(t)$, and put
$D(t,y)=(w_+-w_-)(t,\varsigma(t)+y)$. At fixed $t$ one has $\partial_y=\partial_x$, so
$\partial_y^kD(t,0)$ is the jump across the front of $\partial_x^kw$. By \eqref{eq:lowermatching} these jumps
vanish for $0\leqslant k\leqslant m-2$, and Taylor's formula in $y$ with analytic remainder gives
\[
 D(t,y)=\sum_{k\geqslant m-1}\frac{\partial_y^kD(t,0)}{k!}\,y^k=y^{m-1}H(t,y),\qquad
 H(t,y)=\sum_{k\geqslant m-1}\frac{\partial_y^kD(t,0)}{k!}\,y^{k-m+1},
\]
with $H$ analytic. Since $w=w_-$ for $y<0$ and $w=w_+=w_-+D$ for $y>0$, this is \eqref{eq:potentialform}, and
$H(t,0)=\partial_y^{m-1}D(t,0)/(m-1)!=[\partial_x^{m-1}w]/(m-1)!=\delta_0(t)/(m-1)!$.

\emph{Step 2: the jet.} Write $\partial_t^j\partial_x^{m-1-j}$ as a product of $m-1$ first-order derivations
$L_1,\ldots,L_{m-1}$, each equal to $\partial_t$ or to $\partial_x$, and apply it to $y^{m-1}H$ by the Leibniz rule. One
has $\partial_xy=1$ and $\partial_ty=-\varsigma'(t)=A(t)$, functions of $t$ alone. Each derivation lowers the power
of $y$ by at most one, so a term survives on $y=0$ only if each of the $m-1$ derivations falls on a factor $y$;
there are $(m-1)!$ such terms, each equal to $L_1(y)\cdots L_{m-1}(y)\,H=A^jH$. Hence, on the front,
\[
 \partial_t^j\partial_x^{m-1-j}\bigl(y^{m-1}H\bigr)\big|_{y=0}=(m-1)!\,A^j\,H(t,0)=A^j\delta_0 ,
\]
which is \eqref{eq:conormaljump}, in agreement with \eqref{eq:RH}.
\end{proof}

Compare \eqref{eq:potentialform} with \cref{thm:fold}: at a fold the two
determinations differ by a multiple of $y^{m-1/2}$ and their jets of order $m-1$ coalesce, while across a
shock the two sides differ by a multiple of $(x-\varsigma)^{m-1}$ and these jets jump. A finite shock is
characteristic at its mean state, $A^m=M$, as a fold is at its single limiting state. In the selected
family, $A=a(M)$, and the compression of the shock is the inequality
\begin{equation}\label{eq:compression}
 -a(P_{0,-})>\varsigma'(t)>-a(P_{0,+}).
\end{equation}
For $m=2$ and $P_0>0$ the system \eqref{eq:weakpde} is the $p$-system with pressure $-P_0^2/2$, strictly
hyperbolic with speeds $\mp\sqrt{P_0}$, and \eqref{eq:compression} is Lax's condition \cite{Lax1973} for the
selected family; the condition for the other family holds automatically near the corner, where the other
speed is near $+\lambda$ while the front moves with speed near $-\lambda$. For $m>2$ the roots of $\sigma^m=P_0$
are not all real, and \eqref{eq:compression} concerns the selected real family only.

\subsection{Why the outer sheets cannot be glued}\label{sec:obstruction}
Along a simple wave the transverse coordinates $r_j=P_j-F_j(P_0)$ of \eqref{eq:rdef} are constant. The
next proposition measures how much a conservative jump forces them to change. The answer is cubic in the jump for an
elementary reason: the jump conditions make $[P_j]$ equal to $A^j\delta_0$, the value of $a^j$ at the midpoint of the
jump times its length, while the change of $F_j(P_0)$ is the integral of $a^j$ over the jump, and their difference
$[r_j]$ is minus the error of the midpoint rule: $[r_j]=-\frac1{24}(a^j)''(w_*)\,\delta_0^3$ for some state $w_*$ strictly
between the two states.

\begin{proposition}[The transverse correction required by conservation]\label{prop:defect}
Let $P_{0,\pm}\in\mathcal J$, $A=a(M)$, and suppose \eqref{eq:RH}. Then, for $1\leqslant j\leqslant m-1$,
\begin{equation}\label{eq:defect}
 [r_j]=A^j\delta_0-\int_{M-\delta_0/2}^{M+\delta_0/2}a(w)^j\,dw
 =\frac{j(m-j)}{24\,m^2}\,\frac{A^j}{M^2}\,\delta_0^3+O(\delta_0^5),
\end{equation}
and $[r_j]\neq0$ for every nontrivial jump with states in $\mathcal J$.
\end{proposition}

\begin{proof}
\emph{Step 1: the exact formula.} Since $r_j=P_j-F_j(P_0)$ and $F_j'=a^j$, with $P_{0,\pm}=M\pm\frac12\delta_0$,
\[
 [r_j]=[P_j]-\bigl(F_j(P_{0,+})-F_j(P_{0,-})\bigr)=A^j\delta_0-\int_{M-\delta_0/2}^{M+\delta_0/2}a(w)^j\,dw ,
\]
by \eqref{eq:RH}.

\emph{Step 2: the expansion.} For an analytic function $\phi$, Taylor's formula at $M$ gives, the odd powers integrating
to zero over the symmetric interval,
\[
 \int_{M-\delta_0/2}^{M+\delta_0/2}\phi(w)\,dw=\phi(M)\,\delta_0+\frac{\phi''(M)}{24}\,\delta_0^3+O(\delta_0^5).
\]
Differentiating $a(w)^m=w$ gives $m\,a^{m-1}a'=1$, that is, $a'=a/(mw)$. Hence $(a^j)'=ja^{j-1}a'=\frac jm\,\frac{a^j}w$ and
\[
 (a^j)''=\frac jm\Bigl(\frac{(a^j)'}{w}-\frac{a^j}{w^2}\Bigr)=\frac jm\Bigl(\frac jm-1\Bigr)\frac{a^j}{w^2}=\frac{j(j-m)}{m^2}\,\frac{a^j}{w^2}.
\]
With $\phi=a^j$ and $a(M)=A$, Step~1 gives
$[r_j]=-\frac{j(j-m)}{24\,m^2}\frac{A^j}{M^2}\delta_0^3+O(\delta_0^5)$, which is \eqref{eq:defect}.

\emph{Step 3: the defect never vanishes.} On $\mathcal J$ the function $a$ is real and has no zero, so
$(a^j)''=\frac{j(j-m)}{m^2}\frac{a^j}{w^2}$ has a constant sign and does not vanish, for $1\leqslant j\leqslant m-1$. The function
$a^j$ is therefore strictly convex or strictly concave on $\mathcal J$, and by the strict Hermite--Hadamard inequality its
mean over a nontrivial interval differs from its value at the midpoint:
$\delta_0^{-1}\int_{M-\delta_0/2}^{M+\delta_0/2}a^j\neq a(M)^j=A^j$. By Step~1, $[r_j]\neq0$.
\end{proof}

For the explicit solutions of \cref{prop:explicit}, $r_j=0$ on every sheet, so two of their determinations
can never form a nontrivial conservative shock: the defect \eqref{eq:defect} is an explicit obstruction inside
the very class of \cref{thm:main}. For every datum, the outer sheets of $u$ themselves carry a transverse jump of
smaller order. At a point $(t,x)$ of the cusp with $|x+\lambda t|\leqslant\eta_1t^{3/2}$, $\eta_1<2(\mu/3)^{3/2}$, let
$\varrho_\pm$ be the outer labels, so that $Y(t,\varrho_\pm)=x$. By \eqref{eq:recurrence}, $\partial_\varrho\widetilde r_j=K\,H_j$ with
$H_j$ holomorphic, and $K=\partial_\varrho(Y-x)$; an integration by parts, whose boundary terms vanish because $Y=x$ at
$\varrho_\pm$, gives
\begin{equation}\label{eq:outertransverse}
 \widetilde r_j(t,\varrho_+)-\widetilde r_j(t,\varrho_-)=\int_{\varrho_-}^{\varrho_+}\partial_\varrho(Y-x)\,H_j\,d\varrho
 =-\int_{\varrho_-}^{\varrho_+}(Y-x)\,\partial_\varrho H_j\,d\varrho=O(t^2),
\end{equation}
since $Y-x=O(t^{3/2})$ on an interval of labels of length $O(t^{1/2})$. A conservative jump with these leading states
requires, by \cref{prop:defect}, a transverse jump that is a nonzero multiple of $t^{3/2}$, because $\delta_0$ is of exact
order $t^{1/2}$ by \eqref{eq:predictedstrength}. The outer sheets therefore violate the jump conditions at the third
order in the jump for every datum, and the first necessary correction is of order $t^{3/2}$. The cubic order of the transverse jump is a classical law of hyperbolic systems. In
Lax's terminology, recalled in \cref{sec:goursatreduction}, the functions $R_j$ of \cref{prop:transverse}, which are constant along the integral curves of
the selected eigenvector, are Riemann invariants of the selected family \cite[Definition~8.1, p.~559]{Lax1957},
and the change of such an invariant across a shock of the same family is of the third order in the strength of
the shock \cite[Theorem~8.6, p.~563]{Lax1957}. For $m=2$ this law is used in the constructions of the shock of the
$p$-system \cite{Lebaud1994}, \cite[Lemma~3.2, p.~1146]{Chen2001a}, \cite[Lemma~5.1, p.~3173]{Kong2002}, and Kong
observes that a shock cannot be obtained from the two outer sheets of the triple-valued solution by solving an
ordinary differential equation for the front, since, if the front obeys one of the Rankine--Hugoniot conditions with the
outer values on both sides, the other condition fails in general \cite[p.~3169]{Kong2002}. \Cref{prop:defect} gives the coefficient of the defect for every order $m$, including the
orders $m>2$, for which the companion system is not hyperbolic: among the roots of $\sigma^m=P_0$, the selected root
$a(P_0)$ is real, so is the opposite root $-a(P_0)$ when $m$ is even, and the others are not.

A second, independent obstruction concerns the potential itself, which must be continuous across the shock by
\eqref{eq:lowermatching}. For a scalar conservation law ($m=1$) the continuity of the potential of a multivalued
solution is the whole jump condition, and places the shock by the equal-area rule \cite[\S\S2.8--2.9, pp.~42 and~54]{Whitham1974}, \cite[\S4.5, pp.~168--170]{Lychagin1985}; for
$m\geqslant2$ it is only the first of the conditions. The branch-difference formula computes the jump of the
potential between the outer sheets. Inside the cusp, $p>0$; put $z=\sqrt p\,\zeta$ and $q=p^{3/2}\hat q$, so that
the three roots are $\sqrt p$ times the roots $\zeta_-<\zeta_0<\zeta_+$ of $\zeta^3-\zeta=\hat q$, with
$|\hat q|<2/(3\sqrt3)$, and define
\begin{equation}\label{eq:Phim}
 \Phi_m(\hat q)=\int_{\zeta_-}^{\zeta_+}\bigl(\hat q-\zeta^3+\zeta\bigr)^{m-1}\,d\zeta .
\end{equation}

\begin{proposition}[The jump of the potential between the outer sheets]\label{prop:outerjump}
Inside the real cusp, the outer determinations of $u$ satisfy
\begin{equation}\label{eq:outerjump}
 u_+-u_-=\frac{\beta}{(m-1)!}\,p^{(3m-2)/2}\bigl(\Phi_m(\hat q)+O(\sqrt p)\bigr),
\end{equation}
uniformly for $\hat q$ in the closed interval $[-2/(3\sqrt3),2/(3\sqrt3)]$, at whose ends one outer determination meets the
middle one at a fold. The function $\Phi_m$ satisfies
$\Phi_m(-\hat q)=(-1)^{m-1}\Phi_m(\hat q)$. For even $m$ it is strictly increasing with a single zero at
$\hat q=0$; for odd $m$ it is positive. For $m=2$, $\Phi_2(\hat q)$ is the signed area between the cubic and
the horizontal line at height $\hat q$, the functional of Maxwell's equal-area construction.
\end{proposition}

\begin{proof}
\emph{Step 1: the scaling.} By \cref{prop:branchdifference}, with $G=G_{m-1}$ and the segment from $z_-$ to $z_+$,
\[
 u_+-u_-=\frac1{(m-1)!}\int_{z_-}^{z_+}\bigl(q-\xi^3+p\xi\bigr)^{m-1}\,\partial_\xi G(p,\xi)\,d\xi .
\]
Substitute $\xi=\sqrt p\,\zeta$ and $q=p^{3/2}\hat q$; then $q-\xi^3+p\xi=p^{3/2}(\hat q-\zeta^3+\zeta)$, $d\xi=\sqrt p\,d\zeta$, and the
limits become the outer roots $\zeta_\pm$ of $\zeta^3-\zeta=\hat q$. Since $\frac32(m-1)+\frac12=\frac{3m-2}2$,
\[
 u_+-u_-=\frac{p^{(3m-2)/2}}{(m-1)!}\int_{\zeta_-}^{\zeta_+}\bigl(\hat q-\zeta^3+\zeta\bigr)^{m-1}\,\partial_\xi G\bigl(p,\sqrt p\,\zeta\bigr)\,d\zeta .
\]

\emph{Step 2: the leading term.} By \cref{sec:qderivatives}, $\partial_zG_{m-1}(0,0)=\beta$, so
$\partial_\xi G(p,\xi)=\beta+O(|p|+|\xi|)$. For $|\hat q|\leqslant2/(3\sqrt3)$ the three roots of $\zeta^3-\zeta=\hat q$ lie in
$[-2/\sqrt3,2/\sqrt3]$, since $|\zeta^3-\zeta|>2/(3\sqrt3)$ for $|\zeta|>2/\sqrt3$, so $|\xi|\leqslant2\sqrt{p/3}$ along the path and
$\partial_\xi G=\beta+O(\sqrt p)$ uniformly. On this interval $|\zeta^3-\zeta|\leqslant2/(3\sqrt3)$, so the integrand
$(\hat q-\zeta^3+\zeta)^{m-1}$ is bounded by $(4/(3\sqrt3))^{m-1}$ on a path of length at most $4/\sqrt3$, and
\eqref{eq:outerjump} follows.

\emph{Step 3: the parity.} The map $\zeta\mapsto-\zeta$ sends the roots of $\zeta^3-\zeta=\hat q$ to those of
$\zeta^3-\zeta=-\hat q$ and reverses their order, so the outer roots for $-\hat q$ are $-\zeta_+<-\zeta_-$. Substituting
$\zeta=-\zeta'$,
\[
 \Phi_m(-\hat q)=\int_{-\zeta_+}^{-\zeta_-}\bigl(-\hat q-\zeta^3+\zeta\bigr)^{m-1}d\zeta
 =\int_{\zeta_-}^{\zeta_+}\bigl(-(\hat q-\zeta'^3+\zeta')\bigr)^{m-1}d\zeta'=(-1)^{m-1}\Phi_m(\hat q).
\]

\emph{Step 4: monotonicity and sign.} Differentiating \eqref{eq:Phim} in $\hat q$, the terms coming from the moving limits
vanish, because the integrand vanishes at the roots $\zeta_\pm$, and
\[
 \Phi_m'(\hat q)=(m-1)\int_{\zeta_-}^{\zeta_+}\bigl(\hat q-\zeta^3+\zeta\bigr)^{m-2}\,d\zeta .
\]
For even $m$ the exponent $m-2$ is even, so the integrand is nonnegative and vanishes only at finitely many points;
$\Phi_m$ is strictly increasing, and, being odd by Step~3, it vanishes only at $\hat q=0$. For odd $m$ the exponent
$m-1$ of \eqref{eq:Phim} is even, and $\Phi_m>0$. For $m=2$, $\Phi_2(\hat q)=\int_{\zeta_-}^{\zeta_+}(\hat q-(\zeta^3-\zeta))\,d\zeta$
is the signed area between the horizontal line at height $\hat q$ and the cubic.
\end{proof}

\begin{figure}[tbp]
\centering
\includegraphics[width=\textwidth]{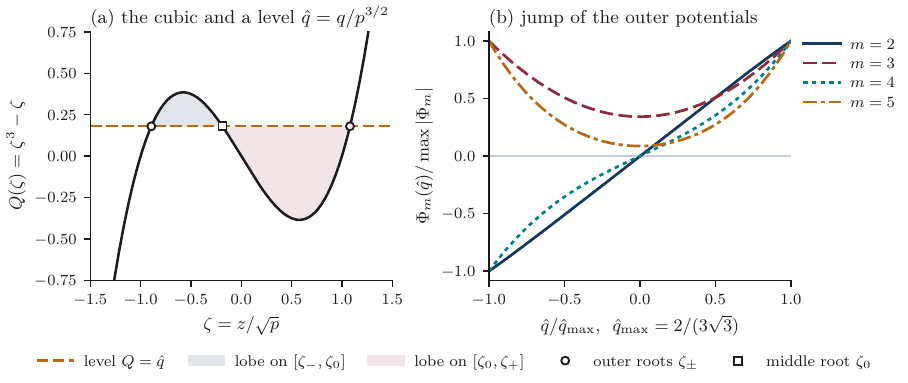}
\caption{The jump of the potential between the outer sheets (\cref{prop:outerjump}). Panel (a) shows the cubic
$Q(\zeta)=\zeta^3-\zeta$, the scaled form of $z^3-pz$, cut by the line at height $\hat q=q/p^{3/2}$: the outer roots
$\zeta_\pm$, the middle root, and the two lobes; for $m=2$ the leading term of the jump of the potential is a multiple of
the signed area of the lobes, Maxwell's functional. Panel (b) shows the normalized functions $\Phi_m$ for $m=2,3,4,5$: odd with a single zero for even
$m$, positive for odd $m$.}
\label{fig:vanishing}
\end{figure}

For even $m$ the outer potentials can therefore be equal near the centre of the cusp, along a curve tangent to
$q=0$; for odd $m$ they cannot be equal anywhere near the vertex, and no gluing of the outer sheets is possible
at all (\cref{fig:vanishing}). Even for $m=2$ the equal-value curve is not a conservative front: for the explicit
solutions with $m=2$ it is $x=-\lambda t-\frac{2}{15}\frac{\mu^3}{\lambda}t^2+O(t^3)$, whereas the front of
\cref{thm:shock} is $x=-\lambda t-\frac15\frac{\mu^3}{\lambda}t^2$. Both obstructions say the same thing: the
complex solution predicts the leading states and the direction of the shock, but not the finite jump law, and a
conservative shock must correct the incident sheets; for systems, as Caflisch, Ercolani, Hou and Landis observed, the
solution after the shock is not part of the multivalued solution \cite[p.~454]{Caflisch1993}.

\subsection{The construction}\label{sec:construction}
A short computation shows where the front must be. Suppose a front
$\varsigma(t)=-\lambda t+\mu^{3/2}\hat q_{\rm sh}t^{3/2}+O(t^2)$, analytic in $\sqrt t$, so that its expansion may be
differentiated term by term, with $|\hat q_{\rm sh}|<2/(3\sqrt3)$ so that it lies strictly inside the cusp, and suppose its two states agree with the outer incident states through their
terms in $\sqrt t$. If $R_-<R_0<R_+$ are the roots of $R^3-R=\hat q_{\rm sh}$, \cref{prop:universal} gives
$M=\alpha+\frac12\beta\sqrt\mu(R_-+R_+)\sqrt t+O(t)$ and $A=\lambda-\frac32\mu^{3/2}\hat q_{\rm sh}\sqrt t+O(t)$.
The condition $A=a(M)$ and $a'(\alpha)\beta=\mu$ give $R_-+R_+=-3\hat q_{\rm sh}$, hence $R_0=3\hat q_{\rm sh}$, and
substituting into the cubic, $\hat q_{\rm sh}(27\hat q_{\rm sh}^2-4)=0$. The nonzero roots are the folds, so
$\hat q_{\rm sh}=0$: a conservative front matched to the incident sheets must be centred on $x=-\lambda t$.

\begin{figure}[tbp]
\centering
\includegraphics[width=\textwidth]{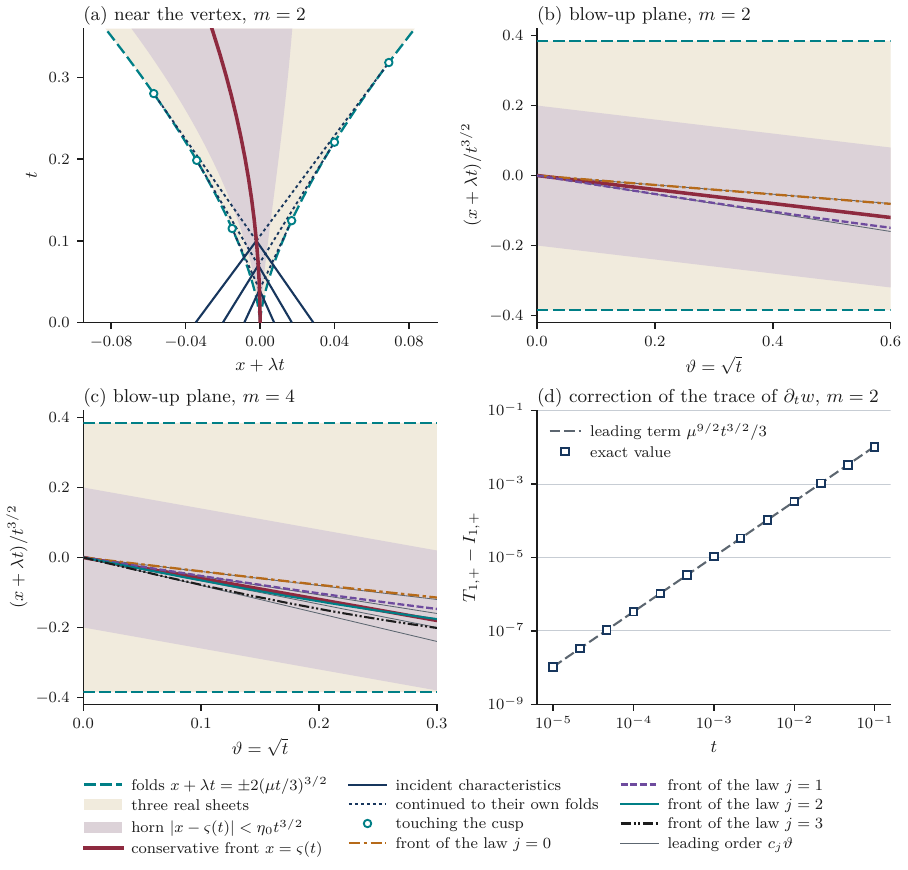}
\caption{The conservative shock of \cref{thm:shock} for the explicit solutions of \cref{prop:explicit} with
$\lambda=\mu=1$. (a) Near the vertex, for $m=2$: the horn $|x-\varsigma(t)|<\eta_0t^{3/2}$, $\eta_0=0.2$, about the
conservative front $\varsigma(t)=-\lambda t-\frac15t^2$ inside the cusp, and the incident characteristics that reach the
front at the times $0.04$, $0.07$ and $0.10$, continued (dotted) up to their own folds at about three times these times.
(b), (c) In the variables $\vartheta=\sqrt t$ and $(x+\lambda t)/t^{3/2}$, for $m=2$ and $m=4$: the folds are horizontal
lines, and the exact fronts on which the potentials of the individual conservation laws are continuous leave the vertex
along the lines $c_j\vartheta$, which are equally spaced and whose mean is the slope $\sigma_4$ of the conservative
front (\cref{thm:barycentre}); away from the vertex the exact fronts bend, the barycentre being a property of the
leading order (\cref{prop:beyondsecond}). (d) For $m=2$, the correction $T_{1,+}-I_{1,+}$ of the trace of $\partial_tw$ on the right of the front,
against its leading term $\mu^{9/2}t^{3/2}/3$; on the left the correction is the opposite (\cref{rem:entropysolution}).}
\label{fig:horn}
\end{figure}

Recall $g=a'(\alpha)$ from \eqref{eq:aprime}, and let $\zeta_*=\widetilde v_t(0,0)$, the derivative at fixed label. The first equation of
\eqref{eq:goursat} at the corner gives $\zeta_*=\varpi(\alpha)\rr_t(0,0)$, and differentiating the boundary
condition at $t=0$, with $v_t(0,0)=\zeta_*+b_*\beta$ and $J_t(0,0)=-\mu$, gives
$(\Id-h\varpi(\alpha))\rr_t(0,0)=2mb_*\lambda^{m-1}\mu\,h$; hence, by \cref{lem:boundarymatrix},
\begin{equation}\label{eq:zetastar}
 \rr_t(0,0)=\frac{4m^2b_*\lambda^{m-1}\mu}{3m-1}\,h,\qquad
 \zeta_*=-\frac{2m(m-1)}{3m-1}\,b_*\lambda^{m-1}\mu,\qquad b_*=\frac\nu3 .
\end{equation}
We choose the front
\begin{equation}\label{eq:front}
 \varsigma(t)=-\lambda t+\sigma_4t^2,\qquad \sigma_4=-\frac12g\zeta_*-\frac15\mu\,(\nu+2g\gamma),
\end{equation}
which, as the proof shows, is the front whose coefficient of $t^2$ matches the mean state of the incident
sheets; the coefficients of the higher powers of $\sqrt t$ are not determined by this matching, and we set them to
zero. The construction needs new variables near the vertex, for the following reason. To build each side of the shock,
one propagates the companion system away from the front, with the distance to the front as the evolution variable, and
this requires the front to be non-characteristic for the states on each side. It is, but only barely: on the front the
determinant of the matrix that must be inverted is $A^m-P_{0,\pm}=\mp\frac12\delta_0$, with $A=-\varsigma'$, of order
$\sqrt t$, since the mean state is characteristic. The variables $\vartheta=\sqrt t$ and
$\eta=(x-\varsigma(t))/t^{3/2}$ turn this small margin into a common factor: the determinant becomes $\vartheta\,\mathfrak D$,
with $\mathfrak D=\mp\beta\sqrt\mu$ at the vertex on the two sides (\cref{lem:desingular}), the right-hand side of the
system carries the same factor $\vartheta$, it cancels, and the theorem of Cauchy and Kovalevskaya applies with $\eta$ as
the evolution variable. The width $t^{3/2}$ of the horn is natural as well: it is the distance covered in the time $t$
at the speed $\mu^{3/2}\sqrt t$ of the incident characteristics relative to the front (\cref{fig:horn}).

In the scaling
$t=\vartheta^2$, $x=\varsigma(\vartheta^2)+\vartheta^3\eta$, the companion system
$\mathbf P_t=\mathsf A(P_0)\mathbf P_x$ for $\mathbf P=\mathbf V_*+\vartheta\,\mathcal U(\vartheta,\eta)$ becomes
\begin{equation}\label{eq:scaled}
 \begin{gathered}
 \mathsf N\,\mathcal U_\eta=-\frac\vartheta2\bigl(\mathcal U+\vartheta\,\mathcal U_\vartheta\bigr),\\
 \mathsf N=\Bigl(\widehat A(\vartheta)-\frac32\vartheta\eta\Bigr)\Id-\mathsf A(\alpha+\vartheta\,\mathcal U_0),
 \qquad \widehat A(\vartheta)=\lambda-2\sigma_4\vartheta^2,
 \end{gathered}
\end{equation}
because $\partial_x=\vartheta^{-3}\partial_\eta$ and
$\partial_t=(2\vartheta)^{-1}\partial_\vartheta+(\widehat A\vartheta^{-3}-\frac32\eta\vartheta^{-2})\partial_\eta$.

\begin{lemma}[Desingularization]\label{lem:desingular}
One has $\det\mathsf N=\vartheta\,\mathfrak D(\vartheta,\eta,\mathcal U)$ with $\mathfrak D$ analytic and
$\mathfrak D(0,\eta,\mathcal U)=-\frac32m\lambda^{m-1}\eta-\mathcal U_0$. Where $\mathfrak D\neq0$, the system
\eqref{eq:scaled} is equivalent to the regular analytic system
\begin{equation}\label{eq:regular}
 \mathcal U_\eta=-\frac{\operatorname{adj}\mathsf N}{2\,\mathfrak D}\bigl(\mathcal U+\vartheta\,\mathcal U_\vartheta\bigr).
\end{equation}
\end{lemma}

\begin{proof}
\emph{The determinant.} The characteristic polynomial of the companion matrix is
$\det(\sigma\Id-\mathsf A(v))=\sigma^m-v$, by \cref{prop:companion}. With $\sigma=\widehat A-\frac32\vartheta\eta$ and
$v=\alpha+\vartheta\,\mathcal U_0$,
\[
 \det\mathsf N=\Bigl(\widehat A(\vartheta)-\frac32\vartheta\eta\Bigr)^m-\alpha-\vartheta\,\mathcal U_0 .
\]
At $\vartheta=0$ this is $\lambda^m-\alpha=0$, so by Hadamard's lemma $\det\mathsf N=\vartheta\,\mathfrak D$ with $\mathfrak D$ analytic,
and $\mathfrak D(0,\eta,\mathcal U)=\partial_\vartheta\det\mathsf N|_{\vartheta=0}=m\lambda^{m-1}\bigl(\widehat A'(0)-\frac32\eta\bigr)-\mathcal U_0=
-\frac32m\lambda^{m-1}\eta-\mathcal U_0$, since $\widehat A'(0)=0$.

\emph{The equivalence.} The adjugate satisfies $\operatorname{adj}\mathsf N\,\mathsf N=\mathsf N\operatorname{adj}\mathsf N=\vartheta\,\mathfrak D\,\Id$.
Multiplying \eqref{eq:scaled} by $\operatorname{adj}\mathsf N$ gives
$\vartheta\,\mathfrak D\,\mathcal U_\eta=-\frac\vartheta2\operatorname{adj}\mathsf N\,(\mathcal U+\vartheta\,\mathcal U_\vartheta)$; the factor $\vartheta$ is not a zero
divisor in the ring of analytic germs and can be cancelled, and dividing by $\mathfrak D\neq0$ gives \eqref{eq:regular}.
Conversely, multiplying \eqref{eq:regular} by $2\mathfrak D\,\mathsf N$ gives
$2\mathfrak D\,\mathsf N\,\mathcal U_\eta=-\vartheta\,\mathfrak D\,(\mathcal U+\vartheta\,\mathcal U_\vartheta)$, and dividing by $2\mathfrak D$ gives back
\eqref{eq:scaled}.
\end{proof}

With this regular system, the construction of the shock reduces to choosing the traces on the front and propagating them
across the horn.

\begin{theorem}[A locally matched conservative shock]\label{thm:shock}
Under \eqref{eq:compressive} there are $\vartheta_0,\eta_0,C>0$ and a conservative weak solution
$w\in W^{m-1,\infty}_{\rm loc}(\Omega_{\rm c})$ on the horn
\begin{equation}\label{eq:horn}
 \Omega_{\rm c}=\bigl\{(t,x)\in\R^2:\ 0<t<\vartheta_0^2,\ |x-\varsigma(t)|<\eta_0t^{3/2}\bigr\},
\end{equation}
classical on each side of the front $x=\varsigma(t)$, whose jet of order $m-1$ is
\begin{equation}\label{eq:shocksolution}
 \mathbf P(t,x)=\mathbf V_*+\sqrt t\;\mathcal U_\pm\Bigl(\sqrt t,\frac{x-\varsigma(t)}{t^{3/2}}\Bigr)\qquad\text{when }\pm(x-\varsigma(t))>0,
\end{equation}
with real-analytic germs $\mathcal U_\pm$. If $\mathbf P^u_\pm$ denote the jets of the outer determinations of $u$,
then $|\mathbf P-\mathbf P^u_\pm|\leqslant Ct^{3/2}$ on the respective sides. The front satisfies \eqref{eq:RH}
and \eqref{eq:compression} exactly, and the jump is
\begin{equation}\label{eq:amplitude}
 [\mathbf P]=\delta_0(t)\,\mathbf e(A(t)),\qquad \delta_0(t)=2\beta\sqrt\mu\,\sqrt t+O(t^{3/2}).
\end{equation}
\end{theorem}

The proof follows a simple plan. The traces of the outer sheets on the front satisfy the jump conditions up to
$O(\vartheta^3)$: the condition $A^m=M$ because the front \eqref{eq:front} makes the mean incident state characteristic to
this order, and the conditions $[P_j]=A^j\delta_0$ because the defect of \cref{prop:defect} is cubic in the jump and the
transverse coordinates of the outer sheets differ by $O(\vartheta^3)$. The traces are corrected by this amount, that is
by $O(t^{3/2})$, so that the conditions hold exactly. The corrected traces are propagated away from the front by the
theorem of Cauchy and Kovalevskaya in the variable $\eta$. The result stays within $O(t^{3/2})$ of the outer sheets,
because the two leading orders in $\vartheta$ of the propagation are governed by equations in $\eta$ alone, which contain
no coefficient of the order $\vartheta^2$ and which the correction does not reach. Finally the jets are integrated to a
potential, level by level.

\begin{proof}
\emph{Step 1: the incident sheets after the blow-up.} Write $O_{\rm wt}(N)$ for a convergent series in
$(t,\varrho)$ whose monomials $t^i\varrho^j$ have $2i+j\geqslant N$. The initial trace and \eqref{eq:Yredresse} give
\begin{equation}\label{eq:weighted}
 \begin{gathered}
 \widetilde v=\alpha+\beta\varrho+\gamma\varrho^2+\zeta_*t+O_{\rm wt}(3),\\
 Y=\varrho^3-\lambda t-\mu t\varrho-\nu t\varrho^2-\frac12g\zeta_*t^2+O_{\rm wt}(5),
 \end{gathered}
\end{equation}
the second because $Y_t=-a(\widetilde v)=-\lambda-\mu\varrho-\nu\varrho^2-g\zeta_*t+O_{\rm wt}(3)$, by
$\nu=g\gamma+\frac12a''(\alpha)\beta^2$. With $t=\vartheta^2$ and $x=\varsigma(\vartheta^2)+\vartheta^3\eta$, the
equation $Y(\vartheta^2,\vartheta\rho)=x$ divided by $\vartheta^3$ is analytic and reduces at $\vartheta=0$ to
$\rho^3-\mu\rho=\eta$. Fix $0<\eta_0<2(\mu/3)^{3/2}$. We claim that for small $\vartheta>0$ and $|\eta|\leqslant\eta_0$
the base point has exactly three preimages, all real, with labels $\vartheta\rho_-<\vartheta\rho_0<\vartheta\rho_+$,
where $\rho_\pm(\vartheta,\eta)$ continue the roots $\pm\sqrt\mu$ at $\eta=0$, and the outer ones are regular. By
\eqref{eq:Kexp}, $|Y(t,\varrho)-Y(t,0)-\varrho^3+\mu t\varrho|\leqslant C_0(|t||\varrho|^2+|t|^2|\varrho|)$ and
$|\varsigma(t)-Y(t,0)|\leqslant C_1t^2$, so a preimage $\varrho=\vartheta\rho$ satisfies
$|\rho^3-\mu\rho|\leqslant\eta_0+C_1\vartheta+C_0(\vartheta|\rho|^2+\vartheta^2|\rho|)$. With
$R_0=2+2\sqrt\mu+(2\eta_0)^{1/3}$ and $\vartheta$ small, $|\rho|\geqslant R_0$ would give
$\frac58|\rho|^3\leqslant\eta_0+1<\frac58R_0^3$, a contradiction; so every preimage has $|\rho|<R_0$. The
function $\rho\mapsto\vartheta^{-3}(Y(\vartheta^2,\vartheta\rho)-\varsigma(\vartheta^2))-\eta$ tends uniformly on
$|\rho|\leqslant2R_0$ to $\rho^3-\mu\rho-\eta$, whose three roots are real, simple and uniformly separated for
$|\eta|\leqslant\eta_0$; Rouch\'e's theorem gives exactly one zero near each of them for small $\vartheta$ and no other.
For real $(\vartheta,\eta)$ the function has real coefficients, so a nonreal zero would come with its conjugate in
the same small disc, which is impossible: the three zeros are real and keep their order. Finally
$K(\vartheta^2,\vartheta\rho_\pm)=\vartheta^2(3\rho_\pm^2-\mu+O(\vartheta))>0$, since $|\rho_\pm|>\sqrt{\mu/3}$ for
$|\eta|<2(\mu/3)^{3/2}$. The incident jets are therefore
$\widehat{\mathbf P}^u_\pm=\widetilde{\mathbf V}(\vartheta^2,\vartheta\rho_\pm)=\mathbf V_*+\vartheta\,\mathcal U^u_\pm(\vartheta,\eta)$,
real-analytic. On the front put $\mathbf I_\pm(\vartheta)=\widehat{\mathbf P}^u_\pm(\vartheta,0)$. By
\eqref{eq:weighted}, $\rho_\pm(\vartheta,0)=\pm\sqrt\mu+\rho_1\vartheta+O(\vartheta^2)$ with
$2\mu\rho_1=\sigma_4+\nu\mu+\frac12g\zeta_*$, and
\[
 I_{0,\pm}=\alpha\pm\beta\sqrt\mu\,\vartheta+(\beta\rho_1+\gamma\mu+\zeta_*)\vartheta^2+O(\vartheta^3).
\]
With $M^u=\frac12(I_{0,+}+I_{0,-})$, the choice \eqref{eq:front} is exactly the equality of the coefficients of
$\vartheta^2$ in $\widehat A^m$ and $M^u$, using $g\beta=\mu$; hence
\begin{equation}\label{eq:mean}
 \widehat A^m-M^u=O(\vartheta^3),\qquad \delta^u:=I_{0,+}-I_{0,-}=2\beta\sqrt\mu\,\vartheta+O(\vartheta^3).
\end{equation}

\emph{Step 2: exact conservative traces.} We first compare the incident jumps with the jump conditions. At
fixed $t=\vartheta^2$, the two front labels $\vartheta\rho_\pm(\vartheta,0)$ are $O(\vartheta)$ apart, and between them
$K=O(\vartheta^2)$ by \eqref{eq:Kexp}. By \eqref{eq:recurrence}, written in the labels,
$\partial_\varrho\widetilde r_j=K\,H_j$ with $H_j$ holomorphic, so
\[
 \widetilde r_j\bigl(t,\vartheta\rho_+\bigr)-\widetilde r_j\bigl(t,\vartheta\rho_-\bigr)
 =\int_{\vartheta\rho_-}^{\vartheta\rho_+}K\,H_j\,d\varrho=O(\vartheta)\cdot O(\vartheta^2)=O(\vartheta^3).
\]
Since $I_{j,\pm}=F_j(I_{0,\pm})+\widetilde r_j(t,\vartheta\rho_\pm)$ and $F_j'=a^j$, Taylor's formula for the
integral of $a^j$ over the interval of centre $M^u$ and length $\delta^u$ gives
\[
 I_{j,+}-I_{j,-}=\int_{I_{0,-}}^{I_{0,+}}a(w)^j\,dw+O(\vartheta^3)
 =a(M^u)^j\,\delta^u+O\bigl((\delta^u)^3\bigr)+O(\vartheta^3)=\delta^u\widehat A^j+O(\vartheta^3),
\]
because $a(M^u)=a(\widehat A^m+O(\vartheta^3))=\widehat A+O(\vartheta^3)$ by \eqref{eq:mean}. The incident jumps
therefore satisfy the jump conditions up to $O(\vartheta^3)$, and we correct them as follows. Put
$d=\delta^u/\vartheta$, which is analytic because $\delta^u$ is analytic and vanishes at $\vartheta=0$, put
$\widehat Z_0=\widehat A^m$ and $\widehat Z_j=\frac12(I_{j,+}+I_{j,-})$ for $j\geqslant1$, and prescribe the traces
\begin{equation}\label{eq:traces}
 \mathbf T_\pm(\vartheta)=\widehat{\mathbf Z}(\vartheta)\pm\frac{\vartheta d(\vartheta)}2\,\mathbf e\bigl(\widehat A(\vartheta)\bigr).
\end{equation}
They satisfy \eqref{eq:RH} exactly with $A=\widehat A$ and $\delta_0=\vartheta d=\delta^u$: indeed
$T_{j,+}-T_{j,-}=\delta^u\widehat A^j$ for every $j$, and the mean of the first components is
$\widehat Z_0=\widehat A^m=A^m$. They are close to the incident traces:
\[
 \begin{aligned}
 T_{0,\pm}-I_{0,\pm}&=\widehat A^m-M^u=O(\vartheta^3),\\
 T_{j,\pm}-I_{j,\pm}&=\pm\frac12\bigl(\delta^u\widehat A^j-(I_{j,+}-I_{j,-})\bigr)=O(\vartheta^3)\qquad(j\geqslant1),
 \end{aligned}
\]
that is, $\mathbf T_\pm-\mathbf I_\pm=O(\vartheta^3)$.

\emph{Step 3: analytic propagation.} The data $\mathcal G_\pm=(\mathbf T_\pm-\mathbf V_*)/\vartheta$ are analytic, because
$\mathbf T_\pm(0)=\mathbf V_*$. Their first components satisfy
$(\mathcal G_\pm(0))_0=\lim_{\vartheta\to0}(\widehat A^m-\alpha\pm\frac12\vartheta d)/\vartheta=\pm\frac12d(0)=\pm\beta\sqrt\mu$, since
$\widehat A^m-\alpha=O(\vartheta^2)$; hence, by \cref{lem:desingular},
\[
 \mathfrak D\bigl(0,0,\mathcal G_\pm(0)\bigr)=-\tfrac32m\lambda^{m-1}\cdot0-(\mathcal G_\pm(0))_0=\mp\beta\sqrt\mu\neq0 .
\]
Near these two states \eqref{eq:scaled} is therefore equivalent to the regular system \eqref{eq:regular}, which
we write $\mathcal U_\eta=\mathcal H(\vartheta,\eta,\mathcal U,\vartheta\,\mathcal U_\vartheta)$ with $\mathcal H$ analytic; its
coefficient of $\mathcal U_\eta$ is the identity, and the singular factor $\vartheta$ has been cancelled in the ring of
analytic germs, so that no inverse of $\mathsf N$ is taken at $\vartheta=0$. The theorem of Cauchy and Kovalevskaya
\cite[Chapter~1, \S D]{Folland1995}, applied with $\eta$ as the evolution variable, gives analytic solutions
$\mathcal U_\pm$ with $\mathcal U_\pm(\vartheta,0)=\mathcal G_\pm(\vartheta)$ on a common bidisc about $(\vartheta,\eta)=(0,0)$.
The incident functions $\mathcal U^u_\pm$ solve the same system, because the outer determinations are classical
solutions of the companion system on regular sheets, and at the origin all four functions take the value
$\mathcal G_\pm(0)$; shrinking the bidisc, we may assume $\mathfrak D\neq0$ along $\mathcal U_\pm$ and $\mathcal U^u_\pm$, so
that \eqref{eq:scaled} and \eqref{eq:regular} are equivalent for all of them. Shrinking $\vartheta_0$ and $\eta_0$, the
bidisc contains $[0,\vartheta_0)\times(-\eta_0,\eta_0)$, and restricting to $\vartheta>0$ and to the two signs of $\eta$
gives the two sides of the horn \eqref{eq:horn}.

\emph{Step 4: comparison with the incident sheets.} For an analytic solution $\mathcal U$ of
$\mathcal U_\eta=\mathcal H(\vartheta,\eta,\mathcal U,\vartheta\,\mathcal U_\vartheta)$ put $\mathcal U^{(0)}(\eta)=\mathcal U(0,\eta)$ and
$\mathcal U^{(1)}(\eta)=\partial_\vartheta\mathcal U(0,\eta)$. Setting $\vartheta=0$ in the equation, where the last argument
$\vartheta\,\mathcal U_\vartheta$ vanishes, gives
\begin{equation}\label{eq:comparison0}
 \frac{d\mathcal U^{(0)}}{d\eta}=\mathcal H\bigl(0,\eta,\mathcal U^{(0)},0\bigr),
\end{equation}
and differentiating the equation once in $\vartheta$ before setting $\vartheta=0$, with $\mathcal V$ the fourth argument of
$\mathcal H$ and $\partial_\vartheta(\vartheta\,\mathcal U_\vartheta)=\mathcal U_\vartheta$ at $\vartheta=0$, gives the affine equation
\begin{equation}\label{eq:comparison1}
 \frac{d\mathcal U^{(1)}}{d\eta}=\partial_\vartheta\mathcal H\bigl(0,\eta,\mathcal U^{(0)},0\bigr)
 +\bigl(D_{\mathcal U}\mathcal H+D_{\mathcal V}\mathcal H\bigr)\bigl(0,\eta,\mathcal U^{(0)},0\bigr)\,\mathcal U^{(1)} .
\end{equation}
No coefficient of order $\vartheta^2$ enters either equation. By Step~2 the data satisfy
$\mathcal G_\pm-\mathcal U^u_\pm(\cdot,0)=(\mathbf T_\pm-\mathbf I_\pm)/\vartheta=O(\vartheta^2)$, so $\mathcal U_\pm$ and $\mathcal U^u_\pm$ have the same
$\mathcal U^{(0)}$ and $\mathcal U^{(1)}$ at $\eta=0$. Uniqueness for the ordinary differential equation \eqref{eq:comparison0},
and then for the linear equation \eqref{eq:comparison1}, gives
\[
 \mathcal U_\pm(0,\eta)=\mathcal U^u_\pm(0,\eta),\qquad\partial_\vartheta\mathcal U_\pm(0,\eta)=\partial_\vartheta\mathcal U^u_\pm(0,\eta)
\]
on the common $\eta$-interval. The analytic difference $\mathcal U_\pm-\mathcal U^u_\pm$ therefore vanishes with its first
$\vartheta$-derivative on $\vartheta=0$, and Taylor's formula in $\vartheta$ gives
$\mathcal U_\pm-\mathcal U^u_\pm=\vartheta^2\mathcal R_\pm$ with $\mathcal R_\pm$ analytic, hence bounded on a smaller closed bidisc.
Consequently
\[
 \mathbf P-\mathbf P^u_\pm=\vartheta\bigl(\mathcal U_\pm-\mathcal U^u_\pm\bigr)=\vartheta^3\mathcal R_\pm=O(t^{3/2}).
\]

\emph{Step 5: the potential and compression.} Off the front the jets are classical solutions of the companion
system, with the traces \eqref{eq:traces}, which satisfy \eqref{eq:RH}; by \cref{prop:RH} they solve
\eqref{eq:weakpde}. We integrate them to a potential level by level. Each side of the horn is simply connected,
since $(t,x)\mapsto(t,(x-\varsigma(t))/t^{3/2})$ maps it onto a rectangle, and the forms
$P_{j+1}\,dt+P_j\,dx$, $0\leqslant j\leqslant m-2$, are closed there by the first $m-1$ equations of the companion system.
They have classical primitives $W_{\pm,j}$ on the two sides, continuous up to the front. Along the front,
\[
 \frac{d}{dt}\bigl[W_j\bigr]\bigl(t,\varsigma(t)\bigr)=[\partial_tW_j]+\varsigma'(t)\,[\partial_xW_j]
 =[P_{j+1}]-A\,[P_j]=A^{j+1}\delta_0-A\cdot A^j\delta_0=0
\]
by \eqref{eq:RH}, so the jump $[W_j]$ is constant along the front, and adding a constant to $W_{+,j}$ makes it zero.
The glued function $W_j$ is then continuous, of class $C^1$ up to the front from each side, with bounded
derivatives; it is Lipschitz, and an integration by parts on each side, whose boundary terms cancel because $W_j$
is continuous, shows that its distributional gradient is $(P_{j+1},P_j)$. At the next level the forms
$W_{j+1}\,dt+W_j\,dx$ have continuous coefficients and are closed on each side, so the jumps of their primitives
along the front have zero derivative, and are made zero in the same way. After $m-1$ levels we obtain
$w\in W^{m-1,\infty}_{\rm loc}(\Omega_{\rm c})$ whose jet of order $m-1$ is $\mathbf P$, unique up to a polynomial of
degree at most $m-2$. Finally \eqref{eq:mean} gives \eqref{eq:amplitude}, since $\delta_0=\delta^u$, and, with
$\beta=m\lambda^{m-1}\mu$,
\[
 \frac{\delta_0(t)}{\widehat A^{m-1}}=\frac{2m\lambda^{m-1}\mu^{3/2}\sqrt t+O(t^{3/2})}{\lambda^{m-1}+O(t)}=2m\mu^{3/2}\sqrt t+O(t^{3/2})>0 .
\]
Since $a'(w)=1/(m\,a(w)^{m-1})$ has, on $\mathcal J$, the sign of $\widehat A^{m-1}$, the number $a'\,\delta_0$ is positive,
so that $a(P_{0,-})=a(M-\frac12\delta_0)<a(M)=A<a(M+\frac12\delta_0)=a(P_{0,+})$; multiplying by $-1$ and using
$\varsigma'=-A$, this is \eqref{eq:compression}.
\end{proof}

The theorem places the front at $x=-\lambda t+\sigma_4t^2$. The next subsection explains this position from the
point of view of the individual conservation laws.

\subsection{The fronts of the individual conservation laws}\label{sec:lawfronts}
Each of the $m$ companion conservation laws has a potential on the normalization plane. Consider the one-forms
\begin{equation}\label{eq:lawpotentials}
 dW_j=P_j\,dx+P_{j+1}\,dt\quad(0\leqslant j<m-1),\qquad dW_{m-1}=P_{m-1}\,dx+\tfrac12P_0^2\,dt,
\end{equation}
evaluated on the lifted jets of $u$, that is, with $P_j=V_j$ and $x=X$. They are closed on the whole normalization
plane, the critical locus included: for $j<m-1$ by \cref{prop:contact}, and for $j=m-1$ because, with
$dX=X_t\,dt+J\,ds$, the coefficient of $dt\wedge ds$ in $d\bigl(V_{m-1}\,dX+\frac12v^2\,dt\bigr)$ is
$J\,\partial_tV_{m-1}-X_t\,\partial_sV_{m-1}-v\,\partial_sv$, which vanishes by \eqref{eq:lifted2}. The plane being simply
connected, they have holomorphic primitives $W_j$, and $W_j=\jj_{m-2,j}$ for $j<m-1$. Let $x=\phi(t)$ be a front
issuing from the vertex along which two regular determinations meet, and let $[W_j](t)$ be the difference of the
values of $W_j$ at the two corresponding preimages of $(t,\phi(t))$. On a regular sheet $\partial_xW_j=P_j$ for every $j$,
while $\partial_tW_j=P_{j+1}$ for $j<m-1$ and $\partial_tW_{m-1}=\frac12P_0^2$, so that, as in Step~5 of the proof of \cref{thm:shock}, with $A=-\phi'$,
\[
 \frac{d}{dt}[W_j]=[P_{j+1}]-A\,[P_j]\quad(j<m-1),\qquad \frac{d}{dt}[W_{m-1}]=\tfrac12[P_0^2]-A\,[P_{m-1}],
\]
which is the defect of the jump condition of the law of index $j$. The jump condition of that law therefore holds
along the front if and only if $[W_j]$ is constant there, and, since $[W_j]$ tends to zero at the vertex, where the
two preimages merge, if and only if the potential $W_j$ takes the same value on the two determinations. This is the
principle by which Lychagin builds discontinuous solutions from multivalued ones,
selecting branches with one conservation law at a time. His jump condition \cite[\S4.3, eq.~(10),
p.~164]{Lychagin1985}, combined with the closedness of the law on the multivalued solution, gives Maxwell's
equal-area rule for a first-order equation, which fixes the front \cite[\S4.5, pp.~168--170]{Lychagin1985}, and an
analogous invariant in several variables \cite[\S4.6, eqs.~(22)--(23), p.~171]{Lychagin1985}; the front so obtained
depends on the law chosen \cite[\S4.8, p.~171]{Lychagin1985}. For our system the $m$ laws must hold at once, and
each proposes its own front: the curve where the potential $W_j$ takes the same value on the two outer
determinations. The next theorem computes these $m$ fronts to second order. Their coefficients of $t^2$ are equally
spaced, and the coefficient $\sigma_4$ of the conservative front of \cref{thm:shock} is their mean, so that this front
is their barycentre to second order; \cref{prop:beyondsecond} shows on the explicit solutions that it is not their
barycentre beyond.

The identity between the coefficients has a structural reason. Write $\mathsf d_j$ for the defect of the jump condition of the law of index
$j$ along a front, that is, $\mathsf d_j=[P_{j+1}]-A\,[P_j]$ for $j<m-1$ and $\mathsf d_{m-1}=\frac12[P_0^2]-A\,[P_{m-1}]$.
These defects telescope:
\[
 \sum_{j=0}^{m-1}A^{m-1-j}\,\mathsf d_j=(M-A^m)\,[P_0],
\]
since the terms $A^{m-j}[P_j]$ cancel in pairs and $\frac12[P_0^2]=M[P_0]$. Along a front $x=-\lambda t+c\,t^2$,
evaluated on the two outer determinations, the right-hand side vanishes at the leading order exactly when $c=\sigma_4$,
because the front of \cref{thm:shock} was chosen so that the mean incident state is characteristic at the order $t$. On
the left-hand side, at the leading order, the weights $A^{m-1-j}$ multiplied by the factor $\lambda^j$ that each defect
carries are all equal to $\lambda^{m-1}$, and the defect of the law of index $j$ is proportional to $c-c_j$, the difference
between the coefficients of $t^2$ of the two fronts. The sum is therefore proportional to $\sum_j(c-c_j)$; it vanishes at the mean of the $c_j$,
which must be $\sigma_4$.

\begin{theorem}[The fronts of the laws and their barycentre to second order]\label{thm:barycentre}
Let $0<\eta_1<2(\mu/3)^{3/2}$. For $0\leqslant j\leqslant m-1$ there is $t_1>0$ such that the set of points $(t,x)$ with
$0<t<t_1$ and $|x+\lambda t|\leqslant\eta_1t^{3/2}$, inside the real cusp, where the two outer determinations of $W_j$
are equal is a curve
\begin{equation}\label{eq:lawfront}
 x=x_j(t)=-\lambda t+c_j\,t^2+O(t^{5/2}),\qquad
 c_j=-\frac12g\zeta_*-\frac{\mu\nu}3-\frac4{15}\mu g\gamma-\frac{2j}{15}\frac{\mu^3}{\lambda}.
\end{equation}
The coefficients $c_j$ are equally spaced, $c_j-c_{j+1}=\frac2{15}\mu^3/\lambda$, so that the $m$ fronts are distinct, and
the coefficient \eqref{eq:front} of the conservative front is their mean: $\sigma_4=\frac1m\sum_{j=0}^{m-1}c_j$. Hence
$\frac1m\sum_{j=0}^{m-1}x_j(t)=\varsigma(t)+O(t^{5/2})$.
\end{theorem}

\begin{proof}
\emph{The jump of a potential.} At fixed $t$, on the normalization, $\partial_\varrho W_j=\widetilde V_j\,K=\widetilde V_j\,\partial_\varrho Y$,
by \eqref{eq:lawpotentials} and $dx=K\,d\varrho$. If $\varrho_\pm$ are the outer labels over $(t,x)$, so that
$Y(t,\varrho_\pm)=x$, an integration by parts gives
\begin{equation}\label{eq:lawjump}
 W_j(t,\varrho_+)-W_j(t,\varrho_-)=\int_{\varrho_-}^{\varrho_+}\widetilde V_j\,\partial_\varrho Y\,d\varrho
 =\int_{\varrho_-}^{\varrho_+}\bigl(x-Y(t,\varrho)\bigr)\,\partial_\varrho\widetilde V_j(t,\varrho)\,d\varrho ,
\end{equation}
the analogue of the branch-difference formula \eqref{eq:branchdifference} for a single primitive.

\emph{Localization.} Put $t=\vartheta^2$ and $x=-\lambda t+\vartheta^3\check\eta$ with $|\check\eta|\leqslant\eta_1$; the variable
$\check\eta$ is measured from the line $x=-\lambda t$, not from the front as the variable $\eta$ of \cref{sec:construction}. As in Step~1 of the proof
of \cref{thm:shock}, the outer labels are $\vartheta\check\rho_\pm(\vartheta,\check\eta)$, where $\check\rho_\pm$ are analytic and continue the outer
roots of $\rho^3-\mu\rho=\check\eta$, which are simple and uniformly separated for $|\check\eta|\leqslant\eta_1$. By \eqref{eq:Kexp},
$x-Y=\vartheta^3(\check\eta-\rho^3+\mu\rho)+O(\vartheta^4)$ for $\varrho=\vartheta\rho$, and $\partial_\varrho\widetilde V_j=\beta\lambda^j+O(\vartheta)$, so
\eqref{eq:lawjump} gives, uniformly for $|\check\eta|\leqslant\eta_1$,
\[
 W_j(t,\varrho_+)-W_j(t,\varrho_-)=\vartheta^4\beta\lambda^j\,\Xi(\check\eta)+O(\vartheta^5),\qquad
 \Xi(\check\eta)=\int_{\check\rho_-(0,\check\eta)}^{\check\rho_+(0,\check\eta)}\bigl(\check\eta-\rho^3+\mu\rho\bigr)\,d\rho .
\]
The function $\Xi$ vanishes at $\check\eta=0$, its integrand being odd, and, the integrand vanishing at the limits,
$\Xi'(\check\eta)=\check\rho_+(0,\check\eta)-\check\rho_-(0,\check\eta)\geqslant c_1>0$ on $[-\eta_1,\eta_1]$. Hence $|\Xi(\check\eta)|\geqslant c_1|\check\eta|$, and a point where
the two values are equal satisfies $c_1|\check\eta|\leqslant C\vartheta$, that is, $|x+\lambda t|\leqslant(C/c_1)\,t^2$. Every such point
is therefore of the form $x=-\lambda\vartheta^2+c\,\vartheta^4$ with $|c|\leqslant C/c_1$, and it suffices to study these points.

\emph{Expansions.} By \eqref{eq:weighted}, $Y=\varrho^3-\lambda t-\mu t\varrho-\nu t\varrho^2-\frac12g\zeta_*t^2+O_{\rm wt}(5)$. At
$t=0$ the labels are the parameter $s$, and $\widetilde V_j(0,\varrho)=F_j(f_{m-1}(\varrho))+r_j(0,\varrho)$ with $r_j(0,\varrho)=O(\varrho^3)$ by
\cref{prop:boundary}. Since $f_{m-1}(\varrho)=\alpha+\beta\varrho+\gamma\varrho^2+O(\varrho^3)$, the chain rule gives
\[
 \partial_\varrho\widetilde V_j(0,\varrho)=F_j'(\alpha)\,\beta+\bigl(F_j''(\alpha)\beta^2+2\gamma F_j'(\alpha)\bigr)\varrho+O(\varrho^2),
\]
and $F_j'=a^j$, $F_j''=ja^{j-1}a'$, $a'(\alpha)\beta=\mu$ give $F_j'(\alpha)\beta=\beta\lambda^j$ and
$\Gamma_j:=F_j''(\alpha)\beta^2+2\gamma F_j'(\alpha)=j\lambda^{j-1}\mu\beta+2\gamma\lambda^j$. A term in $t$ has weight two, so
$\partial_\varrho\widetilde V_j=\beta\lambda^j+\Gamma_j\varrho+O_{\rm wt}(2)$. Put $t=\vartheta^2$, $\varrho=\vartheta\rho$ and
$x=-\lambda\vartheta^2+c\,\vartheta^4$, with $c$ in a compact set. Then
\[
 x-Y=-\vartheta^3\bigl(\rho^3-\mu\rho\bigr)+\vartheta^4\Bigl(c+\nu\rho^2+\frac12g\zeta_*\Bigr)+O(\vartheta^5),\qquad
 \partial_\varrho\widetilde V_j=\beta\lambda^j+\Gamma_j\vartheta\rho+O(\vartheta^2),
\]
and the outer labels are $\vartheta\rho_\pm$ with $\rho_\pm=\pm\sqrt\mu+O(\vartheta)$, analytic in $(\vartheta,c)$, because $\pm\sqrt\mu$ are simple
roots of $\rho^3-\mu\rho$.

\emph{The leading term.} With $d\varrho=\vartheta\,d\rho$, the integrand of \eqref{eq:lawjump} is
\[
 \begin{aligned}
 \bigl(x-Y\bigr)\,\partial_\varrho\widetilde V_j\,d\varrho
 =\Bigl[&-\vartheta^4\beta\lambda^j\bigl(\rho^3-\mu\rho\bigr)\\
 &+\vartheta^5\Bigl(\beta\lambda^j\Bigl(c+\nu\rho^2+\frac12g\zeta_*\Bigr)-\Gamma_j\rho\bigl(\rho^3-\mu\rho\bigr)\Bigr)+O(\vartheta^6)\Bigr]d\rho .
 \end{aligned}
\]
The term of order $\vartheta^4$ integrates to $-\vartheta^4\beta\lambda^jE(\vartheta)$ with $E(\vartheta)=\int_{\rho_-}^{\rho_+}(\rho^3-\mu\rho)\,d\rho$. At
$\vartheta=0$ the limits are $\pm\sqrt\mu$ and the integrand is odd, so $E(0)=0$; and
$E'(\vartheta)=(\rho_+^3-\mu\rho_+)\rho_+'-(\rho_-^3-\mu\rho_-)\rho_-'=O(\vartheta)$, because at the limits $x=Y$, that is,
$\rho_\pm^3-\mu\rho_\pm=O(\vartheta)$. Hence $E=O(\vartheta^2)$ and this term is $O(\vartheta^6)$. In the term of order $\vartheta^5$ the limits
may be replaced by $\pm\sqrt\mu$ at the cost of $O(\vartheta^6)$, and the integrals
\[
 \begin{gathered}
 \int_{-\sqrt\mu}^{\sqrt\mu}d\rho=2\sqrt\mu,\qquad \int_{-\sqrt\mu}^{\sqrt\mu}\rho^2\,d\rho=\frac23\mu^{3/2},\\
 \int_{-\sqrt\mu}^{\sqrt\mu}\rho\bigl(\rho^3-\mu\rho\bigr)\,d\rho=\frac25\mu^{5/2}-\frac23\mu^{5/2}=-\frac4{15}\mu^{5/2}
 \end{gathered}
\]
give
\[
 W_j(t,\varrho_+)-W_j(t,\varrho_-)=\vartheta^5\Bigl[2\sqrt\mu\,\beta\lambda^j\Bigl(c+\frac12g\zeta_*+\frac{\mu\nu}3\Bigr)+\frac4{15}\mu^{5/2}\Gamma_j\Bigr]+O(\vartheta^6).
\]
The bracket vanishes exactly when
\[
 c=-\frac12g\zeta_*-\frac{\mu\nu}3-\frac2{15}\mu^2\,\frac{\Gamma_j}{\beta\lambda^j}
 =-\frac12g\zeta_*-\frac{\mu\nu}3-\frac2{15}\mu^2\Bigl(\frac{j\mu}\lambda+\frac{2\gamma}\beta\Bigr)=c_j ,
\]
using $\mu/\beta=g$, and its derivative in $c$ is $2\sqrt\mu\,\beta\lambda^j\neq0$. The implicit function theorem, applied to the
jump divided by $\vartheta^5$, which is analytic in $(\vartheta,c)$, gives a unique analytic solution $c=c_j+O(\vartheta)$, that is, the
curve \eqref{eq:lawfront}.

\emph{The mean of the coefficients.} Since $\frac1m\sum_{j=0}^{m-1}j=\frac{m-1}2$, the mean of the $c_j$ is
\[
 \frac1m\sum_{j=0}^{m-1}c_j=-\frac12g\zeta_*-\frac13\mu\nu-\frac4{15}\mu g\gamma-\frac{m-1}{15}\,\frac{\mu^3}\lambda .
\]
The expansion of $a(f_{m-1}(s))$ to second order gives $\mu=a'(\alpha)\beta=g\beta$ and $\nu=g\gamma+\frac12a''(\alpha)\beta^2$. By the
computation in the proof of \cref{prop:defect} with $j=1$, $a''=\frac{1-m}{m^2}\frac{a}{w^2}$, so that, with $\alpha=\lambda^m$ and
$\beta=m\lambda^{m-1}\mu$,
\[
 \frac12a''(\alpha)\beta^2=\frac{1-m}{2m^2}\,\frac{\lambda}{\lambda^{2m}}\,m^2\lambda^{2m-2}\mu^2=-\frac{m-1}{2\lambda}\,\mu^2,
 \qquad\text{hence}\qquad g\gamma-\nu=\frac{m-1}{2\lambda}\,\mu^2 .
\]
Subtracting $\sigma_4=-\frac12g\zeta_*-\frac15\mu\nu-\frac25\mu g\gamma$,
\[
 \frac1m\sum_{j=0}^{m-1}c_j-\sigma_4=\Bigl(\frac15-\frac13\Bigr)\mu\nu+\Bigl(\frac25-\frac4{15}\Bigr)\mu g\gamma-\frac{m-1}{15}\,\frac{\mu^3}\lambda
 =\frac2{15}\,\mu\,\bigl(g\gamma-\nu\bigr)-\frac{m-1}{15}\,\frac{\mu^3}\lambda=0 .
\]
The step between consecutive coefficients is $c_j-c_{j+1}=\frac2{15}\mu^3/\lambda$, which is not zero, so the $m$ fronts
are distinct. Finally, averaging \eqref{eq:lawfront} over $j$ gives
$\frac1m\sum_{j=0}^{m-1}x_j(t)=-\lambda t+\sigma_4t^2+O(t^{5/2})=\varsigma(t)+O(t^{5/2})$, by \eqref{eq:front}.
\end{proof}

The theorem explains, in the language of the individual conservation laws, why the outer sheets cannot be glued:
gluing them without correction would require the $m$ potentials to be continuous on one and the same curve, while
their fronts are distinct, with $x_j(t)-x_{j+1}(t)=\frac2{15}\frac{\mu^3}\lambda t^2+O(t^{5/2})$. The constructed shock corrects the
incident states by $O(t^{3/2})$ so that all the jump conditions hold at once on its prescribed front, which is the
barycentre of the $m$ fronts to second order. For $m=2$ the front of the first law is the curve where the
potential $u$ itself is continuous, the equal-value curve of \cref{prop:outerjump}. The barycentre and the equal spacing
are properties of the coefficients of $t^2$, not of the curves, as the explicit solutions show: for them the jumps of
the potentials are integrals of polynomials over the segment between the two outer roots of the cubic, and the fronts
can be expanded to any order.

\begin{lemma}[The fronts of the explicit solutions]\label{lem:explicitfronts}
For the explicit solutions of \cref{prop:explicit} with $\lambda=\mu=1$, put $N=m+j-1$. The front of the law of index
$j$ is the analytic curve
\begin{equation}\label{eq:explicitfronts}
 x_j(t)=-t-\frac{2N}{15}\,t^2+\frac{2N(94N^2+75N-225)}{23625}\,t^3+O(t^4).
\end{equation}
\end{lemma}

\begin{proof}
\emph{Step 1: the jump of a potential.} For the explicit solutions $p=t$ and $q=x+t$, the labels are the roots $z$ of
$z^3=tz+q$, and the characteristic with the label $z$ is $x=Y(t,z)=z^3-tz-t$. By Steps~1 and~4 of the proof of
\cref{prop:explicit}, $a(v)=1+z$ and $\widetilde V_j=F_j(v)$ with $v=(1+z)^m$, so that, with $F_j'=a^j$,
\[
 \partial_z\widetilde V_j=a(v)^j\,\partial_zv=(1+z)^j\,m(1+z)^{m-1}=m(1+z)^N .
\]
Inside the cusp, write the two outer roots as $h-d$ and $h+d$, with $d>0$. The three roots add up to zero, so the middle
root is $-2h$; the sum of their products two by two is $-t$, and their product is $q$, which give
\[
 (h^2-d^2)-4h^2=-t,\qquad -2h\,(h^2-d^2)=q,\qquad\text{that is,}\qquad d^2=t-3h^2,\quad q=2h\,(t-4h^2).
\]
Since $Y(t,z)-x=z^3-tz-q$ vanishes at the three roots, $x-Y(t,h+y)=-(y-d)(y+d)(y+3h)=(d^2-y^2)(y+3h)$, and the jump
formula \eqref{eq:lawjump} becomes
\[
 W_j(t,h+d)-W_j(t,h-d)=m\int_{-d}^{d}\bigl(d^2-y^2\bigr)(y+3h)\,(1+h+y)^N\,dy .
\]

\emph{Step 2: the equation of the front.} The odd powers of $y$ integrate to zero, and
$\int_{-d}^{d}(d^2-y^2)\,y^{2r}\,dy=\frac{4d^{2r+3}}{(2r+1)(2r+3)}$. Dividing the jump by $\frac4{15}md^3>0$ therefore gives a
polynomial $\Lambda_N(t,h)$, once $d^2=t-3h^2$ is substituted, and the front is the zero set of $\Lambda_N$. By the binomial
formula, the coefficients of $y^0$, $y^2$ and $y^4$ in $(y+3h)(1+h+y)^N$ are
\[
 3h(1+h)^N,\qquad N(1+h)^{N-1}+3h\binom N2(1+h)^{N-2},\qquad \binom N3(1+h)^{N-3}+3h\binom N4(1+h)^{N-4},
\]
and they contribute to $\Lambda_N$ the terms $15h(1+h)^N$, $d^2\bigl(N(1+h)^{N-1}+3h\binom N2(1+h)^{N-2}\bigr)$ and
$\frac37d^4\bigl(\binom N3(1+h)^{N-3}+3h\binom N4(1+h)^{N-4}\bigr)$; the higher powers of $y$ carry the factor $d^6$. Keeping the
monomials $t^ah^b$ of degree $a+b\leqslant2$, the first term gives $15h+15Nh^2$, the second gives
$(t-3h^2)N+\bigl(N(N-1)+\frac32N(N-1)\bigr)\,th=Nt-3Nh^2+\frac52N(N-1)\,th$, and the third gives
$\frac37\binom N3t^2=\frac{N(N-1)(N-2)}{14}\,t^2$. Hence
\[
 \Lambda_N(t,h)=15h+Nt+12Nh^2+\frac52N(N-1)\,th+\frac{N(N-1)(N-2)}{14}\,t^2+R_N(t,h),
\]
where $R_N$ collects monomials of degree at least three. Since $\Lambda_N(0,0)=0$ and $\partial_h\Lambda_N(0,0)=15\neq0$, the implicit
function theorem gives a unique analytic germ $h=h_N(t)$ with $h_N(0)=0$ and $\Lambda_N(t,h_N(t))=0$. By the localization step of
the proof of \cref{thm:barycentre}, the front satisfies $q=x+t=O(t^2)$, hence $h=O(t)$, and it is the graph of $h_N$. Writing
$h_N=a_1t+a_2t^2+O(t^3)$, the coefficient of $t$ in $\Lambda_N(t,h_N(t))$ gives $15a_1+N=0$, and that of $t^2$ gives
\[
 15a_2+12Na_1^2+\frac52N(N-1)\,a_1+\frac{N(N-1)(N-2)}{14}=0 .
\]
With $a_1=-\frac N{15}$, the last three terms are $\frac{4N^3}{75}-\frac{N^2(N-1)}6+\frac{N(N-1)(N-2)}{14}$, whose sum is
$\frac{56N^3-175N^2(N-1)+75N(N-1)(N-2)}{1050}=-\frac{44N^3+50N^2-150N}{1050}$, so that
\[
 a_1=-\frac N{15},\qquad a_2=\frac{N(22N^2+25N-75)}{7875}.
\]

\emph{Step 3: the fronts.} On the front, $x=q-t=2h(t-4h^2)-t$, and with $h=h_N(t)$,
\[
 \begin{aligned}
 x_j(t)&=-t+2a_1t^2+\bigl(2a_2-8a_1^3\bigr)t^3+O(t^4),\\
 2a_2-8a_1^3&=\frac{2N(22N^2+25N-75)}{7875}+\frac{8N^3}{3375}=\frac{2N(94N^2+75N-225)}{23625},
 \end{aligned}
\]
the last equality over the common denominator $23625=3\cdot7875=7\cdot3375$. This is \eqref{eq:explicitfronts}. Its coefficient
of $t^2$, $-\frac{2N}{15}$, agrees with $c_j$ of \eqref{eq:lawfront}, since $\zeta_*=\nu=0$, $g=\frac1m$ and $\gamma=\frac{m(m-1)}2$ for
these solutions.
\end{proof}

The lemma gives the coefficients of $t^3$ of all the fronts at once, and the comparison with the conservative front is
then a matter of arithmetic.

\begin{proposition}[Beyond the second order]\label{prop:beyondsecond}
For the explicit solutions of \cref{prop:explicit} with $\lambda=\mu=1$ and every $m\geqslant2$, the coefficient of $t^3$
of $\frac1m\sum_{j=0}^{m-1}x_j(t)-\varsigma(t)$ is positive, and for $m=2$
\[
 \frac{x_0(t)+x_1(t)}2-\varsigma(t)=\frac{26}{1125}\,t^3+O(t^4),\qquad \varsigma(t)=-t-\frac15\,t^2 .
\]
For every $m\geqslant3$ and $0\leqslant j\leqslant m-3$, with $N=m+j-1$,
\[
 x_{j+2}(t)-2x_{j+1}(t)+x_j(t)=\frac{2(564N+714)}{23625}\,t^3+O(t^4),
\]
which is $\frac{1228}{7875}\,t^3+O(t^4)$ for $m=3$. For general $\lambda$ and $\mu$, the coefficient of $t^k$ in each of
these expressions is multiplied by $\mu^{3k-3}/\lambda^{2k-3}$.
\end{proposition}

\begin{proof}
\emph{Step 1: the barycentre.} Write $f(N)=\frac{2N(94N^2+75N-225)}{23625}$, the coefficient of $t^3$ in \eqref{eq:explicitfronts}. For these solutions $\sigma_4=-\frac{m-1}5$ and
$\varsigma(t)=-t-\frac{m-1}5t^2$ has no term in $t^3$, while the coefficients of $t$ and $t^2$ of the mean of the $x_j$ are those of
$\varsigma$, by \cref{thm:barycentre}. The coefficient of $t^3$ of $\frac1m\sum_jx_j-\varsigma$ is therefore
$\frac1m\sum_{N=m-1}^{2m-2}f(N)$. For $m=2$ it is $\frac12\bigl(f(1)+f(2)\bigr)=\frac12\cdot\frac{-112+1204}{23625}=\frac{26}{1125}$. For
$m\geqslant3$ every index satisfies $N\geqslant2$, where $94N^2+75N-225\geqslant376+150-225=301>0$, so every term is positive.

\emph{Step 2: the spacing.} The coefficients of $t$ and $t^2$ in \eqref{eq:explicitfronts} are affine in $N$, so their second
differences vanish. Since $f(N)=\frac{188N^3+150N^2-450N}{23625}$, and the second differences of $N^3$, $N^2$ and $N$ are
$(N+2)^3-2(N+1)^3+N^3=6N+6$, $2$ and $0$, the coefficient of $t^3$ of $x_{j+2}-2x_{j+1}+x_j$ is
$\frac{188(6N+6)+300}{23625}=\frac{2(564N+714)}{23625}$. For $m=3$ the only case is $j=0$, $N=2$, and the value is
$\frac{3684}{23625}=\frac{1228}{7875}$.

\emph{Step 3: general $\lambda$ and $\mu$.} The substitution $z=\frac\lambda\mu Z$, $t=\frac{\lambda^2}{\mu^3}T$,
$x=\frac{\lambda^3}{\mu^3}X$ turns $z^3=\mu tz+x+\lambda t$ into $Z^3=TZ+X+T$, the characteristic $x=z^3-\mu tz-\lambda t$ into
$X=Z^3-TZ-T$, and $\partial_z\widetilde V_j=a(v)^j\,\partial_zv=m\mu(\lambda+\mu z)^N$ into $m\mu\lambda^N(1+Z)^N$. In \eqref{eq:lawjump} the
factor $x-Y$ becomes $\frac{\lambda^3}{\mu^3}$ times its value for $\lambda=\mu=1$ in the variables $(T,X)$, and $dz=\frac\lambda\mu\,dZ$;
the jump is therefore a nonzero constant times the jump for $\lambda=\mu=1$, and its zero set is the same curve. The fronts
are $x_j(t)=\frac{\lambda^3}{\mu^3}X_j\bigl(\frac{\mu^3}{\lambda^2}t\bigr)$, where $X_j$ is the front for $\lambda=\mu=1$, and so is
$\varsigma$, whose coefficients $-\lambda$ and $-\frac{m-1}5\frac{\mu^3}\lambda$ are those of $-T-\frac{m-1}5T^2$ transformed in the same
way. A coefficient of $t^k$ is thereby multiplied by $\frac{\lambda^3}{\mu^3}\bigl(\frac{\mu^3}{\lambda^2}\bigr)^k=\mu^{3k-3}/\lambda^{2k-3}$.
\end{proof}

For the explicit solutions, at every order $m\geqslant2$, the barycentre of the fronts of the individual laws thus leaves
the prescribed conservative front at the order $t^3$, and for $m\geqslant3$ consecutive gaps between the fronts first differ
at the same order. Matching to the incident states while imposing all the conservation laws fixes the front through the
order $t^2$ only, and \eqref{eq:front} chooses its higher coefficients to be zero.

\subsection{Reading the shock back in the complex geometry}\label{sec:readback}
At the front the leading states, speed and jump are
\begin{equation}\label{eq:shocktraces}
 P_{0,\pm}=\alpha\pm\beta\sqrt\mu\,\sqrt t+O(t),\qquad \varsigma'=-\lambda+O(t),\qquad
 [\mathbf P]=2\beta\sqrt\mu\,\sqrt t\,\mathbf e_*+O(t^{3/2}),
\end{equation}
the incoming characteristic speeds are $-a(P_{0,\mp})=-\lambda\pm\mu^{3/2}\sqrt t+O(t)$, pointing into the front from
both sides, which is the real meaning of the compressive coefficient $\mu>0$, and by \eqref{eq:cuspvalues}
\begin{equation}\label{eq:frontfold}
 \varsigma(t)-x_{\min}(t)=2\Bigl(\frac\mu3\Bigr)^{3/2}t^{3/2}+O(t^2),\qquad
 x_{\max}(t)-\varsigma(t)=2\Bigl(\frac\mu3\Bigr)^{3/2}t^{3/2}+O(t^2).
\end{equation}
The shock lies strictly between the folds and is matched to two regular outer sheets: its incident labels are
$\pm\sqrt{\mu t}+O(t)$, with $K=2\mu t+O(t^{3/2})>0$, and their own folds occur at $\tau_{\rm c}=3t+O(t^{3/2})$, later
than their arrival at the front. For the explicit solutions of \cref{prop:explicit},
$\zeta_*=\nu=0$, $\gamma=\binom m2\lambda^{m-2}\mu^2$, $\sigma_4=-\frac{m-1}{5\lambda}\mu^3$ and
$\delta_0=2m\lambda^{m-1}\mu^{3/2}\sqrt t+O(t^{3/2})$; there the defect \eqref{eq:defect} forces a nonzero transverse
jump of order $t^{3/2}$, so a matching of the full jet to $o(t^{3/2})$ is impossible in general. Three further properties
connect the shock with the ramification and with the classical theory: its two sides are two determinations of
one function, its front agrees to second order with the front driven by the incident states, and for $m=2$ it
dissipates energy.

The first property has a simple source. The change $(\vartheta,\eta)\mapsto(-\vartheta,-\eta)$ fixes the base point and
exchanges the two outer roots of the cubic; the scaled system \eqref{eq:scaled} is invariant under it together with
$\mathcal U\mapsto-\mathcal U$, which leaves $\mathbf P=\mathbf V_*+\vartheta\,\mathcal U$ unchanged, the traces of the two
sides are exchanged by it, and the uniqueness in the theorem of Cauchy and Kovalevskaya carries the symmetry to the
shock.

\begin{proposition}[The two sides of the shock are two determinations]\label{prop:reflection}
The map $(\vartheta,\eta)\mapsto(-\vartheta,-\eta)$ fixes the base point $(t,x)=(\vartheta^2,\varsigma(\vartheta^2)+\vartheta^3\eta)$,
and $\mathcal U_-(\vartheta,\eta)=-\mathcal U_+(-\vartheta,-\eta)$: the jet of the shock is $\mathbf P=\Phi_{\rm sh}(\sqrt t,\eta)$ on the
right and $\mathbf P=\Phi_{\rm sh}(-\sqrt t,-\eta)$ on the left, for the single analytic function
$\Phi_{\rm sh}=\mathbf V_*+\vartheta\,\mathcal U_+$, exactly as the two outer sheets of the cubic are exchanged by $\sqrt t\mapsto-\sqrt t$.
Moreover, on the front, the traces of the component $P_0$ of the shock agree with those of the incident sheets up
to $O(t^2)$.
\end{proposition}

\begin{proof}
\emph{Step 1: the base point and the labels.} The front $\varsigma$ is a function of $t=\vartheta^2$, and $\vartheta^3\eta$ is
unchanged under $(\vartheta,\eta)\mapsto(-\vartheta,-\eta)$; so is the base point $(\vartheta^2,\varsigma(\vartheta^2)+\vartheta^3\eta)$. The
equation for the labels, $Y(\vartheta^2,\vartheta\rho)=\varsigma(\vartheta^2)+\vartheta^3\eta$, depends on $(\vartheta,\rho,\eta)$ only through
$\vartheta^2$, $\vartheta\rho$ and $\vartheta^3\eta$, so it is invariant under $(\vartheta,\rho,\eta)\mapsto(-\vartheta,-\rho,-\eta)$: if $\rho$ is a root
at $(\vartheta,\eta)$, then $-\rho$ is a root at $(-\vartheta,-\eta)$. At $\vartheta=0$ the equation is $\rho^3-\mu\rho=\eta$, and
$\rho\mapsto-\rho$ maps its largest root at $-\eta$ to its smallest root at $\eta$. Simple roots continue uniquely, so
\[
 \begin{gathered}
 \rho_-(\vartheta,\eta)=-\rho_+(-\vartheta,-\eta),\\
 \widehat{\mathbf P}^u_-(\vartheta,\eta)=\widetilde{\mathbf V}\bigl(\vartheta^2,\vartheta\rho_-(\vartheta,\eta)\bigr)
 =\widetilde{\mathbf V}\bigl((-\vartheta)^2,(-\vartheta)\rho_+(-\vartheta,-\eta)\bigr)=\widehat{\mathbf P}^u_+(-\vartheta,-\eta),
 \end{gathered}
\]
and in particular $\mathbf I_-(\vartheta)=\mathbf I_+(-\vartheta)$.

\emph{Step 2: the traces.} By Step~1, $M^u(\vartheta)=\frac12(I_{0,+}(\vartheta)+I_{0,+}(-\vartheta))$ and
$\widehat Z_j(\vartheta)=\frac12(I_{j,+}(\vartheta)+I_{j,+}(-\vartheta))$ are even, $\delta^u(\vartheta)=I_{0,+}(\vartheta)-I_{0,+}(-\vartheta)$ is odd,
and $\widehat A$ is even. Hence \eqref{eq:traces} gives
\[
 \mathbf T_-(\vartheta)=\widehat{\mathbf Z}(\vartheta)-\frac{\delta^u(\vartheta)}2\,\mathbf e\bigl(\widehat A(\vartheta)\bigr)
 =\widehat{\mathbf Z}(-\vartheta)+\frac{\delta^u(-\vartheta)}2\,\mathbf e\bigl(\widehat A(-\vartheta)\bigr)=\mathbf T_+(-\vartheta),
\]
that is, $\mathcal G_-(\vartheta)=(\mathbf T_+(-\vartheta)-\mathbf V_*)/\vartheta=-\mathcal G_+(-\vartheta)$.

\emph{Step 3: the solutions.} The matrix of \eqref{eq:scaled} satisfies
$\mathsf N(-\vartheta,-\eta,-\mathcal U)=\bigl(\widehat A(-\vartheta)-\frac32(-\vartheta)(-\eta)\bigr)\Id-\mathsf A\bigl(\alpha+(-\vartheta)(-\mathcal U_0)\bigr)=\mathsf N(\vartheta,\eta,\mathcal U)$.
Put $\widetilde{\mathcal U}(\vartheta,\eta)=-\mathcal U_+(-\vartheta,-\eta)$. Then $\widetilde{\mathcal U}_\eta(\vartheta,\eta)=(\mathcal U_+)_\eta(-\vartheta,-\eta)$ and
\[
 \widetilde{\mathcal U}+\vartheta\,\widetilde{\mathcal U}_\vartheta=-\bigl(\mathcal U_++(-\vartheta)(\mathcal U_+)_\vartheta\bigr)(-\vartheta,-\eta),
\]
so that \eqref{eq:scaled} for $\widetilde{\mathcal U}$ at $(\vartheta,\eta)$ is exactly \eqref{eq:scaled} for $\mathcal U_+$ at $(-\vartheta,-\eta)$:
\[
 \mathsf N\bigl(\vartheta,\eta,\widetilde{\mathcal U}\bigr)\widetilde{\mathcal U}_\eta+\frac\vartheta2\bigl(\widetilde{\mathcal U}+\vartheta\,\widetilde{\mathcal U}_\vartheta\bigr)
 =\Bigl[\mathsf N\bigl(-\vartheta,-\eta,\mathcal U_+\bigr)(\mathcal U_+)_\eta+\frac{-\vartheta}2\bigl(\mathcal U_++(-\vartheta)(\mathcal U_+)_\vartheta\bigr)\Bigr](-\vartheta,-\eta)=0 .
\]
The function $\widetilde{\mathcal U}$ therefore solves \eqref{eq:regular}, with the data
$\widetilde{\mathcal U}(\vartheta,0)=-\mathcal G_+(-\vartheta)=\mathcal G_-(\vartheta)$ by Step~2. By the uniqueness in the theorem of Cauchy and
Kovalevskaya, $\widetilde{\mathcal U}=\mathcal U_-$.

\emph{Step 4: one function on both sides.} On the left of the front, by Step~3,
$\mathbf P=\mathbf V_*+\vartheta\,\mathcal U_-(\vartheta,\eta)=\mathbf V_*+(-\vartheta)\,\mathcal U_+(-\vartheta,-\eta)=\Phi_{\rm sh}(-\vartheta,-\eta)$, while on the right
$\mathbf P=\Phi_{\rm sh}(\vartheta,\eta)$ by definition.

\emph{Step 5: the traces of $P_0$.} By Step~2 of the proof of \cref{thm:shock}, $T_{0,\pm}-I_{0,\pm}=\widehat A^m-M^u$. This
function is even in $\vartheta$, by Step~2 above, and it is $O(\vartheta^3)$ by \eqref{eq:mean}; an even analytic function of
order at least three is of order at least four, so $T_{0,\pm}-I_{0,\pm}=O(\vartheta^4)=O(t^2)$.
\end{proof}

Conservation determines the front of \cref{thm:shock} to second order only. Its tangent $x+\lambda t=0$, the absence of a
term in $t^{3/2}$ and its coefficient $\sigma_4$ of $t^2$ are forced by the requirement that the traces of the shock differ
from the incident ones by $O(t^{3/2})$ (\cref{sec:construction}). This matching does not see the higher coefficients: a
term $t^{5/2}r(\sqrt t)$ with $r$ analytic changes the speed of the front by $O(t^{3/2})$, hence the defect
$\widehat A^m-M^u$ of \eqref{eq:mean} and the corrections of the traces in Step~2 of the proof of \cref{thm:shock} only at the
order $\vartheta^3=t^{3/2}$ that the construction absorbs, and \eqref{eq:front} takes $r=0$. A second natural front moves with
the characteristic speed at the mean of the two incident values of $P_0$, the speed that the condition $A^m=M$ of
\eqref{eq:RH} would give if the incident states were the traces of an exact shock; no speed satisfies all the jump
conditions for the uncorrected pair. It agrees with $\varsigma$ to second order, and in general not beyond (\cref{rem:incidentcubic}). In the variables
$\vartheta$ and $\eta$ this condition becomes a differential equation of Fuchs type for the scaled position of the
front, whose linear part has the coefficient $-4$. Since $-4$ is not a positive integer, the equation has exactly one
formal solution vanishing at the origin, the majorant method makes it converge, and, the coefficient being negative,
every solution tending to zero coincides with it.

\begin{proposition}[The front driven by the incident states]\label{prop:incidentfront}
For $(t,x)$ in the horn \eqref{eq:horn}, let $M^u(t,x)$ be the mean of the values of $\partial_x^{m-1}u$ on the
two outer determinations. There are $t_1>0$ and exactly one function $\varphi$, continuous on $[0,t_1)$, of
class $C^1$ on $(0,t_1)$, with graph in the horn, such that $\varphi(t)-\varsigma(t)=o(t^{3/2})$ as $t\downarrow0$
and
\begin{equation}\label{eq:incidentfront}
 \varphi'(t)=-a\bigl(M^u(t,\varphi(t))\bigr)\qquad(0<t<t_1),
\end{equation}
that is, whose speed is the one for which the mean incident state is characteristic, as \eqref{eq:RH} requires
of an exact shock. The function $(\varphi(t)-\varsigma(t))/t^{3/2}$ is real-analytic in $\sqrt t$ and is
$O(t^{3/2})$; in particular
\[
 \varphi(t)=-\lambda t+\sigma_4t^2+O(t^3).
\]
\end{proposition}

\begin{proof}
\emph{Step 1: the equation in the blow-up variables.} We use the notation of the proof of \cref{thm:shock}. At the
base point $(t,x)=(\vartheta^2,\varsigma(\vartheta^2)+\vartheta^3\eta)$ of the horn the mean of the outer values is
$\widehat M(\vartheta,\eta)=\frac12\bigl(\widehat P^u_{0,+}+\widehat P^u_{0,-}\bigr)(\vartheta,\eta)$, an analytic function on a
bidisc containing $[0,\vartheta_0)\times[-\eta_0,\eta_0]$. A function $\varphi$ with graph in the horn can be written
$\varphi(t)=\varsigma(t)+t^{3/2}\eta(\sqrt t)$, with $\eta(\vartheta)=(\varphi(\vartheta^2)-\varsigma(\vartheta^2))/\vartheta^3$ of class
$C^1$ for $\vartheta>0$ and $|\eta|<\eta_0$. With $\vartheta=\sqrt t$,
\[
 \varphi'(t)=\varsigma'(t)+\frac32t^{1/2}\eta(\sqrt t)+t^{3/2}\,\frac{\eta'(\sqrt t)}{2\sqrt t}
 =-\widehat A(\vartheta)+\frac32\vartheta\,\eta+\frac{\vartheta^2}2\,\eta'(\vartheta),
\]
so \eqref{eq:incidentfront} is equivalent to
\begin{equation}\label{eq:briot}
 \vartheta\,\eta'=G(\vartheta,\eta),\qquad
 G(\vartheta,\eta)=\frac2\vartheta\Bigl(\widehat A(\vartheta)-a\bigl(\widehat M(\vartheta,\eta)\bigr)-\frac32\vartheta\,\eta\Bigr).
\end{equation}

\emph{Step 2: the function $G$.} The bracket $F(\vartheta,\eta)$ in \eqref{eq:briot} is analytic and vanishes at
$\vartheta=0$, because $\widehat M(0,\eta)=\alpha$ and $a(\alpha)=\lambda=\widehat A(0)$; hence $G=2F/\vartheta$ is analytic.
By Step~1 of the proof of \cref{thm:shock},
$\widehat P^u_{0,\pm}(\vartheta,\eta)=\widetilde v(\vartheta^2,\vartheta\rho_\pm)=\alpha+\beta\vartheta\rho_\pm(0,\eta)+O(\vartheta^2)$, where
$\rho_\pm(0,\eta)$ are the outer roots of $\rho^3-\mu\rho=\eta$. The three roots of this cubic add up to zero, so
$\rho_++\rho_-=-\rho_0(\eta)$, where the middle root $\rho_0$ is analytic, with $\rho_0(0)=0$ and
$\rho_0'(0)=1/(3\rho_0^2-\mu)|_{\eta=0}=-1/\mu$. Since $\widehat A'(0)=0$ and $g\beta=\mu$, with $g=a'(\alpha)$,
\[
 G(0,\eta)=2\,\partial_\vartheta F(0,\eta)=2\Bigl(-g\,\frac\beta2\bigl(\rho_++\rho_-\bigr)(0,\eta)-\frac32\eta\Bigr)=\mu\,\rho_0(\eta)-3\eta ,
\]
so that $G(0,0)=0$ and $\partial_\eta G(0,0)=\mu\rho_0'(0)-3=-4$. On the front, $\eta=0$, the function $\widehat M(\vartheta,0)$ is
the mean $M^u$ of \eqref{eq:mean}; the proof of \cref{prop:reflection} shows that $\widehat A^m-M^u$ is even in
$\vartheta$ and $O(\vartheta^3)$, hence $O(\vartheta^4)$. Since $a$ is analytic near $\alpha$ and $a(\widehat A^m)=\widehat A$,
\[
 F(\vartheta,0)=a\bigl(\widehat A^m\bigr)-a\bigl(M^u\bigr)=O(\vartheta^4),\qquad G(\vartheta,0)=O(\vartheta^3).
\]

\emph{Step 3: a formal solution.} Write $G(\vartheta,\eta)=-4\eta+G_0(\vartheta)+G_2(\vartheta,\eta)$, where
$G_0(\vartheta)=G(\vartheta,0)=O(\vartheta^3)$ and $G_2$ collects the monomials $\vartheta^a\eta^b$ of $G$ with $b\geqslant1$ and
$a+b\geqslant2$. We seek $\eta=\sum_{k\geqslant1}\eta_k\vartheta^k$. Writing $[\,\cdot\,]_k$ for the coefficient of $\vartheta^k$,
the coefficient of $\vartheta^k$ in \eqref{eq:briot} gives
\[
 (k+4)\,\eta_k=[G_0]_k+\bigl[G_2\bigl(\vartheta,\eta(\vartheta)\bigr)\bigr]_k .
\]
A monomial $\vartheta^a\eta^b$ of $G_2$ contributes to $\vartheta^k$ the products $\eta_{k_1}\cdots\eta_{k_b}$ with
$a+k_1+\cdots+k_b=k$ and all $k_i\geqslant1$; if $b\geqslant2$, every $k_i$ is at most $k-1$, and if $b=1$, then
$a\geqslant1$ and $k_1\leqslant k-1$. The right-hand side therefore involves only $\eta_1,\ldots,\eta_{k-1}$, and, since
$k+4\neq0$, the recursion determines a unique formal solution. For $k=1$ no monomial of $G_2$ contributes, and
$[G_0]_1=0$, so $\eta_1=0$; for $k=2$ the contributions of $G_2$ are multiples of $\eta_1$ and $\eta_1^2$, and
$[G_0]_2=0$, so $\eta_2=0$. Hence $\eta=O(\vartheta^3)$.

\emph{Step 4: convergence.} Let $\widehat G_0$ and $\widehat G_2$ be the series whose coefficients are the moduli of those of
$G_0$ and $G_2$; they converge near the origin. The function $4\zeta-\widehat G_0(\vartheta)-\widehat G_2(\vartheta,\zeta)$ vanishes at
$(0,0)$ and its derivative in $\zeta$ there is $4$, because $\widehat G_2$ contains no monomial of degree one; the
holomorphic implicit function theorem \cite[Theorem~1.3.8]{Lebl2026} gives an analytic germ
$\zeta=\sum_{k\geqslant1}\zeta_k\vartheta^k$ with $4\zeta=\widehat G_0(\vartheta)+\widehat G_2(\vartheta,\zeta)$, that is,
$4\zeta_k=[\widehat G_0]_k+[\widehat G_2(\vartheta,\zeta)]_k$, and induction on $k$ shows, as in the proof of
\cref{lem:implicitmajorant}, that $\zeta_k\geqslant0$. Induction on $k$ also gives $|\eta_k|\leqslant\zeta_k$: if this holds
below $k$, the triangle inequality and $k+4\geqslant4$ give
\[
 |\eta_k|\leqslant\frac{[\widehat G_0]_k+[\widehat G_2(\vartheta,\zeta)]_k}{4}=\zeta_k .
\]
Hence the formal solution converges. Its coefficients are real, because $G$ is real on real arguments, the datum
being real. For small $\vartheta>0$ one has $|\eta(\vartheta)|<\eta_0$, and by Step~1 the function
$\varphi=\varsigma+t^{3/2}\eta(\sqrt t)$ solves \eqref{eq:incidentfront}, with $\varphi-\varsigma=t^{3/2}\,O(t^{3/2})=O(t^3)$.

\emph{Step 5: uniqueness.} Let $\widetilde\varphi$ be a second function with the stated properties, and put
$\widetilde\eta(\vartheta)=(\widetilde\varphi(\vartheta^2)-\varsigma(\vartheta^2))/\vartheta^3$. Then $\widetilde\eta\to0$ as $\vartheta\downarrow0$, because
$\widetilde\varphi-\varsigma=o(t^{3/2})$, and $\widetilde\eta$ solves \eqref{eq:briot}. The difference $e=\widetilde\eta-\eta$ satisfies
\[
 \vartheta\,e'=G(\vartheta,\widetilde\eta)-G(\vartheta,\eta)=k(\vartheta)\,e,\qquad
 k(\vartheta)=\int_0^1\partial_\eta G\bigl(\vartheta,\eta+\theta e\bigr)\,d\theta,
\]
and $k(\vartheta)\to\partial_\eta G(0,0)=-4$. Choose $\vartheta_2>0$ with $k\leqslant-2$ on $(0,\vartheta_2]$. There
\[
 \frac{d}{d\vartheta}\bigl(\vartheta^4e^2\bigr)=2\vartheta^3e\bigl(2e+\vartheta e'\bigr)=2\vartheta^3e^2\bigl(2+k(\vartheta)\bigr)\leqslant0,
\]
so $\vartheta^4e^2$ is nonincreasing on $(0,\vartheta_2]$. For $0<\vartheta<\vartheta'\leqslant\vartheta_2$ this gives
$e(\vartheta)^2\geqslant(\vartheta'/\vartheta)^4e(\vartheta')^2$; if $e(\vartheta')\neq0$, the right-hand side tends to infinity as
$\vartheta\downarrow0$, which contradicts $e\to0$. Hence $e=0$ on $(0,\vartheta_2]$. For $\vartheta\geqslant\vartheta_2$ both functions
solve the regular equation $\eta'=G(\vartheta,\eta)/\vartheta$ with the same value at $\vartheta_2$, and they coincide by the
Cauchy--Lipschitz theorem. Therefore $\widetilde\varphi=\varphi$.
\end{proof}

\begin{remark}[The two fronts separate at the order $t^3$]\label{rem:incidentcubic}
For the explicit solution of \cref{prop:explicit} with $m=2$ and $\lambda=\mu=1$,
\[
 \varphi(t)=-t-\frac15\,t^2+\frac{47}{1750}\,t^3+O(t^{7/2}),\qquad\text{whereas}\qquad \varsigma(t)=-t-\frac15\,t^2 .
\]
Indeed, by \cref{prop:incidentfront}, $\varphi=\varsigma+t^{3/2}\eta(\sqrt t)$ with $\eta(\vartheta)=\eta_3\vartheta^3+O(\vartheta^4)$, so that
$\varphi(t)=-t-\frac15t^2+ct^3+O(t^{7/2})$ with $c=\eta_3$, and $\varphi'(t)=-1-\frac25t+3ct^2+O(t^{5/2})$. Along
$\varphi$, write the outer roots of $z^3=tz+q$ as $h\pm d$, as in Step~1 of the proof of
\cref{lem:explicitfronts}, so that $d^2=t-3h^2$ and $q=\varphi+t=2h(t-4h^2)$. The ansatz $h=-\frac t{10}+et^2+O(t^{5/2})$ gives
$2h(t-4h^2)=-\frac15t^2+\bigl(2e+\frac1{125}\bigr)t^3+O(t^{7/2})$, hence $e=\frac c2-\frac1{250}$. The mean of $v=(1+z)^2$ on the two
outer roots is
\[
 \begin{aligned}
 M^u&=\frac{(1+h+d)^2+(1+h-d)^2}2=(1+h)^2+d^2=1+2h+t-2h^2\\
 &=1+\frac45t+\Bigl(c-\frac7{250}\Bigr)t^2+O(t^{5/2}),
 \end{aligned}
\]
and, with $a(w)=\sqrt w$ and $\sqrt{1+\epsilon}=1+\frac12\epsilon-\frac18\epsilon^2+O(\epsilon^3)$,
\[
 a(M^u)=1+\frac25t+\Bigl(\frac c2-\frac7{500}-\frac2{25}\Bigr)t^2+O(t^{5/2})=1+\frac25t+\Bigl(\frac c2-\frac{47}{500}\Bigr)t^2+O(t^{5/2}).
\]
The coefficient of $t^2$ in \eqref{eq:incidentfront} gives $3c=-\frac c2+\frac{47}{500}$, that is, $c=\frac{47}{1750}$. The front driven
by the incident states and the front of the shock therefore have the same tangent and the same coefficient of $t^2$, and
they separate at the order $t^3$. On $\varsigma$ itself the relation $\widehat A^2=M^u$ for the incident mean holds through the
order $t$ and fails at the order $t^2$: there $c=0$, and
$\widehat A^2-M^u=\bigl(1+\frac25t\bigr)^2-\bigl(1+\frac45t-\frac7{250}t^2\bigr)+O(t^{5/2})=\frac{47}{250}\,t^2+O(t^{5/2})$, a common shift
of the two traces of $P_0$ that the corrected traces of \cref{thm:shock} absorb.
\end{remark}

The variables $\sqrt t$ and $(x-\varsigma(t))/t^{3/2}$ and a differential equation of Fuchs type for the front, with the
same linear part $\vartheta\eta'+4\eta$ as \eqref{eq:briot}, already appear in Lebaud's construction of the shock of a scalar
conservation law \cite[Chapter~I, eqs.~(4.1.8)--(4.1.11), p.~19]{Lebaud1992}. For $m=2$ the selected branch is
$a(w)=\pm\sqrt w$, with the sign of $\lambda$, and \eqref{eq:incidentfront} is the equation by which Chen and Dong define
their first approximation of the shock: the front moves with the
Rankine--Hugoniot speed of the $p$-system between the two outer branches of the triple-valued solution
\cite[Theorem~2.1, eq.~(2.11), p.~1142]{Chen2001a}, whose square is, for the system \eqref{eq:weakpde} with $m=2$,
the mean of the two outer values of $P_0$. Their estimate of this front stops at a remainder $O(t^2)$
\cite[eq.~(2.12)]{Chen2001a}, which is $o(t^{3/2})$; by \cref{prop:incidentfront}, for the solutions of
\cref{thm:main} its coefficient of $t^2$ is $\sigma_4$. The shock of \cref{thm:shock} is, however, not the classical
solution of the Cauchy problem.

\begin{remark}[The shock germ and the entropy solution for $m=2$]\label{rem:entropysolution}
For $m=2$ the Cauchy problem has, on a full neighbourhood of a generic first singular point, an entropy solution whose
shock issues from that point, unique among the piecewise smooth solutions considered there: for simple waves
\cite{Lebaud1994}, and in general \cite[Theorem~1.1, p.~1140, and p.~1147]{Chen2001a}, \cite[Theorem~5.1, p.~3171]{Kong2002}. On the side of its shock from which
the characteristics of both families enter the front, it coincides with the continuation of the smooth solution,
that is, with the incident outer sheet, and the whole correction is carried by the other side
\cite[eqs.~(5.14)--(5.17), p.~3174]{Kong2002}. The germ of \cref{thm:shock} shares the correction between the two
sides, and the two solutions differ near the front. This is visible at the order $t^{3/2}$, for every datum. By
\eqref{eq:outertransverse} the transverse coordinates of the two incident sheets differ at the front by $O(t^2)$, so
that $I_{1,+}-I_{1,-}=\int_{I_{0,-}}^{I_{0,+}}a(w)\,dw+O(t^2)$, and $\widehat A^2-M^u=O(t^2)$ by the proof of
\cref{prop:reflection}; Step~2 of the proof of \cref{thm:shock} and the expansion of \cref{prop:defect} then give
\[
 \begin{aligned}
 T_{1,\pm}-I_{1,\pm}&=\pm\frac12\Bigl(\delta^u\widehat A-\int_{I_{0,-}}^{I_{0,+}}a(w)\,dw\Bigr)+O(t^2)\\
 &=\pm\frac{\lambda}{192\,\alpha^2}\,\bigl(\delta^u\bigr)^3+O(t^2)
 =\pm\frac{\mu^{9/2}}{3}\,t^{3/2}+O(t^2).
 \end{aligned}
\]
Indeed, with $a(w)=\pm\sqrt w$ one has $a''=-a/(4w^2)$, so the integral equals
$a(M^u)\,\delta^u-a(M^u)(\delta^u)^3/(96(M^u)^2)+O((\delta^u)^5)$, and $\delta^u\widehat A-a(M^u)\,\delta^u=O(t^{5/2})$;
finally $\delta^u=2\beta\sqrt\mu\,\sqrt t+O(t^{3/2})$ with $\beta=2\lambda\mu$ and $\alpha=\lambda^2$. This difference does not
vanish. The germ therefore differs from the incident sheet on both sides at the order $t^{3/2}$,
whereas the entropy solution coincides with it on one side of its own front. At points of the horn close to the
front and on that side of both fronts, the entropy solution is therefore the incident sheet and the germ is not, so
that the two solutions are different. The parity of \cref{prop:reflection} is accordingly a property of the germ and not of the entropy
solution: a conservative shock along a front even in $\sqrt t$ which coincided with an incident sheet on one side and had
that parity would coincide with the other incident sheet on the other side, and the two incident sheets violate
the jump conditions, by \cref{prop:defect} and \eqref{eq:outertransverse}.
\end{remark}

The energy production is cubic in the strength of the shock, for a reason close to that of \cref{prop:defect}.
Written as an integral along the chord that joins the two states, the production has the density $P_1(M-P_0)$, which
vanishes at the midpoint, where the state is characteristic, and it equals
$-A\int_{M-\delta_0/2}^{M+\delta_0/2}(w-M)^2\,dw=-\frac1{12}A\delta_0^3$.

\begin{proposition}[Energy dissipation for $m=2$]\label{prop:energy}
For $m=2$ and $P_0>0$, the energy $\mathscr E(\mathbf P)=\frac12P_1^2+\frac16P_0^3$ is a strictly convex entropy of
\eqref{eq:weakpde} with flux $\mathfrak q(\mathbf P)=-\frac12P_0^2P_1$, and for every jump satisfying \eqref{eq:RH}
\begin{equation}\label{eq:entropyproduction}
 [\mathfrak q]-\varsigma'[\mathscr E]=-\frac{A\,\delta_0^3}{12}.
\end{equation}
The shock of \cref{thm:shock} therefore satisfies $\partial_t\mathscr E+\partial_x\mathfrak q\leqslant0$ in $\mathcal D'(\Omega_{\rm c})$, with
production $-\frac{16}3\lambda^4\mu^{9/2}t^{3/2}+O(t^{5/2})<0$ on the front.
\end{proposition}

\begin{proof}
\emph{Step 1: the entropy pair.} For $m=2$, $\mathcal F(\mathbf P)=(-P_1,-\frac12P_0^2)$, so that, in the variables $(P_0,P_1)$,
\[
 D\mathcal F=\begin{pmatrix}0&-1\\-P_0&0\end{pmatrix},\qquad
 \nabla\mathscr E\,D\mathcal F=\bigl(\tfrac12P_0^2,\ P_1\bigr)\begin{pmatrix}0&-1\\-P_0&0\end{pmatrix}=\bigl(-P_0P_1,\ -\tfrac12P_0^2\bigr)=\nabla\mathfrak q .
\]
For classical solutions this gives $\partial_t\mathscr E+\partial_x\mathfrak q=\nabla\mathscr E\,(\partial_t\mathbf P+D\mathcal F\,\partial_x\mathbf P)=0$. The Hessian
of $\mathscr E$ is $\operatorname{diag}(P_0,1)$, positive definite for $P_0>0$, so $\mathscr E$ is strictly convex.

\emph{Step 2: the jumps.} Write $P_{0,\pm}=M\pm\frac12\delta_0$ and, by \eqref{eq:RH}, $P_{1,\pm}=Z_1\pm\frac12A\delta_0$, with
$Z_1$ the mean of $P_{1,\pm}$. Then
\[
 [\mathscr E]=\frac12\bigl(P_{1,+}-P_{1,-}\bigr)\bigl(P_{1,+}+P_{1,-}\bigr)+\frac16\Bigl(\bigl(M+\tfrac{\delta_0}2\bigr)^3-\bigl(M-\tfrac{\delta_0}2\bigr)^3\Bigr)
 =AZ_1\delta_0+\frac12M^2\delta_0+\frac1{24}\delta_0^3 ,
\]
and, with $(M\pm\frac12\delta_0)^2=M^2+\frac14\delta_0^2\pm M\delta_0$,
\[
 [\mathfrak q]=-\frac12\Bigl(\bigl(M^2+\tfrac14\delta_0^2\bigr)A\delta_0+2MZ_1\delta_0\Bigr)
 =-MZ_1\delta_0-\frac12\Bigl(M^2+\frac14\delta_0^2\Bigr)A\delta_0 .
\]
Since $\varsigma'=-A$,
\[
 [\mathfrak q]-\varsigma'[\mathscr E]=[\mathfrak q]+A[\mathscr E]=\bigl(A^2-M\bigr)Z_1\delta_0-\frac18A\delta_0^3+\frac1{24}A\delta_0^3
 =-\frac1{12}A\delta_0^3 ,
\]
because $A^2=M$ by \eqref{eq:RH}. This is \eqref{eq:entropyproduction}.

\emph{Step 3: the sign for the shock.} By Step~1 of the proof of \cref{prop:RH}, applied to $\mathscr E(\mathbf P)$ and $\mathfrak q(\mathbf P)$,
the distribution $\partial_t\mathscr E+\partial_x\mathfrak q$ is the regular part, which vanishes off the front by Step~1, plus
$([\mathfrak q]-\varsigma'[\mathscr E])\,\delta(x-\varsigma(t))=-\frac1{12}A\delta_0^3\,\delta(x-\varsigma(t))$. For the shock of \cref{thm:shock},
$A=\lambda+O(t)$ and $\delta_0=2\beta\sqrt\mu\,\sqrt t+O(t^{3/2})$ with $\beta=2\lambda\mu$, so
$A\delta_0^3=\lambda\cdot64\lambda^3\mu^{9/2}t^{3/2}(1+O(t))=64\lambda^4\mu^{9/2}t^{3/2}(1+O(t))>0$ for either sign of $\lambda$, and the
production is $-\frac{16}3\lambda^4\mu^{9/2}t^{3/2}+O(t^{5/2})<0$.
\end{proof}

For $m=2$ the companion system is the $p$-system with pressure $-v^2/2$, that is, the nonlinear string
$w_{tt}=(\frac12w_x^2)_x$, which is the case $\alpha=1$ of the model string $y_{tt}=(1+\varepsilon y_x)^\alpha y_{xx}$ of Zabusky
\cite{Zabusky1962} after $w=x+\varepsilon y$, and for which the formation of singularities
\cite{Zabusky1962,Lax1964,John1974,Klainerman1980} and the construction of the shock issuing from the first singular
point \cite{Lebaud1994,Chen2001a,Kong2002} are classical; for the compressible Euler equations in several space
dimensions the shock development problem has been solved in spherical and in azimuthal symmetry
\cite{Christodoulou2016,Buckmaster2022a} and, in its restricted form, without symmetry \cite{Christodoulou2019}. In the
works on the $p$-system the shock is a curve $x=x_0+a(t-t_0)+O((t-t_0)^2)$, across which the Riemann invariant that breaks jumps by
$O((t-t_0)^{1/2})$ and the other one by $O((t-t_0)^{3/2})$ \cite[eq.~(1.5) and Lemma~3.2, pp.~1140 and~1146]{Chen2001a}.
\Cref{thm:shock} describes the next order, which these works leave in their remainders: the coefficient $\sigma_4$ of
$t^2$ of the front, which is also that of the first approximate front of Chen and Dong (\cref{prop:incidentfront}),
the leading amplitude $2\beta\sqrt\mu\,\sqrt t$ of the jump, and real-analytic traces matched to the outer sheets of an explicit
algebraic solution up to $O(t^{3/2})$ on both sides. It does so for a germ on a horn, whose two sides are two
determinations of one function of $\sqrt t$ (\cref{prop:reflection}), and which is not the entropy solution of the
Cauchy problem (\cref{rem:entropysolution}). For a scalar conservation law the corresponding parity is due to Lebaud:
the speed of the shock, and the mean and the scaled half-difference of the feet of the two characteristics that reach
it, have expansions in $\sqrt{t-t_0}$ without odd terms \cite[Chapter~I, Lemma~4.1.3, p.~21]{Lebaud1992}, so that the
two traces are exchanged by $\sqrt{t-t_0}\mapsto-\sqrt{t-t_0}$. For $m>2$ the companion system is not hyperbolic. The principle of building a discontinuous solution from a multivalued
one by means of a conservation law goes back to Lychagin \cite[\S4]{Lychagin1985}, who selects branches with one law at
a time; for the companion system, near the vertex, no selection of the outer branches of $u$ satisfies the $m$ laws
together (\cref{thm:barycentre}), and for $m>2$ we know of no precursor of a construction that, as \cref{thm:shock}
does, corrects the sheets instead. The section has thus
completed the picture announced in the introduction: complex ramification explains the loss of the classical real graph and
organizes the leading geometry, states and direction of the shock, and conservation, through a correction of order
$t^{3/2}$, makes it an actual weak shock. The next section looks at the structure behind these results.

\section{The structure behind the results}\label{sec:structure}

\begin{figure}[tbp]
\centering
\includegraphics[width=\textwidth]{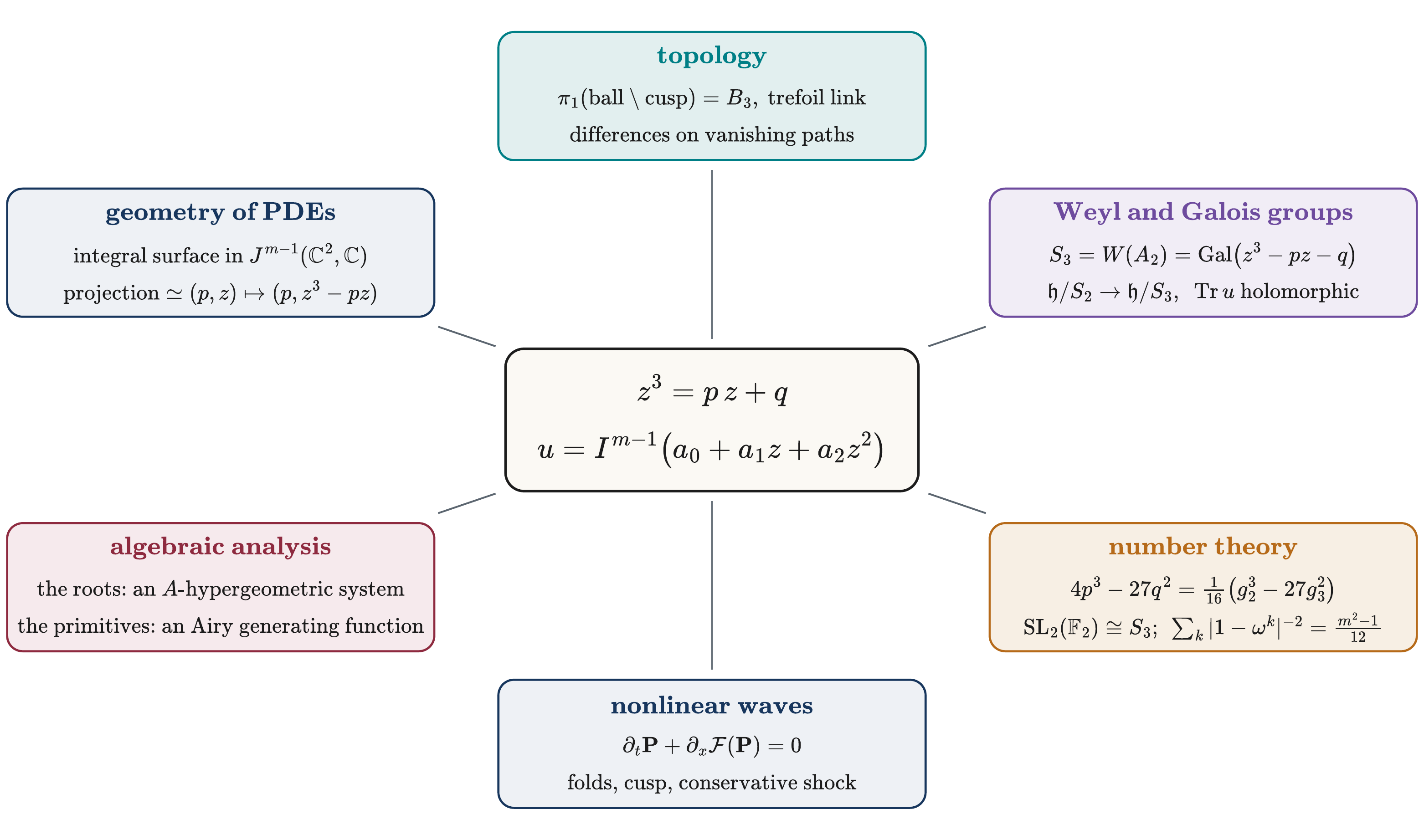}
\caption{The cubic $z^3=pz+q$ and the iterated primitive $u=I^{m-1}(a_0+a_1z+a_2z^2)$ at the centre of
six fields: the geometry of partial differential equations (integral surfaces of the Cartan
distribution, characteristic folds), Weyl and Galois groups ($S_3=W(A_2)$, the differential Galois group),
topology (the trefoil and the braid group $B_3$), number theory (the modular discriminant, $SL_2(\mathbb F_2)$,
cotangent sums), algebraic analysis (hypergeometric systems, the Airy integral) and nonlinear waves (the
$p$-system, the Burgers profile, the shock).}
\label{fig:connections}
\end{figure}

The constructions of the previous sections were analytic, but the objects they produce belong to
several other parts of mathematics, and seeing them there explains several of the results. This
section records these structures, each with its precise content and its proof: the solutions as algebraic
elements of a differential field (\cref{sec:diffalg}), their symmetries and the role of the choice of
conservation laws (\cref{sec:symmetries}), and the topology, arithmetic and singularity theory of the
cusp (\cref{sec:knots,sec:connections}). \Cref{fig:connections} summarizes them.

\subsection{Differential algebra}\label{sec:diffalg}
Let $K$ be the field of fractions of $\OO_B=\C\{t,x\}$, with the derivations $\partial_t$ and $\partial_x$. Its field
of constants is $\C$: a quotient of germs whose two derivatives vanish is constant on the connected complement of
the zeros of its denominator near the origin. By \cref{lem:cubic}, the covering algebra $\cA_B$ is a free
$\OO_B$-module with basis $(1,z,z^2)$, and $z^3=pz+q$. Let $E$ be a splitting field of $Z^3-pZ-q$ over $K$, with roots
$z_1,z_2,z_3$.

\begin{proposition}[The solution as an algebraic element of a differential field]\label{prop:galois}
Let $u$ be the solution of \cref{thm:main}, and $U\in\cA_B$ its lift to the normalization plane.
\begin{enumerate}[label=(\roman*),leftmargin=2.2em]
\item The polynomial $Z^3-pZ-q$ is irreducible over $K$, the field $L=K(z)$ has degree three over $K$ and contains
$\cA_B$, and the derivations $\partial_t,\partial_x$ extend uniquely to $L$ and to $E$, where they commute.
\item In the differential field $L$ the element $U$ satisfies \eqref{eq:pde}; it generates $L$ over $K$, and its three
conjugates over $K$ are the three determinations of $u$.
\item The Galois group of $E$ over $K$ is $S_3$, every element of it commutes with the derivations, and the field of
constants of $E$ is $\C$; consequently $E$ is a Picard--Vessiot extension of $K$ whose differential Galois group is $S_3$.
\item Take the base $B$ to be a polydisc about the origin on which $p$, $q$ and the coefficients $U_0,U_1,U_2$ of
$U=U_0+U_1z+U_2z^2$ are holomorphic, let $K_B\subset K$ be the field of the germs at the origin of the meromorphic
functions on $B$, and put
$E_B=K_B(z_1,z_2)\subset E$. Restriction is an isomorphism from the Galois group of $E$ over $K$ onto that of $E_B$ over
$K_B$. Continuation as meromorphic germs along the loops of $B\setminus\Delta_B$ acts on $E_B$, embedded into the field of
meromorphic germs at a base point, by elements of this Galois group; every element arises in this way, and the action
on the determinations of $u$ is that of the Galois group on the conjugates of $U$.
\end{enumerate}
\end{proposition}

The proof rests on four facts. The derivations extend uniquely to the cubic extension, because differentiating
$z^3=pz+q$ forces the value of $\partial z$; the Galois group is $S_3$ because the cubic has no root in $K$ and its
discriminant $\Delta$ is not a square in $K$, since $\Delta$ vanishes to order one along the irreducible cusp; a finite Galois extension whose automorphisms commute with the derivations and which
has no new constants is a Picard--Vessiot extension; and analytic continuation fixes the coefficients and permutes the
roots, so that the monodromy acts through the Galois group. For the last fact the field must be one of functions on a
fixed neighbourhood: each element of $K$ has a meromorphic representative on a neighbourhood that may depend on the
element, and the continuation is therefore
read on the germs of functions meromorphic on the base.

\begin{proof}
\emph{Step 1: irreducibility.} Suppose that $Z^3-pZ-q$ has a root $c\in K$. Being a root of a monic polynomial with
coefficients in $\OO_B$, $c$ is integral over $\OO_B$, which is integrally closed, being a unique factorization domain;
so $c\in\OO_B$. At the origin $c(0,0)^3=p(0,0)c(0,0)+q(0,0)=0$, so $c(0,0)=0$. Restrict the identity $c^3=pc+q$ to
$t=0$ and compare the coefficients of $x$: the term $c(0,x)^3$ is $O(x^3)$ and the term $p(0,x)c(0,x)$ is $O(x^2)$, both
factors vanishing at $x=0$, while $q(0,x)=x+O(x^2)$, because $q(0,0)=0$ and $q_x(0,0)=1$ by \cref{lem:cubic}. The
identity fails at the order $x$, so $Z^3-pZ-q$ has no root in $K$, and, being of degree three, it is irreducible. The field
$L=K[Z]/(Z^3-pZ-q)=K(z)$ has degree three over $K$. The algebra $\cA_B$ is $\OO_B[Z]/(Z^3-pZ-q)$, since $(1,z,z^2)$ is a
basis, and the natural map to $L$ is injective, because a polynomial of degree at most two with coefficients in
$\OO_B\subset K$ vanishes in $L$ only if its coefficients vanish.

\emph{Step 2: the derivations.} Let $\partial$ be $\partial_t$ or $\partial_x$. The element $3z^2-p$ of $L$ is not zero, being a
nonzero polynomial of degree two in $z$, whose minimal polynomial has degree three. An extension of $\partial$ to $L$ must
satisfy, by differentiation of $z^3-pz-q=0$, the relation $(3z^2-p)\,\partial z-z\,\partial p-\partial q=0$, that is,
\begin{equation}\label{eq:dzalgebraic}
 \partial z=\frac{z\,\partial p+\partial q}{3z^2-p},
\end{equation}
and since $L=K[z]$ this proves uniqueness. For existence, let $R\in K[Z]$ represent the right-hand side of
\eqref{eq:dzalgebraic}, and define $\partial$ on $K[Z]$ by applying $\partial$ to the coefficients and setting $\partial Z=R(Z)$. Then
$\partial(Z^3-pZ-q)=(3Z^2-p)R(Z)-Z\,\partial p-\partial q$, which lies in the ideal $(Z^3-pZ-q)$ by the choice of $R$; by the
Leibniz rule $\partial$ maps the ideal into itself, so it descends to a derivation of $L$. The commutator
$\partial_t\partial_x-\partial_x\partial_t$ is a derivation of $L$ vanishing on $K$, and by the uniqueness just proved, applied to
the zero derivation of $K$, it vanishes. The splitting field is $E=K(z_1,z_2)$, since $z_3=-z_1-z_2$, and the same
argument, applied to the simple extensions $K\subset K(z_1)\subset E$ with the minimal polynomial of $z_2$ over $K(z_1)$,
whose derivative does not vanish at $z_2$ because the three roots are distinct, extends $\partial_t$ and $\partial_x$ uniquely to
$E$, where they commute.

\emph{Step 3: the equation in $L$.} The derivatives of $U$ that occur in \eqref{eq:pde} are elements of $L$, but not, in
general, of $\cA_B$: by \eqref{eq:pole} the lift of $\partial_x^mu$ is $v_s/J$, whose numerator does not vanish near the
origin while $J$ vanishes on the critical curve, so that it has a genuine pole there. Their coordinates in the basis
$(1,z,z^2)$ are nevertheless holomorphic off the branch locus, and this is what allows them to be evaluated on the
regular sheets. Reducing modulo $z^3=pz+q$, with $z^4=pz^2+qz$, gives
\[
 (3z^2-p)(6pz^2-9qz-4p^2)=18pz^4-27qz^3-18p^2z^2+9pqz+4p^3=4p^3-27q^2=\Delta ,
\]
so that \eqref{eq:dzalgebraic} reads
\[
 \partial z=\frac{(z\,\partial p+\partial q)(6pz^2-9qz-4p^2)}{\Delta}.
\]
For $F=f_0+f_1z+f_2z^2$ with $f_k\in K$, the Leibniz rule gives, before reduction modulo $z^3=pz+q$,
\[
 \partial F=\partial f_0+\partial f_1\,z+\partial f_2\,z^2+(f_1+2f_2z)\,\partial z .
\]
Let $B$ be a polydisc as in~(iv), so small that $\pi^{-1}(B)\to B$ is the finite covering of degree three of
\cref{prop:finite}, with branch locus $\Delta_B$. By induction on the order, these two formulas show that the coordinates
of every derivative of $U$ are polynomials in $\Delta^{-1}$ and in the derivatives of $p$, $q$, $U_0$, $U_1$ and $U_2$, hence
holomorphic on $B\setminus\Delta_B$. Now let $b\in B\setminus\Delta_B$, and let $z_l$ be one of the three roots of $z^3=pz+q$
near $b$, a holomorphic function there because the roots are distinct. Evaluation at $z=z_l$ sends an element $F$ of $L$
whose coordinates are holomorphic near $b$ to the holomorphic function $F_l=f_0+f_1z_l+f_2z_l^2$, and it respects sums and
products, since $z_l^3=pz_l+q$. Differentiating this identity gives $(3z_l^2-p)\,\partial z_l=z_l\,\partial p+\partial q$,
where $3z_l^2-p\neq0$ because $z_l$ is a simple root, so that $\partial z_l$ is the value of $\partial z$ at $z_l$, and
\[
 \partial(F_l)=\partial f_0+\partial f_1\,z_l+\partial f_2\,z_l^2+(f_1+2f_2z_l)\,\partial z_l=(\partial F)_l .
\]
Hence, for $U$ and for each of its derivatives, the derivative computed in $L$, evaluated on a regular sheet over
$B\setminus\Delta_B$, is the physical derivative of the corresponding determination. Write
$\partial_t^mU-(\partial_x^{m-1}U)\,\partial_x^mU=c_0+c_1z+c_2z^2$, with coordinates $c_k\in K$ holomorphic on
$B\setminus\Delta_B$. Every determination satisfies \eqref{eq:pde}, by \cref{thm:ramified}, so at each point of
$B\setminus\Delta_B$, $c_0+c_1z_l+c_2z_l^2=0$ for the three distinct roots $z_l$. The Vandermonde determinant
$\prod_{l<l'}(z_{l'}-z_l)$ does not vanish, so $c_0=c_1=c_2=0$ on $B\setminus\Delta_B$, which is dense in $B$; hence
$c_0=c_1=c_2=0$ in $K$, and \eqref{eq:pde} holds in $L$.

\emph{Step 4: the conjugates of $U$.} Write $U=U_0+U_1z+U_2z^2$ with $U_k\in\OO_B$. The three $K$-embeddings of $L$ into
$E$ send $z$ to $z_1$, $z_2$, $z_3$, and $U$ to $U_0+U_1z_l+U_2z_l^2$, which are the values of $U$ on the three sheets over a
regular point, that is, the three determinations of $u$. Since $[L:K]=3$ is prime, the field $K(U)$ is $K$ or $L$. If it
were $K$, the three conjugates would coincide, whereas no two determinations of $u$ coincide (\cref{thm:main}). Hence
$K(U)=L$.

\emph{Step 5: the Galois group.} The Galois group of $E$ over $K$ acts faithfully on the three roots, and transitively,
since the polynomial is irreducible; it is a transitive subgroup of $S_3$, hence $A_3$ or $S_3$. The element
$d=(z_1-z_2)(z_1-z_3)(z_2-z_3)$ satisfies $d^2=4p^3-27q^2=\Delta$, the discriminant of $Z^3-pZ-q$, and a permutation of the
roots multiplies $d$ by its sign. If the group were $A_3$, it would fix $d$, so $d\in K$ and $\Delta$ would be a square in
$K$. It is not. Since $(p,q)$ are coordinates, $\OO_B=\C\{p,q\}$, and $\Delta=-27\bigl(q^2-\frac4{27}p^3\bigr)$ is $-27$ times a
Weierstrass polynomial of degree two in $q$. If $\Delta=gh$ with $g,h$ non-units, both factors are regular in $q$ of
positive order, and the Weierstrass preparation theorem, with the uniqueness of the prepared form, gives
$q^2-\frac4{27}p^3=(q-c_1(p))(q-c_2(p))$ with $c_1,c_2\in\C\{p\}$; then $c_1+c_2=0$ and $c_1^2=\frac4{27}p^3$, which is impossible,
$p^3$ having odd order. So $\Delta$ is irreducible in $\OO_B$. If $\Delta=d^2$ with $d\in K$, then $d$ is integral over $\OO_B$,
hence in $\OO_B$, and it vanishes at the origin, so $\Delta=d\cdot d$ would be a product of two non-units. Hence the Galois
group is $S_3$.

\emph{Step 6: automorphisms and constants.} For $\sigma$ in the Galois group and $\partial\in\{\partial_t,\partial_x\}$, the map
$\sigma\circ\partial\circ\sigma^{-1}$ is a derivation of $E$ extending $\partial$ on $K$, so it equals $\partial$ by the uniqueness of
Step~2: every element of the Galois group commutes with the derivations, and the group of differential automorphisms of
$E$ over $K$ is the Galois group, $S_3$. The field of constants of $E$ is $\C$. Indeed, let $c\in E$ satisfy
$\partial_tc=\partial_xc=0$, and let $Y^d+k_{d-1}Y^{d-1}+\cdots+k_0$ be its minimal polynomial over $K$. Applying $\partial$ to
$c^d+k_{d-1}c^{d-1}+\cdots+k_0=0$ gives $\sum_{i<d}(\partial k_i)\,c^i=0$, the terms containing $\partial c$ being zero; this is a
relation of degree less than $d$, so every $\partial k_i$ vanishes and $k_i\in\C$. The minimal polynomial then has complex
coefficients; it is irreducible over $K\supset\C$, and $\C$ is algebraically closed, so it has degree one, and $c\in\C$.

\emph{Step 7: the Picard--Vessiot property.} The field $E$, of dimension six over $K$, with the derivations $\partial_t$ and
$\partial_x$, is a differential module over $K$. Let $(b_i)_{1\leqslant i\leqslant6}$ be a basis of $E$ over $K$, and $G$ the Galois
group. The matrix $(\sigma(b_i))_{\sigma\in G,\,i}$ is invertible, by Dedekind's theorem on the linear independence of distinct
automorphisms. The vectors $\sum_ib_i\otimes y_{i\sigma}$, where $(y_{i\sigma})$ is the inverse of this matrix, form a basis over
$E$ of $E\otimes_KE$, and they are horizontal for the derivations $\partial\otimes1+1\otimes\partial$, because the map
$a\otimes b\mapsto(\sigma(a)\,b)_{\sigma\in G}$, which sends them to the canonical basis of $E^G$, commutes with the derivations, each
$\sigma$ doing so by Step~6. Hence the differential module $E$ has a full set of solutions with coordinates in $E$; the field
generated over $K$ by these coordinates contains the entries of the inverse of $(y_{i\sigma})$, among which are the $b_i$,
so it is $E$; and $E$ has no new constants, by Step~6. This is the definition of a Picard--Vessiot extension
\cite{Kolchin1973,VanderPut2003}, whose differential Galois group is the group of Step~6.

\emph{Step 8: the field of functions on the base.} The field $K$ itself cannot be embedded into the meromorphic germs at a
fixed point $b_*\neq0$ compatibly with the coordinates. Indeed, let $y$ be one of the coordinates $t,x$ whose value $y_*$ at
$b_*$ is not zero. The germ $H=\sqrt{1-y/y_*}$ belongs to $K$, and its image $\widetilde H$ would satisfy $\widetilde H^2=1-y/y_*$,
whose order of vanishing along the line $y=y_*$ is one, whereas the order of a square along this line is even. We therefore work on the polydisc $B$ of Step~3, over which $\pi$
is the finite covering of degree three of \cref{prop:finite}, with branch locus $\Delta_B$, and on the subfield
$K_B\subset K$ of germs of meromorphic functions on $B$. The coefficients of
$Z^3-pZ-q$ lie in $K_B$. This polynomial is irreducible over $K_B$, since a factorization over $K_B$ would be one over $K$,
and its discriminant is not a square in $K_B$, since it is not one in $K$. The Galois group of the splitting field
$E_B=K_B(z_1,z_2)$ over $K_B$ is therefore a transitive subgroup of $S_3$, hence $A_3$ or $S_3$, and it is not $A_3$, which would
fix $d=(z_1-z_2)(z_1-z_3)(z_2-z_3)$ and make $\Delta=d^2$ a square in $K_B$: it is $S_3$. An element of the Galois group of $E$ over $K$ fixes $K_B$ and permutes
$z_1,z_2,z_3$, so it maps $E_B$ onto itself. Both groups act faithfully on the three roots, so restriction to $E_B$ is
injective, and, both groups having six elements, it is an isomorphism.

\emph{Step 9: the monodromy.} Fix a base point $b_0\in B\setminus\Delta_B$ and a small open bidisc $D\subset B\setminus\Delta_B$ about it on which
the three roots of $z^3=pz+q$ are holomorphic functions. Sending a meromorphic function on $B$ to its germ at $b_0$ is an
injective field homomorphism from $K_B$ into the field $\mathcal M_{b_0}$ of meromorphic germs at $b_0$, by the identity
theorem on the connected set $B$. The image of $Z^3-pZ-q$ splits in $\mathcal M_{b_0}$, its roots being the three root
functions on $D$, so this homomorphism extends to an embedding $\epsilon:E_B\to\mathcal M_{b_0}$; put $\zeta_l=\epsilon(z_l)$. Every
element of $\epsilon(E_B)$ is a polynomial in $\zeta_1,\zeta_2$ whose coefficients are germs of meromorphic functions on $B$.
Continuation as meromorphic germs along a loop $\gamma$ of $B\setminus\Delta_B$ based at $b_0$ returns these coefficients to themselves,
because they are single-valued on $B$, permutes the root functions, $\zeta_l\mapsto\zeta_{\pi_\gamma(l)}$, and preserves sums and
products. Since the Galois group of $E_B$ over $K_B$ acts on $\{z_1,z_2,z_3\}$ as the whole group $S_3$, there is exactly one
element $\sigma_\gamma$ of it with $\sigma_\gamma(z_l)=z_{\pi_\gamma(l)}$ for $l=1,2,3$. The two maps that send $e\in E_B$ to the continuation of
$\epsilon(e)$ along $\gamma$ and to $\epsilon(\sigma_\gamma(e))$ are field homomorphisms which agree on $K_B$ and on the roots, which
generate $E_B$; hence they coincide, and continuation along $\gamma$ acts on $\epsilon(E_B)$ by $\sigma_\gamma$. By \cref{thm:main},
whose monodromy is produced by loops as close to the origin as we wish (Steps~6 and~7 of its proof), the permutations
$\pi_\gamma$ form the whole group $S_3$, so every element of the Galois group is some $\sigma_\gamma$. Finally the conjugates
$U_0+U_1z_l+U_2z_l^2$ of $U$ lie in $E_B$, and by Step~4 their images $U_0+U_1\zeta_l+U_2\zeta_l^2$ are the three determinations of
$u$ near $b_0$; continuation along $\gamma$ maps the determination of index $l$ to that of index $\pi_\gamma(l)$, which is the
action of $\sigma_\gamma$ on the conjugates of $U$.
\end{proof}

Writing $u=I^{m-1}(a_0+a_1z+a_2z^2)$ in \eqref{eq:pde} and reducing modulo $z^3-pz-q$ eliminates $z$, in the manner of
Ritt and Kolchin \cite{Kolchin1973,Boulier1995}, and leaves three equations for the coefficients $(p,q,a_0,a_1,a_2)$, the
coordinates of $\partial_t^mU-(\partial_x^{m-1}U)\partial_x^mU$ in the basis $(1,z,z^2)$, with denominators that are powers of
$3z^2-p$ before the reduction, by \eqref{eq:dzalgebraic}. In \cite{Dutykh2025} the cancellation of the most singular of these
terms was called the eikonal equation and interpreted as the condition that the cusp be characteristic. \Cref{thm:fold}
proves this characteristic property for the solutions constructed here, in the form $x_{\rm c}'=-a_{\rm c}$ at every smooth
point of the cusp, and \cref{prop:criticalcharacteristic} gives its geometric reason: the folds of an integral surface of
the exterior differential system of the equation, formed by the contact forms and the equation forms of \cref{sec:cartan}, are
characteristic.

The filtration of $\cA$ by the modules $\cA^{(k)}$ of \cref{prop:regularpart} is the algebraic shadow of the real exponents.
A function on the covering generically has the Puiseux exponents $\frac12$ at a fold and $\frac13,\frac23$ at the vertex, the
exponents of the singularities $A_1$ and $A_2$. The solution, being an $(m-1)$-fold normalized primitive, has these exponents
shifted by $m-1$: $m-\frac12$ at a fold (\cref{thm:fold}), $m-1+\frac13$ and, generically, $m-1+\frac23$ at the vertex, as in
the datum.

\subsection{Symmetries and conservation laws}\label{sec:symmetries}
The equation \eqref{eq:pde} is invariant under the translations of $t$ and $x$, under the scalings
\begin{equation}\label{eq:scaling}
 u(t,x)\longmapsto l^{2m-1}k^{-m}\,u\bigl(t/k,\,x/l\bigr),\qquad k,l\neq0,
\end{equation}
since both sides of \eqref{eq:pde} are multiplied by $l^{2m-1}k^{-2m}$, and under the addition of a polynomial
$P(t,x)$ of degree less than $m$ in $t$ and at most $m-2$ in $x$, which leaves $\partial_t^mu$,
$\partial_x^{m-1}u$ and $\partial_x^mu$ unchanged. The scalings act on the invariants of the datum: for real
compressive data they normalize $\lambda=\mu=1$, and the cusp scaling $t\mapsto c^2t$, $x+\lambda t\mapsto c^3(x+\lambda t)$
is the scaling under which the universal cubic $\xi=R^3-\varepsilon R$ of \cref{prop:universal} is invariant;
the profile is the self-similar solution of the leading order. The polynomial gauge explains why the weak
potential of \cref{thm:shock} is determined up to a polynomial of degree at most $m-2$: its jet of order
$m-1$ is what the equation sees.

The conservative weak formulation \eqref{eq:weakpde} uses the $m$ companion conservation laws. They are not
the only ones: for $m=2$ the $p$-system has the energy of \cref{prop:energy} and infinitely many further
entropies, and in general the conservation laws of \eqref{eq:pde} are determined by their characteristics
\cite[\S\S4.3 and~5.3]{Olver1993} and computed by the theory of the $\mathscr C$-spectral sequence \cite{Vinogradov1984a}. Each conservation law gives its own jump
condition. For a law whose density and flux are functions of the jet of order $m-1$, as for the companion laws and the
energy, the argument of \cref{sec:lawfronts} shows where this condition holds. Evaluated on the lifted jets, the one-form
of the law is holomorphic on the normalization plane and closed off the critical locus, since the law holds on every
regular sheet; it is therefore closed everywhere and has a holomorphic potential. Along a front issuing from the vertex,
the derivative of the jump of this potential between the two outer sheets is the defect of the jump condition, and the
jump tends to zero at the vertex, so that the jump condition holds along the front exactly when the potential takes the
same value on the two outer sheets at each of its points. When these values agree along a curve, the curve is a candidate
front for that law, as in the construction of discontinuous solutions from multivalued ones \cite{Lychagin1985}.
\Cref{thm:barycentre} shows that each of the $m$ companion laws has such a front, that the coefficients of $t^2$ of these
fronts are equally spaced, and that their mean is the coefficient of the conservative front; \cref{prop:beyondsecond}
gives explicit solutions for which the mean of the fronts leaves the conservative front at the order $t^3$, as does the
equal spacing when $m\geqslant3$.

A conservation law need not propose a front at all, and a law outside the companion system may propose a different one.
Both happen for the explicit solutions of \cref{prop:explicit} with $m=2$ and $\lambda=\mu=1$. Step~1 of the proof of
\cref{lem:explicitfronts} applies to every law whose density, evaluated on these solutions, is a polynomial $\mathfrak n(z)$ in the
label: with the outer roots $h\pm d$ of the cubic, the jump of its potential between the outer sheets is
\[
 [W]=\int_{-d}^{d}(d^2-y^2)(y+3h)\,\mathfrak n'(h+y)\,dy .
\]
The difference $W_1-W_0$ of the potentials \eqref{eq:lawpotentials} is the potential of the conservation law
$\partial_t(P_1-P_0)=\partial_x\bigl(\frac12P_0^2-P_1\bigr)$, the difference of the two companion laws, whose density has the
derivative $\mathfrak n'(z)=2(1+z)^2-2(1+z)=2z(1+z)$. The odd powers of $y$ integrating to zero,
\[
 \begin{aligned}
 [W_1-W_0]&=2\int_{-d}^{d}(d^2-y^2)(y+3h)(h+y)(1+h+y)\,dy\\
 &=2\int_{-d}^{d}(d^2-y^2)\bigl(3h^2(1+h)+(1+5h)\,y^2\bigr)\,dy\\
 &=\frac{8d^3}{15}\bigl(15h^2(1+h)+(1+5h)\,d^2\bigr).
 \end{aligned}
\]
Inside the cusp the middle root $-2h$ lies between the critical points $\pm\sqrt{t/3}$ of $z\mapsto z^3-tz$, so that
$|h|<\frac12\sqrt{t/3}<\frac15$ for $0<t<\frac{12}{25}$, while $d>0$. The jump is then positive: the two outer values of
this potential agree nowhere inside the cusp near its vertex, and the law proposes no front there. The energy of
\cref{prop:energy}, on the other hand, has the density $\mathscr E=\frac12P_1^2+\frac16P_0^3$, and on these solutions
$P_0=(1+z)^2$ and $P_1=\frac23(1+z)^3+\frac13$, so that
\[
 \mathfrak n'(z)=\tfrac73(1+z)^5+\tfrac23(1+z)^2,\qquad \mathfrak n'(0)=3,\qquad \mathfrak n''(0)=13 .
\]
Dividing the jump by $\frac4{15}d^3$, the moments $\int_{-d}^{d}(d^2-y^2)\,y^{2r}\,dy=\frac{4d^{2r+3}}{(2r+1)(2r+3)}$ give
\[
 \frac{15}{4d^3}\,[W_{\mathscr E}]=15h\,\mathfrak n'(h)+d^2\Bigl(\mathfrak n''(h)+\frac32\,h\,\mathfrak n'''(h)\Bigr)+d^4R(h,d^2),
\]
with $R$ a polynomial, and with $d^2=t-3h^2$ the right-hand side is a polynomial in $(t,h)$ whose linear part is
$15\,\mathfrak n'(0)\,h+\mathfrak n''(0)\,t=45h+13t$. The implicit function theorem gives a unique analytic germ $h=-\frac{13}{45}t+O(t^2)$ on which
the two outer values of the energy potential agree; it lies inside the cusp, since $12h^2<t$ there, and there is no other
such point near the vertex, every point of the cusp having $|h|<\frac12\sqrt{t/3}$. By the relation $q=x+t=2h(t-4h^2)$ of
\cref{lem:explicitfronts}, the front of the energy is
\[
 x=-t-\frac{26}{45}\,t^2+O(t^3).
\]
It leaves the conservative front $x=-t-\frac15t^2$ already at the order $t^2$, whereas the fronts $x=-t-\frac2{15}t^2+O(t^3)$
and $x=-t-\frac4{15}t^2+O(t^3)$ of the two companion laws have the conservative front as their barycentre to that order.

\subsection{The trefoil, the braid group and the modular group}\label{sec:knots}
Near a singular point, a complex curve in $\C^2$ is a cone over a link in the three-dimensional sphere
\cite{Milnor1969}: its intersection with a small sphere about the point is a closed curve, which may be knotted,
and which determines the local topology. Were the singularity of the datum to propagate along the
characteristic line $x+\lambda t=0$ through the origin, as for a linear equation, the singular set would be this
smooth line, whose link is an unknotted circle; the fundamental group of its complement is $\Z$, and the three
determinations would undergo the cyclic monodromy $\Z/3$ of the datum. Genuine nonlinearity replaces the line
by the cusp with the same tangent.

\begin{proposition}[The topology of the singular set]\label{prop:trefoil}
In the coordinates $(p,q)$, the branch locus $\{4p^3=27q^2\}$ meets every sphere about the origin in a
trefoil knot. The fundamental group of the complement of the branch locus in a ball about the origin is the braid group
\[
 B_3=\langle\sigma_1,\sigma_2\mid\sigma_1\sigma_2\sigma_1=\sigma_2\sigma_1\sigma_2\rangle,
\]
the isomorphism being given by the braids traced by the three roots of $z^3=pz+q$ along a loop. The monodromy of
the solution is the composition of this isomorphism with the surjection $B_3\to S_3$,
$\sigma_1\mapsto(12)$, $\sigma_2\mapsto(23)$. The loop $\theta\mapsto(e^{4\pi i\theta}p,e^{6\pi i\theta}q)$, $0\leqslant\theta\leqslant1$,
around the vertex is the full twist $(\sigma_1\sigma_2)^3$, which generates the centre of $B_3$: it permutes nothing,
but it is a nontrivial braid.
\end{proposition}

\begin{proof}
\emph{Step 1: the trefoil.} The map $w\mapsto(3w^2,2w^3)$ is a bijection from $\C$ onto the cusp. It takes values in it,
since $4(3w^2)^3=108\,w^6=27(2w^3)^2$. It is injective: if $(3w^2,2w^3)=(3w'^2,2w'^3)$ with $w\neq0$, then $w'/w$ is a square
root and a cube root of $1$, hence equal to $1$. It is surjective: a point $(p,q)\neq0$ of the cusp has $p\neq0$, and
$w=3q/(2p)$ gives $3w^2=27q^2/(4p^2)=p$ and $2w^3=27q^3/(4p^3)=q$, by $4p^3=27q^2$. On the cusp
$|p|^2+|q|^2=9|w|^4+4|w|^6$ increases strictly with $|w|$, so the cusp meets the sphere $|p|^2+|q|^2=\varepsilon^2$ in the circle
$|w|=r$, $9r^4+4r^6=\varepsilon^2$, parametrized by $\theta\mapsto(3r^2e^{2i\theta},2r^3e^{3i\theta})$, $0\leqslant\theta<2\pi$. This closed
curve lies on the torus $\{|p|=3r^2,\ |q|=2r^3\}$ of the sphere and turns twice in the direction of $\arg p$ and three times in
the direction of $\arg q$, the integers $2$ and $3$ being coprime: it is the torus knot of type $(2,3)$, the trefoil.

\emph{Step 2: the braid group.} A point $(p,q)$ off the cusp is the polynomial $z^3-pz-q$ with three distinct roots of sum
zero, and three distinct points of $\C$ with sum zero determine $(p,q)$, by $p=-(z_1z_2+z_1z_3+z_2z_3)$ and $q=z_1z_2z_3$. So
the complement $\C^2\setminus\{\Delta=0\}$ is the space of unordered triples of distinct points of $\C$ with barycentre zero.
Translating a triple to its barycentre identifies the space of all unordered triples of distinct points of $\C$ with the
product of $\C$, the barycentre, and this complement; the factor $\C$ being contractible, the two spaces are homotopy
equivalent. The fundamental group of the space of unordered triples of distinct points of the plane is the braid group
$B_3$, a loop being sent to the braid traced by the three points, and it has the presentation of the proposition, the
generators $\sigma_1$ and $\sigma_2$ being represented, for three points on a line, by loops along which two neighbouring points
exchange by a counterclockwise half-turn about their midpoint while the third stays fixed; in the language of reflection groups this is Brieskorn's theorem for
the Weyl group $W(A_2)=S_3$ acting on $\mathfrak h=\{z_1+z_2+z_3=0\}$ \cite{Brieskorn1971}.

\emph{Step 3: from the plane to a ball.} For $0<c\leqslant1$ the map $R_c(p,q)=(c^2p,c^3q)$ maps the complement of the cusp into
itself, since $\Delta(R_c(p,q))=c^6\Delta(p,q)$, and maps every ball $\{|p|^2+|q|^2<\varepsilon^2\}$ into itself, since
$|c^2p|^2+|c^3q|^2\leqslant|p|^2+|q|^2$. A loop of the complement, or a homotopy of loops, has a compact image, which $R_c$ maps
into the ball for $c$ small; and the maps $R_{c'}$, $c\leqslant c'\leqslant1$, connect the identity to $R_c$ through maps of the
complement which preserve the ball. Hence every loop of the complement is homotopic to a loop in the ball, and a loop in
the ball that is contractible in the complement is contractible in the ball, the base points being joined by the path
$c'\mapsto R_{c'}(x_0)$. The inclusion of the complement of the cusp in the ball into the whole complement therefore induces
an isomorphism of fundamental groups.

\emph{Step 4: the monodromy.} Along a loop, the three roots of $z^3=pz+q$ trace a braid, and their permutation is the image
of the braid under the homomorphism $B_3\to S_3$ that sends $\sigma_1$ to the transposition of the first two points and
$\sigma_2$ to the transposition of the last two. By \cref{lem:cubic} the three determinations of $u$ are the values of the
lifted solution on the three sheets, that is, at the three roots, so they undergo the same permutation. Since no two of
them coincide (\cref{thm:main}), the monodromy of the solution is this homomorphism, which is surjective, $(12)$ and $(23)$
generating $S_3$.

\emph{Step 5: the loop around the vertex permutes nothing and is not trivial.} Let $(p_0,q_0)$ be a point of the complement
and $\gamma(\theta)=(e^{4\pi i\theta}p_0,e^{6\pi i\theta}q_0)$, a loop of the complement since
$\Delta(\gamma(\theta))=e^{12\pi i\theta}\Delta(p_0,q_0)$. If $z_1,z_2,z_3$ are the roots at $\theta=0$, the roots at $\theta$ are
$e^{2\pi i\theta}z_l$, because $(e^{2\pi i\theta}z)^3-e^{4\pi i\theta}p_0\,e^{2\pi i\theta}z-e^{6\pi i\theta}q_0=e^{6\pi i\theta}(z^3-p_0z-q_0)$; each root
returns to itself, and the permutation is trivial. The function $\Delta$ maps the complement to $\C\setminus\{0\}$, and the
winding number of $\Delta$ along a loop is a homomorphism $\mathrm w$ from the fundamental group to $\Z$. Along $\gamma$ it is
$\mathrm w(\gamma)=6$, so $\gamma$ is not contractible. To compute $\mathrm w$ on the generators, take as base point
$(p_0,0)$ with $p_0>0$, whose roots are $-\sqrt{p_0}$, $0$ and $\sqrt{p_0}$, and write
$\Delta=(z_1-z_2)^2(z_1-z_3)^2(z_2-z_3)^2$. Along the loop representing $\sigma_1$, the first two roots are $c\pm\eta$ with the fixed
midpoint $c=-\frac12\sqrt{p_0}$ and $\eta$ turning by a counterclockwise half-turn on the circle $|\eta|=\frac12\sqrt{p_0}$, while
$z_3=\sqrt{p_0}$ stays fixed. The factor $(z_1-z_2)^2=4\eta^2$ turns once around the origin, counterclockwise. The factor
$(z_1-z_3)(z_2-z_3)=(c-z_3)^2-\eta^2=(c-z_3)^2\bigl(1-\eta^2/(c-z_3)^2\bigr)$ does not turn, because $|c-z_3|=\frac32\sqrt{p_0}$, so that
$|\eta^2/(c-z_3)^2|=\frac19$ and the last factor stays in the disc of radius $\frac19$ about $1$. Hence $\mathrm w(\sigma_1)=1$. The loop
representing $\sigma_2$ has the same description, with the roles of the roots $-\sqrt{p_0}$ and $\sqrt{p_0}$ exchanged, so
$\mathrm w(\sigma_2)=1$.

\emph{Step 6: the loop around the vertex is the full twist.} The loop $\gamma$ is central in the fundamental group. Indeed,
$R_\theta(p,q)=(e^{4\pi i\theta}p,e^{6\pi i\theta}q)$, $\theta\in\R/\Z$, acts on the complement, and for a loop $\beta$ at $(p_0,q_0)$ the map
$(\theta,\tau)\mapsto R_\theta(\beta(\tau))$ of the square $[0,1]^2$ to the complement restricts on the four sides to $\gamma$, $\beta$, $\gamma$
and $\beta$, so that $\gamma\beta\gamma^{-1}\beta^{-1}$ is contractible. On the other hand, the elements $x=\sigma_1\sigma_2\sigma_1$ and
$y=\sigma_1\sigma_2$ satisfy $x^2=y^3$, by the braid relation, and the assignments $\sigma_1\mapsto y^{-1}x$, $\sigma_2\mapsto x^{-1}y^2$
and $x\mapsto\sigma_1\sigma_2\sigma_1$, $y\mapsto\sigma_1\sigma_2$ are inverse isomorphisms between $B_3$ and
$\langle x,y\mid x^2=y^3\rangle$; for instance $(\sigma_1\sigma_2)^{-1}\sigma_1\sigma_2\sigma_1=\sigma_1$ and
$(\sigma_1\sigma_2\sigma_1)^{-1}(\sigma_1\sigma_2)^2=\sigma_2$. The element $x^2=y^3=(\sigma_1\sigma_2)^3$ commutes with $x$ and $y$, so it is
central, and the quotient by it is $\langle x,y\mid x^2=y^3=1\rangle$, the free product of a group of order two and a group of
order three, whose centre is trivial by the normal form theorem for free products. Hence the centre of $B_3$ is the
cyclic group generated by $(\sigma_1\sigma_2)^3$, and $\gamma=(\sigma_1\sigma_2)^{3k}$ for an integer $k$. Since
$\mathrm w((\sigma_1\sigma_2)^3)=6=\mathrm w(\gamma)$, $k=1$.
\end{proof}

\begin{figure}[tbp]
\centering
\includegraphics[width=\textwidth]{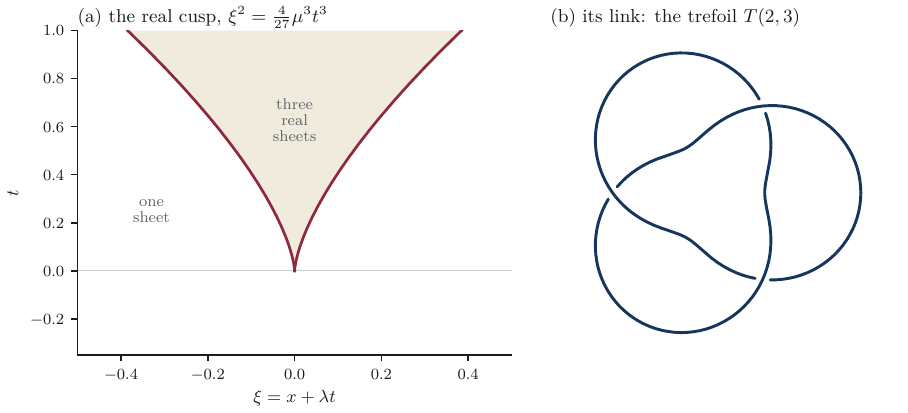}
\caption{The real cusp and its complex link (\cref{prop:trefoil}). (a) For the explicit solutions with $\lambda=\mu=1$,
the folds $\xi=\pm2(\mu t/3)^{3/2}$ bound the region of three real determinations. (b) On a small sphere about the
vertex, the complex cusp $4p^3=27q^2$ is the curve $(p,q)=(3r^2e^{2i\theta},2r^3e^{3i\theta})$, the trefoil knot; the
loops around its strands generate the braid group $B_3$, which acts on the three determinations through $S_3$.}
\label{fig:trefoil}
\end{figure}

The change of monodromy from the cyclic group $\Z/3$ to $S_3$, emphasized in \cite{Dutykh2025}, is therefore the
passage from the unknot to the trefoil (\cref{fig:trefoil}): the equation ties the singular set into a knot. The same cubic
has an arithmetic meaning. Its three roots are the abscissae of the three points of order two of the elliptic curve
$w^2=4(z^3-pz-q)$, so that permuting the roots is acting on these points, and this action is the reduction modulo two
of the action on the homology of the curve. Put
\[
 A=\begin{pmatrix}1&1\\0&1\end{pmatrix},\qquad B=\begin{pmatrix}1&0\\-1&1\end{pmatrix}\in SL_2(\Z).
\]

\begin{proposition}[Elliptic curves and the modular group]\label{prop:modular}
For $(p,q)$ off the cusp let $E_{p,q}$ be the elliptic curve $w^2=4(z^3-pz-q)$, with the Weierstrass invariants $g_2=4p$
and $g_3=4q$.
\begin{enumerate}[label=(\roman*),leftmargin=2.2em]
\item The points of order two of $E_{p,q}$ are the points $(z_l,0)$, where $z_1,z_2,z_3$ are the roots of $z^3=pz+q$, and its
$j$-invariant is $j=1728\,g_2^3/(g_2^3-27g_3^2)=6912\,p^3/\Delta$. As a function on the base, $j$ is holomorphic off the branch
curve, has poles on the branch curve minus its vertex, and is indeterminate at the vertex.
\item One has $ABA=BAB$ and $(AB)^3=-\Id$; the assignment $\sigma_1\mapsto A$, $\sigma_2\mapsto B$ therefore defines a homomorphism
$\rho:B_3\to SL_2(\Z)$, which sends the full twist to $-\Id$.
\item The reduction of $\rho$ modulo two, followed by the action of $SL_2(\mathbb F_2)$ on the three nonzero vectors of
$\mathbb F_2^2$, is the monodromy homomorphism $B_3\to S_3$ of \cref{prop:trefoil}, and $SL_2(\mathbb F_2)\simeq S_3$.
\item The monodromy of the family of curves $E_{p,q}$ on the homology $H_1(E_{p,q};\Z)$ is $\rho$ in a suitable basis, and its
reduction modulo two is the action on the points of order two, that is, the permutation of the roots.
\end{enumerate}
\end{proposition}

In a diagram, parts~(iii) and~(iv), with \cref{prop:trefoil} and part~(iv) of \cref{prop:galois}, say that the square
\[
\begin{tikzcd}[column sep=4.6em,row sep=3.2em]
 \pi_1(\text{ball}\setminus\text{cusp})\cong B_3 \arrow[r,"\rho"] \arrow[d,"\text{monodromy}"'] &
  SL_2(\Z) \arrow[d,"\text{reduction modulo }2"] \\
 S_3 & SL_2(\mathbb F_2) \arrow[l,"\cong"']
\end{tikzcd}
\]
commutes, the left arrow being the monodromy homomorphism, whose image is identified by part~(iv) of \cref{prop:galois}
with the Galois group of the splitting field of \cref{sec:diffalg} through its action on the three roots, and the lower arrow the action of $SL_2(\mathbb F_2)$ on the three nonzero vectors of $\mathbb F_2^2$,
that is, on the three points of order two; the full twist goes to $-\Id$ in $SL_2(\Z)$ and to the identity in $SL_2(\mathbb F_2)$,
and it permutes no root. The proof of~(iv) rests on one local fact: along the loop of a generator $\sigma_i$ two roots
exchange inside a disc, and the action on the homology of the curves is a transvection $x\mapsto x+k\langle x,\delta_i\rangle\delta_i$
about the corresponding vanishing cycle; the braid relation then forces $k^3=k$, and the nontriviality modulo two forces
$k=\pm1$.

\begin{proof}
\emph{Step 1: the points of order two and the invariant.} On a curve $w^2=4z^3-g_2z-g_3$ the opposite of $(z,w)$ is $(z,-w)$, so
a point other than the point at infinity has order two exactly when $w=0$, that is, when $z$ is a root of
$4z^3-g_2z-g_3=4(z^3-pz-q)$. With $g_2=4p$ and $g_3=4q$, one has $g_2^3=64p^3$ and $g_2^3-27g_3^2=64p^3-432q^2=16\Delta$, so that
$j=1728\cdot64p^3/(16\Delta)=6912\,p^3/\Delta$. On the branch curve minus its vertex, $\Delta=0$ while $p\neq0$, because $\Delta=0$
and $p=0$ force $q=0$; there the numerator does not vanish and $j$ has a pole. At the vertex, $j=6912p^3/(4p^3)=1728$ along
$q=0$ and $j=0$ along $p=0$, so $j$ has no limit there.

\emph{Step 2: the braid relation.} A direct multiplication gives
\[
 \begin{gathered}
 AB=\begin{pmatrix}0&1\\-1&1\end{pmatrix},\qquad ABA=\begin{pmatrix}0&1\\-1&0\end{pmatrix}=BAB,\\
 (AB)^2=\begin{pmatrix}-1&1\\-1&0\end{pmatrix},\qquad (AB)^3=-\Id ,
 \end{gathered}
\]
with $BA=\bigl(\begin{smallmatrix}1&1\\-1&0\end{smallmatrix}\bigr)$. Since $B_3$ is defined by the single relation
$\sigma_1\sigma_2\sigma_1=\sigma_2\sigma_1\sigma_2$, the assignment extends to a homomorphism $\rho$, and $\rho((\sigma_1\sigma_2)^3)=(AB)^3=-\Id$.

\emph{Step 3: reduction modulo two.} Modulo two, $A=\bigl(\begin{smallmatrix}1&1\\0&1\end{smallmatrix}\bigr)$ fixes $(1,0)$ and exchanges
$(0,1)$ and $(1,1)$, and $B\equiv\bigl(\begin{smallmatrix}1&0\\1&1\end{smallmatrix}\bigr)$ fixes $(0,1)$ and exchanges $(1,0)$ and $(1,1)$.
With the labels $1\leftrightarrow(0,1)$, $2\leftrightarrow(1,1)$, $3\leftrightarrow(1,0)$, these are the transpositions $(12)$ and $(23)$, the images of
$\sigma_1$ and $\sigma_2$ under the monodromy of \cref{prop:trefoil}; two homomorphisms that agree on the generators of $B_3$
coincide. A linear map of $\mathbb F_2^2$ that fixes the three nonzero vectors is the identity, so $SL_2(\mathbb F_2)$, which has
six elements, acts faithfully on them, and is isomorphic to $S_3$.

\emph{Step 4: vanishing cycles.} Take the base point $(p_0,0)$ with $p_0>0$, whose roots are $e_1=-\sqrt{p_0}<e_2=0<e_3=\sqrt{p_0}$.
The curve $E_0=E_{p_0,0}$ is the double cover of the Riemann sphere branched over $e_1,e_2,e_3$ and $\infty$. For $i=1,2$, let
$D_i$ be a closed disc containing the segment $[e_i,e_{i+1}]$ and no other root. Its preimage in $E_0$ is an annulus, the
double cover of a disc branched at two points, whose core $\delta_i$ is the preimage of the segment: its two lifts, on
which $w$ takes opposite values, joined at the two ramification points. Near the ramification point over $e_2$, in the
local coordinate $\zeta$ with $z-e_2=\zeta^2$, the preimages of $[e_1,e_2]$ and of $[e_2,e_3]$ are the imaginary and the real
axis, which cross transversally; and $\delta_1$, $\delta_2$ meet nowhere else. Hence their intersection number is $\pm1$. They
form a basis of $H_1(E_0;\Z)\simeq\Z^2$: for every $x$, the class $\langle x,\delta_2\rangle\delta_1-\langle x,\delta_1\rangle\delta_2$ has with
$\delta_1$ and $\delta_2$ the intersection numbers of $\langle\delta_1,\delta_2\rangle x$, so it equals $\pm x$ by the nondegeneracy of the
intersection form.

\emph{Step 5: the action modulo two.} The points of order two $(e_l,0)$ move with the roots, so the monodromy permutes them
as it permutes the roots. The Abel--Jacobi map $P\mapsto\int_\infty^P dz/w$ identifies $E_0$ with $\C/\Lambda$, where $\Lambda$ is the lattice
of the periods $\int_\gamma dz/w$, $\gamma\in H_1(E_0;\Z)$, compatibly with the monodromy; the points of order dividing two, the
point at infinity and the three points of order two, correspond to $\frac12\Lambda/\Lambda$, and $\gamma\mapsto\frac12\int_\gamma dz/w$ induces
an isomorphism of $H_1(E_0;\Z)/2H_1(E_0;\Z)$ onto this group, also compatible with the monodromy. Hence the reduction modulo two of
the action on $H_1$ is the action on the three nonzero elements of this group, the points of order two, that is, the
permutation of the roots, in agreement with Step~3.

\emph{Step 6: each generator acts by a transvection.} Shrink $D_1$ to a thin closed neighbourhood of the segment $[e_1,e_2]$, and
let $A_1\subset E_0$ be its preimage, an annulus with core $\delta_1$. Along the loop representing $\sigma_1$ the roots $e_1$ and $e_2$
exchange inside $D_1$, while $e_3$ and $\infty$ stay fixed; the double covers are canonically identified over the complement of
$D_1$, so the monodromy is realized by a homeomorphism $f$ of $E_0$ that is the identity outside $A_1$. By continuity $f$ fixes the two
boundary circles of $A_1$ pointwise, and since each of them is homologous in $A_1$ to $\pm\delta_1$, $f$ acts trivially on
$H_1(A_1;\Z)=\Z\delta_1$. Let $c$ be an arc in $A_1$ joining its two boundary circles and crossing $\delta_1$ once positively. Since $f$ fixes
the endpoints of $c$, the chain $f(c)-c$ is a cycle in $A_1$, and we define $k\in\Z$ by $f(c)-c\sim k\,\delta_1$ in $A_1$. This integer
does not depend on the arc: another such arc $c'$ satisfies $c'-c-b\sim j\,\delta_1$ for some integer $j$ and some chain $b$ in the
boundary circles, and applying $f$, which fixes $b$ and acts trivially on $H_1(A_1;\Z)$, gives $f(c')-f(c)-b\sim j\,\delta_1$, hence
$f(c')-c'\sim f(c)-c$; an arc crossing negatively gives $-k\,\delta_1$. Represent now $x\in H_1(E_0;\Z)$ by a closed curve $\gamma$ that meets
$A_1$ only in arcs joining its two boundary circles, each crossing $\delta_1$ once. Then $f(\gamma)-\gamma$ is the sum of the cycles
$f(c_i)-c_i$ over these arcs, and the signed number of arcs is the intersection number $\langle x,\delta_1\rangle$, so that
\[
 f_*(x)=x+k\,\langle x,\delta_1\rangle\,\delta_1 .
\]
In the language of mapping class groups, $f$ is isotopic to the Dehn twist about $\delta_1$ or to its inverse, according to the
direction of the half-turn, since the Dehn twist about the core of an annulus covers the half-twist exchanging the two
branch points \cite[\S9.4.1]{Farb2012}, and a Dehn twist acts on homology by such a transvection
\cite[Proposition~6.3]{Farb2012}; the argument above, completed in Step~7, establishes directly what is used here.
The loop representing $\sigma_2$ is carried to the loop of $\sigma_1$ by an orientation-preserving homeomorphism of the plane that
maps $D_2$ to $D_1$, $e_2$ to $e_1$ and $e_3$ to $e_2$, and which lifts to the double covers; its monodromy is therefore
$x\mapsto x+k\langle x,\delta_2\rangle\delta_2$, with the same $k$. Normalize $\delta_2$ by $\langle\delta_1,\delta_2\rangle=1$. In the basis
$(\delta_1,\delta_2)$ the two monodromies send $\delta_1\mapsto\delta_1$, $\delta_2\mapsto\delta_2-k\delta_1$, and $\delta_1\mapsto\delta_1+k\delta_2$,
$\delta_2\mapsto\delta_2$, so their matrices are
\[
 T_1=\begin{pmatrix}1&-k\\0&1\end{pmatrix},\qquad T_2=\begin{pmatrix}1&0\\k&1\end{pmatrix}.
\]

\emph{Step 7: the value of $k$.} The monodromy is a homomorphism defined on the fundamental group, which is $B_3$ by
\cref{prop:trefoil}, so $T_1T_2T_1=T_2T_1T_2$. A multiplication gives
\[
 T_1T_2T_1=\begin{pmatrix}1-k^2&k^3-2k\\k&1-k^2\end{pmatrix},\qquad
 T_2T_1T_2=\begin{pmatrix}1-k^2&-k\\2k-k^3&1-k^2\end{pmatrix},
\]
so that $k^3-2k=-k$, that is, $k^3=k$, and $k\in\{-1,0,1\}$. By Step~5 the monodromy of $\sigma_1$ modulo two is the transposition of
the points of order two over $e_1$ and $e_2$, which is not the identity, so $T_1\not\equiv\Id$ modulo two and $k$ is odd. Hence
$k=\pm1$. For $k=-1$ the matrices $T_1$ and $T_2$ are $A$ and $B$; for $k=1$ they become $A$ and $B$ in the basis $(\delta_1,-\delta_2)$. In
either case the monodromy is $\rho$ in a suitable basis, and by Step~5 its reduction modulo two is the action on the points of
order two.
\end{proof}

The full twist, which permutes no root, acts on the homology of the curves by $-\Id$, as the involution $w\mapsto-w$ of the
curves does. Finally, the coefficients of the leading effect in \cref{prop:spectrum} are cotangent sums of Dedekind type, and
the eigenvalues $1/(\omega^k-1)$ of $\lambda D(\alpha)$ are the inverses of the cyclotomic numbers $\omega^k-1$.

\subsection{Singularity theory, reflection groups and algebraic analysis}\label{sec:connections}
\Cref{lem:cubic} is an explicit right--left equivalence between the projection $\pi$ of the normalization plane and
Whitney's cusp map $\pi_{\rm cub}(p,z)=(p,z^3-pz)$ \cite{Whitney1955}: the identity $\pi_{\rm cub}\circ\Theta=\Phi\circ\pi$, with
$\Theta=(p\circ\pi,z)$ and $\Phi=(p,q)$ biholomorphisms near the origin, says $\pi=\Phi^{-1}\circ\pi_{\rm cub}\circ\Theta$, and the
distinguished section is sent to the curve $z=0$. The cusp of the singular set is the generic codimension-two singularity
of a projection, here forced by the datum.

\begin{proposition}[The Weyl group of type $A_2$]\label{prop:weyl}
Let $S_3$ act by permutations on $\mathfrak h=\{(z_1,z_2,z_3)\in\C^3:z_1+z_2+z_3=0\}$, the Cartan subalgebra of $\mathfrak{sl}_3$ with
its Weyl group $W(A_2)$, generated by the reflections in the hyperplanes $z_i=z_j$. The functions
$p=-(z_1z_2+z_1z_3+z_2z_3)$ and $q=z_1z_2z_3$ are algebraically independent generators of the $S_3$-invariant polynomials on
$\mathfrak h$; the functions $z_1$ and $p$ are algebraically independent generators of the invariants of the stabilizer $S_2$
of $z_1$; and in these coordinates the quotient map $\mathfrak h/S_2\to\mathfrak h/S_3$ is $\pi_{\rm cub}(p,z_1)=(p,z_1^3-pz_1)$. The
image of the reflecting hyperplanes is the cusp, since $\prod_{i<j}(z_i-z_j)^2=4p^3-27q^2$. Consequently the covering $\pi$ of
the solution is, near the origin, equivalent to the germ at $0$ of the quotient map $\mathfrak h/S_2\to\mathfrak h/S_3$; the sum
$u_1+u_2+u_3$ of the determinations of $u$ is holomorphic on the base; the product $\prod_{i<j}(u_i-u_j)$ changes sign under
the transpositions; and its square is the function $\operatorname{Disc}(u)$ of \cref{prop:discriminant}.
\end{proposition}

\begin{proof}
\emph{Step 1: the invariants of $S_3$.} By the fundamental theorem on symmetric polynomials, the symmetric polynomials on
$\C^3$ are the polynomials in $e_1=z_1+z_2+z_3$, $e_2=z_1z_2+z_1z_3+z_2z_3$ and $e_3=z_1z_2z_3$. Every polynomial on $\mathfrak h$ that is
invariant under a subgroup of $S_3$ is the restriction of a polynomial on $\C^3$ invariant under the same subgroup, namely
of its composition with the equivariant projection $z\mapsto z-\frac13e_1(z)(1,1,1)$ of $\C^3$ onto $\mathfrak h$. Since $e_1=0$ on
$\mathfrak h$, the $S_3$-invariants on $\mathfrak h$ are the polynomials in $e_2=-p$ and $e_3=q$. They are algebraically independent,
because the map $z\mapsto(p,q)$ from $\mathfrak h$ to $\C^2$ is onto, every pair $(p,q)$ being realized by the roots of $z^3-pz-q$.

\emph{Step 2: the invariants of $S_2$.} The same restriction argument shows that the invariants of the transposition of $z_2$ and
$z_3$ are the restrictions of the polynomials in $z_1$, $z_2+z_3$ and $z_2z_3$. On $\mathfrak h$, $z_2+z_3=-z_1$ and
\[
 p=-\bigl(z_1(z_2+z_3)+z_2z_3\bigr)=z_1^2-z_2z_3,\qquad\text{so}\qquad z_2z_3=z_1^2-p ,
\]
and the invariants are the polynomials in $z_1$ and $p$, which are algebraically independent, the map $z\mapsto(z_1,p)$ being
onto.

\emph{Step 3: the quotient map.} The inclusion of the $S_3$-invariants into the $S_2$-invariants is the map
$\mathfrak h/S_2\to\mathfrak h/S_3$, which in these coordinates sends $(z_1,p)$ to $(p,q)$ with
$q=z_1z_2z_3=z_1(z_1^2-p)=z_1^3-pz_1$.

\emph{Step 4: the reflecting hyperplanes.} The roots of $z^3-pz-q$ are $z_1,z_2,z_3$, so $\prod_{i<j}(z_i-z_j)^2$ is the discriminant
of $z^3-pz-q$, which is $-4(-p)^3-27(-q)^2=4p^3-27q^2$ by the formula $-4a^3-27b^2$ for the discriminant of $z^3+az+b$. It
vanishes exactly on the hyperplanes $z_i=z_j$, whose image is therefore the cusp.

\emph{Step 5: the covering of the solution.} By \cref{lem:cubic}, $\pi=\Phi^{-1}\circ\pi_{\rm cub}\circ\Theta$ with $\Theta$ and $\Phi$
biholomorphisms near the origin, and by Step~3, $\pi_{\rm cub}$ is the quotient map in the coordinates $(z_1,p)$ and $(p,q)$.

\emph{Step 6: the trace and the discriminant of the solution.} The trace of the multiplication by $U$ on the free
$\OO_B$-module $\cA_B$ is an element of $\OO_B$. Over a regular base point with roots $z_1,z_2,z_3$, the fibre algebra
$\cA_B\otimes\C=\C[Z]/(Z^3-pZ-q)$ is identified with $\C^3$ by evaluation at the three roots, by the Chinese remainder theorem;
in this identification the multiplication by $U$ is diagonal, with entries the values $u_1,u_2,u_3$ of $U$ on the three
sheets, and its trace is $u_1+u_2+u_3$. Hence $u_1+u_2+u_3$ is the restriction of a holomorphic function on the base. The
monodromy permutes the $u_l$ (\cref{prop:trefoil}), and a transposition multiplies $\prod_{i<j}(u_i-u_j)$ by $-1$; its square is
invariant, and it is $\operatorname{Disc}(u)$, holomorphic by \cref{prop:discriminant}.
\end{proof}

In terms of the square of \cref{sec:depressed}, the proposition adds a column,
\[
\begin{tikzcd}[column sep=5.2em,row sep=3.2em]
 \mathfrak h/S_2 \arrow[r,"{(p,\,z_1)}","\cong"'] \arrow[d] & \C^2_{p,z} \arrow[d,"\pi_{\rm cub}"] \\
 \mathfrak h/S_3 \arrow[r,"{(p,\,q)}","\cong"'] & \C^2_{p,q}
\end{tikzcd}
\]
in which the horizontal maps are given by the invariants and the left vertical map is the quotient map. Glued to that
square along $\pi_{\rm cub}$, it identifies the covering of the solution with the quotient of the Cartan subalgebra of
$\mathfrak{sl}_3$ by the stabilizer of a coordinate, mapped to its quotient by the Weyl group.

The roots themselves satisfy a linear system of differential equations in the coefficients of the cubic. Its two Euler
equations express the two homogeneities of a root, which is unchanged when the polynomial is multiplied by a constant
and is multiplied by $c$ when the coefficients $a_1$ and $a_3$ are divided by $c$ and $c^3$, and its third equation is
the relation between the exponents of the three monomials.

\begin{proposition}[The roots as $A$-hypergeometric functions]\label{prop:gkz}
Let $z(a)$ be a simple root of $f_a(\zeta)=a_3\zeta^3+a_1\zeta+a_0$, depending holomorphically on $a=(a_0,a_1,a_3)$ near a point where
it is simple. Then
\begin{equation}\label{eq:gkz}
 a_0\partial_{a_0}z+a_1\partial_{a_1}z+a_3\partial_{a_3}z=0,\qquad
 a_1\partial_{a_1}z+3a_3\partial_{a_3}z=-z,\qquad
 \partial_{a_0}^2\partial_{a_3}z=\partial_{a_1}^3z :
\end{equation}
the root satisfies the $A$-hypergeometric system of Gelfand, Kapranov and Zelevinsky
\cite[\S3.1, pp.~104--105]{Saito2000} with
$A=\{(1,0),(1,1),(1,3)\}$ and parameter $(0,-1)$. The roots of $z^3=pz+q$ are its values at $(a_0,a_1,a_3)=(-q,-p,1)$.
\end{proposition}

\begin{proof}
\emph{Step 1: a residue formula.} Let $a^0$ be the base point and $C$ a small circle about the simple root $z(a^0)$ enclosing no
other root. For $a$ near $a^0$ the only zero of $f_a$ inside $C$ is $z(a)$, and it is simple, so the residue theorem gives
\[
 z(a)=\frac1{2\pi i}\oint_C\zeta\,\frac{f_a'(\zeta)}{f_a(\zeta)}\,d\zeta ,
\]
the residue of $\zeta f_a'/f_a$ at a simple zero being the zero itself; the integrand is holomorphic in $a$ on $C$, so the
formula may be differentiated under the integral sign.

\emph{Step 2: the derivatives.} Since $\partial_{a_i}f_a(\zeta)=\zeta^i$, one has
$\partial_{a_i}(f_a'/f_a)=\partial_\zeta(\partial_{a_i}\log f_a)=\partial_\zeta(\zeta^i/f_a)$, and an integration by parts on the closed curve $C$
gives
\[
 \partial_{a_i}z=\frac1{2\pi i}\oint_C\zeta\,\partial_\zeta\Bigl(\frac{\zeta^i}{f_a}\Bigr)d\zeta=-\frac1{2\pi i}\oint_C\frac{\zeta^i}{f_a}\,d\zeta .
\]
Differentiating again, with $\partial_{a_j}f_a^{-k}=-k\,\zeta^jf_a^{-k-1}$, induction on the order gives, for indices
$i_1,\ldots,i_k\in\{0,1,3\}$,
\[
 \partial_{a_{i_1}}\cdots\partial_{a_{i_k}}z=(-1)^k(k-1)!\,\frac1{2\pi i}\oint_C\frac{\zeta^{\,i_1+\cdots+i_k}}{f_a^{\,k}}\,d\zeta ,
\]
which depends only on the order $k$ and on the sum $i_1+\cdots+i_k$.

\emph{Step 3: the system.} The derivatives $\partial_{a_0}^2\partial_{a_3}$ and $\partial_{a_1}^3$ have order three and index sums
$0+0+3=3=1+1+1$, so they agree on $z$. By Step~2,
$\sum_ia_i\partial_{a_i}z=-\frac1{2\pi i}\oint_C\frac{f_a}{f_a}\,d\zeta=0$ and
$a_1\partial_{a_1}z+3a_3\partial_{a_3}z=-\frac1{2\pi i}\oint_C\frac{\zeta f_a'(\zeta)}{f_a(\zeta)}\,d\zeta=-z$. These are the Euler operators of the
matrix with columns $(1,0),(1,1),(1,3)$ and parameter $(0,-1)$, and the integer relations among the columns are the multiples
of $2(1,0)-3(1,1)+(1,3)=0$, whose toric operator is $\partial_{a_0}^2\partial_{a_3}-\partial_{a_1}^3$.
\end{proof}

Summing the Cauchy formula of \cref{prop:cauchy} over the order of the primitive gives a generating function, an
exponential integral of the Airy type.

\begin{proposition}[A generating function for the normalized primitives]\label{prop:airy}
For $g\in\cA$ and $\varepsilon\in\C$, with $Q(\xi)=\xi^3-p\xi$,
\begin{equation}\label{eq:airy}
 \sum_{k\geqslant1}\varepsilon^k\,I^kg=\varepsilon\int_0^z\exp\bigl(\varepsilon(Q(z)-Q(\xi))\bigr)\,g(p,\xi)\,Q'(\xi)\,d\xi ,
\end{equation}
the series converging uniformly near the origin and for $\varepsilon$ in compact sets. For a monomial $g=\xi^j$ and $\varepsilon\neq0$ the
right-hand side is $\varepsilon e^{\varepsilon Q(z)}$ times an incomplete Airy integral: an integral of $\xi^jQ'(\xi)\exp(-\varepsilon(\xi^3-p\xi))$
along a segment from the origin.
\end{proposition}

\begin{proof}
\emph{Step 1: the bound.} By \eqref{eq:cauchy}, for $(p,z)$ in a compact polydisc where $g$ is holomorphic,
$|I^kg(p,z)|\leqslant\frac{N^{k-1}}{(k-1)!}\,|z|\sup|g\,Q'|$, where $N$ bounds $|Q(z)-Q(\xi)|$ for $\xi$ on the segment $[0,z]$. Hence the
series $\sum_k\varepsilon^kI^kg$ converges uniformly there, and for $\varepsilon$ in compact sets.

\emph{Step 2: the sum.} On the segment, the partial sums of $\sum_{k\geqslant1}\frac{\varepsilon^k}{(k-1)!}\bigl(Q(z)-Q(\xi)\bigr)^{k-1}$ converge
uniformly to $\varepsilon\exp\bigl(\varepsilon(Q(z)-Q(\xi))\bigr)$, so summing \eqref{eq:cauchy} multiplied by $\varepsilon^k$ and exchanging the sum
with the integral gives \eqref{eq:airy}.

\emph{Step 3: the Airy form.} The right-hand side of \eqref{eq:airy} is the product of $\varepsilon e^{\varepsilon Q(z)}$ with the
integral from $0$ to $z$ of the function $g(p,\xi)\,Q'(\xi)\,e^{-\varepsilon Q(\xi)}$. With $\xi=c\,\tau$ and $c^3=-1/(3\varepsilon)$, the exponent
$-\varepsilon(\xi^3-p\xi)$ becomes $\frac{\tau^3}3-y\tau$ with $y=-\varepsilon p\,c$, which is the exponent of the integrand of the Airy
function,
\[
 \operatorname{Ai}(y)=\frac1{2\pi i}\int\exp\Bigl(\frac{\tau^3}3-y\tau\Bigr)\,d\tau ,
\]
the integral being taken along a contour from $\infty e^{-i\pi/3}$ to $\infty e^{i\pi/3}$. Here the same exponential is integrated,
against a polynomial in $\tau$ when $g=\xi^j$, along a segment from the origin instead of the infinite contour.
\end{proof}

The branch differences of \cref{prop:branchdifference} are integrals along a path joining two roots $z_j$ and $z_i$ of
$Q(\xi)=q$. When the base point approaches a point of the branch curve at which these two roots merge, the path can be taken to
shrink to a point: it is a vanishing path of the singularity $A_2$ of $Q$. By Cauchy's theorem the integral depends only on the
two endpoints, so the analytic continuation of $u_i-u_j$ along a loop of the complement of the cusp is $u_{\pi(i)}-u_{\pi(j)}$, where
$\pi$ is the permutation of the roots along the loop; and the lift to the curve $E_{p,q}$ of an arc from $z_j$ to $z_i$ that avoids
the third root is the vanishing cycle on which the braid acts by the transvections of \cref{prop:modular}. In the theory of nonlinear waves, the case $m=2$ is the
$p$-system of the nonlinear string \cite{Zabusky1962}, the universal cubic is the self-similar Burgers profile at a preshock
\cite{Eggers2009,Buckmaster2022a}, and the regularizations of the cusp by viscosity or dispersion lead to the Pearcey integral
and to the universality conjectured by Dubrovin \cite{Dubrovin2006}, which are natural continuations of the present study.

These structures do not add hypotheses to the theorems; they explain them. The knot explains the monodromy, the
reflection group explains the trace and the discriminant, the elliptic curve explains the arithmetic of the
monodromy, and the vanishing paths explain the fold exponent. The last section collects what remains open.

\section{Open problems}\label{sec:perspectives}

The results of this paper answer the existence question of Conjectures~7.1 and~7.4 of \cite{Dutykh2025},
replace their implicit uniqueness expectation by a classification, and connect the complex solutions with the
real shock. Several questions remain open, and we state them in the order in which they arise from the paper.

The classification of \cref{thm:classification} raises a selection problem. The iterative scheme proposed in
\cite{Dutykh2025} for $m=2$ was iterated from different initializations, and the truncated iterations appeared to approach
a common fixed point; since that scheme
also imposes conditions on the coefficients of the expansion, it presumably selects one germ $\mathfrak b$, and
identifying which one, by a property of the solution rather than of the scheme, is a natural question. For $m=2$
a second datum would remove the freedom: if two germs of \cref{thm:classification} first differ at the order $t^n$, the
traces of $\partial_tu$ of the two solutions on the initial covering first differ at the order $s^{3n+3}=x^{n+1}$
(\cref{thm:leading}). The map from the germ
$\mathfrak b$ to the holomorphic part of this trace, its part in integer powers of $x$, is therefore triangular: the
coefficient of $x^{n+1}$ depends only on the coefficients of $\mathfrak b$ up to $t^n$, and on the last of them through a
nonzero factor. Whether a ramified Cauchy problem with the two traces of $u$ and $\partial_tu$ is well posed in the class
of normalized solutions, with the holomorphic part of the second trace prescribed and its ramified part determined,
is open.

For $m=2$ the companion system is the $p$-system, and the hodograph transformation offers an independent route, the
one by which Zabusky solved the nonlinear string \cite{Zabusky1962}. With
$v=u_x$, the Riemann invariants $R_\pm=u_t\pm\frac23a(v)^3$ of the selected branch and $r=u_t-F_1(v)$, the Jacobian of the
map $(t,s)\mapsto(R_+,R_-)$ is $2a(v)(v_tr_s-v_sr_t)$, because $R_+-R_-=\frac43a(v)^3$, $R_-=r+\frac13\lambda^3$ and $a'=1/(2a)$. At the vertex,
$r_s=0$ and $v_s=\beta=2\lambda\mu$, while the first equation of \eqref{eq:goursat} and the derivative in $t$ of the boundary
condition $r=v(a(v)-\mathfrak bJ)-F_1(v)$ on $s=0$ give $v_t=\mathfrak b(0)\beta-r_t/(2\lambda)$ and $r_t=\frac\lambda2v_t+\mathfrak b(0)\lambda^2\mu$,
the term in $\mathfrak b'(0)$ carrying the factor $J=0$; hence $r_t=\frac85\mathfrak b(0)\lambda^2\mu$, as in \eqref{eq:zetastar}, with
$\mathfrak b(0)=\frac\nu3$, and the Jacobian there is $-\frac{32}{15}\nu\lambda^4\mu^2$. For $\nu\neq0$ the map is therefore a local
diffeomorphism near the vertex, for every normalized solution. In these coordinates $x_+=a(v)\,t_+$ and $x_-=-a(v)\,t_-$,
the subscripts denoting derivatives in $R_+$ and $R_-$, and with $d=R_+-R_-$ the time and the position satisfy the two
Euler--Poisson--Darboux equations $6d\,t_{+-}=t_+-t_-$ and $6d\,x_{+-}=x_--x_+$. These are the equations of parameters
$\frac16$ and $-\frac16$ that Zabusky derived for the nonlinear string and solved by Riemann's method, with a Legendre
function, hence a Gauss hypergeometric function, as Riemann function
\cite[\S\S3--4, eqs.~(3.24), (3.25) and~(4.24), pp.~1031--1033]{Zabusky1962}; this may make the classification completely explicit for $m=2$, the free germ becoming a
Goursat datum of a linear problem. For $\nu=0$ the Jacobian vanishes at the vertex for every
normalized solution, whether a simple wave or not. It is still a nonzero analytic germ for every solution that is not a
simple wave: the third equation of \eqref{eq:goursat}, $r_s=J\EE\,r_t$, writes it as $2a(v)(J\EE\,v_t-v_s)\,r_t$, whose
middle factor equals $-\beta$ at the vertex, and $r_t\equiv0$ would give $r_s\equiv0$, hence $r\equiv r(0,0)=0$, a simple
wave. The map is then a local diffeomorphism on a dense open set near the vertex, and this route must first resolve
the vertex itself. Both cases remain to be carried out.

The shock of \cref{thm:shock} is a germ on a horn of width $O(t^{3/2})$, matched to the incident sheets; it is
not the solution of a Cauchy problem. For $m=2$ the Cauchy problem near a generic preshock has an entropy
solution on a full neighbourhood of the vertex, unique among the piecewise smooth solutions with one shock
\cite{Lebaud1994,Chen2001a,Kong2002}, and it differs from
the germ near the front (\cref{rem:entropysolution}). Whether that solution admits an analytic description in the
variables $\sqrt t$ and $(x-\varsigma(t))/t^{3/2}$, whether the coefficient of $t^2$ of its shock is $\sigma_4$, as it is
for the first approximate front of Chen and Dong (\cref{prop:incidentfront}), and at which order its front first
departs from $\varsigma$, are open. For $m>2$, where the companion system is not hyperbolic, even the right notion of
admissibility is unclear, and \cref{thm:barycentre} suggests that the choice of conservation laws matters at the
order $t^2$. The regularizations of the cusp by viscosity or by
dispersion, which for the Burgers equation lead to the Pearcey integral and to the universality conjectured by
Dubrovin \cite{Dubrovin2006}, have no counterpart yet for the equations studied here.

Finally, the construction of this paper uses the cubic only at its last step. Other orders of ramification,
general operators in one space variable and, above all, several space variables, where the branch loci become
discriminants of higher dimension such as the swallowtail, are the subject of Conjecture~9.2 of
\cite{Dutykh2025}, which we do not address here.

\clearpage
\appendix
\crefalias{section}{appendix}
\section{Notation}\label{sec:notation}

The symbols used in several sections are collected here, with the place where they are introduced.

\begingroup
\small
\setlength{\tabcolsep}{4pt}
\renewcommand{\arraystretch}{1.15}
\noindent\begin{tabular}{@{}>{\raggedright\arraybackslash}p{0.22\textwidth}
                        >{\raggedright\arraybackslash}p{0.55\textwidth}
                        >{\raggedright\arraybackslash}p{0.17\textwidth}@{}}
\toprule
Symbol & Meaning & Where \\
\midrule
$m$ & order of the equation; the companion jet has order $m-1$ & \eqref{eq:pde} \\
$\widehat f$, $\psi$, $f_k$ & datum on the initial covering $x=s^3$, $\widehat f=s^{3(m-1)}\psi$, lifted spatial derivatives & \cref{sec:data} \\
$\alpha,\beta,\gamma$ & coefficients of $f_{m-1}(s)=\alpha+\beta s+\gamma s^2+\cdots$ & \eqref{eq:highestjet} \\
$\lambda$, $a$, $g$ & root of $\lambda^m=\alpha$, branch of $w^{1/m}$ with $a(\alpha)=\lambda$, and $g=a'(\alpha)$ & \cref{sec:root}, \eqref{eq:aprime} \\
$\mu,\nu$ & coefficients of $a(f_{m-1}(s))=\lambda+\mu s+\nu s^2+\cdots$ & \eqref{eq:rootjet} \\
$\mathfrak b$, $b_*$, $\DD$ & transport parameter, normalized value $\nu/3$, transport field $\partial_t-\mathfrak b\partial_s$ & \cref{sec:parameter} \\
$(t,s)$, $\pi$, $X$, $J$ & normalization plane, projection $\pi=(t,X)$, its Jacobian $J=X_s$ & \cref{sec:parameter} \\
$\varrho$, $Y$, $K$ & characteristic label $s+\int_0^t\mathfrak b$ ($s+\frac\nu3t$ in \cref{sec:real,sec:shock}), projection and Jacobian in labels & \cref{sec:parameter,sec:effective} \\
$\Sigma_0$, $\Gamma_0$, $\chi$, $\kappa$ & distinguished section $s=0$, its image $x=\chi(t)$, $\kappa=-\chi'$ & \cref{sec:parameter,sec:adapted} \\
$v=V_0$, $V_j$, $\jj_{k,j}$, $U$ & lifted jets of order $m-1$, tower of lower jets, lifted solution $U=\jj_{0,0}$ & \cref{prop:jettower} \\
$F_j$, $r_j$, $\rr$ & integral curve of the eigenvector, transverse coordinates $r_j=V_j-F_j(v)$ & \eqref{eq:Fj}, \eqref{eq:rdef} \\
$\varpi$, $D$, $\BB$, $\EE$, $\HH$ & coefficients and boundary map of the Goursat system & \eqref{eq:varpiD}--\eqref{eq:Hboundary} \\
$h$ & corner vector $(j\lambda^j/m)_j$ & \eqref{eq:cornerconstants} \\
$\Delta$ & discriminant $4p^3-27q^2$ of $z^3-pz-q$ & \cref{sec:normalizedprimitive} \\
$I$, $I^k$ & normalized primitive with respect to $q$, vanishing on $z=0$ & \cref{def:primitive} \\
$\cA$, $\OO$, $\cA^{(k)}$ & functions on the covering, on the base, with $k$ holomorphic $q$-derivatives & \cref{sec:primitives} \\
$\zeta$, $P$, $Q$, $\delta$, $\ealg$ & Weierstrass generator, its depressed cubic, value on the section, correction & \cref{sec:depressed} \\
$z$, $p$, $q$ & cubic generator and base coordinates, $z^3=pz+q$ & \cref{lem:cubic} \\
$\Phi$, $\Theta$, $T$, $\mathcal Y$ & base map $(p,q)$, coordinates $(p\circ\pi,z)$ of the normalization plane, inverse of $\Phi$ & \cref{lem:cubic,sec:qderivatives} \\
$G_r$, $A_j$ & holomorphic $q$-derivatives of $U$, amplitudes in the basis $(1,z,z^2)$ & \cref{prop:qholomorphic}, \eqref{eq:amplitudes} \\
$\omega$, $\theta_k$ & primitive $m$th root of unity, eigenvalues $\theta_k/\lambda$ of $D(\alpha)$ & \cref{prop:spectrum} \\
$\mathbf V_*$, $\mathbf e_*$ & corner state and selected eigenvector there & \cref{sec:universal} \\
$x_{\min}$, $x_{\max}$ & the two folds of the real cusp & \eqref{eq:cuspvalues} \\
$\mathbf P$, $\mathcal F$, $A$, $M$, $\delta_0$, $\mathbf e(A)$ & weak jet, flux, opposite front speed, mean state, jump, $(1,A,\ldots,A^{m-1})^{\mathsf T}$ & \cref{sec:jump} \\
$\hat q$, $\Phi_m$ & position $q/p^{3/2}$ inside the cusp, jump functional of the potential & \eqref{eq:Phim} \\
$\varsigma$, $\sigma_4$, $\zeta_*$ & shock front, its coefficient of $t^2$, corner value $\widetilde v_t(0,0)$ & \eqref{eq:front} \\
$\vartheta$, $\eta$, $\Omega_{\rm c}$ & blow-up variables $t=\vartheta^2$, $x=\varsigma+\vartheta^3\eta$, horn & \eqref{eq:horn} \\
$W_j$, $c_j$ & potentials of the conservation laws, coefficients of $t^2$ of their fronts & \cref{thm:barycentre} \\
\bottomrule
\end{tabular}
\endgroup

\section*{Funding}
The authors received no funding for this work.

\section*{Conflict of interest}
The authors declare that they have no conflict of interest.

\end{document}